\documentclass[11pt]{amsart}
\usepackage[english]{babel}
\usepackage{pgf}
\usepackage[utf8]{inputenc}
\usepackage[centering, margin={1in, 0.5in}, includeheadfoot]{geometry}
\usepackage{mathtools}
\usepackage[normalem]{ulem}
\usepackage{array}
\usepackage{tabularx}
\usepackage{graphicx}
\usepackage{amsmath}
\usepackage{amssymb}
\usepackage{amsthm}
\usepackage{enumerate}
\usepackage{tikz}
\usetikzlibrary{arrows}
\usepackage{tkz-euclide}
\usepackage{pgfplots}
\usepackage{color}
\usepackage{xcolor}
\definecolor{myred}{rgb}{0.2,0,0}
\definecolor{myblue}{rgb}{0,0,0.6}
\definecolor{mygreen}{rgb}{0,0.2,0}
\usepackage[colorlinks=true,linkcolor=myred,citecolor=myblue,urlcolor=mygreen]{hyperref}
\usepackage{enumitem}
\usepackage{bm}
\usepackage{bbm}
\usetikzlibrary{shapes,shapes.geometric,arrows,fit,calc,positioning,arrows,automata,snakes,}

\usepackage{scalerel}
\usepackage{needspace}

\numberwithin{equation}{section}

\allowdisplaybreaks

\newcommand{\N}{\mathbb{N}}
\newcommand{\Z}{\mathbb{Z}}
\newcommand{\R}{\mathbb{R}}
\newcommand{\Q}{\mathbb{Q}}
\newcommand{\C}{\mathbb{C}}

\newcommand{\U}{\mathbb{U}}

\newcommand{\K}{\mathbb{K}}

\newcommand{\comment}[1]{}

\newcommand{\A}{\mathcal{A}}

\newcommand{\E}{\mathop{\mathbb{E}}}

\DeclareMathOperator{\e}{\mathrm{e}}

\DeclareMathOperator{\eps}{\epsilon}
\DeclareMathOperator{\ind}{\mathbf{1}}

\DeclareMathOperator{\lcm}{\mathrm{lcm}}
\DeclareMathOperator{\tr}{\mathrm{tr}}

\newcommand{\floor}[1]{\left\lfloor #1 \right\rfloor}
\newcommand{\cb}[1]{\left\{#1 \right \}}

\newcommand{\abs}[1]{\left| #1 \right|}
\newcommand{\norm}[1]{\left\| #1 \right\|}

\newcommand{\rb}[1]{\left( #1 \right)}
\renewcommand{\le}{\operatorname{\leqslant}}
\renewcommand{\ge}{\operatorname{\geqslant}}
\renewcommand{\leq}{\operatorname{\leqslant}}
\renewcommand{\geq}{\operatorname{\geqslant}}
\newcommand{\Id}{\mathbbm{1}}

\newtheorem{theorem}{Theorem}[section]
\newtheorem{lemma}[theorem]{Lemma}
\newtheorem{corollary}[theorem]{Corollary}
\newtheorem{proposition}[theorem]{Proposition}

\newcounter{Cequ}
\newcounter{Caux}

\newenvironment{CAlign}
  {\setcounter{Caux}{\value{equation}}
   \setcounter{equation}{\value{Cequ}}
   
   \align} 
  {\endalign 
   \setcounter{Cequ}{\value{equation}}
   \setcounter{equation}{\value{Caux}}
  }

\theoremstyle{definition}

\newtheorem*{definition*}{Definition} 

\theoremstyle{remark}
\newtheorem*{remark}{Remark}
\newtheorem*{example}{Example}

\tikzset{
	state/.style={draw,ellipse}
}

\newcommand{\Con}{\mathcal{C}}

\usepackage{xparse,etoolbox}

\let\standardsum\sum
\RenewDocumentCommand{\sum}{e{_^}}{
    \ifstrequal{#2}{*}
        {\mathchoice
            {\sideset{}{^*}\standardsum
             \IfNoValueF{#1}{_{#1}}}
            {\standardsum\IfNoValueF{#1}{_{#1}}^*}
            {\standardsum\IfNoValueF{#1}{_{#1}}^*}
            {\standardsum\IfNoValueF{#1}{_{#1}}^*}}
        {\standardsum
         \IfNoValueF{#1}{_{#1}}
         \IfNoValueF{#2}{^{#2}}}
}

\begin{document}
	\selectlanguage{english}
	\title{Prime numbers in several bases}

\author[C. M\"ullner]{Clemens M\"ullner}
\address{Institute of Discrete Mathematics and Geometry, TU Wien, Austria}
\email{clemens.muellner@tuwien.ac.at}

\author[A. Shubin]{Andrei Shubin}
\address{Institute of Analysis and Number Theory,
TU Graz, Austria}
\email{andrei.shubin@tugraz.at}

	\begin{abstract} 

            We prove the Prime Number Theorem for sets of integers $n \in \N$ satisfying $r$~simultaneous congruence conditions of the form
            \[
                s_{q_i} (n) \equiv \ell_i \bmod m_i, \qquad 1 \le i \le r,
            \] where $s_{q_i} (n)$ denotes the sum of digits of $n$ in base $q_i$ under the standard assumptions $\gcd(q_i, q_j)=1$ for $i \neq j$ and $\gcd(m_i, q_i-1) = 1$. This improves upon a previous result of Drmota, Mauduit, and Rivat, who established the PNT for two different bases.
            More generally, we show that the PNT holds for the intersection of any fixed number of (primitive) automatic sets, thereby extending the work of the first author.
            
            Additionally, we show that such sets admit an analogue of the Bombieri–-Vinogradov Theorem with an optimal level of distribution, significantly extending the work of Spiegelhofer.

            Finally, we prove a local central limit theorem for the set of primes $p$ satisfying two simultaneous local restrictions:
            \[
                s_{q_1} (p) = k_1, \quad  s_{q_2} (p) = k_2,
            \] thereby improving another result of Drmota, Mauduit, and Rivat, where they considered a single base. 

            All of these seemingly unrelated results stem from one general estimate for exponential sums, which we will obtain using Gowers uniformity norms and a higher-dimensional $\beta$-sieve. 
	\end{abstract}

		\maketitle


    \section{Introduction}
    \label{sec_intro}

    \subsection{Gelfond problems} 

    In 1967, Gelfond~\cite{Gelfond} showed that sums of digits of integers are uniformly distributed among the residue classes modulo any fixed number. Precisely, denote by $s_q (n)$ the sum of digits of $n$ in base $q \ge 2$ and fix numbers $m \ge 2$ and $0 \le \ell < m$. Then from~\cite{Gelfond} it follows that
    \[
        \sum_{n \le x} \Id \Big( s_q (n) \equiv \ell \bmod m \Big) = \frac{x}{m} + O\big( x^{1-\xi} \big)
    \] with an explicit $\xi > 0$. In fact, Gelfond's result is more general: he proved the equidistribution of sums of digits along arithmetic progressions $d\N + a$ and along squarefree numbers. Precisely, assuming $\gcd(m, q-1)=1$, from~\cite{Gelfond} one gets
    \begin{align*}
        \sum_{\substack{n \le x \\ n \equiv a \bmod d}} \Id \Big( s_q (n) \equiv \ell \bmod m \Big) &= \frac{x/d}{m} + O_{q,m} \big( x^{1-\xi_1} \big), \\
        \sum_{n \le x} \mu^2 (n) \Id \Big( s_q (n) \equiv \ell \bmod m \Big) &= \frac{x / \zeta(2)}{m} + O_{q,m} \big( x^{1-\xi_2} \big)
    \end{align*} with certain $\xi_1, \xi_2 > 0$. The first result is uniform in $a$ and $d$; in particular, it applies to $d$ growing as a power of $x$ depending on $\xi_1$. 
    The restriction $\gcd(m, q-1)=1$ is used to rule out the obvious arithmetic obstruction arising from the congruence $n \equiv s_q (n) \bmod q-1$.
    The crucial ingredient behind the proof of the second formula is a standard bilinear decomposition of sums over squarefree numbers:
    \[
        \sum_{n \le x} \mu^2 (n) f(n) = \sum_{d \le \sqrt{x}} \mu(d) \sum_{n \le x / d^2} f(d^2 n),
    \] which reduces it to the first result with $n \equiv 0 \bmod d^2$. Thus, one can establish similar formulas along all subsequences which can be sufficiently well approximated by arithmetic progressions with sufficiently small difference. 
    The problem might become significantly harder when such a decomposition is not easily available. Gelfond~\cite{Gelfond} proposed several problems concerning such subsequences: \\

    \textit{Problem 1 (Independence in two bases)} For integers $q_1, q_2, m_1, m_2 \ge 2$ such that $\gcd(q_1, q_2) = \gcd(m_1, q_1-1) = \gcd(m_2, q_2 - 1) = 1$, show that
    \[
        \sum_{n \le x} \Id \Big( s_{q_1} (n) \equiv \ell_1 \bmod m_1 \Big) \Id \Big( s_{q_2} (n) \equiv \ell_2 \bmod m_2 \Big) = \frac{x}{m_1 m_2} + O\big( x^{1-\eta} \big)
    \] for any fixed $\ell_1, \ell_2$ with some $\eta > 0$. \\

    \textit{Problem 2 (Prime Number Theorem)} For integers $q, m \ge 2$ such that $\gcd(m, q - 1)= 1$ and any fixed $\ell \in \Z$, find an asymptotic formula for the sum over primes
    \[
        \sum_{p \le x} \Id \Big( s_q (p) \equiv \ell \bmod m \Big).
    \]

    \textit{Problem 3 (Asymptotics along polynomials)} For integers $q, m \ge 2$ such that $\gcd(m, q-1)=1$ and a polynomial $P(n)$ with integer coefficients taking values in $\Z_{>0}$ and any fixed $\ell \in \Z$, find an asymptotic formula for the sum
    \[
        \sum_{n \le x} \Id \Big( s_q (P(n)) \equiv \ell \bmod m \Big).
    \]

    Problem~1 naturally generalizes to any number of  bases $q_1, \ldots, q_r$. In this form it was completely solved by~Kim~\cite{Kim} after partial progress by B\'esineau~\cite{Besineau}. 
    
    Problem~2 was famously resolved by Mauduit and Rivat in~\cite{MR2010}. They found that the main term in the asymptotics for the sum in Problem~2 is equal to $\frac{\pi(x)}{m}$, thus showing the equidistribution of sums of digits of primes (for partial progress, see also~\cite{FM1996_1, FM1996_2, DT06}). 
    The essential tool in their approach is using a version of van der Corput's inequality on sums of digits via the \textit{carry property} combined with a standard bilinear decomposition of prime sums and showing that the discrete Fourier coefficients of $n\mapsto \e(\alpha s_q(n))$ are small whenever $(q-1) \alpha \notin \Z$.

    Additionally, Mauduit and Rivat solved Problem~3 for $P(n) = n^2$~\cite{MR2009}, while the case $P(n) = n^3, q = m = 2$ was recently solved by Spiegelhofer in~\cite{Spieg_cubes} via the novel approach developed by him earlier in~\cite{Spiegelhofer20}. 

    One further direction is to study the hybrid versions of Gelfond's problems. We would like to mention in particular the hybrid of Problems~1 and~2 that concerns the behavior of sums of digits of primes in several bases and the hybrid of Problems~2 and~3 that deals with sums of digits of polynomial values at primes.

    In the first direction, Drmota, Mauduit, and Rivat~\cite{DMR20} made substantial progress: they showed that the sum of digits of prime numbers is equidistributed in two different bases simultaneously (under the assumptions of \textit{Problem 1}):
    \[
        \sum_{p \le x} \Id \Big( s_{q_1} (p) \equiv \ell_1 \bmod m_1 \Big) \Id \Big( s_{q_2} (p) \equiv \ell_2 \bmod m_2 \Big) =
        \frac{\pi(x)}{m_1 m_2} + O\Big(x \exp\big( -c \frac{\log x}{\log \log x} \big) \Big).
    \]

    One main ingredient in their work was the use of Baker's theorems on linear forms in logarithms together with the p-adic version of the Subspace Theorem due to Schlickewei. Crucially, this approach was not directly applicable to three or more different bases due to Diophantine difficulties that arise when one has to control a growing number of frequencies with different denominators. Moreover, it limited the saving in the error term.
    
    As our first theorem, we extend the result in~\cite{DMR20} to an arbitrary number of bases with a power-saving error term:

    \begin{theorem} \label{main_thm_bases}
	Let $q_1, \ldots, q_r$; $m_1, \ldots, m_r$ and $\ell_1, \ldots, \ell_r$ be integers such that for each $1 \le i \le r$ we have $q_i, m_i \ge 2$, $\gcd(m_i, q_i - 1) = 1$, and for each $1 \le i \neq j \le r$ we have $\gcd(q_i, q_j)=1$. Then there is $\xi > 0$ such that
		\begin{equation} \label{PNT_bases}
			\sum_{\substack{p \le x \\ p \in \mathcal{A}}} 1 = \frac{\pi(x)}{m_1 \ldots m_r} + O\big( x^{1-\xi} \big),
		\end{equation} where
		$\mathcal{A} := \big\{ n \in \N: s_{q_i} (n) \equiv  \ell_i \bmod m_i \ \text{for all } 1 \le i \le r        \big\}$, and both $\xi$ and the implied constant depend only on $q_1, \ldots, q_r$, $m_1, \ldots, m_r$. 
    \end{theorem}

    \begin{remark}
        A similar approach can be applied to show M\"obius orthogonality along this set:
        \[
    \sum_{\substack{n\leq x\\n\in\mathcal A}}\mu(n)
    =
    \frac{1}{m_1\cdots m_r}
    \sum_{n\leq x}\mu(n)
    +O(x^{1-\xi}).
\]
    This result was already proved by Drmota, Lema\'nczyk, Rivat and the first author in~\cite{survey}, but without an explicit error term.
    \end{remark}

    \begin{remark}
        All of these problems become easier for sufficiently large bases. For example, the third problem of Gelfond was solved in~\cite{DMR_polynomials}, where the base $q \ge q_0(d)$ was assumed to be sufficiently large depending on the degree $d$. More recently, the equidistribution of sums of digits at squares of primes was established in~\cite{DR25} for all sufficiently large prime bases. 
    \end{remark}

The main analytic input to Theorem~\ref{main_thm_bases} and
the local theorem below (Theorem~\ref{local_thm}) is a uniform
estimate for exponential sums involving sums of digits.
To compare it with earlier work, put $d_i:=q_i-1$.
Specialized to sums of digits, the estimate of Drmota, Mauduit, and Rivat~\cite[Theorem~3]{DMR20} takes the form
\begin{align*}
    \bigg|
        \sum_{n\leq x}\Lambda(n)
        e\big(
            \alpha_1s_{q_1}(n)+\alpha_2s_{q_2}(n)+\theta n
        \big)
    \bigg|
     & \\
    \ll x\exp\Big(-c\frac{\log x}{\log\log x}\Big) &+ 
    (\log x)^A
    x^{
        1-
        \frac{c_1\norm{d_1\alpha_1}^2}
             {\log(\norm{d_1\alpha_1}^{-1})}
        -
        \frac{c_2\norm{d_2\alpha_2}^2}
             {\log(\norm{d_2\alpha_2}^{-1})}
    },
\end{align*}
uniformly for $(\alpha_1,\alpha_2,\theta)\in\R^3$ with
$d_1\alpha_1,d_2\alpha_2\notin\Z$, where
$A,c,c_1,c_2>0$ depend only on the bases.

In contrast, for any fixed number of pairwise coprime bases,
our method gives 
\begin{align*}
    \bigg|
        \sum_{n\leq x}\Lambda(n)
        e\Big(\sum_{i=1}^r\alpha_i s_{q_i}(n)+\theta n\Big)
    \bigg|
    \ll
    x^{1-c_{\mathbf{q}}\sum_{i=1}^r\norm{d_i\alpha_i}^2},
\end{align*} uniformly for all
$(\alpha_1,\ldots,\alpha_r,\theta)\in\R^{r+1}$, with
$c_{\mathbf{q}} > 0$ depending only on the bases.
This bound follows from Proposition~\ref{th_PNT_technical} and the uniform Gowers norm estimates for sums of digits. 
In fact, we treat $\e(n\theta)$ as a function with the carry property (see below) in an additional base $q_{r+1}$ chosen to be coprime to each of $q_1,\ldots,q_r$.

This improves the estimate in~\cite[Theorem~3]{DMR20} in three respects. First, it applies to an arbitrary fixed number of bases. Second, it completely removes the term $\exp(-\frac{\log x}{\log \log x})$ and removes the logarithmic denominators, thus giving a genuine power saving when at least one of the factors $d_i \alpha_i$ is far from an integer. These improvements come from multiple digit truncations, which are done essentially independently for each base, reducing the bound to a product of Gowers norms. This avoids the simultaneous Fourier and Diophantine analysis of the different bases and, in particular, avoids using Baker's theorem in the estimate of the type I and type II sums. In fact, these two improvements are already sufficient for~\eqref{PNT_bases}. The third and final improvement is that our bound has no factor $(\log x)^A$, and this turns out to be crucial for the result of Theorem~\ref{local_thm}. Its proof is based on the circle method, and, due to the limitations of the method on the major arcs, their width can be at most $\frac{K}{\sqrt{\log x}}$, where $K$ tends to infinity very slowly. The resulting saving of $\exp(-cK^2)$ on the minor arcs cannot compensate for any loss of a fixed power of $\log x$.
We note that the standard type I/II sums approach, together with the Gowers norm reduction, is \textit{not sufficient} to overcome this. That is why we additionally employ a presieve (more precisely, a higher-dimensional $\beta$-sieve) to eliminate this loss completely.

    \subsection{Level of distribution}

    By well-known techniques of Vinogradov, Vaughan, and Heath-Brown, the sums over primes can be decomposed into bilinear or multilinear weighted sums over integers:
    \begin{equation} \label{Type_I_II_general}
        \sum_{m \sim M} \sum_{k \sim K} a_m b_k f(mk).
    \end{equation} In this case, unlike for squarefree numbers, one has to consider sparse arithmetic progressions, e.g. one could possibly have $M \approx K \approx \sqrt{x}$, and the coefficients $a_m$ and $b_k$ can be generally non-smooth at the same time, in which case one is in the type II regime, which is usually harder. 
    When using these techniques one has some freedom to choose the ranges of $M, K$ one needs to consider. Following our approach we get type I estimates over a very wide range. They are in turn directly connected with the distribution of $f(n)$ along sparse arithmetic progressions. This naturally leads us to the definition of \textit{the level of distribution} (see also~\cite{Spiegelhofer20}):

    \begin{definition*}
        A given sequence $(c_n)_{n \ge 0}$ of complex numbers has level of distribution~$\theta$ with respect to given non-empty sets $\mathcal{Q}(d) \subseteq \mathcal{R}(d)$ of residue classes $\bmod~d$ if for all $\eps > 0$ and $A > 0$ one has
        \[
            \sum_{d \le x^{\theta - \eps}} \max_{0 \le y \le x} \max_{\substack{0 \le a < d \\ (a + d\Z) \in \mathcal{Q}(d)}} \bigg| \sum_{\substack{n \le y \\ n \equiv a \bmod d}} c_n - \frac{1}{|\mathcal{R}(d)|} \sum_{\substack{n \le y \\ (n + d\Z) \in \mathcal{R} (d)}} c_n \bigg| \ll \frac{1}{(\log x)^A} \sum_{n \le x} |c_n|.
        \]
    \end{definition*}
    
    The foundational example is the sequence of primes $c_n = \Lambda(n)$ along the sets $\mathcal{Q}(d) = \mathcal{R}(d) = (\Z / d\Z)^{\ast}$: in this case, Bombieri and Vinogradov obtained the level of distribution $\theta = \frac{1}{2}$. Their theorem has many applications, for example, the well-known works on bounded gaps between primes~\cite{Maynard, Zhang}. For generic sequences one expects level of distribution $\theta = 1$, which is essentially best possible. For example, for the sequence of primes the value $\theta = 1$ is predicted by the Elliott-Halberstam conjecture.  

    For the sums of digits the results giving $\theta = \frac{1}{2} + \delta$ with an explicit small $\delta > 0$ were known in some cases~\cite{FM1996_1}. After partial progress in~\cite{Mull-Spieg}, Spiegelhofer showed in~\cite{Spiegelhofer20} that the sum of digits in the case $m = q = 2$ (Thue--Morse sequence) admits the optimal level of distribution $\theta = 1$ using the powerful tool of Gowers uniformity norms~\cite{Kon19}. In fact, in~\cite{Spiegelhofer20} a similar result was established along Beatty sequences $\floor{\alpha n + \beta}$. As an application, it was shown that the Thue--Morse sequence is equidistributed along the Piatetski-Shapiro sequence $\floor{n^c}$ for all $1 < c < 2$ improving on a number of previous works~\cite{MR1995PS, MR2005PS, Spiegelhofer2014, Mull-Spieg}. This problem can be seen as a non-integer analogue of Gelfond's third question. Currently, it is open for any non-integer $c > 2$. Finally, we note that recently Toumi~\cite{Toumi} has extended the result in~\cite{Spiegelhofer20} to any $q, m \ge 2$ with $\gcd(m,q-1)=1$. 

    In this work, we show that the sets of integers $n \in \N$ satisfying \emph{multiple} congruence conditions 
    for sums of digits in \emph{any} given number of bases admit the optimal level of distribution. 
    In fact, we establish this result in the more general setting of intersections of an arbitrary number of \emph{automatic sets} (after subtracting the structured parts). We first state our theorem for the case of sums of digits:
    
    \begin{theorem} \label{main_thm_BV_bases}   
        Let $\mathcal{A}$ be the set from Theorem~\ref{main_thm_bases}. Then the sequence $\Id (n \in \mathcal{A})$ has the level of distribution $\theta = 1$ with respect to the sets $\mathcal{Q}(d) = \mathcal{R}(d) = (\Z / d\Z)$. Precisely, for any $\Theta > 0$ there exists an $\eps > 0$ such that for  any $D \leq N^{\Theta}$ one has
		\begin{equation} \label{BV1}
		\sum_{d \le D} \max_{\substack{0\leq a < d \\ 0 \le z       < y \le N}} \Big| \sum_{\substack{z < n \le y \\    nd+a \in \mathcal{A} }} 1 - \frac{y-z}{m_1 \ldots m_r} \Big| \le DN^{1-\eps}
            \end{equation} for all sufficiently large $N > 0$.
    \end{theorem}

    \begin{remark}
        Note that~\eqref{BV1} is stated in terms of the ``dual'' exponent $\Theta = \frac{\theta}{1 - \theta}$, since here we substitute $n \rightarrow nd+a$. Thus, $\theta \to 1$ corresponds to $\Theta \to \infty$. 
    \end{remark}

    \Needspace{6\baselineskip}

    \subsection{Automatic sequences}
    \subsubsection{Background}

    Automatic sequences, that is, sequences computable by finite automata, constitute one of the basic classes of sequences defined in terms of complexity (cf. the Chomsky hierarchy). Being both simple enough to be rigorously analysed and complex enough that interesting phenomena appear, they are the subject of extensive investigation in various branches of mathematics (e.g. analytic number theory, dynamical systems and combinatorics on words) and computer science.

    One particular example of this phenomenon comes from Prime Number Theorems. One can view the Prime Number Theorem in arithmetic progressions as the simple structure of periodic sequences not being able to ``destroy'' the random structure of the prime numbers.
    This was later extended to several other ``simple structures'' which famously include the Thue--Morse sequence (and other automatic sequences defined in terms of the sum of digits) by Mauduit and Rivat~\cite{MR2010} and later to all automatic sequences by the first author~\cite{Mullner17} (see also~\cite{Adamczewski2022}). We note that for general automatic sequences the frequencies along the primes need not exist.
    
    The already mentioned Thue--Morse sequence is one of the most famous automatic sequences. In fact, all the functions corresponding to the sum of digits in base $q$ modulo $m$ can be generated by finite automata. 
    Thus, it is very natural to consider more general automata instead of only the sum of digits.
    We first give a general definition:

    \begin{definition*}
        A \textit{deterministic finite automaton with output (DFAO)} $\mathcal{A}$ is a 6-tuple 
        $(Q, \Sigma, \delta, q_0, \Delta, \tau)$, where $Q$ is a finite set of states, $\Sigma$ is a finite input alphabet, $\delta:~Q~\times~\Sigma~\to~Q$ is a transition function, $q_0 \in Q$ is the initial state, $\Delta$ is a finite output alphabet, and $\tau: Q \to \Delta$ is an output function. A sequence $(a_n)_{n \in \N_0}$ is called \textit{$k$-automatic} for some $k\geq 2$ if there exists a DFAO $(Q, \Sigma, \delta, q_0, \Delta, \tau)$ with $\Sigma = \{0,\ldots, k-1\} =:\Sigma_k$ such that $a(n) = \tau(\delta(q_0, (n)_k))$, where $(n)_k$ denotes the base $k$ expansion of $n$ without leading $0$s with $(0)_k$ being the empty word $\varepsilon$. 
        Here and throughout the paper we always read the digits starting with the most significant digit. That is, we have $\delta(q, aw) = \delta(\delta(q,a),w)$ for all states $q\in Q$, letters $a\in \Sigma$ and words $w\in \Sigma^*$.
    \end{definition*}

    Below we present the transition diagram\footnote{Here the states are $q_0, q_1$, the transitions $\delta$ are given by the directed edges and the value of the output function is written in the state itself, separated by $/$. The initial state is indicated by start.} of the automaton corresponding to the \textit{Thue--Morse sequence}, which is simply $\Id (s_2 (n) \equiv 1 \bmod 2)$. It can be generated with the following automaton:

\begin{center}
\begin{tikzpicture}[->,>=stealth',shorten >=1pt,auto,node distance=2.8cm, semithick, bend angle = 15, cross line/.style={preaction={draw=white,-,line width=4pt}}, scale=1.0, transform shape, squarednode/.style={rectangle, draw=black!60, thick, minimum size=5mm}]

\node(I)	{start};
\begin{scope}[node distance=2.5cm]
\node[state](A)     [right of=I]              {$q_0 / 0$};
\end{scope}
\node[state]         (B) [right of=A] 			{$q_1 / 1$};

\path [every node/.style={font=\footnotesize}, pos = 0.46]
(I) edge 		  node 		 {}      (A)
(A) edge 	[bend left]	  node 		 {1}      (B)
edge [loop above] node [pos=0.5] {0} 	(A)
(B) edge 	[bend left]	  node 		 {1}      (A)
edge [loop above] node 		[pos=0.5] 	{0}	(B);
\end{tikzpicture}
\end{center}

    Therefore, if we repeatedly apply it to the inputs $(0)_2, (1)_2, (2)_2, (3)_2, (4)_2, (5)_2, \ldots$, it will produce the output
    \[
        01101001100101101001011001101001\ldots.
    \] Another prominent example of an automatic sequence is the \textit{Rudin--Shapiro sequence}, which counts the parity of the number of (possibly overlapping) blocks ``$11$'' in the binary expansion of $n$. Informally, the $n$-th element of an automatic sequence can be computed by reading the base $k$ expansion of $n$ while only using bounded memory. For example, the Thue--Morse sequence only needs to keep track of the parity of the number of $1$s that appear in the base $2$ expansion of $n$. A set $A\subset \N$ is called \textit{an automatic set} if there exists an automaton with output $\Delta = \{0,1\}$ such that for any $n \in \N$ we have $n \in A$ if and only if $a(n) = 1$. 
    It is straightforward to see that the level sets of any automatic sequence are automatic sets.
    Thus, it is very natural to ask for the corresponding generalizations of the Gelfond problems for automatic sets.

    In~\cite{Mullner17} the first author showed that for any strongly connected\footnote{i.e. for any two states $q_1, q_2$ there exists $w \in \Sigma^*$ such that $\delta(q_1, w) = q_2$.} and prolongable\footnote{i.e. $\delta(q_0, 0) = q_0$.} deterministic finite automaton, the frequencies of the letters along the prime numbers $a(p)$ exist. In other words, for each output $\alpha$ from the output alphabet, there is an asymptotic formula for
    \[
        \sum_{p \le x} \Id \big( a(p) = \alpha \big).
    \]

    One key idea was to decompose the automatic sequence $n \to \ind(a(n) = \alpha)$ into a sum of what is nowadays called a structured part $a_{str}$ and a uniform part $a_{uni}$. The study of $a$ along the primes then splits naturally into studying independently $a_{str}$ and $a_{uni}$ along the primes.

    \subsubsection{The structured part of automatic sequences}\label{subsec_structured_part}

    One can think of the structured part of an automaton / automatic sequence as a coarse picture that removes some random noise. 
    This structured part usually produces the main term in asymptotics. I.e. if we write $a$ as the sum of a structured and a uniform part: $a(n) = a_{str}(n) + a_{uni}(n)$,
    then we see for example that
    \[
        \sum_{p\leq x} a(p) = \sum_{p\leq x} a_{str}(p) + O\Big( \sum_{p\leq x} a_{uni}(p) \Big),
    \] where the sum over the structured part is easy to compute and the sum over the uniform part is negligible.

    For this construction we may first replace the base $k$ by a fixed power $k^t$ and read the original digits in blocks of length $t$. Since the state set is finite, we can choose $t$ so that the zero transition of the resulting automaton is idempotent. The automaton produces the same sequence by prolongability and remains strongly connected, since a path through $q_0$ can be extended by zero loops at $q_0$ to have length divisible by $t$. We again denote the resulting base by $k$.
    
    To construct the structured part of an automaton we use the sets $S_{i,j}$ that were also used in~\cite{Konieczny2023}, which will be interpreted as states of a new automaton (we only provide a rough sketch).
    We define the column number as
    \[
        c(\mathcal{A}):= \min_{w\in \Sigma_k^{*}} \#\delta(Q,w),
    \]
    where $\delta(M, w) := \{\delta(s,w): s \in M\}$.
    Then the minimal sets are defined as
    \[
        \mathcal{M}(\mathcal{A}) := \{M \subset Q: \# M = c(\mathcal{A}), \ \exists w \in \Sigma_k^*, \ \delta(Q, w) = M\},
    \]
    and we write $\mathcal{M} = \{M_0, M_1, \ldots, M_{p-1}\}$ for some $p \in \N$, where $q_0 \in M_0$. The latter follows from the fact that $\mathcal{M}$ covers $Q$. Indeed, take any minimal set $M$ with $q_1 \in M$. Then for any $q_2 \in Q$ there exists $w$ such that $\delta(q_1, w) = q_2$ (as $\mathcal{A}$ is primitive). Then $\delta(M,w)$ is again a minimal set containing $q_2$.
    We can choose $M_0$ so that $\delta(M_0,0)=M_0$. Indeed, take any minimal set $M$ containing $q_0$ and put $M_0=\delta(M,0)$. This is again a minimal set containing $q_0$, and idempotence gives $\delta(M_0,0)=M_0$.
    
    Next, we define the height which captures the periodic behavior of $\A$ (with periods coprime to~$k$) via
    \begin{align*}
        g_0 &:= \gcd(\{n \in \N: \delta(q_0, (n)_k) = q_0\})\\
        h &:= \max \{m\geq 1: \gcd(m,k) = 1, m \mid g_0\}.
    \end{align*}
    One can easily see that if $h = \# Q$, then the corresponding automatic sequence is periodic (with period $h$).
    
    Next, we define the sets $C_j$ for $0\leq j < h$ as follows:
    \[
        C_j := \{\delta(q_0, (n)_k): n\equiv j \bmod h\}.
    \]

    This allows us to define the sets $S_{i,j}= M_i \cap C_j$ for $0\leq i < p, 0\leq j < h$.
    One can show that for any $w \in \Sigma_k^*$ and $M_i$ the set $\delta(M_i, w)$ is again a minimal set and $\delta(C_j, w) \subseteq C_{(k^{\abs{w}}j+[w]_k) \bmod h}$.
    Finally, we define a transition function $\delta'$ on the sets $S_{i,j}$ (which are now interpreted as states) that is compatible with $\delta$, i.e. if $s\in S_{i,j}, w \in \Sigma_k^*$ then also $\delta(s,w) \in \delta'(S_{i,j}, w)$.
    Then the structured part is produced by the automaton $(\{S_{i,j}\}, \Sigma_k, \delta', S_{0,0}, \Delta', \tau')$ where $$\tau'(S_{i,j}) = \frac{1}{\abs{S_{i,j}}} \sum_{s\in S_{i,j}} \tau(s)$$ and $\Delta'$ is the image of $\tau'$ (in particular, the structured part is unique up to the choice of $M_0$ which contains $q_0$). 
    
    We will see that the structured part of an automatic sequence is usually much simpler than the original automatic sequence --- in many cases $a_{str}$ is periodic or even constant. 

    \begin{example}
        For the Thue--Morse sequence, we have only one new state (as $h=1, c=2$) $S_{0,0} = \{q_0, q_1\}$ with $\tau'(S_{0,0}) = \frac{1}{2}$. In particular, $a_{str}(n) = \frac{1}{2}$ for all $n\in \N$: 

    \begin{center}
        \begin{tikzpicture}[->,>=stealth',shorten >=1pt,auto,node distance=2.0cm, semithick, bend angle = 15, cross line/.style={preaction={draw=white,-,line width=4pt}}]

    \node[state, initial]         (A)  	{$q_0/0$};
    \node[state]         (B) [right of=A, xshift = 6mm] {$q_1/1$};
    \node[state, initial]		(C)   [right=of B, xshift=10mm]                {$\{q_0, q_1\}/0.5$};
    
    \path [every node/.style={font=\footnotesize}, pos = 0.66]
    (A) edge [bend left]  node 	[pos = 0.5]	 {1}      (B)
	edge [loop above] node [pos=0.5] {0} 	(A)
    (B) edge [bend left]  node 	[pos = 0.5]	 {1}	(A)
	edge [loop above] node 	[pos=0.5]	 {0}	(B)
    (C) edge [loop above] node [pos=0.5] {0,1} 	(C);
    
  \end{tikzpicture}
  \end{center}

        Even in the general setting $a(n) = \Id\rb{s_q(n) \equiv \ell \bmod m}$ we can describe the structured part explicitly: $a_{str}(n) = \Id\rb{n\equiv \ell \bmod \gcd(q-1,m)} \cdot \frac{\gcd(q-1,m)}{m}$. In particular, when $\gcd(q-1,m) = 1$, then $a_{str}(n) = \frac{1}{m}$ is constant.
    \end{example}
    Even for much more complicated automata we find that the structured part is usually much simpler.
    \begin{example}\label{ex_complicated_automaton}
    We consider the following automaton:

        \begin{center}
        \begin{tikzpicture}[->,>=stealth',shorten >=1pt,auto,node distance=2.0cm, semithick, bend angle = 15, cross line/.style={preaction={draw=white,-,line width=4pt}}]

    \node[state, initial]         (C)  	{$a$};
    \node[state]         (B) [right of=C, xshift = 5mm] {$b$};
    \node[state]		(A)   [below right=of B, yshift=4mm]                {$c$};
    \node[state]         (D) [below of=B, yshift=-15mm] {$e$};
    \node[state]         (E) [left of=D, xshift = -5mm]       {$d$};
    
    \path [every node/.style={font=\footnotesize}, pos = 0.66]
    (A) edge [bend left]  node 		 {0}      (B)
	edge [loop above] node [pos=0.5] {1} 	(A)
    (B) edge [bend left]  node 		 {0}	(A)
	edge              node 	[]	 {1}	(E)
    (C) edge [loop above] node [pos=0.5] {0} 	(C)
	edge [cross line] node 	[]	 {1}	(D)
    (D) edge              node 		 {0}	(A)
	edge              node 		 {1}	(B)
    (E) edge              node 	 {0,1}	(C);
    
  \end{tikzpicture}
    \end{center}

    We find $\delta(a, 1110) = \delta(a,1111) = a$ which implies $h=1$ and one can compute $c=3$ with $\mathcal{M} = \{\{a,b,c\}, \{c,d,e\}\}$. Thus we have $S_{0,0} = \{a,b,c\}, S_{1,0} = \{d,e,c\}$ which gives the following transition diagram: 

    \begin{center}
    \tikzset{elliptic state/.style={draw,ellipse}}
    \begin{tikzpicture}[->,>=stealth',shorten >=1pt,auto,node distance=2.8cm, semithick, bend angle = 15, cross line/.style={		preaction={draw=white,-,line width=4pt}}]
        
        \node[elliptic state, initial]	(A)                    {$a,b,c$};
        \node[elliptic state]	         (B) [right of=A] 	{$d,e, c$};
        
        \path [every node/.style={font=\footnotesize}, pos = 0.5]
        (A) edge [loop above] node 		 	{0}      	(A)
                edge [bend left]  node 		 	{1} 	(B)
        (B) edge [bend left]  node [align=center]	{0, 1}	(A);
    \end{tikzpicture}
    \end{center}
    
    Here we see that the structured part is not a periodic sequence, but a synchronizing automatic sequence:
    we say that an automaton (or the corresponding sequence) is \emph{synchronizing} if there exists a synchronizing word $w_0$ such that $\delta(q, w_0)$ is independent of $q\in Q$. In our example the synchronizing word is $0$ as $\delta'(S_{0,0},0) = \delta'(S_{1,0}, 0) = S_{0,0}$. 
    In particular, when $(n)_2$ ends with $0$, then $\delta'(S_{0,0}, (n)_2) = S_{0,0}$. 
    Moreover, when $(n)_2$ ends with any word $w$ containing $0$, then $\delta'(S_{0,0}, (n)_2) = \delta'(S_{0,0}, w)$. Thus, we can decompose $\N$ into the residue classes modulo $2^k$ and see that the structured part is constant on all but one of them.
    For a particular choice of an output map on this automaton,
    Appendix~\ref{app:matrix_example} computes the decomposition explicitly and shows how the standard two-dimensional representation of $S_3$ is used. 
    \end{example}
    \begin{remark}
    This example showcases the general phenomenon that one can approximate $a_{str}$ arbitrarily well with periodic sequences. In particular, there exists $h \in \N$ such that for any $\varepsilon > 0$ there exists $l \in \N$ such that $a_{str}$ is constant on all but at most $\floor{\varepsilon k^l \cdot h}$  residue classes modulo $k^l \cdot h$.
    \end{remark}
    
    \subsubsection{Main results}
    By the discussion above we see that studying $a_{str}$ along the primes can be achieved by solely using the classical Prime Number Theorem in arithmetic progressions.
    
    The main difficulty with this approach is to show that $a_{uni}$ does not contribute (significantly) to the average value of $a$ along the primes. To do so, the first author utilized in~\cite{Mullner17} a \textit{carry property} together with Fourier estimates for $a_{uni}$ (as was pioneered by Mauduit and Rivat~\cite{MR2010}).

    Our next result is the following generalization of Theorem~\ref{main_thm_bases} to the intersections of automatic sets:

    \begin{theorem} \label{main_thm_automata}
        For $j = 1, \ldots, r$ let $A_j$ be a $q_j$-automatic set with corresponding automatic sequence $a_j(n)$ that is produced by a prolongable and strongly connected automaton.
        Furthermore, let us assume that $\gcd(q_i, q_j) = 1$ for $1\leq i \neq j \leq r$. Then we have
        \[
            \sum_{p \le x} \Id \big(p \in A_1 \big) \ldots \Id \big( p \in A_r \big) = \sum_{p\le x} a_{1,str}(p) \cdot \ldots \cdot a_{r,str}(p) + O\big( x^{1-\eps} \big)
        \] for all sufficiently small $\eps > 0$.
        Moreover, the main term in this formula (which could be $0$) is effectively computable. 
    \end{theorem}

    We also prove an analogue of the Bombieri--Vinogradov theorem with an optimal level of distribution: 
    \begin{theorem} \label{main_thm_BV_automata}
        Let $A_1, \ldots, A_r$ be the automatic sets from Theorem~\ref{main_thm_automata} corresponding to automatic sequences $a_1 (n), \ldots, a_r (n)$. 
        Set $b := a_1\cdots a_r - a_{1,str}\cdots a_{r,str}$. 
        For any $\Theta > 0$ there exists $\eps > 0$ such that for any $D \le N^{\Theta}$ one has
        \[
            \sum_{d \le D} \max_{\substack{0\leq a < d \\ 0 \le z < y \le N}} \Big| \sum_{z < n \le y} b(nd+a) \Big| \le DN^{1-\eps}
        \] for all sufficiently large $N > 0$.
        In particular, if $\sum_{n\leq x} \abs{b(n)}\gg x$, then $b$ has level of distribution $1$ with respect to the sets $\mathcal{Q}(d) = \mathcal{R}(d) = (\Z / d\Z)$.
    \end{theorem}

    Thus, we see that $a_1\cdots a_r$ can be extremely well approximated by $a_{1,str}\cdots a_{r,str}$, which is much easier to analyze. Clearly, Theorem~\ref{main_thm_automata} generalizes Theorem~\ref{main_thm_bases}, and Theorem~\ref{main_thm_BV_automata} generalizes Theorem~\ref{main_thm_BV_bases}.

\subsection{Local theorem}

As one further application of our exponential sum estimates, we prove a local central limit theorem for the joint distribution of the sums of digits of primes in two
different bases. Here one studies sets of the form
\[
    \big\{ n \le x:  s_q (n) = k \big\}
\] and their intersections. Note that there is no longer a modulo $m$ restriction on $s_q (n)$. 

This is another classical question related to $q$-additive functions. If $n$ is chosen uniformly from $\{ 0, \ldots, q^L-1\}$, then $s_q (n)$ is the sum of its $L$ digits are independent and uniformly distributed. The corresponding central and local limit laws follow from
elementary probability theory. Passing $x=q^L$ to arbitrary $x$ requires some additional technical work. In general, it is again a more difficult problem to obtain similar
results for $n$ along subsequences. Central limit theorems for $q$-additive functions and
related digital functions were studied by Bassily and K\'atai;
see, for instance,~\cite{Katai_digits_primes, Bassily_Katai_q_additive}. In particular, K\'atai proved
a central limit theorem for $s_q(p)$ along the primes.
\[
    \frac{1}{\pi(x)}
    \#\bigg\{
        p\le x:
        \frac{s_q(p)-\mu_q\log_q x}
             {\sqrt{\sigma_q^2\log_q x}}
        \le y
    \bigg\}
    =
    \Phi(y)+o(1),
    \qquad
    \mu_q=\frac{q-1}{2},\quad
    \sigma_q^2=\frac{q^2-1}{12},
\] where $\Phi(y)$ denotes the standard normal distribution function. Drmota~\cite{Drmota_01} subsequently studied the joint distribution of sums of
digits in two different bases. In the case where $q_1$ and $q_2$ are coprime, he proved a local limit theorem for the number of integers $n\le x$ satisfying $s_{q_1}(n)=k_1, s_{q_2}(n)=k_2$:
\[
    \frac{1}{x}
    \# \big\{
        n<x:
        s_{q_1}(n)=k_1, 
        s_{q_2}(n)=k_2
    \big\}
    = 
    d\prod_{\ell=1}^{2}
    \frac{1}{
        \sqrt{2\pi\sigma_{q_\ell}^2\log_{q_\ell}x}
    }
    \exp\!\bigg(
        -
        \frac{
            \big(k_\ell-\mu_{q_\ell}\log_{q_\ell}x\big)^2
        }{
            2\sigma_{q_\ell}^2\log_{q_\ell}x
        }
    \bigg) + o \Big( \frac{1}{\log x} \Big)
\] uniformly for admissible $k_1, k_2$, in particular with $k_1\equiv k_2 \pmod d$, where $d = \gcd(q_1 - 1, q_2 - 1)$.

The corresponding local problem over primes is substantially harder. For a
single base, it was resolved by Drmota, Mauduit and Rivat~\cite{DMR_09}, who
showed 
\[
    \frac{1}{\pi(x)}
    \# \big\{
        p\le x:
        s_q(p)=k
    \big\}
    =
    \frac{q-1}{\varphi(q-1)}
    \frac{1}{
        \sqrt{2\pi\sigma_q^2\log_q x}
    }
    \exp\!\bigg(
        -
        \frac{
            \big(k-\mu_q\log_q x\big)^2
        }{
            2\sigma_q^2\log_q x
        }
    \bigg) + o\Big( \frac{1}{(\log x)^{1/2}} \Big)
\] uniformly for all admissible $k$, i.e., all $k$ such that $\gcd(k,q-1)=1$. Their work combines the Mauduit--Rivat method with a delicate analysis of
Fourier coefficients of digital functions. Their estimates for the sums of digits of primes in two bases~\cite[Theorem~3]{DMR20} do not appear to be strong enough to obtain a similar asymptotic formula: as we have already mentioned above, the exponential sum bounds on the minor arcs give an error term which is sufficient only for a single base (it dominates the contribution from the major arcs in the case of at least two bases if one uses an analogous decomposition).

Our minor arcs estimate is sufficiently strong to obtain the following simultaneous extension of Drmota's two-base theorem for integers and the Drmota--Mauduit--Rivat single-base theorem for primes. For $q\ge2$, let $\mu_q$ and $\sigma_q^2$ be as above.

\begin{theorem} \label{local_thm}
    Let $q_1,q_2\ge2$ be coprime, and put
    $d := \gcd(q_1-1,q_2-1)$, $Q_0 := \frac{(q_1-1)(q_2-1)}{d}$.
    Then, uniformly for all integers $k_1,k_2\ge0$ satisfying
    $k_1\equiv k_2 \pmod d$, $\gcd(k_1,q_1-1)=\gcd(k_2,q_2-1)=1$,
    one has
    \begin{multline*}
        \#\Big\{
            p\le x:
            s_{q_1}(p)=k_1,\
            s_{q_2}(p)=k_2
        \Big\}
        \\ =
        \pi(x) \cdot \frac{dQ_0}{\varphi(Q_0)}
        \bigg(
        \prod_{\ell=1}^{2}
        \frac{1}{
            \sqrt{2\pi\sigma_{q_\ell}^2\log_{q_\ell} x}
        }
        \exp \Big(
            -
            \frac{
                \big(
                    k_\ell-\mu_{q_\ell}\log_{q_\ell}x
                \big)^2
            }{
                2\sigma_{q_\ell}^2\log_{q_\ell}x
            }
        \Big) \bigg)
        +
        o \Big(\frac{\pi(x)}{\log x}\Big).
    \end{multline*}
\end{theorem}

The congruence conditions in this theorem are necessary. Indeed, for every base $q$ we have $s_q(n)\equiv n \bmod (q-1)$. Thus, if a prime $p$ satisfies $s_{q_1}(p)=k_1$ and
$s_{q_2}(p)=k_2$, then necessarily $k_1\equiv p \bmod (q_1-1)$ and $k_2\equiv p \bmod (q_2-1)$. By the Chinese remainder theorem this is possible only if
$k_1\equiv k_2 \bmod d$. Moreover, the above sets of primes are not finite only if $\gcd(k_1,q_1-1)=\gcd(k_2,q_2-1)=1$.

Similarly to Drmota's theorem for integers, our argument is restricted to two bases. The limitation comes from the bound following from Baker's theorem on linear forms in logarithms used for estimates on the major arcs.

In forthcoming work, we will also extend the local limit theorem
for primes (Theorem~\ref{local_thm}) to \textit{any} fixed number of pairwise coprime bases. In the new argument we will retain only a fixed proportion of the digits and will control the omitted digits in every fixed $L^p$-norm. This truncation allows us to deal with the power losses in Evertse's inequality, which gives a replacement for Baker's theorem for more than two bases. This approach arose from discussions with ChatGPT~6.

\subsection{Notation} For the proofs of the main results it will be convenient for us to work with matrix-valued sequences (see Section~\ref{sec_tech_red} for the details). Here we introduce the related notation.
Throughout the paper $\{ x \} = x - \floor{x}$ denotes the fractional part, $\norm{x}$ is the distance to the nearest integer, $e(x) := e^{2 \pi i x}$ is the additive character, $f^{(\lambda)} (n) := f(n \bmod q^{\lambda})$ denotes the $q^{\lambda}$-truncation of the matrix-valued function $f: \N \to \U(d)$, where $\U(d)$ denotes the set of unitary $d \times d$ matrices and $q$ is either the base or (equivalently) the size of the input alphabet of a $q$-automatic sequence. By $n \bmod m$ we always mean the unique $x\in \{0, \ldots, m-1\}$ such that $x \equiv n \bmod m$. Next, $\K^{n \times n}$ denotes the set of $n \times n$ matrices with entries in $\K$, and $\N_0 := \N \cup \{ 0 \}$. For a given matrix $A$ we denote its conjugate transpose by $A^H$. The Frobenius norm of $A$ is denoted by
    \[
        \norm{A}_F = \sqrt{\sum_{i=1}^m \sum_{j=1}^n |a_{ij}|^2}.
    \] The norm $\norm{A}_2$ denotes the operator norm induced by the Euclidean norm, namely
    \[
        \norm{A}_2 := \sup_{v\in\C^d\setminus\{0\}}
        \frac{\norm{Av}_2}{\norm{v}_2},
        \qquad
        \norm{v}_2 := \Big(\sum_{j=1}^d |v_j|^2\Big)^{1/2}.
    \]

    Next, $\langle \bm{x}, \bm{y} \rangle$ denotes the inner product of $\bm{x}, \bm{y} \in \R^n$. The Gowers norms and scalar product are defined in Section~\ref{sec_gowers}.
    We use the standard notation for the discrepancy of points in $[0, 1]^n$:
	\[
		D_N (\bm{x}) := \sup_{J} \Big| \frac{1}{N} \# \big\{ 1 \le i \le N : \bm{x}_i \bmod{1} \in J \big\} - \text{Leb}(J) \Big|,
	\] where $J$ runs through all $n$-dimensional boxes $[a_1, b_1) \times \ldots \times [a_n, b_n)$ in $[0, 1)^n$. The Kronecker product of matrices $A$ and $B$ is denoted as $A \otimes B$. The conjugation operator applied $k$ times is denoted as $\Con^k$. By $\omega(n)$ we denote the number of distinct prime factors of $n$. Next, $1_y (n)$ is the indicator function for $n$ not having prime divisors $< y$. Similarly, $1_y^{(q)} (n)$ is the same function, but with the prime divisors of $q$ allowed. We write $M\mid Q^\infty$ if every prime divisor of $M$ divides $Q$, or equivalently, if $M\mid Q^j$ for some integer $j\geq1$. We use $\bigsqcup$ to denote a disjoint union.
	
	The relations $f(x) \ll g(x)$ and $f(x) = O(g(x))$ are equivalent to the inequality $|f(x)| \le C g(x)$ for fixed $C > 0$ and all sufficiently large $x$. The relation $f(x) \asymp g(x)$ means that $f(x) \ll g(x)$ and $g(x) \ll f(x)$ simultaneously. Next, $f(x) = o(g(x))$ means $\frac{f(x)}{g(x)} \to 0$ as $x \to +\infty$. The subscripts in $O_{a,b,c,\ldots}(\ldots)$, $\ll_{a,b,c,\ldots}$, and $\asymp_{a,b,c,\ldots}$ mean that the implied constant in the inequality depends on the parameters $a,b,c,\ldots$. For simplicity, when referring to the bases $q_1, \ldots, q_r$, we will write $O_{q_1, \ldots, q_r} (\ldots)$ as $O_q (\ldots)$. Often we write $\gcd(a,b)$ as $(a,b)$ for brevity.

	Finally, for a finite nonempty set $X$ we use the shorthand
	\[
		\E_{x\in X} := \frac{1}{\abs{X}} \sum_{x\in X}.
	\]

\subsection*{Acknowledgements}

    This research was funded in whole or in part by the Austrian Science Fund (FWF). The first author was supported by the FWF-ANR project Arithrand (I 4945-N and ANR-20-CE91-0006). The second author was supported by grants 10.55776/ESP531 and 10.55776/I5554 and by the FWF-ANR project Arithrand (I 4945-N and ANR-20-CE91-0006). Additionally, a part of this work was supported by the Swedish Research Council under grant no.~2021-06594 while the second author was in residence at the Institut Mittag-Leffler in Djursholm, Sweden, during the analytic number theory program in 2024, and another part of the work was completed while the second author stayed at the Centre de recherches math\'ematiques at Universit\'e de Montr\'eal in 2026, which he thanks for its excellent working conditions. We thank Michael Drmota and Lukas Spiegelhofer for many helpful discussions. We also thank Sun Kai Leung and Kunjakanan Nath for discussions on sieve methods.

\subsection*{Declaration of AI use}

All main mathematical ideas of the present work are due to the
authors. The AI tools ChatGPT (OpenAI) and Claude (Anthropic)
were used to assist with checking and filling in selected
technical details, polishing the language, and improving
the presentation.

The only substantial mathematical suggestion from these tools
was a different method of proving Lemma~\ref{lem:central_digits_major_arc} allowing to extend the result in Theorem~\ref{local_thm} to any fixed number of pairwise coprime bases. We will present this extension in a separate forthcoming paper.

Very recently, a largely AI-generated preprint~\cite{Ringer26}
appeared, claiming to resolve Gelfond's third problem in full
and to establish analogues of Theorems~\ref{main_thm_bases}
and~\ref{main_thm_automata}. To the best of our knowledge,
the results in Theorems~\ref{main_thm_BV_bases},
\ref{main_thm_BV_automata}, and~\ref{local_thm}
are completely new. All the results of the present paper
were obtained independently of that work.


    
\section{Technical reductions} \label{sec_tech_red}
In this section we give all the necessary background to state the technical results (Propositions~\ref{prop_main} and~\ref{prop_type_II}) that are the core of the paper.

    \subsection{Decomposition of automatic sequences}
    In this section we discuss the decomposition of automatic sequences into a uniform and a structured part. These parts possess particularly helpful properties when we decompose them further. In particular they satisfy the carry property (see Subsection~\ref{sec_carry}) and for the uniform part they are also Gowers uniform (see Subsection~\ref{sec_gowers}).
        
    This decomposition is based on~\cite{BKM23} and~\cite{Mullner17} where one starts by considering an automaton taking values in a finite group. To study the distribution of these group elements one naturally uses (irreducible and unitary) representations, which also allows us to have the carry property. Therefore, we consider matrix-valued functions from here on.

    \subsubsection{Carry property}\label{sec_carry}

    To proceed further, we need to introduce the necessary definitions. Let $f$ be a matrix-valued function $f: \N \to \U(d)$, where $\U(d)$ is the set of unitary matrices of size $d \times d$.
    
    Denote by $f^{(\lambda)}$ the truncated $q^{\lambda}$-periodic version of $f$: $f^{(\lambda)}(n) := f(n \bmod q^{\lambda})$. In particular, when $f(n) = \e(\alpha s_q(n))$, then $f^{(\lambda)}(n)$ takes the sum of only \textit{the last} $\lambda$ digits of~$n$ in base~$q$, rather than the full sum of digits $s_q (n)$.

    \begin{definition*}[Carry property]\label{def_carry}
	A matrix-valued function $f: \N_0 \to \U(d)$ has the carry property in base $q$ with constant $c\geq 1$ and exponent $0 < \eta \leq 1$ if uniformly for $(\lambda, \kappa_1, \kappa_2) \in \N^3$ with $\kappa_2<\lambda < \kappa_1+ \kappa_2$, the number of integers $0 \leq \ell <q^{\kappa_1}$ such that there exists $(n_1, n_2) \in \{0,\ldots, q^{\kappa_2} -1\}^2$ with
		\begin{align}\label{eq_carry_property}
			f(\ell q^{\kappa_2} + n_1 + n_2)^H f(\ell q^{\kappa_2} + n_1) \neq f^{(\lambda)}(\ell q^{\kappa_2} + n_1 + n_2)^H f^{(\lambda)}(\ell q^{\kappa_2} + n_1)
		\end{align} is at most $c q^{\kappa_1-\eta(\lambda-\kappa_2)}$. 
    \end{definition*}

    \begin{remark}
        Henceforth we always denote the bases by $q_1,\ldots,q_r$; in the automatic case, the corresponding sequence is $q_i$-automatic. By Proposition~\ref{th_decompose_aut}, such sequences will admit a decomposition into matrix-valued functions with the carry property in these bases.
    \end{remark}

    The key idea of the carry property is that usually the digits (in base $q$) of $\ell q^{\kappa_2} + n_1 + n_2$ and $\ell q^{\kappa_2} + n_1$ coincide at positions (significantly) larger than $\kappa_2$. Informally, the carry property states that the contributions of these coinciding digits cancel out (most of the time).

    \begin{example}
        Let $q \geq 2$ and $\alpha \in \R$. Then both $\e(\alpha s_q(n))$ and $\e(\alpha n)$ have the carry property with $c = \eta = 1$ (see, e.g.,~\cite[Lemma~5]{MR2010}). 
    \end{example} The carry property is particularly useful to ``cut off digits'' (see Lemma~\ref{carry_lemma_gen_new}).

    \subsubsection{Gowers norms}\label{sec_gowers}

    We recall the notion of the \textit{Gowers $m$-uniformity norm} for a function $f: \N_0 \to \C$; see for example~\cite[Section~1.3.3]{Tao2012} for more details. We first define the Gowers $m$-uniformity norm for a function $f: G \to \C$, where $G$ is a finite abelian group:
    \[
        \norm{f}_{U^m(G)}^{2^m} := \E_{n\in G} \E_{\mathbf{h}\in G^m} \prod_{\eps \in \{0,1\}^m} \Con^{\abs{\eps}} f(n+ \langle \eps , \mathbf{h} \rangle),
    \] where $\abs{\eps}$ is the $\ell^1$-norm of $\eps$ (i.e. $\abs{\eps} = \sum_{1\leq i \leq m} \eps_i$), $\langle \bm{x}, \bm{y} \rangle$ is the inner product in $\R^m$, and $\Con$ is the conjugation operator. This allows us to define the Gowers norm for a function $f: \N \to \C$ on $[N]$. For any $m > 0$ we can choose 
    $\tilde{N} \geq 2^m N$ and define the function $\tilde{f}: \Z/\tilde{N}\Z \to \C$ via
    \[
        \tilde{f}(x) = \begin{cases}
            f(x) & \text{ if } x \in [N],\\
            0 & \text{ otherwise}.
        \end{cases}
    \]
    Then we can define
    \[
        \norm{f}_{U^m[N]} :=
        \frac{\|\tilde{f}\|_{U^m(\mathbb{Z}/\tilde{N}\mathbb{Z})}}{        \|1_{[N]}\|_{U^m(\mathbb{Z}/\tilde{N}\mathbb{Z})}
        }.
    \]
    We note that this norm is well-defined because, for any $\tilde{N}$ sufficiently large to prevent modular wrap-around effects, the normalization factors dependent on $\tilde{N}$ cancel out in the ratio, making the resulting value independent of $\tilde{N}$.

    We note that $\norm{f}_{U^m[N]}$ and $\norm{f}_{U^m(\Z/N\Z)}$ are always of roughly the same size. Indeed, take any $1$-bounded $f$ defined on $[N]$. Then we take $N' = 2^m N$ and define $f_{per}$ as the $N$-periodic continuation of $f$. Then we have 
    \[
        \norm{f}_{U^m[N]} \ll_m \norm{f_{per}\cdot 1_{[N]}}_{U^m(\Z/N'\Z)} \ll_m \norm{f_{per}}_{U^m(\Z/N'\Z)}^{\alpha_m} = \norm{f}_{U^m(\Z/N\Z)}^{\alpha_m},
    \] where $\alpha_m = (m+1)/(2^{m-1} +m + 1)$. Here the second inequality is the analogue of Proposition 2.5 in~\cite{BKM23}, and the last equality is a simple fact about periodic continuations.
    For the other direction we have by the triangle inequality and shift invariance of the Gowers norms 

    \[
        \norm{f}_{U^m(\Z/N\Z)} = \norm{f_{per}}_{U^m(\Z/N'\Z)} \leq 2^m \norm{f_{per}\cdot 1_{[N]}}_{U^m(\Z/N'\Z)} \ll_m \norm{f}_{U^{m}[N]}.
    \]

    Next, the \emph{Gowers scalar product} of the functions $f_{\bm{\eps}}: G \to \C$ is denoted as
    \[
        \big\langle f_{\bm{\eps}} \big\rangle_{U^m (G)} := \E_{n\in G} \E_{\mathbf{h}\in G^m} \prod_{\eps \in \{0,1\}^m} \Con^{\abs{\eps}} f_{\eps}(n+ \langle \eps , \mathbf{h} \rangle).
    \]
    Clearly, one has $\big\langle f,f,\ldots, f \big\rangle_{U^m (G)} = \norm{f}_{U^m(G)}^{2^m}$.
    Moreover, the Gowers scalar product can be controlled by the Gowers norms via the Gowers-Cauchy-Schwarz inequality:
    \[
        \big| \big\langle f_{\bm{\eps}} \big\rangle_{U^m (G)} \big| \leq \prod_{\bm{\eps}\in \{0,1\}^m} \norm{f_{\bm{\eps}}}_{U^m(G)}.
    \] By choosing $f_{\bm{\eps}} = f$ for all $\eps$ with $\eps_m = 0$ and $f_{\bm{\eps}} = 1$ for all $\eps$ with $\eps_m = 1$ we see that $\norm{f}_{U^{m-1}(G)} \leq \norm{f}_{U^m(G)}$ for all $m\geq 2$, i.e. the Gowers norms are nested.
    
    We will also use a notion of the \textit{Gowers $m$-uniformity norm} of a matrix-valued function. Let $f : G \to \C^{d\times d}$, then we define
    \[
        \norm{f}_{U^m (G)} := \max_{1\leq i,j \leq d} \norm{f_{i,j}}_{U^m(G)}.
    \]
    This naturally extends to functions $f: \N\to \C^{d\times d}$. We say that a function $f$ is \emph{highly Gowers uniform} if for each $m\in \N$ there exists $\varepsilon > 0$ such that $\norm{f}_{U^m[N]} \ll N^{-\varepsilon}$. 
    In particular, if $f$ is highly Gowers uniform, then, for every fixed $m\geq2$, there exists $\varepsilon_m>0$ such that
    \[
        \norm{f^{(\nu)}}_{U^m(\Z/q^\nu\Z)}
        \ll_m
        \norm{f}_{U^m[q^\nu]}
        \ll_{f,m}
        q^{-\varepsilon_m\nu}.
    \] Indeed, $f^{(\nu)}$ agrees with $f$ on
$\{0,\ldots,q^\nu-1\}$, and the first inequality follows from
the comparison of cyclic and interval Gowers norms shown above.
The same argument applies entrywise to matrix-valued functions.

    We note that there are different ways to define the Gowers norm for matrix-valued functions, e.g. using $\bullet^H$ and the trace together with the usual matrix multiplication, or using the Kronecker product of the appearing matrices instead of multiplication, which is (up to a constant) equivalent to our definition.\footnote{The definition which uses the Kronecker product always produces larger Gowers norms (up to a constant factor).}

    Now we are ready to state the main result for the decomposition into the structured and uniform parts:
    
       \begin{proposition} \label{th_decompose_aut}
        Let $(a(n))_{n\in \N}$ be a primitive and prolongable $q$-automatic sequence with $q\geq 2$. 
        After replacing $q$ by a fixed power as in Section~\ref{subsec_structured_part}, one can decompose $a(n) = a_{str}(n) + a_{uni}(n)$ which can be further written as
        \[
            a_{str}(n) = \sum_{1\leq j \leq t_1} \alpha_j(f_j(n)), \qquad a_{uni}(n) = \sum_{t_1+1 \leq j \leq t_1+t_2} \alpha_j(f_j(n)),
        \]
        where $f_j: \N \to \U(d_j)$ and $\alpha_j: \C^{d_j\times d_j} \to \C$ is linear (with $d_j \geq 1$). Moreover, 
        \begin{enumerate}
            \item The function $f_j$ has the carry property for every $1\leq j \leq t := t_1 + t_2$ in base $q$.
            \item The function $f_j$ is the product of a periodic and a synchronizing $q$-automatic sequence for every $1\leq j \leq t_1$.
            \item The function $f_j$ is highly Gowers uniform for every $t_1+1 \leq j \leq t$.
        \end{enumerate}
       \end{proposition} 

    This decomposition is quite close to the one in~\cite{BKM23}. The exact derivation is given in Appendix~\ref{appendix_proof_of_prop}.

    We now give an illustrative example:

    \begin{example}
        Let $a(n) = \Id\rb{s_q(n) \equiv \ell \bmod m}$. Then by orthogonality of additive characters we write
        \[
            a(n) = \sum_{0\leq h < m} \frac{1}{m} \e \Big( \frac{h(s_q(n)-\ell)}{m} \Big),
        \]
        where the function $g_h := \e\rb{\frac{h(s_q-\ell)}{m}}$ plays the role of the $f_j$ and the constant $\frac{1}{m}$ plays the role of the $\alpha_j$. One sees easily that $g_h$ is periodic iff $m$ divides $h(q-1)$. These $h$ correspond to the structured part and the others correspond to the uniform part.

        In particular, for the Thue--Morse sequence ($q= m = 2$) we have
        \[
            a_{str}(n) = \frac{1}{2}, \qquad a_{uni}(n) = \frac{1}{2} \e\Big( \frac{s_2(n)}{2} \Big).
        \]
    \end{example}
    
    As illustrated by the example above, it is often useful to think of the structured part as periodic sequences and the uniform part as functions of the form $\e\rb{\alpha s_q(n)}$, where $\alpha (q-1) \notin \Z$.

    \subsection{Main technical results}
    We recall that the Kronecker product of two matrices $A$ and $B$ of sizes $m \times n$ and $p \times q$, respectively, is the block matrix
    \[
        A \otimes B = \begin{pmatrix}
            a_{11} B & \ldots & a_{1n} B \\
            \ldots & \ldots & \ldots \\
            a_{m1} B & \ldots & a_{mn} B
        \end{pmatrix}
    \] of size $mp \times nq$. 
    We can now reformulate Theorem~\ref{main_thm_BV_automata} using the above notions: 

\begin{proposition}[Type I bound] \label{prop_main}
Let $r\geq 1$ be an integer and consider pairwise coprime bases $q_1, \ldots, q_r$.
Furthermore, for $1\leq i \leq r$ let $f_i:\N_0 \to\U(d_i)$ be a function with the carry property in base $q_i\geq 2$, with uniform constant $c\geq1$ and exponent $0<\eta\leq1$.  
Let $\Theta>0$ be fixed. There exists $u_0=u_0(c,\eta,\Theta,r,q_1,\ldots,q_r,d_1,\ldots,d_r)>0$ such that the following holds for sufficiently large $N$: let $2\leq y\leq N^{u_0}$,
$Q:=q_1\cdots q_r$, $m:=\floor{3\Theta}+3$,
and put
\[
    \rho_i :=
    \Big\lfloor
        \frac{1}{1000\cdot50r}\log_{q_i}N
    \Big\rfloor.
\] If $y <D \leq N^\Theta$, then there exist $\kappa_1,\kappa_2,\kappa_3\in(0,1)$, depending only
on $\Theta,r,q_1,\ldots,q_r$, such that
\begin{multline*}
    \sum_{d\leq D}1_y^{(Q)}(d)
    \max_{0\leq z<w\leq N}
    \max_{0\leq a<d}
    \bigg\|
        \sum_{z<n\leq w}
        1_y^{(Q)}(n)
        \bigotimes_{i=1}^r f_i(dn+a)
    \bigg\|_F 
    \\ \ll_{c,\eta,q_i,d_i}
    \frac{DN}{(\log y)^2}
    \prod_{i=1}^r
    \Big(
        \norm{f_i^{(\rho_i)}}_
        {U^{rm+2}[\Z/q_i^{\rho_i}\Z]}
    \Big)^{\kappa_1\eta}
    + DN^{1-\eta\kappa_2} +
    \frac{DN}{(\log y)^2}
    \Big(
        \frac{\log N}{\log y}
    \Big)^{
        -\kappa_3\frac{\log N}{\log y}
    }.
\end{multline*}

 If instead $1\leq D\leq y$, then, for every fixed $d\leq D$ satisfying $1_y^{(Q)}(d)=1$, one has 
\begin{multline*}
    \max_{0\leq z<w\leq N}
    \max_{0\leq a<d}
    \bigg\|
        \sum_{z<n\leq w}
        1_y^{(Q)}(n)
        \bigotimes_{i=1}^r f_i(dn+a)
    \bigg\|_F  \\ \ll_{c,\eta,q_i,d_i}
    d^{c_{r,m}} \frac{N}{\log y}
    \prod_{i=1}^r
    \Big(
        \norm{f_i^{(\rho_i)}}_
        {U^{rm+2}[\Z/q_i^{\rho_i}\Z]}
    \Big)^{\kappa_1\eta}
    +
    N^{1-\eta\kappa_2}
    +
    \frac{N}{\log y}
    \Big(
        \frac{\log N}{\log y}
    \Big)^{
        -\kappa_3\frac{\log N}{\log y}
    },
\end{multline*} where $c_{r,m} = (rm+3) / 2^{rm+2}$.
\end{proposition}

    In order to prove Theorem~\ref{main_thm_automata}, we will also need estimates for the sums~\eqref{Type_I_II_general} with non-smooth coefficients (type II sums). They can be reduced to a bilinear analogue of a Bombieri--Vinogradov like inequality. We state the necessary bound in our next proposition. Since the level of distribution is optimal in the type I regime, we can relax the restrictions on the size of $D$ in the type~II regime:

\begin{proposition}[Type II bound] \label{prop_type_II}
Let $r\geq1$ be an integer and consider pairwise coprime bases $q_1,\ldots,q_r$. Furthermore, for $1\leq i\leq r$ and
$1\leq j\leq2$, let $f_{i,j}:\N_0\to\U(d_i)$ be a function
with the carry property in base $q_i\geq2$, with uniform
constant $c\geq1$ and exponent $0<\eta\leq1$.
Let $0<\delta<\Theta<1$ be fixed. There exists
\[
    0<u_0 = u_0(c,\eta,\delta, \Theta,q_1, \ldots, q_r, d_1, \ldots, d_r) < \delta
\] such that the following holds for all sufficiently
large $N$: let $2\leq y\leq N^{u_0}$, $Q:=q_1\cdots q_r$,
and put
\[
    \rho_i :=
    \Big\lfloor
        \min\Big(
            \frac{1}{1000\cdot12r}\log_{q_i}N,
            \frac{1}{100\cdot8r}\log_{q_i}D,
            \frac{1}{100r}\log_{q_i}\frac{N}{D}
        \Big)
    \Big\rfloor.
\]
If $N^\delta\leq D\leq N^\Theta$, then there exist
$\kappa_1,\kappa_2,\kappa_3,\kappa_4\in(0,1)$,
depending only on $\delta,\Theta,r,q_1,\ldots,q_r$,
such that
\begin{multline*}
    \sum_{d_1,d_2\leq D}
    1_y^{(Q)}(d_1)1_y^{(Q)}(d_2)
    \max_{0\leq z<w\leq N}
    \bigg\|
        \sum_{z<n\leq w}
        1_y^{(Q)}(n)
        \bigotimes_{i=1}^r \big(
        f_{i,1}(d_1n)\otimes f_{i,2}(d_2n) \big)
    \bigg\|_F
    \\ \ll_{c,\eta,\delta,\Theta,r,q_i,d_i}
    \frac{D^2N}{(\log y)^3}
    \Big(
        \prod_{i=1}^r
        \norm{f_{i,1}^{(\rho_i)}}_
        {U^{4r+3}(\Z/q_i^{\rho_i}\Z)}
    \Big)^{\kappa_1\eta^2} \\
    +
    D^2N^{1-\eta\kappa_2}
    +
    D^{2-\eta\kappa_3}N
    +
    \frac{D^2N}{(\log y)^3}
    \Big(
        \frac{\log N}{\log y}
    \Big)^{
        -\kappa_4\frac{\log N}{\log y}
    }.
\end{multline*}
\end{proposition}

    Additionally, we note that in the type II regime we also do not have to be concerned about very small values of $D$ due to the parameter choice in Vaughan's identity (see Lemma~\ref{Vaughan_presieved}). That is why here the final saving from the Gowers norm can be given with respect to any of the numbers $N, D, \frac{N}{D}$. However, we note that with the same approach as in Proposition~\ref{prop_main} and more effort one can get the same range for $D$ in the type II regime as well. We do not pursue this here, as it is not necessary for our applications.

	
	 \section{Outline of the proof}

In this section, we provide a sketch of the proof of the main results. For simplicity, we restrict ourselves to sums of digits rather than general automatic sequences. Below we describe the main ideas behind the proofs of the PNT (Theorem~\ref{main_thm_bases}), the
necessary type I (Theorem~\ref{main_thm_BV_bases},
Proposition~\ref{prop_main}) and type II
(Proposition~\ref{prop_type_II}) estimates, and the local theorem (Theorem~\ref{local_thm}).

\subsection{Proof of the PNT}

By a standard Fourier decomposition, the proof reduces to estimating
\[
    S:= \sum_{p\leq x}
    e\Big(\sum_{i=1}^r\alpha_i s_{q_i}(p)\Big)
\]
for fixed rational $\alpha_i$, with
$\norm{(q_i-1)\alpha_i}>0$ for at least one $i$.
The remaining $\alpha_i$ give periodic phases, since $s_q(n)\equiv n\bmod(q-1)$, and contribute
to the main term. Put
\[
    f_i(n):=e\big(\alpha_i s_{q_i}(n)\big),
    \qquad
    f_i^{(\rho)}(n):=
    e\big(\alpha_i s_{q_i}^{(\rho)}(n)\big),
\]
where $s_q^{(\rho)}(n):=s_q(n\bmod q^\rho)$.
The standard Vinogradov--Vaughan--Heath-Brown approach reduces the problem to type I and type II
sums, which (after Cauchy in type II) can be written schematically as
\begin{gather*}
    W_I= \sum_{d\leq D_1}a_d \sum_{n\leq N}\prod_{i=1}^r f_i(dn),\\
    W_{II}= \sum_{d_1,d_2\leq D_2} a_{d_1}\overline{a_{d_2}} \sum_{n\leq N} \prod_{i=1}^r
    f_i(d_1n)\overline{f_i(d_2n)},
\end{gather*}
where $D_j N \asymp x$.
Here we suppressed logarithmic weights and simplified interval ranges; we may also assume $|a_d| \le 1$. We choose the parameters in Vaughan's identity so that in the type I sum $D_1$ is an arbitrary large fixed power of $N$, while the type II range satisfies
$N^c\leq D_2\leq N^\Theta$ for some fixed $0<c<\Theta<1$.

Next, Proposition~\ref{prop_main}, applied with the functions $f_i$ above and $y=2$, gives
\[
    |W_I|
    \ll
    D_1N
    \prod_{i=1}^r
    \norm{f_i^{(\rho_i)}}_
    {U^{rm+2}(\Z/q_i^{\rho_i}\Z)}^{c_1}
    +
    D_1N^{1-c_2}
    \ll D_1N^{1-c_3},
\]
with some $c_1,c_2,c_3>0$ and the corresponding truncation parameters $\rho_i$. The last inequality follows from the Gowers uniformity
of truncated sum-of-digits.

Analogously, Proposition~\ref{prop_type_II}, applied with
$f_{i,1}=f_i$, $f_{i,2}=\overline{f_i}$ and $y=2$, gives
\[
    |W_{II}|
    \ll
    D_2^2N
    \prod_{i=1}^r
    \norm{f_i^{(\rho_i)}}_
    {U^{4r+3}(\Z/q_i^{\rho_i}\Z)}^{c_4}
    +
    D_2^2N^{1-c_5}
    +
    D_2^{2-c_6}N
    \ll D_2^2N^{1-c_7}
\]
with $c_4,c_5,c_6,c_7>0$.

Next, we note that the direct application of Vaughan's identity leads to a bound of the form
\begin{equation} \label{direct_Vaughan_sketch}
    |S|
    \ll
    (\log x)^A
    \sum_{\text{dyadic } D_1, D_2}
    \Big(
        |W_I|+N^{1/2}|W_{II}|^{1/2}
    \Big)
\end{equation}
with some $A>0$. The preceding
bounds therefore give the desired power saving for fixed
$\alpha_i$ away from $\frac{1}{q_i-1} \Z$.

This is sufficient for the PNT. However, the proof of the local theorem (Theorem~\ref{local_thm}) uses the circle method and requires a bound uniform in the $\alpha_i$. 
For every fixed $s\geq2$, we use the uniform Gowers norm
estimate:
\[
    \norm{e(\alpha s_q^{(\rho)})}_
    {U^s(\Z/q^\rho\Z)}
    \ll_{q,s}
    q^{-c_{q,s}\rho\norm{(q-1)\alpha}^2}.
\]
Thus~\eqref{direct_Vaughan_sketch} gives
\[
    |S|
    \ll
    (\log x)^A
    x^{1-\sum_{i=1}^r
        \kappa_i\norm{(q_i-1)\alpha_i}^2},
\]
with $\kappa_1,\ldots,\kappa_r>0$, uniformly in the
frequencies. However, in the proof of Theorem~\ref{local_thm}, the limitations of Baker's theorem require us to keep the major arcs relatively
small. The minor arcs therefore occupy a larger volume, and
the loss of a factor $(\log x)^A$ becomes too large.

In fact, we will essentially remove the logarithmic loss completely by using a pre-sieved version of Vaughan's identity (see Lemma~\ref{Vaughan_presieved}) with a roughness parameter $y$ that may be as large as a small fixed power of $x$. This will replace $(\log x)^A$ by $(\frac{\log x}{\log y})^A$. The precise choice of $y$ will depend on the size of
\[
    \Big(
        \sum_{i=1}^r\norm{(q_i-1)\alpha_i}^2
    \Big)\log x.
\]
When this expression is small, $y$ can be close to $x^{u_0}$; for fixed $\alpha_i$, such that the expression above does not vanish, bounded $y$ already suffices because the logarithmic losses can be absorbed into the power saving. The resulting type I and II sums are restricted to $y$-rough numbers, apart from prime factors dividing $Q:=q_1\cdots q_r$. More precisely, their weights are
\[
    1_y^{(Q)}(n)
    :=
    \Id_{(n,P^{(Q)}(y))=1},
    \qquad
    P^{(Q)}(y):=
    \prod_{\substack{p<y\\p\nmid Q}}p.
\]
We then combine the Gowers norm reduction for type I and type II sums (outlined below) with the
higher-dimensional $\beta$-sieve of Rosser--Iwaniec (see
\cite[Chapter~11]{Opera}). 
Here increasing $y$ reduces the factor $(\frac{\log x}{\log y})^A$ we get from (presieved) Vaughan's identity, but increases the error from the fundamental lemma of the sieve. We choose $y$ so that the sieve error stays sufficiently
small, and, at the same time, the factor $(\frac{\log x}{\log y})^A$ can be compensated with the saving from the Gowers norm estimate. Finally, after partial summation and decreasing the constants $\kappa_i$ if necessary, we will obtain the uniform estimate
\begin{equation} \label{final_expsum_bound}
    |S| \ll \pi(x) \cdot
    x^{-\sum_{i=1}^r
        \kappa_i\norm{(q_i-1)\alpha_i}^2}.
\end{equation} For two bases, this improves the bound in~\cite[Theorem~3]{DMR20} in several aspects, as discussed in Section~\ref{sec_intro}. See also Proposition~\ref{minor_arcs_prop}.

\subsection{Type I estimate}

The necessary type I estimate follows from
Proposition~\ref{prop_main}, which gives
\begin{multline*}
    W_I:=
    \sum_{d\leq D}1_y^{(Q)}(d)
    \max_{a\bmod d}
    \Big|
        \sum_{n\leq N}
        1_y^{(Q)}(n)
        \prod_{i=1}^r f_i(dn+a)
    \Big|
    \\ \ll
    \frac{DN}{(\log y)^2}
    \prod_{i=1}^r
    \norm{f_i^{(\rho_i)}}_
    {U^{rm+2}(\Z/q_i^{\rho_i}\Z)}^{c_1}
    +
    DN^{1-c_2}
    +
    \frac{DN}{(\log y)^2}\mathcal E(N,y),
\end{multline*}
where
$\mathcal E(N,y):=
(\frac{\log N}{\log y})^{-c_3\log N/\log y}$.
Here we omit the maximum over $w,z$ and focus on the range
$D>y$, since the other one is treated similarly.
It is instructive to think of very large $D$, e.g. $D\geq N^{100}$. 

The reduction to Gowers norms of truncated sums of digits
somewhat resembles the approaches in~\cite{Spiegelhofer20}
and~\cite{DMS_big}, based on repeated applications of weighted
van der Corput inequalities and the removal of short blocks of
leading digits. We should emphasize, however, that the arguments in~\cite{Spiegelhofer20} and~\cite{DMS_big} treat only a single base and apply only to specific functions, namely sums of digits. 

We develop a more general framework that is applicable to any finite product of functions with the carry property where we apply similar ideas separately in each base. The shifts used to truncate one sum of digits are distributed sufficiently uniformly in the other bases. Thus, the different bases can be essentially treated separately, which is the main advantage over the direct approach with simultaneous expanding of all the sums of digits into Fourier series as it is done in~\cite{DMR20}.

In the schematic estimates below, we suppress the
error terms arising from differencing,
truncation, the sieve, etc. We start with Cauchy's inequality in $d$ and the ordinary van der Corput inequality (Lemma~\ref{le_vdc_matrix}\textup{(i)} in dimension $1$),
obtaining roughly
\begin{multline*}
    W_I^2
    \ll
    \frac{D}{\log y}
    \sum_{d\leq D}1_y^{(Q)}(d)
    \max_{a\bmod d}
    \frac{N}{K_0}\sum_{0<k_0<K_0}
    \bigg|
        \sum_{n\leq N}
        1_y^{(Q)}(n+k_0)1_y^{(Q)}(n)
        \\
        e\Big(
            \sum_{i=1}^r\alpha_i
            \big(
                s_{q_i}(d(n+k_0)+a)
                -
                s_{q_i}(dn+a)
            \big)
        \Big)
    \bigg|,
\end{multline*}
where $K_0\asymp q_1^{5r\rho_1}$.
Applying the carry property to each difference
$s_{q_i}(d(n+k_0)+a)-s_{q_i}(dn+a)$, we replace it by
\[
    s_{q_i}^{(\lambda_i)}(d(n+k_0)+a)
    -
    s_{q_i}^{(\lambda_i)}(dn+a),
\]
where $q_i^{\lambda_i}\asymp
Dq_i^{(10r+1)\rho_i}$. The choice
$DK_0 = o(q_i^{\lambda_i})$ makes the resulting carry error small.

Next, we iterate Cauchy's inequality, the weighted van der Corput inequality (Lemma~\ref{le_vdc_matrix}\textup{(ii)}) and the carry propagation lemma (Lemma~\ref{carry_lemma_gen_new}) $rm$ times:
$m$ times for each base, removing $\mu_i$ leading digits at each step. The remaining blocks of digits have sizes
$\rho_i=\lambda_i-m\mu_i$.
For convenience, for each truncation $1\le j \le rm$ we write $j=i+r(t-1)$ and put
\[
    \lambda_{i,t}:=\lambda_i-(t-1)\mu_i,
    \qquad
    K_j(d):=
    \Big\{
        1\leq k\leq B_{i,t}:
        dk\bmod q_i^{\lambda_{i,t}}
        <q_i^{\lambda_{i,t}-\mu_i-\sigma_i}
    \Big\}.
\]
Thus $dk_j$ and $dk_j'$ have zero digits in the block needed
to replace a difference of $\lambda_{i,t}$-truncated functions
by the corresponding difference of
$(\lambda_{i,t}-\mu_i)$-truncated functions.
The carry error must be counted along the rough numbers,
which is where the sieve first enters.
The parameters are chosen so that
\begin{gather*}
    q_i^{\mu_i}
    \asymp D^{1/m}q_i^{10r\rho_i/m},
    \qquad
    q_i^{\rho_i}\asymp N^{1/(50000r)},
    \\
    B_{i,t}\asymp
    \begin{cases}
        D^{1/m}q_i^{100r\rho_i},
        &q_i^{\lambda_{i,t}}>Nq_i^{-10r\rho_i},
        \\[1ex]
        Nq_i^{-\rho_i},
        &q_i^{\lambda_{i,t}}\leq Nq_i^{-10r\rho_i}.
    \end{cases}
\end{gather*}
The quantities $q_i^{\sigma_i}$ are small compared with
$q_i^{\rho_i}$ and are chosen at the end of the proof in terms of the Gowers norm saving. These extra digit windows reduce the error corresponding to the carries,
but introduce losses at the final step. Roughly we have the relations
\[
    K_0\ll B_{i,t}\ll N,
    \qquad
    DK_0\ll q_i^{\lambda_i}\ll DB_{i,t},
    \qquad
    q_i^{\sigma_i}\ll q_i^{\rho_i}.
\]
Put $P:=2^{rm+1}$ and
$\bm k=(k_0,k_1,k_1',\ldots,k_{rm},k_{rm}')$, and define
\[
    L_{\bm\varepsilon}(n,\bm k)
    :=
    n+\varepsilon_0k_0+
    \sum_{j=1}^{rm}\varepsilon_j(k_j-k_j'),
    \qquad
    \bm\varepsilon\in\{0,1\}^{rm+1}.
\]
The iterated process gives roughly
\begin{multline} \label{after_iteration}
    W_I^P
    \ll
    \Big(\frac{DN}{\log y}\Big)^{P-1}
    \sum_{d\leq D}1_y^{(Q)}(d)
    \max_{a\bmod d}
    \frac1{K_0}\sum_{0<k_0<K_0}
    \Big(
        \prod_{j=1}^{rm}
        \frac1{\#K_j(d)^2}
        \sum_{k_j,k_j'\in K_j(d)}
    \Big)
    \\
    \Big|
        \sum_{n\leq N}
        \Psi(n,\bm k)F(dn,d\bm k,a)
    \Big|,
\end{multline}
where
\begin{gather*}
    \Phi(n,\bm k):=
    \prod_{\bm\varepsilon\in\{0,1\}^{rm+1}}
    L_{\bm\varepsilon}(n,\bm k),
    \qquad
    \Psi(n,\bm k):=1_y^{(Q)}(\Phi(n,\bm k)),
    \\
    F(x,\bm x,a):=
    \prod_{\bm\varepsilon\in\{0,1\}^{rm+1}}
    \Con^{|\bm\varepsilon|}
    \prod_{i=1}^r
    f_i^{(\rho_i)}
    \big(L_{\bm\varepsilon}(x,\bm x)+a\big).
\end{gather*}
Here $\Con$ denotes complex conjugation.

The remaining task is to replace $dn$ and all the shifts
$dk_0,dk_j,dk_j'$ by uniformly distributed residues modulo
$Q_\rho:=\prod_{i=1}^r q_i^{\rho_i}$, while retaining the rough
weight $\Psi$.

Therefore, our goal is to simplify the current upper bound
for $W_I^P$ in~\eqref{after_iteration} by removing the rough
weights and the weights involving $\#K_j(d)$, and making $F$
independent of $d$. Applying the $\beta$-sieve machinery
(see Proposition~\ref{prop_sieve} and
Corollaries~\ref{cor_sieve_rotation} and~\ref{cor_sieve_F})
will lead us to estimate certain main and error terms by
analyzing the distribution of $dn$ and $dk_j$
(for $k_j\in K_j(d)$) modulo $\ell Q_\rho$.
The restrictions modulo $\ell$ come, as usual, from the sieve,
while those modulo $Q_\rho$ are used in our reduction to
Gowers norms. Eventually, we will show that, at the cost of several negligible error terms, the initial upper bound~\eqref{after_iteration}
can be replaced by an expression close to 
\[
    S_{\mathrm{final}}
    :=
    \frac{\log y}{D}
    \sum_{\substack{d\leq D\\(d,Q_\rho)=1}}
    1_y^{(Q)}(d)\max_{a\bmod d}
    \E_{\bm b\bmod Q_\rho}
    \Big|
        \E_{b\bmod Q_\rho}F(b,\bm b,a)
    \Big|,
\]
where $\bm b=(b_0,b_1,b_1',\ldots,b_{rm},b_{rm}')$.
The additional $(rm+2)$-th dimension comes at the last round of truncation and explained below. Since $\sum_{d \le D} 1_y^{(Q)}(d) \ll \frac{D}{\log y}$, the sum above is essentially bounded by the Gowers norm of the product of $f_i^{(\rho_i)}$'s.

Throughout this computation the indices $1 \le j \le rm$ are split into three groups. The first (the largest) group corresponds to $B_{i,t}\asymp D^{1/m}q_i^{100r\rho_i}$, which is smaller than the full period $q_i^{\lambda_{i,t}}$. Therefore, the equidistribution requires some tools from discrepancy theory. For the remaining indices~$j$ but with $t<m$, it follows directly from CRT counting. However, the third group (corresponding to the last $r$ truncations) is a little subtler. In this case, the definition of $K_j(d)$ implies
\[
    dk_j\bmod q_i^{\mu_i+\rho_i}
    <q_i^{\rho_i-\sigma_i},
\] so the residues can only equidistribute among the first $q_i^{\rho_i - \sigma_i}$ residues $\bmod q_i^{\rho_i}$. Applying Cauchy we can trivially extend these sums to the full system $\bmod q_i^{\rho_i}$ at the cost of the factor $\prod q_i^{2\sigma_i}$. Thus, we will finally obtain
\[
    W_I^P
    \ll
    \Big(\frac{DN}{(\log y)^2}\Big)^P
    \Big(\prod_{i=1}^r q_i^{2\sigma_i}\Big)
    S_{\mathrm{final}},
\]
where Cauchy's inequality and CRT give
\[
    S_{\mathrm{final}}
    \ll
    \Big\|\prod_{i=1}^r f_i^{(\rho_i)}\Big\|_
    {U^{rm+2}(\Z/Q_\rho\Z)}^P
    =
    \prod_{i=1}^r
    \norm{f_i^{(\rho_i)}}_
    {U^{rm+2}(\Z/q_i^{\rho_i}\Z)}^P.
\]
Choosing $q_i^{\sigma_i}$ in terms of Gowers norm saving completes the proof.

\subsection{Type II estimate}

Here the proof is somewhat similar to the type I argument, but the resulting Gowers norm involves a product of two dilated functions, which cannot be bounded immediately. Since $D\leq N^\Theta$ with $\Theta<1$, the distribution of the sets $K_j$ is simpler: the regime requiring discrepancy estimates is absent. 

Here we perform two rounds of truncations for each base and
each factor $d_1$ and $d_2$. Thus there are $4r+1$ differencing steps (and so $P := 2^{4r+1}$). Relabeling the shifts so that the first $2r$ belong to $d_1$ and the remaining $2r$ to $d_2$, we obtain
\begin{multline*}
    W_{II}^P
    \ll
    \Big(\frac{D^2N}{(\log y)^2}\Big)^{P-1}
    \sum_{d_1,d_2\leq D}
    1_y^{(Q)}(d_1)1_y^{(Q)}(d_2)
    \frac1{K_0}\sum_{0<k_0<K_0}
    \\
    \Big(
        \prod_{j=1}^{2r}
        \frac1{\#K_j(d_1)^2\#K_{2r+j}(d_2)^2}
        \sum_{\substack{k_j,k_j'\in K_j(d_1)\\
            k_{2r+j},k_{2r+j}'\in K_{2r+j}(d_2)}}
    \Big)
    \Big|
        \sum_{n\leq N}
        \Psi(n,\bm k)
        F(d_1n,d_1\bm k,0)
        \overline{F(d_2n,d_2\bm k,0)}
    \Big|.
\end{multline*}
Here $\Phi,\Psi,F,K_j$ have the same definitions as before, with $rm$ replaced by $4r$. We then replace $d_1 n$ and $d_2 n$ (as well as all the pairs of shifts $d_1 k_j$ and $d_2 k_j$) by $b$-variables jointly, \textit{retaining} $d_1$ and $d_2$ factors. Roughly this will eventually lead to the bound
\begin{equation} \label{W_II_P}
    W_{II}^P
    \ll
    \Big(\frac{D^2N}{(\log y)^3}\Big)^P
    \Big(\prod_{i=1}^r q_i^{\sigma_i}\Big)^C
    \cdot
    \bigg(
        \frac{(\log y)^2}{D^2}
        \sum_{d_1,d_2\leq D}
        1_y^{(Q)}(d_1)1_y^{(Q)}(d_2)
        \prod_{i=1}^r
        \mathcal G_i(d_1,d_2)^{2^{4r+2}}
    \bigg)^{1/2},
\end{equation}
with a fixed $C>0$, where
\[
    \mathcal G_i(d_1,d_2)
    :=
    \Big\|
        f_i^{(\rho_i)}(d_1\cdot\bullet)
        \overline{f_i^{(\rho_i)}(d_2\cdot\bullet)}
    \Big\|_{U^{4r+2}(\Z/q_i^{\rho_i}\Z)}.
\]
We cannot estimate the latter expressions right away. Instead,
we reduce it (via Lemma~\ref{lem_rough_fixed_gcd_reduction}) to the averages
\[
    \E_{d_1,d_2\bmod Q_\rho}
    \prod_{i=1}^r
    \mathcal G_i(d_1,d_2)^{2^{4r+2}}.
\]
For simplicity, consider the case $\gcd(d_1, Q_{\rho}) = \gcd(d_2, Q_{\rho})=1$. Fixing $i$, put
\[
    M:=q_i^{\rho_i},
    \qquad k:=4r+2,
    \qquad f:=f_i,
    \qquad g:=\overline{f_i}.
\] Since multiplication by $d_2^{-1}$ reduces the double average to a single average, it remains to evaluate
the sum
\[
    S:= \E_{\substack{d\bmod M\\(d,M)=1}}
    \norm{
        f^{(\rho_i)}(d\cdot\bullet)
        g^{(\rho_i)}(\bullet)
    }_{U^k(\Z/M\Z)}^{2^k}.
\]
The second factor has no multiplier $d$, which allows us to truncate it (much further) one more time. Cauchy
and van der Corput give
\[
    S^2 \ll \frac1{K_0'} +
    \frac1{K_0'}
    \sum_{0<k_0'<K_0'}
    \E_{\substack{d\bmod M\\(d,M)=1}}
    \Big\|
        f^{(\rho_i)}(d(\bullet+k_0'))
        \overline{f^{(\rho_i)}(d\cdot\bullet)}
        g^{(\rho_i)}(\bullet+k_0')
        \overline{g^{(\rho_i)}(\bullet)}
    \Big\|_{U^k}^{2^k}.
\]
Put
\[
    L:=q_i^{\lambda_i'},
    \qquad
    h_{k_0'}(n):=
    g^{(\lambda_i')}(n+k_0')
    \overline{g^{(\lambda_i')}(n)}.
\]
For $K_0'\ll L<M$, carry propagation replaces $g^{(\rho_i)}(\bullet+k_0')\overline{g^{(\rho_i)}(\bullet)}$ by $h_{k_0'}$ at a total cost $O_k(K_0'/L)$. Writing
$\Gamma:=\norm{f^{(\rho_i)}}_{U^{k+1}(\Z/M\Z)}$,
we take $K_0'\asymp\Gamma^{-1}$ and
$L\asymp\Gamma^{-2}$, with $L$ being a power of $q_i$.
These choices are made when $\Gamma$ is sufficiently small;
otherwise the required estimate is trivial.

Finally, the shorter period $L$ allows us to expand
$h_{k_0'}$ into a short Fourier series:
\[
    h_{k_0'}(n) =
    \sum_{j\bmod L}\widehat h_{k_0'}(j)e(jn/L),
    \qquad
    \widehat h_{k_0'}(j)
    := \E_{n\bmod L}h_{k_0'}(n)e(-jn/L).
\]
Parseval gives
$\sum_j|\widehat h_{k_0'}(j)|\leq L^{1/2}$.
Since $k\geq2$, multiplication by a linear phase preserves the
$U^k$-norm. Therefore,
\begin{multline*}
    \Big\|
        f^{(\rho_i)}(d(\bullet+k_0'))
        \overline{f^{(\rho_i)}(d\cdot\bullet)}
        h_{k_0'}(\bullet)
    \Big\|_{U^k}
    \\ \leq
    \sum_{j\bmod L}|\widehat h_{k_0'}(j)|
    \Big\|
        f^{(\rho_i)}(d(\bullet+k_0'))
        \overline{f^{(\rho_i)}(d\cdot\bullet)}
        e(j\cdot\bullet/L)
    \Big\|_{U^k} \leq
    L^{1/2}
    \Big\|
        f^{(\rho_i)}(\bullet+dk_0')
        \overline{f^{(\rho_i)}(\bullet)}
    \Big\|_{U^k}.
\end{multline*}
In the last step, we changed all variables except $k_0'$ by their products with $d^{-1}$. Thus, one further differencing step allowed us to remove $g$: we truncated its shifted product and expanded it in a Fourier series. Next, the sum with $\gcd(d, M)=1$ can be trivially extended to $d \bmod M$. As $d$ runs through all residues modulo $M$, so does $dk_0'$ if $\gcd(k_0',M)=1$ (and, more generally, if $t=\gcd(k_0',M)$, then $dk_0'$ runs through the multiples of $t$ modulo $M$, each exactly $t$ times).
By the corresponding property of Gowers norms the multiplication of the shift by $k_0'$ can be removed at the cost of the factor $\gcd(k_0',M)$. Finally, averaging over the new full shift inside $f$ increases the order of its Gowers norm from $k$ to $k+1$:
\begin{multline*}
    \E_{\substack{d\bmod M\\(d,M)=1}}
    \Big\|
        f^{(\rho_i)}(\bullet+dk_0')
        \overline{f^{(\rho_i)}(\bullet)}
    \Big\|_{U^k}^{2^k}
    \ll
    \gcd(k_0',M)
    \E_{b\bmod M}
    \Big\|
        f^{(\rho_i)}(\bullet+b)
        \overline{f^{(\rho_i)}(\bullet)}
    \Big\|_{U^k}^{2^k}
    =
    \gcd(k_0',M)\Gamma^{2^{k+1}}.
\end{multline*}

Since,
\[
    \frac1{K_0'}
    \sum_{0<k_0'<K_0'}\gcd(k_0',M)
    \ll_{q_i}
    \big(\log(2K_0')\big)^{\omega(q_i)},
\] where $\omega(q_i)$ is the number of distinct prime divisors of $q_i$, we essentially get
\[
    S^2
    \ll
    \big(\log(2K_0')\big)^{\omega(q_i)}
    L^{2^{k-1}}\Gamma^{2^{k+1}}
    \ll\Gamma,
\] which completes the proof via~\eqref{W_II_P}.

   \subsection{Proof of the local theorem}

The proof of Theorem~\ref{local_thm} is based on the circle
method. It starts with the identity
\[
    S(x):=
    \#\Big\{
        p\leq x:
        s_{q_1}(p)=k_1,\ s_{q_2}(p)=k_2
    \Big\}
    =
    \int_0^1\int_0^1
    \sum_{p\leq x}
    e\big(
        \alpha s_{q_1}(p)+\beta s_{q_2}(p)
        -\alpha k_1-\beta k_2
    \big)\,d\alpha\,d\beta.
\]
The integral on the right-hand side is then decomposed into
major and minor arcs.

We pick a slowly growing $K=K(x)>0$. The minor arcs consist of
the frequencies for which either $\alpha$ or $\beta$ is at
distance at least $\frac{K}{\sqrt{\log x}}$ from the
corresponding rationals $\frac{\ell}{q_1-1}$ or
$\frac{\ell}{q_2-1}$. For simplicity, we describe only the
square around the origin:
\[
    \mathcal B:=
    \prod_{i=1}^2
    \Big[
        -\frac1{2(q_i-1)},\frac1{2(q_i-1)}
    \Big],
\]
and define major and minor arcs as
\[
    \mathcal M:=
    \Big[
        -\frac K{\sqrt{\log x}},
        \frac K{\sqrt{\log x}}
    \Big]^2, \qquad
    \mathbbm m:=\mathcal B\setminus\mathcal M.
\]

On the minor arcs, we use our exponential sum
bound~\eqref{final_expsum_bound}.
After the substitutions
$u=\alpha\sqrt{\log x}$ and $v=\beta\sqrt{\log x}$,
the standard Gaussian tail estimate
\[
    \int_K^\infty e^{-cu^2}\,du
    \leq \frac{e^{-cK^2}}{2cK}
\]
gives essentially
\[
    |S_{\mathbbm m}(x)|
    \ll
    \frac{\pi(x)}{\log x}
    \frac{e^{-cK^2}}K.
\]
This is sufficient upon letting $x\to\infty$.

On the major arcs, our proof resembles that of
Drmota~\cite{Drmota_01} for integers in two bases.
We first replace $s_{q_i}$ by $s_{q_i}^{\ast}$, removing
$O((\log x)^\nu)$ lowest and highest digits, where
$0<\nu<\frac{1}{2}$. More precisely, put
\[
    L_i:=\lceil\log_{q_i}x\rceil,
    \qquad
    \mathcal J_i:=
    \{j\in\Z:L_i^\nu<j\leq L_i-L_i^\nu\},
    \qquad
    \widetilde L_i:=|\mathcal J_i|.
\]
The function $s_{q_i}^{\ast}$ retains exactly the digits at
positions in $\mathcal J_i$.
Since $|\alpha|,|\beta|\leq \frac{K}{\sqrt{\log x}}$, the
contribution of the removed digits to the major-arc integral is
$o(\frac{\pi(x)}{\log x})$.
We then compare the characteristic function of the retained
digits with that of independent random digits, uniformly
distributed on their respective digit alphabets:
\[
    \frac1{\pi(x)}
    \sum_{p\leq x}
    e\big(
        \alpha s_{q_1}^{\ast}(p)
        +
        \beta s_{q_2}^{\ast}(p)
    \big)
    =
    \Big(
        \frac1{q_1}\sum_{a=0}^{q_1-1}e(\alpha a)
    \Big)^{\widetilde L_1}
    \Big(
        \frac1{q_2}\sum_{b=0}^{q_2-1}e(\beta b)
    \Big)^{\widetilde L_2}
    +
    O\Big(e^{-cK^2}
    +(\log x)^{-A}\Big).
\]
To prove this, we evaluate the centered moments
\[
    \frac1{\pi(x)}
    \sum_{p\leq x}
    \big(\alpha T_1(p)+\beta T_2(p)\big)^m,
    \qquad 0\leq m\leq2R,
\]
where
\[
    T_1(n):=
    \sum_{j\in\mathcal J_1}(\varepsilon_j(n)-\mu_1),
    \qquad
    T_2(n):=
    \sum_{j\in\mathcal J_2}(\delta_j(n)-\mu_2).
\]
Here $\varepsilon_j(n)$ and $\delta_j(n)$ are the digits at
position $j$ in bases $q_1$ and $q_2$,
and $\mu_i:=\frac{q_i-1}{2}$ are the corresponding means.
Expanding these moments and grouping repeated positions reduces
the comparison to
\begin{equation} \label{local_to_show}
    \frac1{\pi(x)}
    \sum_{p\leq x}
    \prod_{s=1}^{u}\Id_{\varepsilon_{a_s}(p)=e_s}
    \prod_{t=1}^{v}\Id_{\delta_{b_t}(p)=f_t}
    =
    \frac1{q_1^u q_2^v}
    +
    O\big((\log x)^{-A}\big),
\end{equation}
where the positions are distinct within each base,
$a_s\in\mathcal J_1$, $b_t\in\mathcal J_2$, and $u+v\leq2R$.
This estimate is proved for every fixed $A>0$, chosen sufficiently
large relative to $R$ to allow summation over all position
tuples. We take $R=\lceil CK^2\rceil$ with a sufficiently large
fixed $C$. The moment bounds for independent bounded digits and
Stirling's formula then bound both Taylor remainders by
$O(e^{-cK^2})$. After integration, this error contributes
$O(\frac{\pi(x)}{\log x}K^2e^{-cK^2})$, which is sufficient.

To prove~\eqref{local_to_show}, we use the smooth digit
indicators from Drmota's argument and truncate their Fourier
expansions at $H=(\log x)^B$, with $B$ sufficiently large.
Their Fourier coefficients vanish at nonzero frequencies
divisible by the corresponding base. The zero-frequency term
gives $q_1^{-u}q_2^{-v}$, while the remaining terms involve
exponential sums
\[
    \sum_{p\leq x}e(\theta p),
    \qquad
    \theta:=
    \sum_{s=1}^{u}\frac{h_s}{q_1^{a_s+1}}
    +
    \sum_{t=1}^{v}\frac{r_t}{q_2^{b_t+1}}.
\]
Here $|h_s|,|r_t|\leq H$, not all coefficients are zero,
and every nonzero $h_s$ or $r_t$ is not divisible by $q_1$
or $q_2$, respectively. The required cancellation follows
from standard arguments
(see Lemma~\ref{lem:prime_sum_small_frequency_AP}) once we
show that, for some $\eta>0$,
\[
    \frac1x\exp((\log x)^\eta)
    \leq|\theta|
    \leq\exp(-(\log x)^\eta).
\]
The upper bound follows from the removal of the lowest digits.
For the lower bound, we group the terms by base and separate
terms of widely different magnitudes in a certain way. Within
each group the required lower bound is obtained from a variant
of Baker's theorem (see Lemma~\ref{Baker_lemma}).

    

    \section{Deduction of Theorems~\ref{main_thm_automata} and~\ref{main_thm_BV_automata}}

    In this section we assume that Propositions~\ref{th_decompose_aut},~\ref{prop_main} and~\ref{prop_type_II} hold true and use them to prove Theorems~\ref{main_thm_automata} and~\ref{main_thm_BV_automata}.

    \begin{proof}[Proof of Theorem~\ref{main_thm_BV_automata}] 
    We use Proposition~\ref{th_decompose_aut} to write
    \begin{align*}
        a_1(n) \cdots a_r(n) &= \prod_{i=1}^{r} \bigg( \sum_{j_i=1}^{r_1(i) + r_2(i)} \alpha_{i,j_i}(f_{i,j_i}(n)) \bigg), \\
        a_{1,str}(n) \cdots a_{r,str}(n) &= \prod_{i=1}^{r} \bigg( \sum_{j_i=1}^{r_1(i)} \alpha_{i,j_i}(f_{i,j_i}(n)) \bigg).
    \end{align*}  Let $\mathcal J$ be the set of tuples $\bm j=(j_1,\ldots,j_r)$ such that $1\leq j_i\leq r_1(i)+r_2(i)$ for every $i$ and $j_i>r_1(i)$ for at least one $i$. For $\bm j\in\mathcal J$, put
\[
    F_{\bm j}(n):=\bigotimes_{i=1}^r f_{i,j_i}(n),
    \qquad
    \alpha_{\bm j}:=\bigotimes_{i=1}^r\alpha_{i,j_i}.
\]
Then
\begin{equation}\label{desired_equality}
    \prod_{i=1}^r\alpha_{i,j_i}\big(f_{i,j_i}(n)\big)
    = \alpha_{\bm j}\big(F_{\bm j}(n)\big),
\end{equation}
and consequently
\[
    \prod_{i=1}^r a_i(n)-\prod_{i=1}^r a_{i,\mathrm{str}}(n)
    = \sum_{\bm j\in\mathcal J}\alpha_{\bm j}\big(F_{\bm j}(n)\big).
\]
By the definition of $\mathcal J$, each term on the right contains
at least one factor $f_{i,j_i}$ that is highly Gowers uniform.
    Note that the Kronecker product of the linear functions $\alpha_i: \C^{d_i\times d_i} \to \C$ is again a linear function from $\C^{\prod d_i \times \prod d_i}$ to $\C$. When we have a linear function $\alpha_i: \C^{d_i\times d_i} \to \C$, we can write it for $X\in \C^{d_i\times d_i}$ as $\alpha_i(X) = \tr(M_i^T\cdot X)$, where $(M_i)_{j,k} = \alpha_i(E_{j,k})$ and $E_{j,k}$ is the matrix with entry $1$ for row $j$, column $k$ and $0$ otherwise.
    Then we define $\bigotimes_{1\leq i \leq r} \alpha_i$ as the linear function corresponding to $\bigotimes_{1\leq i \leq r} M_i$.
    The equality~\eqref{desired_equality} then follows from equation~\eqref{eq_prod_kronecker} and \eqref{eq_trace_prod}.
    
    Since $\alpha_{\bm j}$ is a bounded linear functional with respect
to the Frobenius norm, we have
\[
    \bigg|
        \sum_{z<n\leq w}\alpha_{\bm j}\big(F_{\bm j}(dn+a)\big)
    \bigg|
    \ll_{\bm j}
    \bigg\|
        \sum_{z<n\leq w}F_{\bm j}(dn+a)
    \bigg\|_F.
\]
We now apply Proposition~\ref{prop_main} with $y=2$, for which
$1_2^{(Q)}\equiv1$. For each $\bm j\in\mathcal J$, the highly
Gowers uniform factor gives a power saving at its truncation
scale. Taking the maxima over $z,w,a$, summing over $d$, and
then summing over the finitely many $\bm j\in\mathcal J$ finishes the proof.
    \end{proof}

    \vspace{2ex}

    Next, Theorem~\ref{main_thm_automata} would follow from the following proposition: 

    \begin{proposition} \label{th_PNT_technical}
    Let $r\geq 1$ be an integer and for $1\leq i \leq r$ let
    $f_i:\N_0 \to\U(d_i)$ be functions with the carry property in pairwise
    coprime bases $q_i$ with (uniform) constant $c\geq1$ and exponent
    $0<\eta\leq1$. Furthermore, fix $C_0\geq 1$.
    Suppose that there exist $i_0$, and $\beta=\beta(x)\in[0,1]$ such that
\[
    \norm{f_{i_0}^{(\nu)}}_{U^{15r+2}(\Z/q_{i_0}^\nu\Z)} \leq C_0 q_{i_0}^{-\beta\nu}
\]
for every integer $\nu\geq1$. Then
    \[
        \norm{\sum_{n\leq x}\Lambda(n) \bigotimes_{1\leq i\leq r}f_i(n)}_F \ll
        x^{1-\frac{\kappa \eta^2 \beta}{r}},
    \]
    where $\kappa>0$ only depends on $r, q_1, \ldots, q_r$, and the implied constant may additionally depend  on $c,\eta, d_1, \ldots, d_r$ and $C_0$.
\end{proposition}

    We will derive the following estimate from Vaughan's identity with an additional roughness indicator $1_y^{(Q)}$:

   \begin{lemma} \label{Vaughan_presieved}
    Let $a:\N\to\C$ be a one-bounded function, let $Q\geq 1$ be fixed, and let
    $2\leq y\leq V$, $U\geq2$, $UV\leq x$.
    Set
    \[
        P^{(Q)}(y):=\prod_{\substack{p<y\\p\nmid Q}}p,
        \qquad
        1_y^{(Q)}(n):=\Id_{(n,P^{(Q)}(y))=1},
        \qquad
        c_k:=\sum_{\substack{d\mid k\\d\leq V}}\mu(d).
    \]
    Then
    \begin{multline} \label{Vaughan_presieved_formula}
        \sum_{n\leq x}\Lambda(n)a(n)\ll_Q y+\sqrt{x}+U 
        +(\log x) \sum_{t\leq UV} 1_y^{(Q)}(t)\max_{w \le x/t}
        \bigg| \sum_{w\leq h\leq x/t} 1_y^{(Q)}(h)a(th) \bigg| \\ +
        \frac{(\log x)^3}{(\log y)^{9/4}} \bigg( x^3 \max_{U<L\leq x/V} \frac{1}{L}
        \sum_{\substack{L<m_1,m_2\leq \min(2L,x/V)\\1_y^{(Q)}(m_1)=1_y^{(Q)}(m_2)=1}}
        \max_{V\leq z<w\leq x/L} \bigg| \sum_{z<k\leq w} 1_y^{(Q)}(k) a(km_1)\overline{a(km_2)} \bigg| \bigg)^{1/4}.
    \end{multline}
\end{lemma}

\begin{proof}
    Since $\Lambda(n)$ is supported on prime powers, and the contribution of higher prime powers is $O(\sqrt{x})$, we first have
    \[
        \sum_{n\leq x}\Lambda(n)a(n) = \sum_{n\leq x} \Lambda(n)1_y^{(Q)}(n)a(n) + O(y+\sqrt{x}).
    \]
    We use Vaughan's identity in the form
    \[
        \Lambda = \Lambda^{\leq U}-\Lambda^{\leq U}*\mu^{\leq V}*1
            +\mu^{\leq V}*\log+\mu^{>V}*\Lambda^{>U}*1
    \] (see, for example,~\cite[Chapter~24]{Davenport}).
    Multiplying by $1_y^{(Q)}(n)a(n)$ and summing over $n\leq x$, we denote the four resulting terms by $S_1,S_2,S_3,S_4$.
    Clearly, $S_1\ll U$. Next, using
    $1_y^{(Q)}(rs)=1_y^{(Q)}(r)1_y^{(Q)}(s)$ and
    \[
        \sum_{m\mid t}\Lambda(m)=\log t,
    \]
    we obtain
    \[
        S_2\ll(\log x)\sum_{t\leq UV}1_y^{(Q)}(t)\max_{w \le x/t}
            \bigg| \sum_{w\leq r\leq x/t} 1_y^{(Q)}(r)a(rt) \bigg|.
    \]
    Similarly, partial summation gives
    \[
        S_3\ll (\log x)\sum_{d\leq V} 1_y^{(Q)}(d) \max_{w \le x/d} 
        \bigg| \sum_{w\leq h\leq x/d} 1_y^{(Q)}(h) a(dh) \bigg|,
    \]
    which is bounded by the same Type I term.

    It remains to estimate $S_4$. Recall that
$c_k=(\mu^{\leq V}*1)(k)$. For $k>1$, we have
\[
    (\mu^{>V}*1)(k)
    = \sum_{d\mid k}\mu(d)-c_k
    = -c_k.
\]
Moreover, $(\mu^{>V}*1)(k)=0$ for $k\leq V$, since such a $k$
has no divisor exceeding $V$. Hence
\[
    S_4
    = -\sum_{U<m\leq x/V}\Lambda(m)1_y^{(Q)}(m)
      \sum_{V<k\leq x/m} c_k 1_y^{(Q)}(k)a(mk).
\]

    Splitting the $m$-sum into $O(\log x)$ dyadic intervals and applying Cauchy's inequality together with
    \[
        \sum_{L<m\leq2L}\Lambda(m)^2\ll L\log x,
    \]
    we obtain
    \begin{equation} \label{Vaughan-S4-first-CS}
        S_4^2\ll
        (\log x)^3
        \max_{U<L\leq x/V}
        L
        \sum_{\substack{V<k_1,k_2\leq x/L\\
        1_y^{(Q)}(k_1)=1_y^{(Q)}(k_2)=1}}
        |c_{k_1}c_{k_2}| \bigg|
        \sum_{\substack{L<m\leq2L\\
        m\leq x/k_1,\;m\leq x/k_2}}
        1_y^{(Q)}(m)
        a(k_1m)\overline{a(k_2m)}
        \bigg|.
    \end{equation}
    Using $|c_{k_1}c_{k_2}|
        \leq
        \frac{|c_{k_1}|^2+|c_{k_2}|^2}{2}$
    and symmetry in $k_1,k_2$, the right-hand side of
    \eqref{Vaughan-S4-first-CS} is bounded by
    \[
        (\log x)^3
        \max_{U<L\leq x/V}
        L
        \bigg(
        \sum_{\substack{V<k\leq x/L\\1_y^{(Q)}(k)=1}}
        |c_k|^2
        \bigg)
        \max_{\substack{V<k_1\leq x/L\\1_y^{(Q)}(k_1)=1}}
        \sum_{\substack{V<k_2\leq x/L\\1_y^{(Q)}(k_2)=1}}
        \bigg|
        \sum_{\substack{L<m\leq2L\\
        m\leq x/k_1,\;m\leq x/k_2}}
        1_y^{(Q)}(m)
        a(k_1m)\overline{a(k_2m)}
        \bigg|.
    \]
    Since $|c_k|\leq\tau(k)$, Lemma~\ref{lem_rough_number_bounds} (ii) gives, uniformly for
    $X\geq V\geq y$,
    \[
        \sum_{\substack{k\leq X\\1_y^{(Q)}(k)=1}}
        |c_k|^2
        \ll_Q
        \sum_{k\leq X}1_y^{(Q)}(k)\tau(k)^2
        \ll_Q
        X\frac{(\log X)^3}{(\log y)^4}.
    \]
    Hence
    \[
        S_4^2
        \ll_Q
        x\frac{(\log x)^6}{(\log y)^4}
        \max_{U<L\leq x/V}
        \max_{\substack{V<k_1\leq x/L\\1_y^{(Q)}(k_1)=1}}
        \sum_{\substack{V<k_2\leq x/L\\1_y^{(Q)}(k_2)=1}}
        \bigg|
        \sum_{\substack{L<m\leq2L\\
        m\leq x/k_1,\;m\leq x/k_2}}
        1_y^{(Q)}(m)
        a(k_1m)\overline{a(k_2m)}
        \bigg|.
    \]

    We apply Cauchy's inequality once more to the $k_2$-sum. Since
    \[
        \sum_{k\leq x/L}1_y^{(Q)}(k)
        \ll_Q
        \frac{x}{L\log y},
    \]
    expanding the resulting square, exchanging the order of summation, and using $|a|\leq1$ gives
    \[
        S_4^4
        \ll_Q
        x^3\frac{(\log x)^{12}}{(\log y)^9}
        \max_{U<L\leq x/V}
        \frac{1}{L}
        \sum_{\substack{L<m_1,m_2\leq \min(2L,x/V)\\
        1_y^{(Q)}(m_1)=1_y^{(Q)}(m_2)=1}}
        \max_{V\leq z<w\leq x/L}
        \Big|
        \sum_{z<k\leq w}
        1_y^{(Q)}(k)
        a(km_1)\overline{a(km_2)}
        \Big|.
    \]
    Taking fourth roots gives the Type II term in
    \eqref{Vaughan_presieved_formula}.
\end{proof}

    \vspace{2ex}

\begin{proof}[Proof of Proposition~\ref{th_PNT_technical}]

    We apply Lemma~\ref{Vaughan_presieved} with $U=x^{1/5}$, $V=x^{3/5}$. The parameter $y$ will be chosen depending on $\beta$. Put $T:=\beta\log x$
    and let $A>0$ and $u_*>0$ be sufficiently small constants,
    depending only on the parameters from
    Propositions~\ref{prop_main} and~\ref{prop_type_II}. We set
    \[
        u:=
        \min\Big(
            u_*,
            A\frac{\log(2+T)}{1+T}
        \Big),
        \qquad
        y:=x^u.
    \] When $\beta=0$, the parameter $u$ is a fixed positive
    constant, and hence $\log y\asymp\log x$.
    We choose~$u_*$ sufficiently small so that all applications of
    Propositions~\ref{prop_main} and~\ref{prop_type_II} below are admissible. In particular, $2\leq y\leq V$ for all sufficiently large $x$.

    We record two elementary consequences of this choice. For every
    fixed $C>0$ and every $\varepsilon>0$,
    \begin{equation} \label{adaptive_y_log_loss}
        u^{-C}\ll_{C,\varepsilon} e^{\varepsilon T}
        =x^{\varepsilon\beta}.
    \end{equation}
    Additionally, throughout the ranges of $\frac{x}{t}$ used below,
    $\frac{\log x/t}{\log y}\asymp\frac{1}{u}$,
    and our choice of $u$ gives
    \begin{equation} \label{choice_gives}
        \frac{\log(1/u)}{u}\gg 1+T.
    \end{equation}

    We apply Lemma~\ref{Vaughan_presieved} to each entry of $\bigotimes_{i=1}^{r}f_i(n)$, and obtain
    \begin{equation} \label{Vaughan_in_action}
        \bigg\|
            \sum_{n\leq x}\Lambda(n)
            \bigotimes_{1\leq i\leq r}f_i(n)
        \bigg\|_F
        \ll
        y+\sqrt{x}+x^{1/5}+\Sigma_I+\Sigma_{II},
    \end{equation}
    where $\Sigma_I$ and $\Sigma_{II}$ denote the full Type I and
    Type II contributions in~\eqref{Vaughan_presieved_formula}.

    We first estimate $\Sigma_I$. Let $u_I>0$ denote the constant
    $u_0$ supplied by Proposition~\ref{prop_main} with $\Theta=4$,
    and put
    \[
        \delta_I:=\frac{u_I}{1+u_I}<1.
    \]
    We choose $u_*$ sufficiently small that
    $u_* \leq \min (\delta_I,\frac{u_I}{5})$.
    We split the Type I sum at $t=y$.

    First suppose that $t\leq y$ and $1_y^{(Q)}(t)=1$. Then
    $t\leq y\leq x^{\delta_I}$, and a short computation shows that $y\leq (\frac{x}{t})^{u_I}$. Then we may apply the pointwise part of
    Proposition~\ref{prop_main} with $d=t$, $N=\frac{x}{t}$, and
    $m=15$. We note that $c_{r,15}<1$. By the Gowers norm bound at the truncation scales and the nesting of the Gowers norms, there exists $c_1>0$ such that
    \begin{equation} \label{type_I_pointwise_single}
        \max_w
        \bigg\|
            \sum_{w\leq h\leq x/t}
            1_y^{(Q)}(h)
            \bigotimes_{i=1}^r f_i(th)
        \bigg\|_F
        \ll
        t^{c_{r,15}}
        \frac{x/t}{\log y}
        \Big(\frac{x}{t}\Big)^{-\frac{c_1\eta\beta}{r}}
        +
        \Big(\frac{x}{t}\Big)^{1-c_1\eta}
        +
        \frac{x/t}{\log y}
        \mathcal E \big(\frac{x}{t},y\big),
    \end{equation}
    where
    \[
        \mathcal E (X,y):=
        \Big(
            \frac{\log X}{\log y}
        \Big)^{
            -c_1\frac{\log X}{\log y}
        }.
    \]
    Since $t\leq y\leq x^{\delta_I}$, we have
    $\frac{x}{t} \geq x^{1-\delta_I}$,
    and consequently
    \[
        \Big(\frac{x}{t}\Big)^{-\frac{c_1\eta\beta}{r}}
        \leq
        x^{-\frac{c_1(1-\delta_I)\eta\beta}{r}}.
    \]
    Moreover, after choosing the constant $u_*$ sufficiently small, the function $v\longmapsto v^{-c_1v}$
    is decreasing throughout the range in question. Hence
    $\mathcal E (\frac{x}{t},y) \leq \mathcal E (x^{1-\delta_I},y)$. If $t<y$ and $1_y^{(Q)}(t)=1$, then every prime divisor of $t$
    divides $Q$. Therefore,
    \[
        \sum_{t\leq y}
        \frac{1_y^{(Q)}(t)}
             {t^{1-c_{r,15}}}
        \leq
        1+\prod_{p\mid Q}
        \frac{1}{1-p^{-(1-c_{r,15})}}
        \ll_{Q,r}1,
    \]
    where the additional $1$ covers the possible term $t=y$.
    Also, Lemma~\ref{lem_rough_number_bounds} (iii) gives
    \[
        \sum_{t\leq y}
        \frac{1_y^{(Q)}(t)}{t}
        \ll_Q
        1
        \ll_Q
        \frac{1}{u}.
    \]
    Therefore the first term on the right-hand side of
    \eqref{type_I_pointwise_single}, after summing over $t$ and
    recalling the factor $\log x$ in
    \eqref{Vaughan_presieved_formula}, contributes
    \[
        (\log x)
        \sum_{t\leq y}
        1_y^{(Q)}(t)
        t^{c_{r,15}}
        \frac{x/t}{\log y}
        \Big(\frac{x}{t}\Big)^{-\frac{c_1\eta\beta}{r}}
        \ll
        \frac{x\log x}{\log y}
        x^{-\frac{c_1(1-\delta_I)\eta\beta}{r}}
        \sum_{t\leq y}
        \frac{1_y^{(Q)}(t)}
             {t^{1-c_{r,15}}}
        \ll \frac{x}{u}
        x^{-\frac{c_1(1-\delta_I)\eta\beta}{r}}.
    \] 
    Similarly, the third term in~\eqref{type_I_pointwise_single} contributes
    \[
        (\log x)
        \sum_{t\leq y}
        1_y^{(Q)}(t)
        \frac{x/t}{\log y}
        \mathcal E\big( \frac{x}{t},y \big)
        \ll
        \frac{x\log x}{\log y}
        \mathcal E(x^{1-\delta_I},y)
        \sum_{t\leq y}
        \frac{1_y^{(Q)}(t)}{t}
        \ll
        \frac{x}{u}
        \mathcal E(x^{1-\delta_I},y).
    \]

    Finally, for the second term we use the trivial bound
    \[
        \sum_{t\leq X}t^{-1+c_1\eta}
        \ll_{c_1,\eta} X^{c_1\eta},
    \]
    and obtain
    \[
        (\log x)
        \sum_{t\leq y}
        1_y^{(Q)}(t)
        \Big(\frac{x}{t}\Big)^{1-c_1\eta}
        \ll
        x^{1-c_1\eta} \cdot (\log x)
        \sum_{t\leq x^{\delta_I}}
        t^{-1+c_1\eta}
        \ll
        x^{1-c_1(1-\delta_I)\eta}\log x.
    \]
    Hence, after decreasing $c_1$ and writing the resulting constant
    as $c_2>0$, we conclude that
    \begin{align} 
        (\log x)
        \sum_{t\leq y}
        1_y^{(Q)}(t)
        \max_w
        \bigg\|
            \sum_{w\leq h\leq x/t}
            1_y^{(Q)}(h)
            \bigotimes_{i=1}^r f_i(th)
        \bigg\|_F & \notag
        \\ \label{type_I_pointwise_range} \ll
        \frac{x}{u}
        \Big(
            x^{-\frac{c_2\eta\beta}{r}}
            +
            \mathcal E(x^{1-\delta_I},y) &
        \Big)
        +
        x^{1-c_2\eta}\log x.
    \end{align}

    We now consider $t>y$. We split this part into
    $O(\log x)$ dyadic intervals $(L,2L]$, with $y\leq L<UV$,
    restricting the last interval to $t\leq UV$.
    For each such interval,
    Proposition~\ref{prop_main} applies in its averaged form with
    \[
        D=2L,
        \qquad
        N=\frac{2x}{L},
        \qquad
        \Theta=4.
    \]
    Indeed, $D>y$, and, since $L\leq UV=x^{4/5}$, we have
    $N\geq 2x^{1/5}$, $D\leq N^4$, $y\leq N^{u_I}$.
    Thus, for some $0<c_3\leq c_2$,
    \[
        \sum_{L<t\leq2L}
        1_y^{(Q)}(t)
        \max_w
        \bigg\|
            \sum_{w\leq h\leq x/t}
            1_y^{(Q)}(h)
            \bigotimes_{i=1}^r f_i(th)
        \bigg\|_F
        \ll
        \frac{x}{(\log y)^2}
        x^{-\frac{c_3\eta\beta}{r}}
        +
        x^{1-c_3\eta}
        +
        \frac{x}{(\log y)^2}
        \mathcal E(x^{1/5},y).
    \]
    After summing over the dyadic intervals and recalling the factor
    $\log x$ in~\eqref{Vaughan_presieved_formula}, the bound for this part of $\Sigma_I$ becomes
    \begin{equation} \label{type_I_average_range}
        xu^{-2}
        \Big(
            x^{-\frac{c_3\eta\beta}{r}}
            +
            \mathcal E(x^{1/5},y)
        \Big)
        +
        x^{1-c_3\eta}(\log x)^2.
    \end{equation}
    We now estimate explicitly the sieve error occurring here. Since
    $\log y=u\log x$, we have
    \[
        \mathcal E(x^{1/5},y)
        =
        \Big(
            \frac{1}{5u}
        \Big)^{-\frac{c_1}{5u}}
        =
        \exp\Big(
            -\frac{c_1}{5u}
            \log\frac{1}{5u}
        \Big).
    \]
    From~\eqref{choice_gives} we find
    \[
        \frac{1}{u}\log\frac{1}{5u}
        \gg 1+T.
    \] Consequently, for some $c_4>0$,
    \begin{equation} \label{type_I_sieve_error_bound}
        \mathcal E(x^{1/5},y)
        \ll
        e^{-c_4T}
        =
        x^{-c_4\beta}.
    \end{equation}
    The same argument, with $x^{1/5}$ replaced by
    $x^{1-\delta_I}$, gives $\mathcal E(x^{1-\delta_I},y)
        \ll x^{-c_4\beta}$,
    after possibly decreasing $c_4$.
    Next, by~\eqref{adaptive_y_log_loss}, for every
    $\eps>0$, $u^{-2}\ll_{\eps}x^{\eps\beta}$.
    Taking $\varepsilon>0$ sufficiently small compared with
    $\frac{c_3\eta}{r}$ and $c_4$, we therefore obtain
    \[
        u^{-2}x^{-\frac{c_3\eta\beta}{r}}
        \ll
        x^{-\frac{c_5\eta\beta}{r}},
        \qquad
        u^{-2}\mathcal E(x^{1/5},y)
        \ll
        x^{-\frac{c_5\eta\beta}{r}}
    \]
    for some $c_5>0$. The same estimates apply to the two terms
    in~\eqref{type_I_pointwise_range}.
    Finally, $x^{1-c_3\eta}(\log x)^2
        \ll x^{1-\frac{c_5\eta\beta}{r}}$,
    after decreasing $c_5$ once more, since $0\leq\beta\leq1$.

    Combining~\eqref{type_I_pointwise_range},
    \eqref{type_I_average_range}, and the estimates above gives
    \begin{equation} \label{type_I_bound}
        \Sigma_I
        \ll
        x^{1-\frac{c_5\eta\beta}{r}}.
    \end{equation}

    We next estimate $\Sigma_{II}$. Since
    $U=x^{1/5}$, $V=x^{3/5}$,
    the parameter $L$ occurring in the Type II term of
    Lemma~\ref{Vaughan_presieved} satisfies
    $x^{1/5}<L\leq x^{2/5}$.
    Put
    $D_L:=\min(2L,x^{2/5})$, $N_L:=\frac{x}{L}$.
    Then $x^{3/5}\leq N_L<x^{4/5}$ and
    $D_L\leq x^{2/5}\leq N_L^{2/3}$.    
    We apply Proposition~\ref{prop_type_II} with $\delta = 1/4$ and $\Theta = 2/3$ and denote its constant $u_0$ by $u_{II}$.
    We choose $u_*$ so that $u_* \le \frac{u_{II}}{5}$. Then we also have $y\leq N_L^{u_{II}}$. 
    Since $N_L<x^{4/5}$, we have $N_L^{1/4}<x^{1/5}<L\leq D_L$.
    Hence the Proposition~\ref{prop_type_II} applies with
    \[
        \Theta=\frac23,
        \qquad
        f_{i,1}=f_i,
        \qquad
        f_{i,2}=\overline{f_i}.
    \] Using again the Gowers norm bound at the truncation scales and the nesting of the Gowers norms, and decreasing $c_5$ if necessary, we obtain
    \begin{multline} \label{type_II_technical}
        \sum_{\substack{L<m_1,m_2\leq D_L\\
        1_y^{(Q)}(m_1)=1_y^{(Q)}(m_2)=1}}
        \max_{V\leq z<w\leq x/L}
        \bigg\|
            \sum_{z<k\leq w}
            1_y^{(Q)}(k)
            \bigotimes_{i=1}^r
            f_i(m_1k)\otimes\overline{f_i(m_2k)}
        \bigg\|_F
        \\ \ll
        \frac{xL}{(\log y)^3}
        \Big(
            x^{-\frac{c_5\eta^2 \beta}{r}}
            +
            \mathcal E(N_L,y)
        \Big)
        +
        xL\,x^{-c_5\eta}.
    \end{multline}
    Here we used that throughout the present range both
    $N_L^{-\eta\kappa_2}$ and $D_L^{-\eta\kappa_3}$ give fixed
    powers of $x$. Inserting~\eqref{type_II_technical} into
    \eqref{Vaughan_presieved_formula}, we obtain
    \begin{equation} \label{type_II_bound_preliminary}
        \Sigma_{II}
        \ll
        xu^{-3}
        \Big(
            x^{-\frac{c_5\eta^2 \beta}{4r}}
            +
            \mathcal E(x^{3/5},y)^{1/4}
        \Big) +
        x^{1-c_6\eta}
        u^{-9/4}(\log x)^{3/4}
    \end{equation}
    with some $c_6>0$. Since $\mathcal E(x^{3/5},y)\leq\mathcal E(x^{1/5},y)$,
\eqref{type_I_sieve_error_bound} gives
$\mathcal E(x^{3/5},y)^{1/4}\ll x^{-c_4\beta/4}$.
Moreover, $y\geq2$ implies $u^{-1}\ll\log x$, so the last term
in~\eqref{type_II_bound_preliminary} is
$\ll x^{1-c_6\eta}(\log x)^3$.
Using~\eqref{adaptive_y_log_loss} to absorb $u^{-3}$, we obtain
    \begin{equation} \label{type_II_bound}
        \Sigma_{II}
        \ll
        x^{1-\frac{c_7\eta^2 \beta}{r}}
    \end{equation}
    for some $c_7>0$, again uniformly for $\beta\in[0,1]$. Finally, combining
    \eqref{Vaughan_in_action}, \eqref{type_I_bound}, and
    \eqref{type_II_bound}, we conclude the proof.
\end{proof}

    \begin{remark}
        We note that the same argument gives 
        \[
            \norm{\sum_{n\leq x} \Lambda(n) \bigotimes_{i=1}^{r} f_i(n)}_F = o(x)
        \] if for some $i$ the $U^{15r+2}$-norm of $f_i^{\nu}$ tends to zero at any rate as $\nu\to \infty$. To do so, we choose $y = x^{u}$ with $u>0$ fixed and sufficiently small, the Gowers norm terms contribute $o(x)$, and letting $u\to 0$ removes the remaining sieve error.
    \end{remark} 

    \begin{remark}
        For fixed $\beta>0$, the analogous Type I and Type II estimates with $y=2$ also give a power saving for the M\"obius function.
    \end{remark}

\begin{proof}[Proof of Theorem~\ref{main_thm_automata}]
Using the notation from the proof of
Theorem~\ref{main_thm_BV_automata}, we obtain from the decomposition
and~\eqref{desired_equality} that
\[
    \prod_{i=1}^r a_i(n) -
    \prod_{i=1}^r a_{i,\mathrm{str}}(n) =
    \sum_{\bm j\in\mathcal J}
    \alpha_{\bm j}\big(F_{\bm j}(n)\big).
\]

Every $f_{i,j_i}$ has the carry property. Moreover, for every
$i$ and every $j>r_1(i)$, the function $f_{i,j}$ is highly
Gowers uniform. Hence there exists $\varepsilon_{i,j}>0$
such that
\[
    \norm{f_{i,j}^{(\nu)}}_
    {U^{15r+2}(\Z/q_i^\nu\Z)}
    \ll_r
    \norm{f_{i,j}}_{U^{15r+2}[q_i^\nu]}
    \ll
    q_i^{-\varepsilon_{i,j}\nu}.
\]
Since only finitely many functions occur, we may choose
common constants $\eta>0$, $C_0\geq1$, and $0<\beta\leq1$
such that all the functions have the carry property with
exponent $\eta$, and
\[
    \norm{f_{i,j}^{(\nu)}}_
    {U^{15r+2}(\Z/q_i^\nu\Z)}
    \leq C_0q_i^{-\beta\nu}
\]
for every $i$, every $j>r_1(i)$, and every integer $\nu\geq1$.
By the definition of $\mathcal J$, each tuple
$\bm j\in\mathcal J$ contains at least one such factor.

Proposition~\ref{th_PNT_technical}, together with the boundedness of
the finitely many linear maps $\alpha_{\bm j}$, therefore gives some
$\delta>0$ such that
\[
    \sum_{n\leq X}\Lambda(n)
    \bigg(
        \prod_{i=1}^r a_i(n)
        -
        \prod_{i=1}^r a_{i,\mathrm{str}}(n)
    \bigg)
    \ll X^{1-\delta}.
\] Put
\[
    b(n)
    :=
    \prod_{i=1}^r a_i(n)
    -
    \prod_{i=1}^r a_{i,\mathrm{str}}(n).
\]
The sequence $b$ is bounded. Removing the contribution of prime
powers, we obtain
\[
    \sum_{p\leq X}(\log p)b(p)
    \ll
    X^{1-\delta}+X^{1/2}\log X.
\]
Hence, after decreasing $\delta>0$ once more,
\[
    \sum_{p\leq X}(\log p)b(p)
    \ll X^{1-\delta}.
\]
Partial summation now gives
\[
    \sum_{p\leq x}b(p)
    =
    \frac{1}{\log x}
    \sum_{p\leq x}(\log p)b(p)
    +
    \int_2^x
    \frac{1}{t(\log t)^2}
    \sum_{p\leq t}(\log p)b(p)\,dt
    \ll x^{1-\delta}.
\]
Since $a_i(n)=\Id(n\in A_i)$, this proves
\[
    \sum_{p\leq x}
    \Id(p\in A_1)\cdots\Id(p\in A_r)
    =
    \sum_{p\leq x}
    a_{1,\mathrm{str}}(p)\cdots
    a_{r,\mathrm{str}}(p)
    +
    O\big(x^{1-\delta}\big).
\]

It remains to describe the main term of the structured
contribution. By Proposition~\ref{th_decompose_aut}, every component of $a_{i,\mathrm{str}}$ is the product of a periodic sequence and a synchronizing automatic sequence. By the periodic approximation property of synchronizing sequences discussed above, for every $\varepsilon>0$ the function
$a_{1,\mathrm{str}}(n)\cdots a_{r,\mathrm{str}}(n)$
can be approximated by a periodic function $g_\varepsilon(n)$, of some period~$M_\varepsilon$, outside at most
$\varepsilon M_\varepsilon$ residue classes modulo
$M_\varepsilon$. Moreover, $M_\varepsilon$ has prime divisors in a fixed finite set depending only on the original automata, and hence $\frac{M_\varepsilon}{\varphi(M_\varepsilon)} \ll 1$.
The Prime Number Theorem in arithmetic progressions therefore yields
\[
    \sum_{p\leq x}g_\varepsilon(p)
    =
    C_\varepsilon \pi(x)
    +
    o_\varepsilon(\pi(x)),
\]
where
\[
    C_\varepsilon
    :=
    \frac{1}{\varphi(M_\varepsilon)}
    \sum_{\substack{a\bmod M_\varepsilon\\
                    (a,M_\varepsilon)=1}}
    g_\varepsilon(a).
\]
The exceptional residue classes contribute
$O(\varepsilon\pi(x))+o_\varepsilon(\pi(x))$. 
Therefore, we have 
\begin{align*}
    \limsup_{x\to \infty} \bigg| \frac{1}{\pi(x)} \sum_{p\leq x} a_{1,\mathrm{str}}(p)\cdots
    a_{r,\mathrm{str}}(p) - C_{\varepsilon} \bigg| \leq K \varepsilon,
\end{align*}
where $K$ is independent of $\varepsilon$.
Hence, for any $\varepsilon_1, \varepsilon_2>0$ we have
\begin{align*}
    \abs{C_{\varepsilon_1} - C_{\varepsilon_2}} \leq K(\varepsilon_1 + \varepsilon_2).
\end{align*}
It follows, that $C_{\varepsilon}$ converges to a constant $C_{\mathrm{str}}$ as $\varepsilon\to 0$, and
\[
    \sum_{p\leq x}
    a_{1,\mathrm{str}}(p)\cdots a_{r,\mathrm{str}}(p)
    =
    C_{\mathrm{str}}\pi(x)+o\big(\pi(x)\big).
\]
The constant $C_{\mathrm{str}}$ is effectively computable from the automata, since the periodic approximations~$g_\varepsilon$ and the finite sums defining $C_\varepsilon$ are explicit. This proves the last assertion of the theorem.
\end{proof}



	\section{Auxiliary results}

	In this section, we collect the technical results needed in the proofs of Propositions~\ref{prop_main} and~\ref{prop_type_II} below.

    \subsection{Tensor / Kronecker products} We recall a few important basic properties of Kronecker products. We consider matrices $A_0, \ldots, A_k, B_0, \ldots, B_k$ such that $A_i \cdot B_i$ is defined for $i= 0, \ldots, k$. We find by a direct computation
	\begin{align}\label{eq_prod_kronecker}
		\big( A_0 \otimes \ldots \otimes A_{k} \big) \cdot \big(B_0 \otimes \ldots \otimes B_{k} \big) = \big( (A_0 \cdot B_0)\otimes \ldots \otimes (A_{k}\cdot B_{k}) \big).
	\end{align}
	Similarly one finds for all matrices $A, B$
    \begin{align}\label{eq_trace_prod}
        \tr(A) \cdot \tr(B) &= \tr(A\otimes B)\\
        \label{eq_otimes_F}
        \norm{A\otimes B}_F &= \norm{A}_F \norm{B}_F
    \end{align}

	\begin{lemma}\label{le_norm_basic}
		Let $A = (a_{ij}) \in \C^{d\times d}$. Then, $\norm{A}_F^2 = \tr(AA^H)$ and $\abs{\tr(A)}\leq \sqrt{d}\norm{A}_F$.
	\end{lemma}
	\begin{proof}
		The first part follows immediately from the definition of the Frobenius norm.
		For the second part we use the Cauchy inequality to find
		\[
			\abs{\tr(A)} \leq \sum_{1\leq i \leq d} \abs{a_{ii}}\leq \sqrt{d}\sqrt{\sum_{1\leq i \leq d}\abs{a_{ii}}^2}\leq \sqrt{d}\sqrt{\sum_{1\leq i,j\leq d}\abs{a_{ij}}^2} = \sqrt{d}\norm{A}_F.
		\]
	\end{proof}

	\begin{lemma}\label{le_prod_to_otimes}
		Let $A(n), B(n)$ be two sequences of $d \times d$ matrices. Then we have
		\[
			\bigg\| \sum_{n\leq N} A(n) \cdot B(n) \bigg\|_F \leq \sqrt{d} \bigg\| \sum_{n\leq N} A(n) \otimes B(n) \bigg\|_F.
		\]
	\end{lemma}
	\begin{proof}
		We have
		\begin{align*}
			\norm{\sum_{n\leq N} A(n) \cdot B(n)}_F^2 &= \sum_{1\leq i,k \leq d} \abs{ \sum_{1\leq j \leq d} \sum_{n\leq N} a_{i,j}(n) b_{j,k}(n)}^2\\
			&\leq \sum_{1\leq i,k \leq d} \rb{ \sum_{1\leq j \leq d} \abs{\sum_{n\leq N} a_{i,j}(n) b_{j,k}(n) } }^2 \\
			&\overset{C-S}{\leq} \ \sum_{1\leq i,k \leq d} d \sum_{1\leq j \leq d} \abs{ \sum_{n\leq N} a_{i,j}(n) b_{j,k}(n)}^2 \\
			 &\leq \sum_{1\leq i,k \leq d} d \sum_{1\leq j_1,j_2 \leq d} \abs{ \sum_{n\leq N} a_{i,j_1}(n) b_{j_2,k}(n)}^2 = d \cdot \norm{\sum_{n\leq N} A(n) \otimes B(n)}_F^2.
		\end{align*}
	\end{proof}

    \begin{lemma}\label{le_change_order}
        Let $A(n), B(n)$ be two sequences of $d_1 \times d_1$ and $d_2 \times d_2$ matrices respectively. Then we have
        \begin{align*}
            \bigg\| \sum_{n\leq N} A(n) \otimes B(n) \bigg\|_F &= \bigg\| \sum_{n\leq N} B(n) \otimes A(n) \bigg\|_F = \bigg\| \sum_{n\leq N} A(n) \otimes (B(n)^{T}) \bigg\|_F\\
                 &=\bigg\| \sum_{n\leq N} \mathcal{C} \big( A(n)\otimes B(n) \big) \bigg\|_F.
        \end{align*}
    \end{lemma}
    \begin{proof}
        We see that the squares of the first three are all equal to
        \[
            \sum_{1\leq i_1, j_1 \leq d_1} \sum_{1\leq i_2, j_2\leq d_2} \bigg| \sum_{n\leq N} a_{i_1, j_1}(n) b_{i_2, j_2}(n) \bigg|^2.
        \]
        Noting that $\abs{z} = \abs{\mathcal{C} (z)}$ for all $z\in \C$ gives the last equality.
    \end{proof}

    \vspace{2ex}

    \subsection{Discrepancy theory and congruence arithmetic}
    Here we provide standard tools from exponential sum theory and congruence arithmetic.

\begin{lemma}[Telescoping identity]\label{lem_replace_product}
Let $W\geq0$ be an integer and let $x_0,\ldots,x_W$ and
$y_0,\ldots,y_W$ be complex numbers. Then
\begin{equation}\label{eq_replace_product}
    \prod_{j=0}^{W} x_j - \prod_{j=0}^{W} y_j
    = \sum_{j=0}^{W} (x_j-y_j)
    \prod_{0\leq i<j} y_i
    \prod_{j<i\leq W} x_i,
\end{equation}
where an empty product equals $1$.
\end{lemma}

\begin{proof}
Starting with $\prod_{j=0}^{W}x_j$, replace $x_j$ by $y_j$
in the order $j=0,\ldots,W$. The difference between the products
before and after the $j$-th replacement is the $j$-th summand
in~\eqref{eq_replace_product}. Summing these differences gives
the identity.
\end{proof}

	\begin{lemma}[Generalized van der Corput inequality]\label{le_vdc_matrix}
		Let $J$ be a half-open interval of length $N \in \N$. Let
    $d\geq 1$, and let $z_n \in \C^{d\times d}$ for all $n\in J$.
		Then
		\begin{enumerate}
			\item[i)] For all integers $K_0, R_0 \geq 1$, we have
			\begin{align*}
				\bigg\| \sum_{n\in J} z_n \bigg\|_F^2 \leq \frac{N+R_0(K_0-1)}{K_0}\sum_{\abs{k_0}<K_0} \Big( 1-\frac{\abs{k_0}}{K_0} \Big) \sum_{\substack{n\in J\\n+R_0 k_0\in J}} \tr \big( z_{n+R_0k_0}\cdot z_n^{H} \big).
			\end{align*}
			\item[ii)] Assume that $K \subset \N$ is a finite nonempty set. Then
			\begin{align*}
				\bigg\| \sum_{n\in J} z_n \bigg\|^2_F \leq \frac{N+\max K - \min K}{\# K^2} \sum_{k_1, k_2 \in K} \sum_{\substack{n\in J\\n+k_1-k_2 \in J}} \tr \big( z_{n+k_1-k_2} \cdot z_n^{H} \big).
			\end{align*}
		\end{enumerate}
	\end{lemma}
	
	\begin{proof} We begin with the proof of ii). Without loss of generality assume that $J$ is open from the left. Set $z_n = 0^{d\times d}$ for $n \notin J$. Moreover, let $A = \inf J - \max K$ and $B = \max J - \min K$. We find by the triangle inequality and the Cauchy inequality
		\begin{align*}
			\bigg\| \abs{K}\sum_{m\in J} z_m \bigg\|_F^2 &= \bigg\| \sum_{k\in K}\sum_{m\in \Z} z_{m+k} \bigg\|_F^2 = \bigg\| \sum_{m\in \Z}\sum_{k\in K} z_{m+k} \bigg\|_F^2\\
			&\leq \bigg( \sum_{A < m \leq B} \bigg\| \sum_{k\in K} z_{m+k} \bigg\|_F \bigg)^2 \le
			\big( N+\max K - \min K \big) \sum_{A < m \leq B} \bigg\| \sum_{k\in K} z_{m+k} \bigg\|_F^2\\
			&= \big( N+\max K - \min K \big) \sum_{A < m \leq B} \tr \bigg( \Big( \sum_{k_1\in K}z_{m+k_1} \Big) \Big( \sum_{k_2\in K} z_{m+k_2} \Big)^H \bigg)\\
			&=\big( N+ \max K - \min K \big) \sum_{k_1, k_2 \in K} \tr \Big( \sum_{A < m \leq B} z_{m+k_1} \cdot z_{m+k_2}^{H} \Big).
		\end{align*}
		Renaming $n = m + k_2$ gives the desired result. Now, part i) follows from part ii) by taking $K = \{ R_0 k_0 : 1 \le k_0 \le K_0 \}$ and substituting $R_0 k_0 = k_2 - k_1$. 
	\end{proof}

\begin{remark}
    In both parts of Lemma~\ref{le_vdc_matrix}, we may use
    $\tr(z_{n+h}^H z_n)$ in place of $\tr(z_{n+h}z_n^H)$, since
    \[
        \tr(z_{n+h}z_n^H) = \overline{\tr(z_{n+h}^H z_n)}.
    \] This replacement conjugates the full correlation sum, which is real. We will use the order $z_{n+h}^H z_n$ before passing to the Frobenius norm, so that the ensuing truncations use the carry property in the form~\eqref{eq_carry_property}.
\end{remark}

    \begin{lemma} \label{gcd_sum}
        Let $m\in \N, m\geq 2$ and $\alpha, \beta \in \R$. Then we have for any $D\in \N, D\geq 2$
        \begin{align*}
            \sum_{d\leq D} \gcd(d,m)^{\alpha} d^{\beta} \ll_{\beta} (\log_2(m) + 1)^{\omega(m)} \begin{cases}
                D^{\beta+1} (m^{\alpha-1}+1) & \beta>-1\\
                (\log D) (m^{\alpha-1}+1) & \beta = -1\\
                (m^{\alpha+\beta}+1) & \beta <-1
            \end{cases}.
        \end{align*}
    \end{lemma}

    \begin{proof}
        Let $\sigma_{\alpha} (m) = \sum_{d|m}d^{\alpha}$. We first show that $\sigma_{\alpha} (m) \le (m^{\alpha} + 1) (\frac{\log m}{\log 2}+1)^{\omega(m)}$. Indeed, 
        \begin{equation} \label{sigma_bound}
            \sum_{d|m} d^{\alpha} \le (m^{\alpha} + 1) \sum_{d|m} 1  = (m^\alpha +1) \prod_{p\mid m} (\nu_p(m)+1) \le (m^{\alpha} + 1) \Big(\frac{\log m}{\log 2}+1\Big)^{\omega(m)}.
        \end{equation}

        Next, we write $d = d_1 d_2$ with $d_1 = \gcd(d, m)$ and $\gcd(d_2, \frac{m}{d_1})=1$. This gives
        \[
            \sum_{d \le D} \gcd(d,m)^{\alpha} d^{\beta} = \sum_{\substack{d_1 | m \\ d_1 \le D}} \sum_{\substack{d_2 \le D / d_1 \\ \gcd(d_2, m/d_1)=1}} d_1^{\alpha} (d_1 d_2)^{\beta}.
        \] By the integral test the last expression can be bounded by
        \[
            \ll_{\beta} \begin{cases}
                \displaystyle \sum_{d_1|m} d_1^{\alpha+\beta} \Big( \frac{D}{d_1} \Big)^{\beta+1}, & \beta > -1 \\
                \displaystyle \sum_{\substack{d_1|m\\d_1 \leq D}} d_1^{\alpha+\beta} \log \frac{2D}{d_1}, & \beta = -1 \\
                \displaystyle \sum_{d_1|m} d_1^{\alpha+\beta}, & \beta < -1 
            \end{cases},
        \] which is bounded by
        \[
            \begin{cases}
                D^{\beta+1} \sigma_{\alpha-1} (m), & \beta > -1 \\
                (\log D) \sigma_{\alpha+\beta}(m), & \beta = -1 \\
                \sigma_{\alpha+\beta}(m), & \beta < -1 
            \end{cases}.
        \] The desired result now follows from~\eqref{sigma_bound}. 
    \end{proof}

	\begin{lemma}[Erd\"os-Tur\'an-Koksma inequality] \label{Erdos-Turan-Koksma} Let $\bm{x}_1, \ldots, \bm{x}_N$ be a sequence of points in $\R^m$. Then for any integer $H > 0$, we have
		\[
		D_N (\bm{x}) \leq \frac{c}{H} + c \sum_{\substack{\bm{h} \in \Z^m \\ 0 < \norm{\bm{h}}_{\infty} \le H}} \frac{1}{r(\bm{h})} \bigg| \frac{1}{N} \sum_{n \le N} e\big( \langle \bm{h}, \bm{x}_n \rangle \big) \bigg|,
		\] where $\norm{\bm{h}}_{\infty} = \max_{j \le m} |h_j|$, $r(\bm{h}) = \prod_{j=1}^m \max(1, |h_j|)$, and the constant $c = c(m)$ only depends on the dimension. 
	\end{lemma} For a proof see~\cite[Chapter~2]{KN74}.

	\begin{lemma} \label{mean-expsum}
		For $K, N \geq 1$ and integer $q \ge 2$, $m \ge 1$ we have
		\[
			\sum_{k \le K} \Big| \sum_{n \le N} e\Big( \frac{mkn}{q} \Big) \Big| \ll \rb{\frac{KN}{q'} + N + K + q'} \log (2q'),
		\] where $q' = \frac{q}{\gcd(q, m)}$. 
	\end{lemma} For a proof see~\cite[Lemma~13.7]{IK04}.

\begin{lemma} \label{mean-discr}
    Let $Q\geq2$ and $N\geq1$ be integers. Then, uniformly for
    $D\geq1$ and integers $\ell$ with $\gcd(\ell,Q)=1$, we have
    \[
        \sum_{d\leq D} D_N\Big(\frac{d\ell n}{Q}\Big)
        \ll
        \Big(\frac{D}{Q}+1\Big)
        \Big(1+\frac{Q}{N}\Big)
        (\log Q)^{2+\omega(Q)}.
    \]
    Similarly, uniformly for $D_1,D_2\geq1$ and integers
    $\ell_1,\ell_2$ with $\gcd(\ell_1,Q)=\gcd(\ell_2,Q)=1$,
    we have
    \[
        \sum_{d_1\leq D_1}\sum_{d_2\leq D_2}
        D_N\Big(\frac{d_1\ell_1 n}{Q},\frac{d_2\ell_2 n}{Q}\Big)
        \ll
        \Big(\frac{D_1}{Q}+1\Big)
        \Big(\frac{D_2}{Q}+1\Big)
        \Big(Q+\frac{Q^2}{N}\Big)
        (\log Q)^{3+\omega(Q)}.
    \]
\end{lemma}

    \begin{proof}
        In both estimates the summand is nonnegative and periodic modulo $Q$ in each summation variable. Completing the last period in each variable therefore bounds the sum by the corresponding complete sum multiplied by $\lceil \frac{D}{Q} \rceil$ in the first estimate and by $\lceil \frac{D_1}{Q} \rceil \lceil \frac{D_2}{Q} \rceil$ in the second. Since multiplication by an integer coprime to $Q$ permutes the residue classes modulo $Q$, we may remove the multipliers $\ell$, $\ell_1$, and $\ell_2$ from the complete sums. It thus suffices to prove both estimates for complete sums with all multipliers equal to $1$.
    
        By the Erd\"os-Tur\'an-Koksma inequality (Lemma~\ref{Erdos-Turan-Koksma} with $H = Q$) we have
        \[
            \sum_{d \le Q} D_N \Big( \frac{dn}{Q} \Big) \ll \sum_{d \le Q} \bigg( \frac{1}{Q} + \sum_{q \le Q} \frac{1}{q} \Big| \frac{1}{N} \sum_{n \le N} e\Big( \frac{qd n}{Q} \Big) \Big| \bigg).
        \] Applying Lemma~\ref{mean-expsum} to the sums over $d$ and $n$ we bound the last expression by
        \begin{align*}
            1 +  \frac{1}{N} &\sum_{q \le Q} \frac{1}{q} \bigg( Q + N + \frac{NQ}{(Q / \gcd(q, Q))} + \frac{Q}{\gcd(Q, q)} \bigg) \log Q \\
            &\ll 1 + \frac{Q (\log Q)^2}{N} + (\log Q) \sum_{q \le Q} \frac{\gcd(q, Q)}{q} \ll 1 + \frac{Q (\log Q)^2}{N} + (\log Q)^{2+\omega(Q)},
        \end{align*} where the last inequality follows from Lemma~\ref{gcd_sum}.

        Similarly, we apply Lemma~\ref{Erdos-Turan-Koksma} to the 2-dimensional case:
        \[
            \sum_{d_1, d_2 \le Q} D_N \Big( \frac{d_1 n}{Q}, \frac{d_2 n}{Q} \Big) \ll
            \sum_{d_1, d_2 \le Q} \bigg( \frac{1}{Q} + \sum_{\substack{|q_1|, |q_2| \le Q \\ |q_1| + |q_2| \neq 0}} \frac{1}{r(q_1, q_2)} \bigg| \frac{1}{N} \sum_{n \le N} e\Big( n \frac{q_1 d_1 + q_2 d_2}{Q} \Big) \bigg| \bigg), 
        \] where $r(q_1, q_2) = \max(1, |q_1|) \max(1, |q_2|)$. The first term on the right hand side of the inequality (in the brackets) contributes $O(Q)$, which fits the desired bound. For the second sum, we separate the term $q_1 = 0$. Its contribution is bounded, up to an absolute constant, by
        \[
            \sum_{d_1, d_2 \le Q} \sum_{q_2 \le Q} \frac{1}{q_2 N} \Big| \sum_{n \le N} e\Big( \frac{q_2 d_2 n}{Q} \Big) \Big| \ll Q \sum_{d_2 \leq Q} \sum_{q_2 \le Q} \frac{1}{q_2 N} \Big| \sum_{n \le N} e\Big( \frac{q_2 d_2 n}{Q} \Big) \Big|.
        \] By the computation in the 1-dimensional case this can be bounded by
        \[
            Q \Big( 1 + \frac{Q}{N} \Big) (\log Q)^{2+\omega(Q)}.
        \] Now consider the remaining sum over $q_1 \neq 0$. Its contribution is at most 
        \begin{equation} \label{remaining_sum}
            \frac{1}{N} \sum_{\substack{|q_1|, |q_2| \le Q \\ q_1 \neq 0}} \frac{1}{|q_1| \max(1, |q_2|)} \sum_{d_2 \le Q} \sum_{d_1 \le Q} \min \bigg( N, \norm{\frac{q_1 d_1 + q_2 d_2}{Q}}^{-1} \bigg). 
        \end{equation} Here we have used the standard geometric series bound
        \[
            \sum_{n \le N} e\big( \alpha n \big) \ll \min\Big( N, \norm{\alpha}^{-1} \Big).
        \] The inner sum in~\eqref{remaining_sum} is estimated as
        \begin{multline*}
            \sum_{d_1 \le Q} \min \bigg( N, \norm{\frac{q_1 d_1}{Q} + x(d_2)}^{-1} \bigg) \\ \ll
            \gcd(|q_1|, Q) \bigg( N + \sum_{m=1}^{Q / \gcd(|q_1|, Q)-1} \rb{\frac{m}{(Q / \gcd(|q_1|, Q))}}^{-1} \bigg) \ll N \gcd(|q_1|, Q) + Q \log Q. 
        \end{multline*} Thus, the total contribution to~\eqref{remaining_sum} is
        \[
            \ll \frac{Q \log Q}{N} \sum_{0 < |q_1| \le Q} \frac{1}{|q_1|} \Big(  N \gcd(|q_1|, Q) + Q \log Q \Big) \ll Q (\log Q)^{2+\omega(Q)} + \frac{Q^2 (\log Q)^3}{N}.
        \]
    \end{proof}

    \begin{lemma} \label{le_discrepancy_3}
        For integers $N \ge 1, d\geq 1, Q\geq 2$ we have the bound
        \[
            D_N \Big( \frac{dn}{Q} \Big) \ll \frac{\gcd(d,Q)}{Q} + \frac{Q/\gcd(d,Q)}{N}.
        \]
    \end{lemma}
    
    \begin{proof}
        We write $g = \gcd(d,Q)$ and $Q' = \frac{Q}{g}$.
        We decompose $N = Q' \cdot \lfloor \frac{N}{Q'} \rfloor + r$ with $0\leq r < Q'$.
        We bound the discrepancy for $n=1,\ldots, N$ by the sum of the discrepancies of $\lfloor \frac{N}{Q'} \rfloor$ full periods with length $Q'$ and the discrepancy of the remaining $r$ terms.
        For each full period with length $Q'$ the points are exactly $\frac{0}{Q'}, \frac{1}{Q'}, \ldots, \frac{Q'-1}{Q'}$ which have discrepancy $\frac{1}{Q'}$. Thus, we obtain
        \begin{align*}
            N D_N \Big( \frac{dn}{Q} \Big) &\leq \floor{\frac{N}{Q'}} Q'\cdot \frac{1}{Q'} + r, \\
            D_N \Big( \frac{dn}{Q} \Big) &\leq \frac{\gcd(d,Q)}{Q} + \frac{Q/\gcd(d,Q)}{N}.
        \end{align*}
    \end{proof}

    \begin{lemma}\label{le_linear_congruence}
        The congruence relation
        $d x \equiv s \bmod m$
        has a solution $x$ if and only if $\gcd(d,m)\mid s$ in which case the solution is unique modulo $\frac{m}{\gcd(d,m)}$.
    \end{lemma}
    \begin{proof}
        First let us suppose that there is a solution $x$, i.e. there exists $x \in \Z$ and $z \in \Z$ such that
        \[
            dx = s + zm \quad \Rightarrow \quad s = dx - zm,
        \]
        which shows directly that $\gcd(d,m) \mid s$.
        Now $dx \equiv s \bmod m$ if and only if there exists $z \in \Z$ such that $dx = s + zm$ which we can divide by $\gcd(d,m)$. This gives
        \[
            \frac{d}{\gcd(d,m)} \cdot x = \frac{s}{\gcd(d,m)} + z \frac{m}{\gcd(d,m)} \Leftrightarrow \frac{d}{\gcd(d,m)} \cdot x \equiv \frac{s}{\gcd(d,m)} \bmod \frac{m}{\gcd(d,m)}.
        \]
        For the last congruence relation there exists a unique solution $x \bmod \frac{m}{\gcd(d,m)}$ as a direct consequence of B\'ezout's identity (note that $\frac{d}{\gcd(d,m)}$ is coprime with $\frac{m}{\gcd(d,m)}$).
    \end{proof}

    \begin{lemma}[Generalized Chinese Remainder Theorem] \label{le_CRT}
        Let $r \geq 1, m_1, \ldots, m_r \in \N$, $d \in \N$ and $s_1, \ldots, s_r \in \Z$.
        There exists a unique solution
        \[
            x \bmod \lcm \Big(\frac{m_1}{\gcd(m_1, d)}, \ldots, \frac{m_r}{\gcd(m_r, d)}\Big)
        \] for the set of equations
        \begin{align*}
            d x &\equiv s_1 \bmod m_1,\\
            &\vdots\\
            d x &\equiv s_r \bmod m_r
        \end{align*}
        if and only if 
        \begin{enumerate}
            \item \label{ite:1} for each $1\leq i \leq r$ we have $\gcd(m_i, d) \mid s_i$;
            \item \label{ite:2} for each $1\leq i,j \leq r$ we have $s_i \equiv s_j \bmod \gcd(m_i, m_j)$.
        \end{enumerate}
    \end{lemma}
    \begin{proof}
        We note that if \eqref{it:1} does not hold for some $1\leq i \leq r$ then there is no solution to $d x \equiv s_i \bmod m_i$. Similarly, if \eqref{ite:2} does not hold for some $1\leq i,j\leq r$ then there exists no $x$ that simultaneously satisfies $d x \equiv s_i \bmod m_i$ and $d  x \equiv s_j \bmod m_j$.
        By \eqref{ite:1} we can divide the $i$-th congruence by $g_i = \gcd(m_i, d)$ and get
        \[
            d_i x \equiv \frac{s_i}{g_i} \bmod m_i' \ \Longleftrightarrow \ x \equiv \frac{s_i}{g_i} \cdot d_i^{-1} \bmod m_i',
        \]
        where $d_i = \frac{d}{g_i}$ and $m_i' = \frac{m_i}{g_i}$. This is now in the standard form for the Chinese Remainder Theorem. Hence, there exists a unique solution 
        \[
            x \bmod \lcm \rb{m_1', \ldots, m_r'}
        \] if and only if for any $1\leq i,j \leq r$ we have
        \begin{equation}\label{eq_crt_toshow}
            \underbrace{\frac{s_i}{g_i} \cdot d_i^{-1}}_{:=a_i} \equiv \underbrace{\frac{s_j}{g_j} \cdot d_j^{-1}}_{:=a_j} \bmod \gcd\rb{m_i', m_j'},
        \end{equation}
        where $d_i^{-1}$ is the multiplicative inverse of $d_i$ modulo $m_i'$.

        It remains to show that~\eqref{eq_crt_toshow} always holds if \eqref{ite:1} and \eqref{ite:2} are satisfied.
        It follows directly from the definition of $a_i$ that
        \[
            d_i \cdot a_i \equiv \frac{s_i}{g_i} \bmod m_i'.
        \]
        Multiplying this equivalence by $g_i$ gives
        \[
            d \cdot a_i \equiv s_i \bmod m_i.
        \]
        Thus, we have by~\eqref{ite:2}
        \[
            d \cdot a_i \equiv d \cdot a_j \bmod \gcd(m_i, m_j).
        \]
        Dividing by $\gcd(d, \gcd(m_i,m_j))$ (and multiplying by $(\frac{d}{\gcd(d,\gcd(m_i,m_j))})^{-1}$) gives
        \[
            a_i \equiv a_j \bmod \frac{\gcd(m_i, m_j)}{\gcd(d, \gcd(m_i, m_j))}.
        \]
        
        By standard properties of $\gcd$ and $\lcm$ we find
        \begin{align*}
            \frac{\gcd(m_i, m_j)}{\gcd(d,\gcd(m_i,m_j))} &= \frac{\lcm(d,\gcd(m_i, m_j))}{d} = \frac{\gcd(\lcm(d, m_i), \lcm(d, m_j))}{d}\\
            &= \gcd \Big( \frac{\lcm(d, m_i)}{d}, \frac{\lcm(d, m_j)}{d} \Big) = 
            \gcd \Big( \frac{m_i}{\gcd(m_i, d)}, \frac{m_j}{\gcd(m_j,d)} \Big),
        \end{align*}
        which finishes the proof. 
    \end{proof}

\begin{lemma}[Carry propagation lemma]
\label{carry_lemma_gen_new}
Let $f:\N_0 \to \U(k)$ have the carry property in base $q$,
with constant $c\geq1$ and exponent $0<\eta\leq1$.
Let $\lambda,\mu,\sigma\in\N$ satisfy $\lambda\geq\mu+\sigma$, and put $\delta=q^{-\mu-\sigma}$. Furthermore, let $s_1,s_2\in\Z$ satisfy
$0\leq s_j\bmod q^\lambda < q^{\lambda-\mu-\sigma}$, $j=1,2$.
Then there exist a finite set $\mathcal L$ and half-open
intervals $J_v\subseteq\R/\Z$, $v\in\mathcal L$, each of
length $\delta$, with $\abs{\mathcal L}\ll_c q^{\mu+\sigma(1-\eta)}$, such that for each $n\in\Z$, 
\begin{align}\label{eq_carry_happens}
    f^{(\lambda)}(n+s_1)^{H}\cdot f^{(\lambda)}(n+s_2)
    \neq f^{(\lambda-\mu)}(n+s_1)^{H} \cdot f^{(\lambda-\mu)}(n+s_2)
\end{align}
implies
\[
    \Big\{ \frac{n}{q^\lambda} \Big\}
    \in \bigcup_{v\in\mathcal L}J_v.
\]
\end{lemma}

\begin{proof}
We put $\kappa_1:=\mu+\sigma$, $\kappa_2:=\lambda-\mu-\sigma$. Let $u_j$ denote the residue of $s_j$ modulo $q^\lambda$. Thus, we have $0\leq u_1,u_2<q^{\kappa_2}$.
Both truncated functions are $q^\lambda$-periodic, so we may replace $s_j$ by $u_j$. If $\kappa_2=0$, then $u_1=u_2=0$ and~\eqref{eq_carry_happens} is impossible. 
Therefore, we assume that $\kappa_2\geq1$.
After interchanging $u_1,u_2$ and taking conjugate transposes of both products if necessary, we may suppose that $u_1\geq u_2$. We put $n_2:=u_1-u_2<q^{\kappa_2}$, and write 
\[
    n+u_2 = n_1+v q^{\kappa_2}+r q^\lambda, \qquad
    0\leq n_1<q^{\kappa_2}, \qquad
    0\leq v<q^{\kappa_1},
\]
where $r\in\Z$. All truncated functions are understood
as periodic functions on $\Z$.

We apply the carry property with truncation parameter
$\lambda-\mu$ and with
$\kappa_1=\mu+\sigma$, $\kappa_2=\lambda-\mu-\sigma$.
Since $(\lambda-\mu)-\kappa_2=\sigma$,
there exists a set $\mathcal{L}_0 \subseteq\{0,\ldots, q^{\kappa_1}-1\}$ of size at most $c q^{\kappa_1-\eta\sigma} = c q^{\mu+\sigma(1-\eta)}$ such that for every $v \notin \mathcal{L}_0$ and all $0\leq n_1, n_2<q^{\kappa_2}$, we have
\[
    f(vq^{\kappa_2} + n_1 + n_2)^{H} \cdot f(vq^{\kappa_2}+n_1) = f^{(\lambda-\mu)}(vq^{\kappa_2} + n_1 + n_2)^{H} \cdot f^{(\lambda-\mu)}(vq^{\kappa_2}+n_1).
\]
We define $\mathcal{L} = \mathcal{L}_0\cup\{q^{\kappa_1}-1\}$ to account for possible wraparound modulo $q^\lambda$ when adding $n_2$.

For $v\notin\mathcal L$, both $vq^{\kappa_2}+n_1$ and $vq^{\kappa_2}+n_1+n_2$ belong to $[0,q^\lambda)$.
Thus, $f^{(\lambda)}$ agrees with $f$ at these arguments, and the carry property shows that~\eqref{eq_carry_happens} does not hold.
Consequently, the conclusion follows with $J_v = [\frac{v}{q^{\mu+\sigma}}, \frac{v+1}{q^{\mu+\sigma}}) - \frac{u_2}{q^{\lambda}} \bmod 1$, for $v\in \mathcal{L}$.
\end{proof}

\vspace{2ex}

\subsection{Sieve theory}    
Here we provide several more technical statements related to the use of the higher-dimensional $\beta$-sieve. We start with several standard estimates for sums along rough numbers (we recall that $P^{(Q)}(y) = \prod_{\substack{p<y\\p\nmid Q}} p$):

\begin{lemma}
\label{lem_rough_number_bounds}
Let $Q\geq1$ be fixed and put
$1_y^{(Q)}(n) := \Id_{(n,P^{(Q)}(y))=1}$.
Then the following estimates hold.

\begin{enumerate}[label=\textup{(\roman*)}]
    \item Uniformly for $x\geq0$ and $H\geq y\geq2$,
    \[
        \sum_{x<n\leq x+H}1_y^{(Q)}(n)
        \ll_Q
        \frac{H}{\log y}.
    \]

    \item Uniformly for $x\geq y\geq2$,
    \[
        \sum_{n\leq x}1_y^{(Q)}(n)\tau(n)^2
        \ll_Q
        x\frac{(\log x)^3}{(\log y)^4}.
    \]

    \item Uniformly for $x\geq1$ and $y\geq2$,
    \[
        \sum_{n\leq x}\frac{1_y^{(Q)}(n)}{n}
        \ll_Q
        1+\frac{\log x}{\log y}.
    \]

    \item Uniformly for $1 \le x < y$ and $y \ge 2$,
    \[
        \sum_{n\leq x}1_y^{(Q)}(n)
        \ll_Q
        (1+\log x)^{\omega(Q)}.
    \]
\end{enumerate}
\end{lemma}

\begin{proof}
We first prove part~\textup{(i)}. Put $z:=\min(y,H^{1/4})$. Since $1_y^{(Q)}(n)\leq 1_z^{(Q)}(n)$, the one-dimensional upper-bound sieve~\cite[Theorem~11.13]{Opera}, applied to the interval
$(x,x+H]$, gives
\[
    \sum_{x<n\leq x+H}1_y^{(Q)}(n)
    \leq
    \sum_{x<n\leq x+H}1_z^{(Q)}(n)
    \ll_Q
    \frac{H}{\log z} + z \ll_Q \frac{H}{\log y},
\] since, from $H\geq y$, we have
\[
    \log z =
    \min\Big(\log y,\frac14\log H\Big)
    \geq 
    \frac14\log y.
\] 

For part~\textup{(ii)}, we apply Shiu's bound \cite[Theorem~1]{Shiu1980} to the non-negative multiplicative function $   g(n):=1_y^{(Q)}(n)\tau(n)^2$. This gives
\[
    \sum_{n\leq x}g(n)
    \ll_Q
    \frac{x}{\log x}
    \exp\bigg(
        \sum_{p\leq x}\frac{g(p)}{p}
    \bigg).
\]
Since $\tau(p)^2=4$ and
\[
    1_y^{(Q)}(p)
    =
    \begin{cases}
        0, & p<y,\ p\nmid Q,\\
        1, & p\geq y\ \text{or}\ p\mid Q,
    \end{cases}
\]
we obtain
\[
    \sum_{p\leq x}\frac{g(p)}{p}
    =
    4\sum_{y\leq p\leq x}\frac{1}{p}
    +
    O_Q(1)
    =
    4\log\frac{\log x}{\log y}
    +
    O_Q(1).
\]
Therefore
\[
    \sum_{n\leq x}1_y^{(Q)}(n)\tau(n)^2
    \ll_Q
    \frac{x}{\log x}
    \bigg(
        \frac{\log x}{\log y}
    \bigg)^4
    =
    x\frac{(\log x)^3}{(\log y)^4}.
\]

We next prove part~\textup{(iii)}. If $n<y$ and
$1_y^{(Q)}(n)=1$, every prime divisor of $n$ divides $Q$. Hence
\[
    \sum_{n<y}\frac{1_y^{(Q)}(n)}{n}
    \leq
    \prod_{p\mid Q}
    \sum_{\nu\geq0}\frac{1}{p^\nu}
    =
    \prod_{p\mid Q}
    \bigg(1-\frac1p\bigg)^{-1}
    \ll_Q1.
\]
For $x\geq y$, by part~\textup{(i)} and partial summation we get
\[
    \sum_{y\leq n\leq x}\frac{1_y^{(Q)}(n)}{n}
    \ll_Q
    \frac{1}{\log y}
    +
    \int_y^x\frac{dt}{t\log y}
    \ll_Q
    1+\frac{\log x}{\log y}.
\]

Finally, for part (iv), if $n\leq x$ and
$1_y^{(Q)}(n)=1$, every prime divisor of $n$ must again divide $Q$, which immediately leads to the required bound.
\end{proof}

We now state the form of the fundamental lemma of the $\beta$-sieve which will be used below. 

\begin{lemma} \label{lem_beta_sieve}
Let $\kappa\geq1$ be fixed, let $R\geq y\geq2$, and put $s:=\frac{\log R}{\log y}$. There exist coefficients $\lambda_\ell^+$ and $\lambda_\ell^-$,
supported on squarefree divisors $\ell\leq R$ of $P^{(Q)}(y)$,
such that $|\lambda_\ell^\pm|\leq1$
and, for every integer $m$,
\[
    \sum_{\ell\mid m}\lambda_\ell^-
    \leq
    \Id_{(m,P^{(Q)}(y))=1}
    \leq
    \sum_{\ell\mid m}\lambda_\ell^+.
\]
Moreover, let $g$ be a multiplicative function such
that $0\leq g(p)<1$ for every prime $p\nmid Q$ and
\[
    \prod_{\substack{w\leq p<z\\p\nmid Q}}
    (1-g(p))^{-1}
    \ll_{\kappa}
    \Big(\frac{\log z}{\log w}\Big)^\kappa
\]
uniformly for $2\leq w\leq z$. Then, provided $s$ is sufficiently
large in terms of $\kappa$,
\[
    \sum_{\ell}\lambda_\ell^\pm g(\ell)=V_g(y)\Big(1+O_\kappa(s^{-s/2})\Big),
    \qquad
    V_g(y):=\prod_{\substack{p<y\\p\nmid Q}}(1-g(p)).
\]
\end{lemma}

This is the standard fundamental lemma of the $\beta$-sieve; see
\cite[Theorem~6.9]{Opera} and the construction of the
$\beta$-sieve weights in \cite[Chapter~11]{Opera}. We have written
the error in the weaker form $O_\kappa(s^{-s/2})$, which is
sufficient for our purposes. 
In the following lemma we collect the necessary ingredients used to apply the $\beta$-sieve.

\begin{lemma}\label{le_setup_sieve}
        Let $W, X\in \N$ and for $1\leq x \leq X$, $n \in \Z$, and $\bm{u} \in \Z^W$ consider the linear function 
        \[
            L_{x}(n,\bm{u}) = L_{x}(n, u_1, \ldots, u_W) = n + \sum_{j=1}^{W} c_{x, j} u_j,
        \] where $c_{x, j} \in \Z$ for all $x, j$.
        For $\ell,Q\geq 1$ we define
        \begin{align*}
            G(n,\bm{u}) &= \prod_{1\leq x\leq X} L_{x}(n,\bm{u}); \\
            g(\ell) &= \frac{1}{\ell^{W+1}} \# \Big\{(a_0, \ldots, a_W) \in (\Z/\ell\Z)^{W+1}: G(a_0, a_1, \ldots, a_W) \equiv 0 \bmod \ell \Big\}; \\
            V_g(z) &= \prod_{\substack{p< z\\ p \nmid Q}} (1-g(p)).
        \end{align*}
        Suppose the functions $L_{x}$ are pairwise different (i.e. the vectors $c_{x, \bullet}$ are pairwise different). Then we have
        \begin{enumerate}
            \item\label{it:1} $0\leq g(\ell) < 1$ for all $\ell\geq 2$;
            \item\label{it:2} $g$ is multiplicative;
            \item\label{it:3} $g(p) = \frac{X}{p} + O_{L}\big( \frac{1}{p^2} \big)$;
            \item\label{it:4} There exists a constant $C_{L,Q}>0$ such that $V_g(z) \sim \frac{C_{L,Q}}{(\log z)^X}$;
            \item\label{it:5} Uniformly for $2\leq w \leq z$ we have $\frac{V_g(w)}{V_g(z)} \ll_{L,Q} \big( \frac{\log z}{\log w} \big)^{X}$.
        \end{enumerate}
    \end{lemma}
    \begin{proof}
        \eqref{it:1} follows directly from $G(1,0,\ldots, 0) = 1$, whereas \eqref{it:2} follows directly from the Chinese Remainder Theorem. To see \eqref{it:3} we first consider $L_{x}(n,u) \equiv 0 \bmod p$ which defines a hyperplane with exactly $p^{W}$ points in $(\Z/p\Z)^{W+1}$. 
        The intersection of two distinct such hyperplanes contains for sufficiently large $p$ (e.g. $p > 2 \max_{x, j} \abs{c_{x, j}}$) exactly $p^{W-1}$ points.
        Thus, we have by inclusion/exclusion $\frac{X}{p} \geq g(p) \geq \frac{X}{p} - \binom{X}{2} \frac{1}{p^2}$, which proves \eqref{it:3}. 

        The latter implies 
        \begin{align*}
            \frac{1-g(p)}{(1-1/p)^X} = \frac{1-X/p + O_{L}(p^{-2})}{1-X/p + O_X(p^{-2})} = 1+O_{L}(p^{-2}).
        \end{align*}
        Hence, by Mertens' third theorem we have for $z>Q$
        \begin{align*}
            V_g(z) &= \bigg( \log z \prod_{p<z} \Big( 1-\frac{1}{p} \Big) \bigg)^X \cdot \prod_{p<z} \frac{1-g(p)}{(1-1/p)^X} \cdot \prod_{p\mid Q} \frac{1}{1-g(p)}\cdot \frac{1}{(\log z)^X} \\
             &\sim \e^{-\gamma X} \cdot \prod_{p<z} \frac{1-g(p)}{(1-1/p)^X} \cdot \prod_{p\mid Q} \frac{1}{1-g(p)}\cdot \frac{1}{(\log z)^X}, 
        \end{align*}
        which shows~\eqref{it:4} with
        \begin{align*}
            C_{L, Q} = e^{-\gamma X} \cdot \prod_{\substack{p\mid Q}} \Big( 1-\frac{1}{p} \Big)^{-X} \cdot \prod_{\substack{p\nmid Q}} \frac{1-g(p)}{(1-1/p)^X},
        \end{align*}
        which converges to a positive value as its factors are positive and equal to $1+O_L(p^{-2})$.
        
        Finally, \eqref{it:5} follows directly from~\eqref{it:4}: let $w_0$ be such that for all $w\geq w_0$ we have
        \[
            \frac{1}{2} \leq \frac{V_g(w) (\log w)^X}{C_{L,Q}} \leq 2.
        \] Then, for $z\geq w \geq w_0(L, Q)$, we have $\frac{V_g(w)}{V_g(z)} \leq 4 (\frac{\log z}{\log w})^X$. If $z\geq w_0 \geq w$, then 
        \begin{align*}
            \frac{V_g(w)}{V_g(z)} \leq \frac{2}{C_{L,Q} (\log z)^{-X}} \leq \frac{2  \log (w_0)^X}{C_{L, Q}} \cdot \Big( \frac{\log z}{\log w} \Big)^X.
        \end{align*}
        For $w\leq z \leq w_0$ we have
        \begin{align*}
            \frac{V_g(w)}{V_g(z)} \leq \frac{1}{V_g(w_0)} \leq \frac{1}{V_g(w_0)} \Big( \frac{\log w_0}{\log 2} \Big)^X \Big( \frac{\log z}{\log w} \Big)^X.
        \end{align*}
    \end{proof}

Before giving the next proposition, which applies the $\beta$-sieve, we recall that $1_y^{(Q)}(n) = \Id_{\gcd(n, P^{(Q)}(y)) = 1}$ and set
\[
    \sum_{\ell}^*:= \sum_{\substack{\ell\leq R\\ \ell\mid P^{(Q)}(y)}}.
\] Additionally, we fix an integer $M \ge 1$ such that $M \mid Q^{\infty}$ (later, this number will always be clear from the context). Next, for a $\beta$-sieve of level $R$, we set $s := \frac{\log R}{\log y}$ as usual. Consider $U_0 = \mathcal{N}, U_1, \ldots, U_W$, some finite non-empty subsets of $\Z$, and for $0\leq j \leq W$ and $a \bmod \ell$ (with $\ell \geq 1$) define
    \begin{gather*}
        C_j(a_j,\ell) =  \# \big\{u_j \in U_j: u_j \equiv a_j \bmod \ell \big\} , \qquad e_j(a_j,\ell) = C_j(a_j,\ell) - \frac{\# U_j}{\ell}, \\
        E_j(\ell) = \max_{a_j\bmod \ell} \abs{e_j(a_j,\ell)}, \qquad 
        \eta_j(\ell) = E_j(\ell) \cdot \frac{\ell}{\# U_j}.
    \end{gather*}

    Similarly, we set
    \begin{align*}
        H_j(b_j) &= \# \big\{ u_j \in U_j: u_j \equiv b_j \bmod M \big\}, \\
        C_j(b_j, a_j, \ell) &= \# \big\{u_j \in U_j: u_j \equiv b_j \bmod M, u_j \equiv a_j \bmod \ell \big\}, \\
        E_j(b_j, \ell) &= \max_{a_j} \Big| C_j(b_j, a_j, \ell) - \frac{H_j(b_j)}{\ell} \Big|, \\
        F_j(\ell) &= \frac{\ell}{\# U_j} \sum_{b_j \bmod M} E_j(b_j, \ell).
    \end{align*}
    The triangle inequality implies $\eta_j(\ell)\leq F_j(\ell)$. Additionally, we have $F_j(\ell) \leq \ell$.

    Next, we also define the normalized discrepancy of intervals of length $\delta \in (0,1]$ for a non-empty set of integers $Y$ and the rotation by $\alpha$:
    \[
        D_Y(\alpha;\delta) := \sup_{\substack{I \subset \R/\Z, \ \abs{I} = \delta \\ I \text{ is half-open}}} \Big| \frac{1}{\# Y} \sum_{n\in Y} \ind_{\cb{\alpha n} \in I} - \delta \Big|,
    \] where we have of course $D_Y(\alpha; \delta) \leq D_Y(\alpha)$. Furthermore, we set $D_{\emptyset}(\alpha; \delta) = 0$. Next, define for any $m\geq 1$
    \begin{align*}
        \mathcal{N}_{c, m} &:= \big\{n\in \mathcal{N}: n \equiv c \bmod m \big\}, \\
        D_{\mathcal{N}}^{(\ell)} (\alpha; \delta) &:= \max_{c\bmod M\ell}
        D_{\mathcal{N}_{c, M\ell}}(\alpha; \delta), \\
        D_{\mathcal{N}}^{(M,R)}(\alpha; \delta) &:= \sum_{\ell}^{*} D_{\mathcal{N}}^{(\ell)} (\alpha; \delta).
    \end{align*}

    Finally, we define the errors corresponding to the distribution of the $U_j$ in the residue classes:
    \begin{align*}
        \mathcal{E}_{j}(M,R) := \sum_{\ell}^{*} F_j(\ell), \qquad
        \mathcal{E} (M,R) := \sum_{j=1}^{W} \mathcal{E}_j(M,R), \qquad 
        \mathcal{E}_{\mathcal{N}}(M,R) := \sum_{\ell}^{*} \eta_0(M\ell).
    \end{align*}

    \begin{proposition}\label{prop_sieve}
        Let $L_x, G, g, V_g$ be as in Lemma~\ref{le_setup_sieve} and fix some $Q\geq 1$.
        Let $\mathcal{N}, U_1, \ldots, U_W$ be finite non-empty subsets of $\Z$, and let $F: \Z^{W+1} \to \C$ be $M$-periodic in all variables with $M \mid Q^{\infty}$ and $\abs{F}\leq 1$.
        Moreover, let $I(\bm{u}) \subset \R/\Z$ be a half-open interval of the same length $\delta$ for all $\bm{u}$ and $\alpha \in \R$. Finally, suppose that $s = \frac{\log R}{\log y}$ is sufficiently large (namely, larger than some $s_0 =  s_0(Q,L)$). Then we have uniformly in $R\geq y \geq 2$,
        \begin{multline*}
            S_0 = \sum_{u_1 \in U_1} \ldots \sum_{u_W \in U_W} \Big| \sum_{n\in \mathcal{N}} 1^{(Q)}_{y} (G(n,\bm{u})) F(n,\bm{u}) \ind_{\cb{\alpha n}\in I(\bm{u})} \Big|  \\ \ll_{L,Q}
            \frac{\abs{\mathcal{N}} \delta}{M (\log y)^X} \sum_{b_1, \ldots, b_W \bmod M} \prod_{j=1}^{W} H_j(b_j) \Big| \sum_{b_0 \bmod M} F(b_0, \bm{b}) \Big| \\ +
         \abs{\mathcal{N}} \prod_{j=1}^{W} \abs{U_j} \bigg( \frac{\delta \exp(-\frac{1}{2} s \log s)}{(\log y)^X} + \delta (\mathcal{E}(M,R) + \mathcal{E}_{\mathcal{N}}(M,R)) + D_{\mathcal{N}}^{(M,R)}(\alpha; \delta) \bigg),
        \end{multline*} where $\bm{b} = (b_1, \ldots, b_W)$.
    \end{proposition}
    \begin{remark}
        Using $D_{Y}(\alpha; \delta)$ instead of $D_Y(\alpha)$ allows us to remove the factor $\Id_{\cb{\alpha n} \in I(\bm{u})}$ by setting $\delta = 1$, which gives $D_Y(\alpha; \delta) = 0$.
    \end{remark}

    \begin{proof}
    We split $S_0 \leq S_1 + S_2$, where $S_1$ is obtained by replacing $1_y^{(Q)}$ with the upper sieve weight and $S_2$ captures the resulting error. By the upper and lower sieve inequalities, we have
    \begin{multline*}
        S_2 = \sum_{u_1 \in U_1} \ldots \sum_{u_W \in U_W} \bigg| \sum_{n\in \mathcal{N}} \bigg( 1^{(Q)}_{y}\big(G(n,\bm{u})\big)-\sum_{\substack{\ell\leq R\\ \ell \mid (G(n,\bm{u}), P^{(Q)}(y))}}\lambda^+(\ell) \bigg)  F(n,\bm{u}) \Id_{\cb{\alpha n}\in I(\bm{u})} \bigg| \\ \leq
        \sum_{u_1 \in U_1} \ldots \sum_{u_W \in U_W} \sum_{n\in \mathcal{N}} \sum_{\substack{\ell\leq R\\ \ell \mid (G(n,\bm{u}), P^{(Q)}(y))}} \Big( \lambda^+(\ell) - \lambda^-(\ell) \Big) \Id_{\cb{\alpha n}\in I(\bm{u})}
        = \sum_{\ell}^{*} \Big(\lambda^+(\ell) - \lambda^-(\ell)\Big) A_\ell,
    \end{multline*}
    where
    \begin{align*}
        A_\ell = \sum_{\substack{(a_0, \ldots, a_W) \bmod \ell\\ G(a_0, \ldots, a_W) \equiv 0 \bmod \ell}} \sum_{\substack{u_j\in U_j\\ u_j \equiv a_j \bmod \ell}} \sum_{n\in \mathcal{N}_{a_0, \ell}} \Id_{\cb{\alpha n} \in I(\bm{u})}.
    \end{align*}
    We will use the definition of $D_{\mathcal{N}}^{(\ell)}(\alpha;\delta)$ to write
    \[
        \sum_{n\in \mathcal{N}_{a_0, \ell}} \Id_{\cb{\alpha n} \in I(\bm{u})} = \# \mathcal{N}_{a_0, \ell} \cdot \Big( \delta + O \big(D_{\mathcal{N}}^{(\ell)}(\alpha; \delta)\big) \Big).
    \]
    Indeed, we have
\[
    \mathcal{N}_{a_0,\ell} = \bigsqcup_{i=0}^{M-1}\mathcal{N}_{a_0+i\ell,M\ell}.
\]
Applying the discrepancy bound to each of these sets and
summing, we obtain
\[
    \bigg|\sum_{n\in\mathcal{N}_{a_0,\ell}}\ind_{\cb{\alpha n}\in I(\bm{u})}
        -\delta \cdot \# \mathcal{N}_{a_0,\ell}\bigg|
    \leq D_{\mathcal{N}}^{(\ell)}(\alpha;\delta) \sum_{i=0}^{M-1} \# \mathcal{N}_{a_0+i\ell,M\ell}
    = D_{\mathcal{N}}^{(\ell)}(\alpha;\delta) \cdot \# \mathcal{N}_{a_0,\ell},
\] as required.
    Hence, for each fixed $a_0 \bmod \ell$, the main term $\delta \cdot \# \mathcal{N}_{a_0,\ell}$ is independent of $u$, and the error is uniform in $u$.
    Consequently,
\begin{align*}
    A_\ell =
    \delta
    \sum_{\substack{a_0,\ldots,a_W\bmod \ell\\
                    G(a_0,\ldots,a_W)\equiv0\bmod \ell}}
    \prod_{j=0}^W C_j(a_j,\ell)
    +
    O\bigg(
        D_{\mathcal{N}}^{(\ell)}(\alpha;\delta)
        \sum_{\substack{a_0,\ldots,a_W\bmod \ell\\
                        G(a_0,\ldots,a_W)\equiv0\bmod \ell}}
        \prod_{j=0}^W C_j(a_j,\ell)
    \bigg).
\end{align*}
Next we want to replace $\prod_{j=0}^{W} C_j(a_j,\ell)$ by $\prod_{j=0}^{W} \frac{\# U_j}{\ell}$. To do so we use Lemma~\ref{lem_replace_product}
with $x_j = C_j(a_j, \ell), y_j = \frac{\# U_j}{\ell}$, and empty products to be understood to equal $1$.  
Thus, we get for the main term (after replacing $\prod_{j=0}^{W} C_j(a_j,\ell)$ by $\prod_{j=0}^{W} \frac{\# U_j}{\ell}$ via the definition of $g(\ell)$):
\[
    A_\ell = \delta \cdot g(\ell) \cdot \# \mathcal{N} \cdot  \prod_{j=1}^{W} \# U_j + R_\ell,
\]
where $R_{\ell}$ captures the discrepancy error and the error coming from~\eqref{eq_replace_product}.
To estimate $R_{\ell}$, we use $\abs{C_j(a_j,\ell)-\frac{\# U_j}{\ell}}\leq \eta_j(\ell) \cdot \frac{\# U_j}{\ell}$ and, after applying the triangle inequality and extending the sum to all $a_j$, apply the identity $\sum_{a_j \bmod \ell} C_j(a_j,\ell) = \# U_j$:
\begin{multline*}
    R_\ell = \delta
    \sum_{\substack{a_0,\ldots,a_W\bmod \ell\\
                    G(a_0,\ldots,a_W)\equiv0\bmod \ell}}\sum_{j=0}^{W} \Big( C_j(a_j,\ell) - \frac{\#U_j}{\ell} \Big) \prod_{i<j} \frac{\# U_i}{\ell} \prod_{i>j} C_i(a_i, \ell) \\ +
                    O\bigg( D_{\mathcal{N}}^{(\ell)}(\alpha;\delta)
        \sum_{\substack{a_0,\ldots,a_W\bmod \ell\\
                        G(a_0,\ldots,a_W)\equiv0\bmod \ell}}
        \prod_{j=0}^W C_j(a_j,\ell) \bigg) \\ \ll
        \delta \sum_{j=0}^{W} \eta_j(\ell) \prod_{i\leq j} \bigg( \sum_{a_i\bmod \ell} \frac{\# U_i}{\ell} \bigg) \prod_{i>j} \bigg( \sum_{a_i \bmod \ell} C_i(a_i, \ell) \bigg) \\ +
        D_{\mathcal{N}}^{(\ell)}(\alpha;\delta) \prod_{j=0}^{W} \sum_{a_j \bmod \ell} C_j(a_j, \ell)
        =
    \# \mathcal{N} \cdot \prod_{j=1}^{W} \# U_j \bigg( \delta \sum_{j=0}^{W} \eta_j(\ell) + D_{\mathcal{N}}^{(\ell)}(\alpha; \delta) \bigg).
\end{multline*}

    This formulation is essential as $\lambda^+(\ell) - \lambda^-(\ell)$ can be negative. Thus we have
    \[
        S_2 \ll \# \mathcal{N} \cdot \prod_{j=1}^{W} \# U_j \cdot \delta \sum_{\ell}^{*} \big(\lambda^+(\ell) - \lambda^-(\ell)\big) g(\ell) + \sum_{\ell}^* \big| \lambda^+(\ell) - \lambda^-(\ell) \big| \cdot \abs{R_\ell}.
    \]
    The fundamental lemma of the $\beta$-sieve (Lemma~\ref{lem_beta_sieve}) of dimension $X$ and level $R$ gives (together with Lemma~\ref{le_setup_sieve})
    \[
        \sum_{\ell}^{*} \big(\lambda^+(\ell) - \lambda^-(\ell)\big) g(\ell) = V_g(y) O\Big(\exp \big(-\frac{1}{2} s \log s\big)\Big) \ll \frac{\exp(-\frac{1}{2} s \log s)}{(\log y)^X}.
    \]
    For the remainder $R_\ell$ we use $\abs{\lambda^{\pm}(\ell)}\leq 1$.
    Thus, we have in total (by using $\eta_0(\ell)\leq \eta_0(M\ell)$ and $\eta_j(\ell) \leq F_j(\ell)$)
    \[
        S_2 \ll \# \mathcal{N} \cdot \prod_{j=1}^{W} \# U_j \bigg( \frac{\delta \exp(-\frac{1}{2} s \log s)}{(\log y)^X} + \delta \big(\mathcal{E}(M, R) + \mathcal{E}_{\mathcal{N}}(M,R)\big) + D_{\mathcal{N}}^{(M,R)}(\alpha; \delta) \bigg).
    \]

    Next we estimate $S_1$. 
    We define for fixed $u_1, \ldots, u_W$: $\rho_\ell(\bm{u}) = \#\{a_0 \in \Z/\ell\Z: G(a_0,\bm{u}) \equiv 0 \bmod \ell\}$. After splitting $u_j$ according to its residue class mod $M$ (denoted by $b_j$) we use the fact that $\gcd(\ell, M) = 1$. Thus, we have by the Chinese Remainder Theorem for each $a_0 \bmod \ell$ and $b_0 \bmod M$ one unique $c_0 = c_0(a_0, b_0) \bmod M\ell$ such that 
    $c_0 \equiv a_0 \bmod \ell$ and $c_0 \equiv b_0 \bmod M$.
    Since $F$ is $M$ periodic, we have
    \[
        \sum_{\substack{n\in \mathcal{N}\\n \equiv a_0 \bmod \ell}} F(n,b) \Id_{\cb{\alpha n} \in I(\bm{u})} = \sum_{b_0 \bmod M} F(b_0, \bm{b}) \cdot \# \mathcal{N}_{c_0(a_0, b_0), M\ell} \Big(\delta + O(D_{\mathcal{N}_{c_0(a_0, b_0), M\ell}}(\alpha; \delta))\Big).
    \]
    Summing the discrepancy error gives
    \[
        \sum_{a_0 \bmod \ell} \sum_{b_0 \bmod M} \# \mathcal{N}_{c_0(a_0, b_0), M\ell} \cdot D_{\mathcal{N}_{c_0(a_0, b_0), M\ell}}(\alpha;\delta)\leq \# \mathcal{N} \cdot D_{\mathcal{N}}^{(\ell)}(\alpha; \delta).
    \]
    In the remaining main term we use $\# \mathcal{N}_{c_0, M\ell} = \frac{\#\mathcal{N}}{M\ell} + O( \frac{\# \mathcal{N}}{M\ell} \eta_0(M\ell))$
    and $\rho_\ell(\bm{u})\leq \ell\leq R$ to find
    \[
        S_1 \leq S_{1}' + E_{1,0} + E_{1,disc}
    \]
    with
    \[
        S_1' = \frac{\# \mathcal{N} \delta}{M} \sum_{b_1, \ldots, b_W \bmod M} \bigg| \sum_{b_0 \bmod M} F(b_0, \bm{b}) \bigg| \sum_{\substack{u_j\in U_j\\ u_j \equiv b_j \bmod M}} \big| \mathcal{W}(\bm{u}) \big|
    \]
    where $\mathcal{W}(\bm{u}) = \sum_{\ell}^{*} \frac{\lambda^+(\ell) \rho_\ell(\bm{u})}{\ell}$ and 
    \begin{align*}
        E_{1,0} &\ll \# \mathcal{N} \prod_{j=1}^{W} \# U_j \cdot \delta \sum_{\ell}^{*} \eta_0(M\ell), \\
        E_{1,disc} &\ll \# \mathcal{N} \prod_{j=1}^{W} \# U_j \cdot \sum_{\ell}^*D_{\mathcal{N}}^{(\ell)}(\alpha;\delta) = \#\mathcal{N} \prod_{j=1}^{W} \# U_j \cdot D_{\mathcal{N}}^{(M, R)}(\alpha; \delta).
    \end{align*}
    We use the following identity for $\rho_\ell(\bm{u})$ which relies on the fact that $\ell \mid P^{(Q)}(y)$:
    \[
        \frac{\rho_\ell(\bm{u})}{\ell} = \frac{1}{P^{(Q)}(y)} \sum_{a_0 \bmod P^{(Q)}(y)} \Id_{\ell\mid G(a_0, \bm{u})}.
    \]
    Thus, we write
    \[
        \mathcal{W}(\bm{u}) = \frac{1}{P^{(Q)}(y)} \sum_{a_0 \bmod P^{(Q)}(y)} \sum_{\substack{\ell\mid P^{(Q)}(y)\\ \ell \mid G(a_0,\bm{u})\\\ell\leq R}} \lambda^+(\ell) \geq 0,
    \]
    where we used the non-negativity of the sum over $\ell$ (by Lemma~\ref{lem_beta_sieve}).
    Thus, we can drop the absolute value of $\mathcal{W}(\bm{u})$ in $S_1'$.
    We see by the definitions of $\rho_\ell, g(\ell)$ that $\sum_{a_1, \ldots, a_W \bmod \ell} \rho_\ell(a_1, \ldots, a_W) = \ell^{W+1} g(\ell)$.
    Therefore, we have 
    \[
        \sum_{\substack{u_j \in U_j\\ u_j \equiv b_j \bmod M}} \rho_\ell(\bm{u}) = \sum_{a_1, \ldots, a_W \bmod \ell} \rho_\ell(\bm{a}) \prod_{j=1}^{W} C_j(b_j, a_j,\ell).
    \]
    We use the same idea (that is Lemma~\ref{lem_replace_product} and the subsequent argument) as in the estimate of $S_2$ to replace $\prod_{j=1}^{W} C_j(b_j, a_j, \ell)$ by $\prod_{j=1}^{W} \frac{H_j(b_j)}{\ell}$.
    Using $\rho_{\ell}(\bm{a})\leq \ell$ and $\sum_{a_j\bmod \ell} C_j(b_j, a_j, \ell) = H_j(b_j)$, we find
    \[
        \sum_{\substack{u_j \in U_j\\ u_j \equiv b_j \bmod M}} \rho_\ell(\bm{u}) = g(\ell) \cdot \ell \cdot \prod_{j=1}^{W} H_j(b_j) + O\bigg( \ell^2 \sum_{j=1}^{W} E_j(b_j, \ell)\prod_{\substack{1\leq i \leq W\\i\neq j}} H_i(b_i) \bigg).
    \]
    Thus, we have
    \begin{align*}
        S_1' &= \frac{\# \mathcal{N} \cdot \delta}{M} \sum_{b_1, \ldots, b_W \bmod M} \bigg| \sum_{b_0 \bmod M} F(b_0, \bm{b}) \bigg| \sum_{\ell}^{*} \lambda^+(\ell) g(\ell) \prod_{j=1}^{W} H_j(b_j)\\
        &\qquad + O\bigg( \frac{\# \mathcal{N} \cdot \delta}{M} \sum_{b_1, \ldots, b_W \bmod M} M \sum_{\ell}^{*} \ell \sum_{j=1}^{W} E_j(b_j,\ell) \prod_{\substack{1\leq i \leq W\\i\neq j}} H_i(b_i) \bigg) \\
            &=\frac{\# \mathcal{N} \cdot \delta}{M} \sum_{b_1, \ldots, b_W \bmod M} \bigg| \sum_{b_0 \bmod M} F(b_0, \bm{b}) \bigg| \sum_{\ell}^{*} \lambda^+(\ell) g(\ell) \prod_{j=1}^{W} H_j(b_j)\\
            &\qquad + O\bigg( \# \mathcal{N} \cdot \delta \sum_{\ell}^{*} \sum_{j=1}^{W} F_j(\ell) \prod_{i=1}^{W} \# U_i \bigg).
    \end{align*}
    
    We recall that by the fundamental lemma of the $\beta$-sieve we have
    \[
        \sum_\ell^{*} \lambda^+(\ell) g(\ell)  = V_g(y) \Big(1+ O(\exp\big(-\frac{1}{2} s \log s)\big)\Big) \ll \frac{1}{(\log y)^X}.
    \]
    This gives the final estimate
    \begin{multline*}
        S_1 \ll_{L,Q} \frac{\# \mathcal{N} \cdot \delta}{M (\log y)^X} \sum_{b_1, \ldots, b_W \bmod M} \prod_{j=1}^{W} H_j(b_j) \bigg| \sum_{b_0 \bmod M} F(b_0, \bm{b}) \bigg| \\ +
        \# \mathcal{N} \prod_{j=1}^{W} \# U_j \cdot \Big( \delta \big( \mathcal{E}(M, R) + \mathcal{E}_{\mathcal{N}}(M, R) \big) + D_{\mathcal{N}}^{(M,R)}(\alpha; \delta) \Big).
    \end{multline*}
    \end{proof}

\begin{corollary}\label{cor_sieve_rotation}
    Under the same assumptions as in Proposition~\ref{prop_sieve} with $M=1$ and with the assumptions on $F$ omitted we have
    \begin{align*}
        S_0 &= \sum_{u_1 \in U_1} \ldots \sum_{u_W \in U_W} \sum_{n\in \mathcal{N}} 1^{(Q)}_{y} (G(n,\bm{u})) \Id_{\cb{\alpha n}\in I(\bm{u})}  \\
        &\ll_{L,Q} \# \mathcal{N} \prod_{j=1}^{W} \# U_j \Big( \frac{\delta}{(\log y)^X} + \delta \big(\mathcal{E}(1,R) + \mathcal{E}_{\mathcal{N}}(1,R)\big) + D_{\mathcal{N}}^{(1,R)}(\alpha; \delta) \Big).
    \end{align*}
\end{corollary}
\begin{proof}
    This follows directly by setting $M=1, F=1$ and absorbing the error from the fundamental lemma of the $\beta$-sieve into the main term $\# \mathcal{N} \prod_{j=1}^{W} \# U_j \cdot \frac{\delta}{(\log y)^X}$.
\end{proof}

\begin{corollary}\label{cor_sieve_F}
    Under the same assumptions as in Proposition~\ref{prop_sieve} with $\delta=1$ we have
    \begin{align*}
         S_0 &= \sum_{u_1 \in U_1} \ldots \sum_{u_W \in U_W} \bigg| \sum_{n\in \mathcal{N}} 1^{(Q)}_{y} (G(n,\bm{u})) F(n,\bm{u}) \bigg|  \\
             &\ll_{L,Q} \frac{\abs{\mathcal{N}}}{M (\log y)^X} \sum_{b_1, \ldots, b_W \bmod M} \prod_{j=1}^{W} H_j(b_j) \bigg| \sum_{b_0 \bmod M} F(b_0, \bm{b}) \bigg| \\
        &\qquad + \# \mathcal{N} \prod_{j=1}^{W} \# U_j  \bigg( \frac{\exp(-\frac{1}{2} s \log s)}{(\log y)^X} + \mathcal{E}(M,R) + \mathcal{E}_{\mathcal{N}}(M,R) \bigg).
    \end{align*}
\end{corollary}
\begin{proof}
    This follows directly by setting $\delta=1$ and choosing $\alpha$ arbitrarily. In this case, we have $D_{\mathcal{N}}^{(M,R)}(\alpha, 1) = 0$, which implies the desired result.
\end{proof}

	
	\section{Level of distribution}\label{sec_type1}

In this section we prove
Proposition~\ref{prop_main}. We first provide a detailed proof of the first part, when $D > y$. Most steps are the same in the proof of the second part, when $D \le y$, and it is in fact easier. We emphasize the differences in the last subsection.

\subsection{Van der Corput differencing and digit truncation} Our goal is to estimate the sum
\[
    S_0
    :=
    \sum_{d\leq D}1_y^{(Q)}(d)
    \max_{0\leq z<w\leq N}
    \max_{0\leq a<d}
    \bigg\|
        \sum_{z<n\leq w}
        1_y^{(Q)}(n)
        \bigotimes_{i=1}^r f_i(dn+a)
    \bigg\|_F.
\] 
Put $Q_\rho=\prod_{i=1}^r q_i^{\rho_i}$, with $\rho_i$ as in Proposition~\ref{prop_main}. We first discard the integers $d$ for which $\nu_p(d)>\frac12\nu_p(Q_\rho)$ for some $p\mid Q$. Their number is at most $D\sum_{p\mid Q}p^{-\nu_p(Q_\rho)/2}\ll DN^{-c_0}$ for some $c_0>0$ depending only on the bases. The inner sum is $O(N)$ uniformly in $d,a,z,w$, so these integers contribute $O(DN^{1-c_0})$ to $S_0$. We restrict the remaining argument to the other $d$.

By Lemma~\ref{lem_rough_number_bounds}
\textup{(i)} we have
\begin{equation} \label{rough-d-count}
    \sum_{d\leq D}1_y^{(Q)}(d)
    \ll \frac{D}{\log y}.
\end{equation}

Fix a sufficiently small constant $c_1 > 0$. For each fixed $d$, put
\[
    \widetilde N:= \widetilde N (d) = w-z.
\] Next, note that we may restrict ourselves to $\widetilde N\geq N^{1-c_1}$. Indeed, by~\eqref{rough-d-count}, the total contribution of the remaining intervals into $S_0$ is
\[
    \sum_{d\leq D}1_y^{(Q)}(d)
    \max_{\substack{0\leq z<w\leq N \\ w-z < N^{1-c_1}}} \ldots
    \ll \frac{DN^{1-c_1}}{\log y}.
\] Therefore, we can now assume that $N^{1-c_1} \leq \widetilde N\leq N$.

Applying Cauchy's inequality to the outer sum over $d$ and using
\eqref{rough-d-count}, we find 
\[
    S_0^2 \ll
    \frac{D}{\log y}
    \sum_{d \le D} 1_y^{(Q)}(d)
    \max_{\substack{0\leq z<w\leq N \\ w-z\geq N^{1-c_1} \\ 0\leq a<d}}
    \bigg\|
        \sum_{z<n\leq w}
        1_y^{(Q)}(n)
        \bigotimes_{i=1}^r f_i(dn+a)
    \bigg\|_F^2 + \Big( \frac{DN}{(\log y)^2} \Big)^2 E_0,
\] where
\begin{CAlign} \label{short-interval-error}
    E_0 := N^{-c_1} \log y. 
\end{CAlign} From now on for convenience we number the upper bounds for all final error terms as $(C\ast)$, to collect them easily at the end of the proof. We note that since we will eventually show that $E_0$ and other similar error terms will be $\ll O(1)$, we will often implicitly use a bound such as $E_0^2 \ll E_0$, to avoid accumulating powers. We now apply Lemma~\ref{le_vdc_matrix}~\textup{(i)} with $R_0=1$, using the form $\tr(z_{n+k_0}^H z_n)$ from the remark following the lemma. This gives
\begin{multline*}
    S_0^2
    \ll
    \frac{D}{\log y}
    \sum_{d \le D} 1_y^{(Q)}(d)
    \max_{\substack{0\leq z<w\leq N \\ w-z\geq N^{1-c_1} \\ 0\leq a<d}}
    \frac{\widetilde N+K_0-1}{K_0}
    \sum_{|k_0|<K_0}
    \Big(1-\frac{|k_0|}{K_0}\Big)
    \\
    \sum_{\substack{z<n\leq w\\
                    z<n+k_0\leq w}}
    \tr\bigg(
        1_y^{(Q)}(n+k_0) 1_y^{(Q)}(n)
        \Big(\bigotimes_{i=1}^r f_i(dn+dk_0+a)\Big)^H
        \cdot
            \bigotimes_{i=1}^r f_i(dn+a)
    \bigg) + \Big( \frac{DN}{(\log y)^2} \Big)^2 E_0.
\end{multline*}
By additivity of the trace, we may move it outside the sum
over $n$. Moreover, using
\[
    \Big(
        \bigotimes_{i=1}^r A_i
    \Big)^H
    =
    \bigotimes_{i=1}^r A_i^H
\]
and the mixed-product property of Kronecker products,
\[
    \Big(
        \bigotimes_{i=1}^r A_i
    \Big)
    \Big(
        \bigotimes_{i=1}^r B_i
    \Big)
    =
    \bigotimes_{i=1}^r(A_iB_i),
\]
we obtain
\begin{multline*}
    S_0^2 \ll
    \frac{D}{\log y}
    \sum_{d \le D} 1_y^{(Q)}(d)
    \max_{\substack{0\leq z<w\leq N \\ w-z\geq N^{1-c_1} \\ 0\leq a<d}}
    \frac{\widetilde N+K_0-1}{K_0}
    \sum_{|k_0|<K_0}
    \Big(1-\frac{|k_0|}{K_0}\Big)
    \\
    \bigg|
        \tr\bigg(
            \sum_{\substack{z<n\leq w\\
                            z<n+k_0\leq w}}
            1_y^{(Q)}(n)1_y^{(Q)}(n+k_0)
            \bigotimes_{i=1}^r
            \Big(
                f_i(dn+dk_0+a)^H
                f_i(dn+a)
            \Big)
        \bigg)
    \bigg| + \Big( \frac{DN}{(\log y)^2} \Big)^2 E_0.
\end{multline*}
Lemma~\ref{le_norm_basic} now implies
\begin{multline*}
    S_0^2
    \ll
    \frac{D}{\log y}
    \sum_{d\leq D} 1_y^{(Q)}(d)
    \max_{\substack{0\leq z<w\leq N \\ w-z\geq N^{1-c_1} \\ 0\leq a<d}}
    \frac{\widetilde N+K_0-1}{K_0}
    \sum_{|k_0|<K_0}
    \Big(1-\frac{|k_0|}{K_0}\Big)
    \\
    \bigg\|
        \sum_{\substack{z<n\leq w\\
                        z<n+k_0\leq w}}
        1_y^{(Q)}(n)1_y^{(Q)}(n+k_0)
        \bigotimes_{i=1}^r
        \Big(
            f_i(dn+dk_0+a)^H
            f_i(dn+a)
        \Big)
    \bigg\|_F + \Big( \frac{DN}{(\log y)^2} \Big)^2 E_0.
\end{multline*}

We next remove the restriction $z<n+k_0\leq w$ from the sum over $n$. Suppose first
that $0<k_0<K_0$. Set
\[
    Z_n
    :=
    1_y^{(Q)}(n)1_y^{(Q)}(n+k_0)
    \bigotimes_{i=1}^r
    \Big(
        f_i(dn+dk_0+a)^H
        f_i(dn+a)
    \Big).
\]
By the triangle inequality, we have
\[
    \bigg\|
        \sum_{\substack{z<n\leq w\\z<n+k_0\leq w}}Z_n
    \bigg\|_F
    =
    \bigg\|
        \sum_{z<n\leq w-k_0}Z_n
    \bigg\|_F \leq
    \bigg\|
        \sum_{z<n\leq w}Z_n
    \bigg\|_F
    +
    \bigg\|
        \sum_{w-k_0<n\leq w}Z_n
    \bigg\|_F.
\]
Since the functions $f_i$ take values in $\U(d_i)$, each matrix occurring in
the last sum has Frobenius norm bounded in terms of
$d_1,\ldots,d_r$ only, and hence this sum is $\ll_{d_i} k_0$. Then, applying Lemma~\ref{lem_rough_number_bounds}(i) to the sum over $d$, we evaluate the contribution from $w-k_0 < n \le w$ to $S_0^2$ by
\begin{equation} \label{init_error_1}
    \frac{D}{\log y}\,
    \frac{N+K_0}{K_0}
    \sum_{d\leq D}1_y^{(Q)}(d)
    \sum_{0<k_0<K_0} k_0
    \ll
    \Big(\frac{DN}{(\log y)^2}\Big)^2
    (\log y)^2 \frac{K_0}{N}.
\end{equation}

The negative values of $k_0$ give the same contribution. Indeed,
write $k_0=-h$, where $0<h<K_0$, and make the change of variables
$n=\widetilde n+h$. The corresponding inner sum becomes
\[
    \sum_{\substack{z<\widetilde n\leq w\\
                    z<\widetilde n+h\leq w}}
    1_y^{(Q)}(\widetilde n)1_y^{(Q)}(\widetilde n+h)
    \bigotimes_{i=1}^r
    \Big(
        f_i(d\widetilde n+a)^H
        f_i(d\widetilde n+dh+a)
    \Big),
\] which can be estimated in exactly the same way since $\|A^H\|_F=\|A\|_F$.

We next separate the term $k_0=0$. Since
$f_i(n)^Hf_i(n)=I_{d_i}$ and $1_y^{(Q)}(n)^2=1_y^{(Q)}(n)$, by Lemma~\ref{lem_rough_number_bounds}~\textup{(i)} its contribution to $S_0^2$ is
\begin{equation} \label{init_error_2}
    \ll
    \frac{D}{\log y}
    \sum_{d\leq D}1_y^{(Q)}(d)
    \frac{\widetilde N+K_0}{K_0}
    \frac{\widetilde N}{\log y}
    \ll
    \Big(\frac{DN}{(\log y)^2}\Big)^2
    \frac{\log y}{K_0}.
\end{equation}

Finally, for the remaining terms $0<k_0<K_0$, we may replace
$\widetilde N+K_0-1$ by $\widetilde N$. Indeed, the contribution
of the additional $O(K_0)$ in the numerator is bounded trivially by
\begin{equation} \label{init_error_3}
    \ll
    \frac{D}{\log y}
    \sum_{d\leq D}1_y^{(Q)}(d)
    \sum_{0<k_0<K_0}N
    \ll
    \Big(\frac{DN}{(\log y)^2}\Big)^2
    (\log y)^2\frac{K_0}{N}.
\end{equation}
We may also discard the factor
$1-\frac{k_0}{K_0}\leq1$. Consequently, combining~\eqref{init_error_1}, \eqref{init_error_2}, and~\eqref{init_error_3}, we get
\begin{multline} \label{first-vdc-rough}
    S_0^2
    \ll
    \frac{D}{\log y}
    \sum_{d \le D} 1_y^{(Q)}(d)
    \max_{\substack{0\leq z<w\leq N \\ w-z\geq N^{1-c_1} \\ 0\leq a<d}}
    \frac{\widetilde N}{K_0} \\
    \sum_{0<k_0<K_0}
    \bigg\|
        \sum_{z<n\leq w}
        1_y^{(Q)}(n)1_y^{(Q)}(n+k_0)
        \bigotimes_{i=1}^r
        \Big(
            f_i(dn+dk_0+a)^H
            f_i(dn+a)
        \Big)
    \bigg\|_F
    +
    O\bigg(
        \Big(\frac{DN}{(\log y)^2}\Big)^2 E_{1,0}
    \bigg),
\end{multline}
where 
\[
    E_{1,0}
    \ll N^{-c_1} \log y +
    \frac{\log y}{K_0}
    +
    (\log y)^2\frac{K_0}{N}.
\]

We next truncate the functions $f_i$ in
\eqref{first-vdc-rough}. 
Fix $1\leq i\leq r$ and put $\nu_{2,i}:=\lceil\log_{q_i}(DK_0)\rceil$ and
$\nu_{1,i}:=\lceil\log_{q_i}(\frac{N}{K_0})\rceil+2$. For fixed
$d,a,k_0$, the carry property shows that there are at most $\ll q_i^{\nu_{1,i}-\eta(\lambda_i-\nu_{2,i})}$
exceptional blocks (values of $\ell \in [0, q_i^{\nu_{1,i}})$ in the definition of carry property) for which $f_i$ cannot be replaced by
$f_i^{(\lambda_i)}$. For each such block there are at most $\ll \frac{q_i^{\nu_{2,i}}}{d}+1$
corresponding values of $n$. Hence, uniformly in $a$ and $k_0$,
the total number of exceptional pairs $(d,n)$ is 
\[
    \ll
    q_i^{\nu_{1,i}-\eta(\lambda_i-\nu_{2,i})}
    \sum_{d\leq D}1_y^{(Q)}(d)
    \Big(\frac{q_i^{\nu_{2,i}}}{d}+1\Big)
    \ll
    DN(\log N)
    \Big(\frac{DK_0}{q_i^{\lambda_i}}\Big)^\eta
    +
    \frac{DN}{K_0}
    \Big(\frac{DK_0}{q_i^{\lambda_i}}\Big)^\eta,
\]
where we used
$q_i^{\nu_{1,i}}\ll \frac{N}{K_0}$,
$q_i^{\nu_{2,i}}\ll DK_0$ and
$\sum_{d\leq D}d^{-1}\ll\log N$.

It follows from~\eqref{first-vdc-rough} that the total error
arising from this replacement is
\[
    \ll
    \Big(\frac{DN}{(\log y)^2}\Big)^2
    (\log N)^4
    \Big(
        \frac{DK_0}{q_i^{\lambda_i}}
    \Big)^\eta.
\]
After truncation, we apply Lemma~\ref{le_prod_to_otimes} to separate the two matrix factors.
By Lemma~\ref{le_change_order}, we may transpose the shifted tensor factor and place the unshifted factor first. This gives
\begin{multline*}
    S_0^2
    \ll
    \frac{D}{\log y}
    \sum_{d \le D} 1_y^{(Q)}(d)
    \max_{\substack{0\leq z<w\leq N \\ w-z\geq N^{1-c_1} \\ 0\leq a<d}}
    \frac{\widetilde N}{K_0} \\
    \sum_{0<k_0<K_0}
    \bigg\|
        \sum_{z<n\leq w}
        1_y^{(Q)}(n)1_y^{(Q)}(n+k_0)
        \bigotimes_{i=1}^r
        f_i^{(\lambda_i)}(dn+dk_0+a)
        \otimes
        f_i^{(\lambda_i)}(dn+a)^H
    \bigg\|_F
    +
    O\bigg(
        \Big(\frac{DN}{(\log y)^2}\Big)^2E_1
    \bigg),
\end{multline*}
where 
\begin{equation} \label{eq_E1}
    E_1 \ll (\log N)^4 \bigg( \frac{1}{N^{c_1}} + \frac{1}{K_0} + \frac{K_0}{N} +
        \sum_{i=1}^r \Big( \frac{DK_0}{q_i^{\lambda_i}} \Big)^\eta \bigg).
\end{equation}

\vspace{1ex}

To proceed with the digit truncation, we introduce the sets
\begin{align} \label{eq_def_K_i}
    K_{i+r(t-1)}(d)
    :=
    \Big\{
        k\leq B_{i,t}:
        \delta_{\ell,i}(dk)=0
        \ \text{for every }\
        \ell\in
        [\lambda_i-t\mu_i-\sigma_i,
        \lambda_i-(t-1)\mu_i)
    \Big\},
\end{align}
where $\delta_{\ell,i}(n)$ denotes the $\ell$-th digit of $n$ in
base $q_i$. Here $1\leq i\leq r$, $1\leq t\leq m$, and
$\lambda_i-m\mu_i-\sigma_i\geq0$. The parameters $\lambda_i$, $\mu_i$, $\sigma_i$, $B_{i,t}$ will be specified later. We will write $K$-sets as $K_j (d)$, where
$j=j(i,t):=i+r(t-1)$ is uniquely determined by $i$ and $t$.
We note that alternatively one can write
\[
    K_j (d) = \Big\{ k \le B_{i,t}: dk \bmod q_i^{\lambda_{i,t}} < q_i^{\lambda_{i,t}-\mu_i-\sigma_i} \Big\}.
\] Additionally, set
\[
    \lambda_{i,t}:=\lambda_i-(t-1)\mu_i.
\]

Given the bound for $S_0^P$, where $P$ will double at every iteration, we will repeatedly apply ($rm$ times) Cauchy's inequality, van der Corput inequality
(Lemma~\ref{le_vdc_matrix}~\textup{(ii)}), carry propagation lemma (Lemma~\ref{carry_lemma_gen_new}), and bound the trace by the Frobenius norm of the corresponding new Kronecker product (Lemma~\ref{le_norm_basic}, \ref{le_prod_to_otimes}, and~\ref{le_change_order}). 

We first write out the first cycle
$(i,t)=(1,1),\ldots,(r,1)$ corresponding to the first $r$ applications of this process in more detail.
Indeed, consider $I = i+r(t-1)$ (with $t = 1$) and put
\begin{align*}
    P_I:=2^{I+1}, \qquad
    L_{\bm\varepsilon}^{(I)} (n, \bm{k})
    :=
    n+\varepsilon_0k_0+
    \sum_{j=1}^I\varepsilon_j(k_j-k_j'), \\
    \Phi^{(I)}(n,\bm k)
    :=
    \prod_{\bm\varepsilon\in\{0,1\}^{I+1}}
    L_{\bm\varepsilon}^{(I)}, \qquad \Psi_y^{(I)}(n,\bm k) := 1_y^{(Q)}(\Phi^{(I)}(n,\bm k))
\end{align*}
and
\[
    Z_I(n,\bm k)
    :=
    \bigotimes_{\bm\varepsilon\in\{0,1\}^{I+1}}
    \Con^{|\bm\varepsilon|}
    \bigg[
        \bigotimes_{i=1}^I
        f_i^{(\lambda_i-\mu_i)}
        (dL_{\bm\varepsilon}^{(I)}+a)
        \otimes
        \bigotimes_{i=I+1}^r
        f_i^{(\lambda_i)}
        (dL_{\bm\varepsilon}^{(I)}+a)
    \bigg],
\] where $\bm{k} = (k_0, k_1, k_1', \ldots, k_I, k_I')$ is a vector of size $2I+1$. We claim that at each step we obtain
\begin{multline} \label{eq_inductions_hyp}
    S_0^{P_I}
    \ll
    \Big(\frac{D}{\log y}\Big)^{P_I-1}
    \sum_{d \le D} 1_y^{(Q)}(d)
    \max_{\substack{0\leq z<w\leq N \\ w-z\geq N^{1-c_1} \\ 0\leq a<d}}
    \frac{\widetilde N^{P_I-1}}
    {K_0\prod_{j=1}^I \# K_j(d)^2} \\
    \sum_{0<k_0<K_0}
    \prod_{j=1}^I
    \sum_{k_j,k_j'\in K_j(d)}   
    \bigg\|
        \sum_{z<n\leq w}
        \Psi_y^{(I)}(n,\bm k)Z_I(n,\bm k)
    \bigg\|_F 
    +
    O\bigg(
        \Big(\frac{DN}{(\log y)^2}\Big)^{P_I}
        \big(
            E_1+E_2(I)+E_3(I)
        \big)
    \bigg),
\end{multline}
where
\begin{equation} \label{E2I}
    E_2(I)
    \ll
    (\log y)^{P_I}
    \sum_{i=1}^I\frac{B_{i,1}}{N},
\end{equation}
and $E_3 (I)$ is the sum $\sum_{h=1}^{I} E_3'(h)$ where the error term $E_3'(h)$ defined in~\eqref{E_3_def} is produced by the carry propagation. Indeed, consider a general step $(i,t)$ with $j = i+r(t-1)$.
After applying Cauchy inequality and Lemma~\ref{le_vdc_matrix} we can absorb the terms 
\[
    \frac{\max K_j (d) - \min K_j (d)}{\# K_j (d)^2}
\] into the error term~\eqref{E2I} by evaluating the sum over $n$ (and the Frobenius norm) trivially, and using Lemma~\ref{lem_rough_number_bounds} to the sum over $d$. Additionally, the error from the removing of the conditions $z < n + k_j - k_j' \le w$ is also bounded by $E_2 (I)$.

We note that for large values of $d$ one can potentially have $K_j (d) = \emptyset$. However, this can only happen for a small proportion of $d$'s. In that case we estimate the contributions to $S_0^{P_I}$ trivially. This contribution will be bounded by the error in~\eqref{former_R_j_ex} below.
Thus, we will assume from now on that $K_j(d)\neq \emptyset$.

In the remaining main term we can replace the corresponding function $f_i^{(\lambda_{i,t})}$ by $f_i^{(\lambda_{i,t} - \mu_i)}$ at the cost of the following error
\begin{equation} \label{E_3_def}
    E_3' (I) := \frac{\log y}{D} \sum_{d \le D} 1_y^{(Q)} (d) \frac{1}{K_0} \sum_{k_0 \le K_0} \Big( \prod_{j=1}^I \frac{1}{\# K_j (d)^2} \sum_{k_j, k_j' \in K_j (d)} \Big)    \frac{(\log y)^{P_I}}{N} \sum_{\substack{n \le N \\ n \in \mathcal A_I (d, \bm{k})}} \Psi_y^{(I)} (n, \bm k),
\end{equation} where $\mathcal{A}_I (d, \bm{k})$ is the union of the sets of $n \in \N$ that satisfy
\begin{multline*}
    f_i^{(\lambda_{i,t})}(dn+a(d,\bm{k})+ d(k_I - k_I') )^H
    f_i^{(\lambda_{i,t})}(dn+a(d,\bm{k}))
    \\ \neq
    f_i^{(\lambda_{i,t}-\mu_i)}(dn+a(d,\bm{k}) + d(k_I - k_I'))^H
    f_i^{(\lambda_{i,t}-\mu_i)}(dn+a(d,\bm{k})),
\end{multline*} where $\bm{k}$ encodes various combinations of the previous variables $k_0, k_1, k_1', \ldots, k_{I-1}, k_{I-1}'$. The number of such combinations is $2^I = \frac{P_I}{2} \ll_{r,m} 1$.

Since $k_I,k_I'\in K_I(d)$, we have
\[
    0\leq dk_I\bmod q_i^{\lambda_{i,t}}
    <q_i^{\lambda_{i,t}-\mu_i-\sigma_i},
    \qquad
    0\leq dk_I'\bmod q_i^{\lambda_{i,t}}
    <q_i^{\lambda_{i,t}-\mu_i-\sigma_i}.
\]
We apply Lemma~\ref{carry_lemma_gen_new} to each exceptional
comparison, with shifts $dk_I,dk_I'$ and common argument
$dn+a(d,\bm k)-dk_I'$.
For each comparison, the lemma gives a family of half-open
intervals $J\subseteq\R/\Z$, each of length
$\delta_i=q_i^{-\mu_i-\sigma_i}$, such that the comparison
can fail only if
\[
    \Big\{
        \frac{dn+a(d,\bm k)-dk_I'}
             {q_i^{\lambda_{i,t}}}
    \Big\}\in J
\]
for one of these intervals.
For each such interval, we have
\[
    \Big\{
        \frac{dn+a(d,\bm k)-dk_I'}
             {q_i^{\lambda_{i,t}}}
    \Big\}\in J
    \quad\Longleftrightarrow\quad
    \Big\{
        \frac{dn}{q_i^{\lambda_{i,t}}}
    \Big\}
    \in
    J-\frac{a(d,\bm k)-dk_I'}{q_i^{\lambda_{i,t}}}
    \pmod 1.
\]
We denote all the translated intervals obtained from the
exceptional comparisons by $J_{I,v}(d,\bm k)$,
$v\in\mathcal L_I$, keeping separate labels for intervals
coming from different comparisons. Thus,
\[
    \Id_{n\in\mathcal A_I(d,\bm k)}
    \leq
    \sum_{v\in\mathcal L_I}
    \Id\bigg(
        \Big\{\frac{dn}{q_i^{\lambda_{i,t}}}\Big\}
        \in J_{I,v}(d,\bm k)
    \bigg).
\]
Translation preserves interval length, so every
$J_{I,v}(d,\bm k)$ has length $\delta_i$.
Since there are at most $2^I\ll_{r,m}1$ exceptional
comparisons, Lemma~\ref{carry_lemma_gen_new} also gives
\[
    \#\mathcal L_I
    \ll_{c,r,m}
    q_i^{\mu_i+\sigma_i(1-\eta)}.
\] We recall that
\[
    1_y^{(Q)}(\Phi^{(I)} (n, \bm{k})) = \Psi_y^{(I)}(n,\bm k).
\]
For each fixed $d$ with $1_y^{(Q)}(d)=1$, we apply the sieve (Corollary~\ref{cor_sieve_rotation}) with
\begin{align*}
    \mathcal{N} = \{1,\ldots, N\}, \qquad U_1^{(d)} = \{1,\ldots, K_0\}, \qquad U_{2j}^{(d)} = U_{2j+1}^{(d)} = K_j(d) \quad (1\leq j \leq I),\\
    G = \Phi^{(I)}, \qquad W = 2I+1, \qquad X = P_I,\qquad M=1, \qquad \alpha^{(d)} = \frac{d}{q_i^{\lambda_{i,t}}}, \qquad \delta = \delta_i.
\end{align*}
We denote the error $\mathcal{E}(1,R)$ there by $\mathcal{E}^{(d)}_{carry}(1,R)$, suppressing its dependence on $I$ as this only influences the sets $K_j$ taken into account.
Summing over the covering intervals and using
\[
    \# \mathcal{L}_I \cdot \delta_i \ll q_i^{-\eta \sigma_i}, \qquad \sum_{d\leq D} 1_y^{(Q)}(d) \ll \frac{D}{\log y},
\]
we obtain
\begin{multline*}
    E_3'(I) \ll q_i^{-\eta \sigma_i} \\
    + \frac{(\log y)^{P_I+1}}{D} \sum_{d\leq D} 1_y^{(Q)}(d) \bigg( q_i^{-\eta \sigma_i} \Big( \mathcal{E}^{(d)}_{carry}(1,R) + \mathcal{E}_{\mathcal{N}}(1,R) \Big) + q_i^{\mu_i+\sigma_i(1-\eta)} D^{(1,R)}_{\mathcal{N}} \Big( \frac{d}{q_i^{\lambda_{i,t}}}; \delta_i \Big) \bigg).
\end{multline*}
We estimate the errors $\mathcal{E}^{(d)}_{carry}(1,R)$ and $\mathcal{E}_{\mathcal{N}}(1,R)$ in subsection~\ref{subsec_das} and the discrepancy error $D_{\mathcal{N}}^{(1,R)}$ in subsection~\ref{subsec_de}.

Finally, Lemma~\ref{le_norm_basic} and the mixed-product property of
Kronecker products transform the main term back into the Frobenius norm form. Next, we square $S_0^{P_I}$, use $(|a| + |b|)^2 \ll |a|^2 + |b|^2$, and repeat the whole procedure. This gives~\eqref{eq_inductions_hyp} with $I+1$ in place of $I$. This completes the induction. We note again that  all the (normalized) error terms will be shown to satisfy $E < 1$, and so at each iteration we can trivially apply $E^2 < E$. 

Taking $I=r$ gives
\begin{multline*}
    S_0^{2^{r+1}}
    \ll
    \Big(\frac{D}{\log y}\Big)^{2^{r+1}-1}
    \sum_{d \le D} 1_y^{(Q)}(d)
    \max_{\substack{0\leq z<w\leq N\\ w-z\geq N^{1-c_1}\\0\leq a<d}}
    \frac{\widetilde N^{2^{r+1}-1}}
    {K_0\prod_{j=1}^r \# K_j(d)^2} 
    \sum_{0<k_0<K_0}
    \prod_{j=1}^r
    \sum_{k_j,k_j'\in K_j(d)} \\
    \bigg\|
        \sum_{z<n\leq w}
        \Psi_y^{(r)} (n,\bm k)
        \bigotimes_{\bm\varepsilon\in\{0,1\}^{r+1}}
        \Con^{|\bm\varepsilon|}
        \bigotimes_{i=1}^r
        f_i^{(\lambda_i-\mu_i)}
        (dL_{\bm\varepsilon}^{(r)}+a)
    \bigg\|_F +
    O\bigg(
        \Big(\frac{DN}{(\log y)^2}\Big)^{2^{r+1}}
        \big(
            E_1+E_2(r)+E_3(r)
        \big)
    \bigg).
\end{multline*}

We repeat the same procedure for $t=2,\ldots,m$, using
$K_{i+r(t-1)}(d)$ and replacing the truncation level
$\lambda_{i,t}$ by $\lambda_{i,t}-\mu_i$.
Set $P:=2^{rm+1}$ and $\rho_i:=\lambda_i-m\mu_i$. Write
\[
    \mathcal F(dn,dk_0,d\bm{k},d\bm{k'}, a)
    :=
    \bigotimes_{\bm\varepsilon\in\{0,1\}^{rm+1}}
    \Con^{|\bm\varepsilon|}
    \bigotimes_{i=1}^r
    f_i^{(\rho_i)}(dL_{\bm\varepsilon}^{(rm)}+a).
\]
Thus
\begin{multline} \label{after_cutting_rough}
    S_0^P
    \ll
    \Big(\frac{D}{\log y}\Big)^{P-1}
    \sum_{d \le D} 1_y^{(Q)}(d)
    \max_{\substack{0\leq z<w\leq N\\ w-z\geq N^{1-c_1}\\0\leq a<d}}
    \frac{\widetilde N^{P-1}}
    {K_0\prod_{j=1}^{rm} \# K_j(d)^2}
    \sum_{0<k_0<K_0}
    \prod_{j=1}^{rm}
    \sum_{k_j,k_j'\in K_j(d)} \\
    \bigg\|
        \sum_{z<n\leq w}
        \Psi_y^{(rm)} (n,\bm k)\,
        \mathcal F(dn,dk_0,d\bm{k},d\bm{k'}, a)
    \bigg\|_F
    +
    O\bigg(
        \Big(\frac{DN}{(\log y)^2}\Big)^P
        \big(
            E_1+E_2+E_3
        \big)
    \bigg),
\end{multline}
where 
\begin{equation} \label{eq_E2}
    E_2
    \ll
    (\log y)^P
    \sum_{i=1}^r\sum_{t=1}^m
    \frac{B_{i,t}}{N},
\end{equation} and $E_3 = \sum_{j=1}^{rm} E_3'(j)$ where $E_3'(j)$ is given by~\eqref{E_3_def}.
At step $j = i + r(t-1)$ the sets $\mathcal A_j(d, \bm{k})$ are now the unions of multiple sets of the following form, with $k = t-1$:
\begin{multline*}
    f_i^{(\lambda_i-k\mu_i)}(dn+a(d,\bm{k})+ d(k_j - k_j') )^H
    f_i^{(\lambda_i-k\mu_i)}(dn+a(d,\bm{k}))
    \\ \neq
    f_i^{(\lambda_i-(k+1)\mu_i)}(dn+a(d,\bm{k}) + d(k_j - k_j'))^H
    f_i^{(\lambda_i-(k+1)\mu_i)}(dn+a(d,\bm{k})).
\end{multline*}

Next we reduce the matrix-valued expression in
\eqref{after_cutting_rough} to scalar functions.
To do so, we use the notation
\begin{align*}
    \Psi(n,\bm{k}) := \Psi_y^{(rm)}(n,\bm{k}), \qquad Q_\rho:=\prod_{i=1}^r q_i^{\rho_i}.
\end{align*}
Since the dimensions
of the matrices are fixed constants, the
Frobenius norm is bounded, up to a constant, by the maximum of the absolute values of the entries. Precisely, if $d_* := \prod_{i=1}^r d_i^P$, we can write
\begin{multline*}
    \bigg\|
        \sum_n \Psi(n,\bm{k}) \,
       \mathcal F(dn,d\bm{k},d\bm{k'}, a)
    \bigg\|_F
    \ll
    \max_{1\leq u,v\leq d_*}
    \bigg|
        \sum_n \Psi(n,\bm{k}) \,
        \big(
            \mathcal F(dn,d\bm{k},d\bm{k'}, a)
        \big)_{u,v}
    \bigg|
    \\
    \ll \max_{\{u_{i,\bm\varepsilon},
           v_{i,\bm\varepsilon}\}}
    \bigg|
        \sum_n \Psi(n,\bm{k})
        \prod_{\bm\varepsilon\in\{0,1\}^{rm+1}}
        \Con^{|\bm\varepsilon|}
        \prod_{i=1}^r
        \Big(
            f_i^{(\rho_i)}
            \big(
                dL_{\bm\varepsilon}+a
            \big)
        \Big)_{
            u_{i,\bm\varepsilon},
            v_{i,\bm\varepsilon}}
    \bigg|.
\end{multline*} The last expression can be trivially bounded by the same with $\max$ over $u_{i,\bm{\eps}}, v_{i.\bm{\eps}}$ replaced by the sum over \textit{all} components $u_{i,\bm{\eps}}, v_{i.\bm{\eps}}$. Therefore, this sum can be moved outside of the sums over $\bm{k}, \bm{k'}$, and $d$, and then replaced by the max again. Thus, after choosing
one entry from each matrix factor, to estimate the main term in the bound for $S_0^P$ it is enough to evaluate the expression
\begin{multline*}
    \Big(\frac{D}{\log y}\Big)^{P-1}
    \sum_{d \le D} 1_y^{(Q)}(d)
    \max_{\substack{0\leq z<w\leq N\\ w-z\geq N^{1-c_1}\\0\leq a<d}}
    \frac{\widetilde N^{P-1}}
    {K_0\prod_{j=1}^{rm}\# K_j(d)^2}
    \sum_{0<k_0<K_0}
    \prod_{j=1}^{rm}
    \sum_{k_j,k_j'\in K_j(d)} \\
    \bigg|
        \sum_{z<n\leq w}
        \Psi(n,\bm{k}) \,
        F(dn,dk_0, d\bm{k},d\bm{k'}, a)
    \bigg|,    
\end{multline*} where the scalar function $F(x,x_0,\bm x,\bm x',a)$ satisfies $|F|\leq1$ and is periodic modulo $Q_\rho$ in each of the variables $x,x_0,\bm x,\bm x'$. For the main term we have
\[
    F(x,x_0,\bm x,\bm x',a)
    :=
    \prod_{\bm\varepsilon\in\{0,1\}^{rm+1}}
    \Con^{|\bm\varepsilon|}
    \prod_{i=1}^r
    f_{i,\bm\varepsilon}^{(\rho_i)}
    \Big(
        x+a+\varepsilon_0x_0+
        \sum_{j=1}^{rm}
        \varepsilon_j(x_j-x_j')
    \Big),
\]
where the $f_{i, \bm\varepsilon}$ are entries of the function $f_i$ depending on $\bm\varepsilon$.

Next, we fix $d$ with $1_y^{(Q)}(d) = 1$, an admissible interval $(z,w]$ and $0\leq a < d$ and put
\[
    Q_d:=\gcd(d,Q_\rho),
    \qquad
    M_d:=\frac{Q_\rho}{Q_d},
    \qquad
    d_0:=\frac{d}{Q_d}.
\]
Then $(d_0,M_d)=1$. Define
\[
    F^{(d)} (x,x_0,\bm x,\bm x', a)
    :=
    F(
        Q_dx,Q_dx_0,Q_d\bm x,Q_d\bm x',a
    ).
\]
For each fixed $a$, the function $F^{(d)}$ is $M_d$-periodic in $x, x_0, \bm x , \bm x'$, and
\[
    F(dn,dk_0,d\bm k,d\bm k',a) = F^{(d)}(d_0n,d_0k_0,d_0\bm k,d_0\bm k', a).
\]

We will apply Corollary~\ref{cor_sieve_F} to estimate the main term. We note that since $d_0 \mid d$ and $\gcd(d, P^{(Q)}(y))~=~1$ we have $1_y^{(Q)}(\Phi^{(rm)}(d_0 n, d_0 \bm k)) = \Psi(n,\bm k)$. Again, for each $d$ we set
\begin{gather*}
    \mathcal{N}^{(d)} = d_0 \cdot \{z+1,\ldots, w\}, \qquad U_1^{(d)} = d_0\cdot \{1,\ldots, K_0\}, \qquad U_{2j}^{(d)} = U_{2j+1}^{(d)} = d_0 \cdot K_j(d) \quad (1\leq j \leq rm), \\
    G = \Phi^{(rm)}, \qquad W = 2rm+1, \qquad X = P = 2^{rm+1}, \qquad M = M_d. 
\end{gather*} For brevity, we will sometimes write $F^{(d)}(\bullet,a)$ as just $F^{(d)}(\bullet)$. Here the enlargement of the sum over $k_0 < K_0$ to $k_0 \le K_0$ does not play a role since the terms are positive. Thus, we can estimate the main term in~\eqref{after_cutting_rough} by
\begin{multline*}
    \Big( \frac{D}{\log y} \Big)^{P-1} \sum_{d\leq D} 1_y^{(Q)}(d) \max_{\substack{0\leq z<w\leq N\\ w-z\geq N^{1-c_1}\\0\leq a<d}} \frac{\tilde{N}^P}{(\log y)^P} \sum_{b_1, \ldots, b_{2rm+1} \bmod M_d} \prod_{j=1}^{2rm+1} \frac{H_j^{(d)}(b_j)}{\# U_j^{(d)}} \Big| \E_{b_0 \bmod M_d} F^{(d)}(b_0, \bm{b}) \Big| \\ +
    \Big( \frac{D}{\log y} \Big)^{P-1} \sum_{d\leq D} 1_y^{(Q)}(d) \max_{\substack{0\leq z<w\leq N\\ w-z\geq N^{1-c_1}\\0\leq a<d}} \tilde{N}^P \bigg( \frac{\exp(-\frac{1}{2} s \log s)}{(\log y)^P} + \mathcal{E}^{(d)} (M_d, R) + \mathcal{E}_{\mathcal{N}^{(d)}}(M_d, R) \bigg). 
\end{multline*}

Again, we will estimate the errors $\mathcal{E}^{(d)} (M_d, R)$ and $\mathcal{E}_{\mathcal{N}^{(d)}}(M_d, R)$ in the subsection~\ref{subsec_das} and the main term involving $F$ in the subsection~\ref{subsec_mt}. Next we will choose most of the parameters in such a way that $E_1$ and $E_2$ are small.

\subsection{Choice of parameters}

We now specify some of the parameters introduced earlier. We take $m = \floor{3\Theta}+3$. As in the statement of
Proposition~\ref{prop_main}, for $1\leq i\leq r$ we put
\[
    \rho_i
    :=
    \Big\lfloor
        \frac{1}{1000\cdot50r}\log_{q_i}N
    \Big\rfloor.
\]
Thus $q_i^{\rho_i} \asymp N^{\frac{1}{1000\cdot50r}}$, and in particular
$q_i^{\rho_i} \asymp q_j^{\rho_j}$ for all $i,j$. We also take
\[
    K_0:=q_1^{5r\rho_1}
\]
and choose all $\sigma_i$ so that
\[
    q_i^{\sigma_i} \asymp \mathfrak S,
    \qquad
    1\leq\mathfrak S
    \leq
    \min_{1\leq i\leq r}q_i^{\rho_i/4},
    \qquad
    \sigma_i \leq \mu_i.
\] The parameter $\mathfrak S$ (and, correspondingly, all the $q_i^{\sigma_i}$'s) will be chosen at the end of the proof depending on the size of the Gowers norms of $f_i$. Additionally, we introduce the $\beta$-sieve level $R := N^{\vartheta}$ for sufficiently small fixed $\vartheta>0$ specified later, and let $s:=\frac{\log R}{\log y}$.

We choose $\mu_i = \lfloor \frac1m (\log_{q_i}D+10r\rho_i) \rfloor$. Recall that 
$\lambda_i:=\rho_i+m\mu_i$. Then
\[
    q_i^{\lambda_i}
    \asymp
    Dq_i^{(10r+1)\rho_i},
    \qquad
    q_i^{\mu_i}
    \asymp
    D^{1/m}q_i^{10r\rho_i/m}.
\] We choose
\begin{equation} \label{B_it_choice_large_D}
    B_{i,t}
    :=
    \begin{cases}
        \lfloor D^{1/m}q_i^{100r\rho_i}\rfloor,
        &
        q_i^{\lambda_{i,t}}
        >
        Nq_i^{-10r\rho_i},
        \\[1ex]
        \lfloor Nq_i^{-\rho_i}\rfloor,
        &
        q_i^{\lambda_{i,t}}
        \leq
        Nq_i^{-10r\rho_i}.
    \end{cases}
\end{equation}

We can now evaluate $E_1$ more explicitly. Since
$K_0\asymp q_i^{5r\rho_i}$, we have
\[
    \frac{DK_0}{q_i^{\lambda_i}}
    \ll_{q_i}
    q_i^{-(5r+1)\rho_i}.
\]
Hence~\eqref{eq_E1} gives
\begin{CAlign} \label{eq_E1_final}
    E_1
    \ll
    (\log N)^4
    \bigg( \frac{1}{N^{c_1}} +
        \frac{1}{q_1^{5r\rho_1}}
        +
        \frac{q_1^{5r\rho_1}}{N}
        +
        \sum_{i=1}^r
        \frac{1}{q_i^{(5r+1)\eta\rho_i}}
    \bigg) \ll N^{-c_1 / 2}
    +
    \sum_{i=1}^r q_i^{-c_1\eta\rho_i} \ll N^{-c_2},
\end{CAlign} where $c_2 = \min (\frac{c_1}{2}, \frac{\eta}{20000})$ depending only on $r$ and the bases $q_1, \ldots, q_r$.

Next, from~\eqref{eq_E2} and~\eqref{B_it_choice_large_D},
\[
    E_2
    \ll
    (\log y)^P
    \sum_{i=1}^r
    \bigg(
        q_i^{-\rho_i}
        +
        \frac{D^{1/m}q_i^{100r\rho_i}}{N}
    \bigg).
\] Since $D\leq N^\Theta$ and
$m = \floor{3\Theta}+3$, we have
$D^{1/m}\leq N^{1/3}$. Therefore
\begin{CAlign} \label{eq_E2_final}
    E_2
    \ll
    (\log N)^P
    \sum_{i=1}^r
    \bigg(
        \frac1{q_i^{\rho_i}}
        +
        \frac{q_i^{100r\rho_i}}{N^{2/3}}
    \bigg)
    \ll
    \sum_{i=1}^r q_i^{-\rho_i/2}
    +
    N^{-1/2} \ll N^{-\frac{1}{100000r}}.
\end{CAlign}
Here and below fixed powers of $\log N$ are absorbed into the
corresponding power savings.

\vspace{2ex}	
			
\subsection{Distribution of the averaging sets}
\label{subsec_das}
We first deal with the sets $\mathcal{N}$ and $\mathcal{N}^{(d)}$. We see directly that
\begin{CAlign} \label{E_N_1_R}
    \mathcal{E}_{\mathcal{N}}(1,R) = \sum_{\ell}^{*} \eta_0(\ell) = \sum_{\ell}^{*} \frac{\ell}{N} \max_{a \bmod \ell} \bigg| \sum_{\substack{n\leq N\\n\equiv a \bmod \ell}}1 - \frac{N}{\ell} \bigg| 
    \leq \sum_{\ell}^{*} \frac{\ell}{N} \leq \frac{R^2}{N}.
\end{CAlign}
For $1_y^{(Q)}(d) = 1$ and every sieve module $\ell \mid P_y^{(Q)}$ we have $\gcd(d_0, M_d \ell) = 1$. Thus, multiplication by $d_0$ permutes the residue classes modulo $M_d \ell$ and we get
\begin{CAlign} \label{E_N_d_Md_R}
\begin{split}
    \mathcal{E}_{\mathcal{N}^{(d)}}(M_d, R) = \sum_{\ell}^{*} \eta_0(M_d \ell) &= \sum_{\ell}^{*} \frac{M_d \ell}{\tilde{N}} \max_{a\bmod M_d \ell} \bigg| \sum_{\substack{z<n\leq w\\n\equiv a \bmod M_d \ell}}1 - \frac{\tilde{N}}{M_d\ell} \bigg|  \\
    &\leq \sum_{\ell}^{*} \frac{M_d \ell}{\tilde{N}} \leq \frac{R^2 M_d}{\tilde{N}} \leq \frac{R^2 M_d}{N^{1-c_1}}. 
\end{split}
\end{CAlign}
We will see that $\mathcal{E}^{(d)}_{carry}(1,R)$ can be bounded by $\mathcal{E}^{(d)}(M_d, R)$. For convenience, set $K_0(d) = \{1,\ldots, K_0\}$.
Since $\gcd(d_0, \ell) =1$ for every sieve modulus $\ell$, multiplication by $d_0$ permutes the residue classes modulo $\ell$. Therefore, we have for $0\leq j \leq rm$, $\eta_{K_j(d)}(\ell) = \eta_{d_0 K_j(d)}(\ell)$.
Using $\eta_h^{(d)}(\ell) \leq F_h^{(d)}(\ell)$ gives the desired inequality. Here for any finite nonempty set $U\subseteq\Z$, we use the notation
\[
    \eta_U(\ell)
    :=
    \frac{\ell}{|U|}
    \max_{a\bmod\ell}
    \bigg|
        \#\{u\in U:u\equiv a\bmod\ell\}
        -\frac{|U|}{\ell}
    \bigg|.
\]
We see that $\eta_j(\ell)=\eta_{U_j}(\ell)$ in our earlier notation. 

Next we consider $\mathcal{E}^{(d)}_1(M_d,R)$. First, we note that $H_1(b_1) = \frac{K_0}{M_d} + O(1)$ as $\gcd(d_0, M_d) = 1$. Moreover, $C_1(b_1, a_1, \ell) = \frac{K_0}{\ell M_d} + O(1)$ as $d_0, M_d$ and $\ell$ are pairwise coprime and using the Chinese Remainder Theorem. Therefore, we have
\begin{CAlign} \label{E_1_Md_R}
\begin{split}
    \mathcal{E}^{(d)}_1(M_d, R) = \sum_{\ell}^{*} F_1^{(d)}(\ell) &= \sum_{\ell}^{*} \frac{\ell}{K_0} \sum_{b_1 \bmod M_d} \max_{a_1 \bmod \ell} \Big| C_1(b_1, a_1, \ell) - \frac{H_1(b_1)}{\ell} \Big| \\
    &\ll \sum_{\ell}^{*} \frac{\ell}{K_0} M_d \ll \frac{R^2 M_d}{K_0}.
\end{split}
\end{CAlign}

The remaining distribution estimates are split into three parts depending on the index $1 \le j \le rm$. We now briefly emphasize the difference between these three parts.
 
For the first portion of indices $j \le j_0$ we have $q_i^{\lambda_{i,t}} > Nq_i^{-10r\rho_i}$. Here the parameter $B_{i,t}$ is relatively small and we use averaging over $d$ to control the size and distribution of $K_j(d)$. This regime will not be present in the proof of the second part of Proposition~\ref{prop_main}, when $D \le y$.

For the second portion, where $j_0 < j \le r(m-1)$ (thus, all remaining $t$ except $t = m$), the parameter $B_{i,t}$ is relatively large, and we use the fact that $[1, B_{i,t}]$ contains the full period modulo relevant powers of $q_i$ arising from the restrictions modulo $M_d$, modulo $q_i^{\lambda_{i,t}}$ (from the definition of $K_j (d)$-set), and modulo $\ell$.

The final $r$ indices $r(m-1)<j\leq rm$, corresponding to $t=m$, will be treated separately. In this case, the condition
in the definition of $K_j(d)$ restricts the possible residue classes $b\bmod M_d$
of $d_0k_j$: only those satisfying $Q_d b\bmod q_i^{\rho_i}<q_i^{\rho_i-\sigma_i}$ can occur.

For $j = i + r(t-1)$, the corresponding residue counts are
\begin{align*}
    C_{2j}^{(d)}(b_j, a_j, \ell) = C_{2j+1}^{(d)}(b_j, a_j, \ell) &= \#\big\{ k_j\in K_j(d): d_0 k_j \equiv b_j \bmod M_d, d_0 k_j \equiv a_j \bmod \ell \big\} \\
    &= \# \big\{ k_j\in K_j(d): d k_j \equiv Q_d b_j \bmod Q_{\rho}, d k_j \equiv Q_d a_j \bmod \ell \big\}.
\end{align*}
We will split the sum over $d$ depending on $\gcd(d, Q_{\rho}) = Q_d$.

\vspace{2ex}

\textit{Case 1: $t < m$ and $q_i^{\lambda_{i,t}} > N q_i^{-10r\rho_i}$.} This only takes place when $D$ is large, as
    \[
        N q_i^{-10r\rho_i} < q_i^{\lambda_{i,t}} \le q_i^{\lambda_i} \ll Dq_i^{(10r + 1) \rho_i},
    \] and hence
    \[
        D \gg Nq_i^{-(20r+1)\rho_i} \gg N^{1 - 1/2000}.
    \]
    Therefore, in this case, $q_i^{\lambda_{i,t}}$ is large in comparison with $B_{i,t}$ and $Q_{\rho}$. 
\begin{lemma}\label{lem_distribution_Kj1}
    Let $j = i+r (t-1)$ and suppose that $q_i^{\lambda_{i,t}}> N q_i^{-10r \rho_i}$.
    Let $Q_0 \mid Q_{\rho}$ with $\nu_p(Q_0) < \nu_p(Q_{\rho})$ for every $p \mid Q$ and put $M_0 = Q_{\rho}/Q_0$.
    
    Then, uniformly for $b_j \bmod M_0$ and $\ell \leq R$ with $\ell \mid P^{(Q)}(y)$, we have
    \begin{align*}
        \sum_{\substack{d\leq D\\ (d, Q_{\rho}) = Q_0}} 1_y^{(Q)}(d) \max_{a_j\bmod \ell} \bigg| C_{2j}^{(d)}(b_j, a_j, \ell)- \frac{B_{i,t}}{q_i^{\mu_i+\sigma_i}M_0 \ell} \bigg| \ll \frac{D B_{i,t}}{q_i^{\mu_i+\sigma_i} M_0} \frac{\ell \mathfrak{S}}{N^{1/1000}}. 
    \end{align*}
    The implied constant only depends on the bases $q_i$, $r$ and $m$.
\end{lemma}
\begin{proof}
    We recall that $K_j(d):=\{k\leq B_{i,t}:
        \delta_{\ell,i}(dk)=0
        \ \text{for every }\
        \ell\in
        (\lambda_i-t\mu_i-\sigma_i,
        \lambda_i-(t-1)\mu_i]\}$.
    The main idea of our strategy is that the behavior of $d k_j \bmod Q_{\rho}$ and the digits of $d k_j$ at positions $(\lambda_{i,t}-\mu_i-\sigma_i, \lambda_{i,t}]$ should not influence each other.
      We write $d = d_2 Q_{\rho} \ell + d_1$ with $0\leq d_1 < Q_{\rho}\ell$ and $d_2\geq 0$, and for given $d_1$ we use the notation $D_0 := \frac{D-d_1}{Q_{\rho}\ell}$.

We will first replace the first condition
	\[
		\Big\{ \frac{d k_j}{q_i^{\lambda_{i,t}}} \Big\} < \frac{1}{q_i^{\mu_i + \sigma_i}} \qquad \text{by} \qquad \Big\{ \frac{d_2 Q_{\rho} \ell k_j}{q_i^{\lambda_{i,t}}} \Big\} < \frac{1}{q_i^{\mu_i + \sigma_i}}
	\] \textit{for most} $k_j$ since $d$ is close to $d_2 Q_{\rho} \ell$. The exceptional set can be bounded by the error
	\begin{multline*}
		R_{j,1}(Q_0, \ell) := \sum_{\substack{d_1 \bmod Q_{\rho}\ell \\ (d_1,Q_{\rho}) = Q_0}} \sum_{0 \le d_2 \le D_0} 1_y^{(Q)}(d) 
		\sum_{k_j \le B_{i,t}} \mathbbm{1} \Big(\frac{1}{q_i^{\mu_i + \sigma_i}} - \frac{Q_{\rho} \ell B_{i,t}}{q_i^{\lambda_{i,t}}}  \leq  \Big\{ \frac{d_2 Q_{\rho}\ell k_j}{q_i^{\lambda_{i,t}}} \Big\} < \frac{1}{q_i^{\mu_i + \sigma_i}}  \Big) \\ +
        \sum_{\substack{d_1 \bmod Q_{\rho}\ell \\ (d_1,Q_{\rho}) = Q_0}} \sum_{0 \le d_2 \le D_0} 1_y^{(Q)}(d) 
		\sum_{k_j \le B_{i,t}} \mathbbm{1} \Big(1 - \frac{Q_{\rho} \ell B_{i,t}}{q_i^{\lambda_{i,t}}}  \leq \Big\{ \frac{d_2 Q_{\rho}\ell k_j}{q_i^{\lambda_{i,t}}} \Big\} < 1  \Big).
	\end{multline*}
    Let $\mathbbm{I}$ denote the union of the two intervals from the last condition. Applying the Erd\"os-Tur\'an inequality individually to both intervals with $H = H_j \asymp DN$ followed by Lemmas~\ref{mean-expsum} and~\ref{gcd_sum}, we get (note that $\gcd(\ell,Q) = \gcd(\ell, q_i) = 1$)
    \begin{multline*} 
        \sum_{0\le d_2\leq D/(Q_\rho \ell)}
    \sum_{k_j \leq B_{i,t}}
    \Id_{
        \big\{
            \frac{d_2 Q_\rho \ell k_j}{q_i^{\lambda_{i,t}}}
        \big\}
        \in \mathbbm{I}
    } \\ \ll
   \frac{DB_{i,t}}{Q_\rho \ell} |\mathbbm{I}|
    +
    \frac{DB_{i,t}}{Q_\rho \ell H_j}
    +
    \sum_{d_2 \le D / (Q_{\rho} \ell)} \sum_{h_j \le H_j} \frac{1}{h_j} \Big| \sum_{k_j \le B_{i,t}} \e\Big( h_j \frac{d_2 Q_{\rho} \ell k_j}{q_i^{\lambda_{i,t}}} \Big) \Big| \\ \ll
    \frac{DB_{i,t}}{Q_\rho \ell} |\mathbbm{I}|
    +
    \frac{DB_{i,t}}{Q_\rho H_j \ell} + \sum_{h_j \le H_j} \frac{1}{h_j} \bigg( \frac{DB_{i,t} \gcd(h_j Q_{\rho}, q_i^{\lambda_{i,t}})}{Q_{\rho} \ell q_i^{\lambda_{i,t}}} + \frac{D}{Q_{\rho} \ell} + B_{i,t} + \frac{q_i^{\lambda_{i,t}}}{\gcd(h_j Q_{\rho}, q_i^{\lambda_{i,t}})} \bigg) \log q_i^{\lambda_{i,t}} \\ \ll
    \frac{DB_{i,t}^2}{q_i^{\lambda_{i,t}}} + \frac{B_{i,t}}{Q_{\rho} \ell N} + \Big( \frac{DB_{i,t} q_i^{\rho_i}}{Q_{\rho} \ell q_i^{\lambda_{i,t}}} + \frac{D}{Q_{\rho} \ell} + B_{i,t} + q_i^{\lambda_{i,t}} \Big) (\log DN)^{O(1)},
    \end{multline*} 
    which implies (after summing over $d_1$)
    \begin{multline*}
        R_{j,1} \ll \frac{D B_{i,t}}{q_i^{\mu_i+\sigma_i} M_0} \Bigg(\frac{B_{i,t} q_i^{\mu_i+\sigma_i} Q_{\rho} M_0 \ell}{q_i^{\lambda_{i,t}}} + \frac{q_i^{\mu_i+\sigma_i} M_0}{DN} + \frac{q_i^{\mu_i+\sigma_i} q_i^{\rho_i}M_0}{q_i^{\lambda_{i,t}}} + \frac{q_i^{\mu_i+\sigma_i} M_0}{B_{i,t}} \\ +
            \frac{q_i^{\mu_i+\sigma_i} Q_{\rho} M_0\ell}{D} + \frac{q_i^{\mu_i+\sigma_i}q_i^{\lambda_{i,t}}Q_{\rho} M_0 \ell}{DB_{i,t}}\Bigg) (\log DN)^{O(1)}.
    \end{multline*}
    By our choice of the parameters this gives
    \[
        R_{j,1} \ll D \cdot \frac{B_{i,t}}{q_i^{\mu_i+\sigma_i} M_0} \cdot \frac{\ell \mathfrak{S}}{N^{1/1000}}.
    \]
    Next we consider the congruence conditions.
    Since $d \equiv d_1 \bmod \ell \cdot Q_{\rho}$, we see that $d k_j \equiv Q_0 b_j \bmod Q_{\rho}$ iff $\frac{d_1}{Q_0} k_j \equiv b_j \bmod M_0$,
      and $dk_j \equiv Q_0 a_j \bmod \ell$ iff $d_1 k_j \equiv Q_0 a_j \bmod \ell$.
      Hence, for given $d_1$ we have a unique $s_j\in \{1,\ldots, M_0 \ell\}$ such that $k_j$ has to be of the form $k_j = r_j M_0 \ell + s_j$ to satisfy the congruence conditions.
      Here we need to sum $r_j$ over $\cb{0,\ldots, L-1}$ where $L = \frac{B_{i,t}}{M_0 \ell} + O(1)$. 
      As $B_{i,t}\geq M_0\ell$, we can replace $L$ by $O(\frac{B_{i,t}}{M_0 \ell})$ in the following upper bounds. Replacing the Erd\"os-Tur\'an main term $\delta_i L$ by $\frac{B_{i,t}}{q_i^{\mu_i+\sigma_i} M_0 \ell}$ costs $O(1)$ for each $d$.

    Hence, we consider for fixed $d_1$ the remaining main term:
	\begin{equation} 
		R_{j,2}' :=\sum_{0 \le d_2 \le D_0} 1_y^{(Q)}(d) \bigg| \sum_{0\leq r_j < L}
        \Id \bigg(  \Big\{ \frac{d_2 Q_{\rho} M_0 \ell^2 r_j + d_2 Q_{\rho} \ell s_j}{q_i^{\lambda_{i,t}}} \Big\} < \frac{1}{q_i^{\mu_i + \sigma_i}}  \bigg) -\frac{B_{i,t}}{q_i^{\mu_i+\sigma_i} M_0 \ell} \bigg| + 1.
	\end{equation} 
    Thus, we have separated the contribution of $d_1$ and $d_2$. We note that $L$ may take two different values $(\floor{\frac{B_{i,t}}{M_0\ell}}$ or $\floor{\frac{B_{i,t}}{M_0\ell}}+1$) depending on $a_j$ and $d$. 
    We can simply sum the two corresponding estimates for the two choices of $L$. This gives a bound independent of~$a_j$. 
    Therefore, by Erd\"os-Tur\'an (after dropping $1_y^{(Q)}(d)$) this can be bounded from above by
	\[
		R_{j,2}'\ll \sum_{0 \le d_2 \le D_0} \bigg( 1+ \frac{B_{i,t}}{H_j \ell M_0} + 
		  \sum_{h_j < H_j} \frac{1}{h_j} \bigg| \sum_{0\leq r_j <L} e\Big( h_j \frac{d_2 Q_{\rho} M_0 \ell^2 r_j}{q_i^{\lambda_{i,t}}}  \Big)  \bigg| \bigg).
	\]
    We first separate $d_2 = 0$. Its total contribution (after summing over $d_1$) is $O(Q_{\rho} B_{i,t}/M_0)$.
    For the remaining sum over $d_2 \geq 1$, we apply Lemma~\ref{mean-expsum} separately for the two possible lengths $L$ and obtain the upper bound
    \[
		\frac{D_0 B_{i,t}}{H_j\ell M_0} + \sum_{h_j \le H_j} \frac{1}{h_j}   \bigg( \frac{D_0 B_{i,t} \cdot \gcd(q_i^{\lambda_{i,t}}, h_j \ell^2 Q_{\rho}^2 / Q_0)}{\ell M_0 q_i^{\lambda_{i,t}}} + 
        D_0 + \frac{B_{i,t}}{\ell M_0} + \frac{q_i^{\lambda_{i,t}}}{\gcd(q_i^{\lambda_{i,t}}, h_j \ell^2 Q_{\rho}^2 / Q_0)} \bigg) \log q_i^{\lambda_{i,t}}. 
	\] 
    Then, using $\gcd(q_i^{\lambda_{i,t}}, h_j \ell^2 Q_{\rho}^2 / Q_0) \le q_i^{2\rho_i} \gcd(q_i^{\lambda_{i,t}}, h_j)$ and Lemma~\ref{gcd_sum}, we get the upper bound
    \[
        \ll \frac{D_0 B_{i,t}}{H_j\ell M_0} + \bigg( \frac{D_0 B_{i,t} q_i^{2\rho_i}}{\ell M_0 q_i^{\lambda_{i,t}}} + D_0 + \frac{B_{i,t}}{\ell M_0} + q_i^{\lambda_{i,t}} \bigg) \log H_j \big( \log q_i^{\lambda_{i,t}}\big)^{\omega(q_i)+1}.
    \]
    Taking $H_j = D$ and summing over $d_1$ gives (together with the contribution from $d_2 = 0$ and the two different values of $L$) 
    \begin{multline*} \label{R_j_2}
    R_{j,2} := \sum_{\substack{0\leq d_1<Q_\rho\ell\\
                    (d_1,Q_\rho)=Q_0\\
                    (d_1,\ell)=1}}
            R_{j,2}'(d_1) \\ \ll
         \frac{D B_{i,t}}{q_i^{\mu_i+\sigma_i} M_0} \rb{\frac{q_i^{\mu_i+\sigma_i}}{D \ell} + \frac{q_i^{2\rho_i} q_i^{\mu_i+\sigma_i}}{\ell q_i^{\lambda_{i,t}}} + \frac{q_i^{\mu_i+\sigma_i} M_0}{B_{i,t}} + \frac{q_i^{\mu_i+\sigma_i} Q_{\rho}}{D} + \frac{q_i^{\lambda_{i,t}} q_i^{\mu_i+\sigma_i} Q_{\rho} M_0 \ell}{D B_{i,t}}} (\log DN)^{\omega(q_i)+2}.
    \end{multline*}
    Using again our choice of parameters, we find
    \begin{align*}
        R_{j,2} \ll \frac{D B_{i,t}}{q_i^{\mu_i+\sigma_i} M_0} \frac{\mathfrak{S}\ell}{N^{1/1000}}.
    \end{align*}
    Combining the estimates for $R_{j,1}$ and $R_{j,2}$ finishes the proof.
\end{proof}

Next we will use this lemma to obtain an upper bound for
\[
    \sum_{\substack{d\leq D\\(d, Q_{\rho}) = Q_0}} 1_y^{(Q)}(d) \mathcal{E}_{2j}^{(d)}(M_0, R) = \sum_{\substack{d\leq D\\(d, Q_{\rho}) = Q_0}} 1_y^{(Q)}(d) \mathcal{E}_{2j+1}^{(d)}(M_0, R).
\]
Applying Lemma~\ref{lem_distribution_Kj1} with $\ell = 1$ and summing over $b_j \bmod M_0$ we obtain
\[
    \sum_{\substack{d\leq D\\(d, Q_{\rho}) = Q_0}} 1_y^{(Q)}(d) \sum_{b_j\bmod M_0} \bigg| H_{2j}^{(d)}(b_j) - \frac{B_{i,t}}{q_i^{\mu_i+\sigma_i} M_0} \bigg| \ll D \frac{B_{i,t}}{q_i^{\mu_i+\sigma_i}} \frac{\mathfrak{S}}{N^{1/1000}}.
\] 
Since $\sum_{b_j \bmod M_0} H_{2j}^{(d)}(b_j) = \# K_j(d)$, we find using the triangle inequality
\[
    \sum_{\substack{d\leq D\\(d, Q_{\rho}) = Q_0}} 1_y^{(Q)}(d) \Big| \# K_j(d) - \frac{B_{i,t}}{q_i^{\mu_i+\sigma_i}} \Big| \ll D \frac{B_{i,t}}{q_i^{\mu_i+\sigma_i}} \frac{\mathfrak{S}}{N^{1/1000}}.
\]
We define
\[
    \mathcal{D}_j(Q_0) := \bigg\{ d\leq D: 1_y^{(Q)}(d) = 1, \gcd(d, Q_{\rho}) = Q_0, \Big| \# K_j(d) - \frac{B_{i,t}}{q_i^{\mu_i+\sigma_i}} \Big| \geq \frac{1}{2} \cdot  \frac{B_{i,t}}{q_i^{\mu_i+\sigma_i}} \bigg\}.
\]
Chebyshev's inequality shows $\# \mathcal{D}_j(Q_0) \ll D \cdot \frac{\mathfrak{S}}{N^{1/1000}}$. We also note that this is the only range of $j$ where we can potentially have $K_j (d) = \emptyset$. In that case, as we have already mentioned earlier, we do not apply Lemma~\ref{le_vdc_matrix}(ii), but instead directly use the bound
\[
    \sum_{\substack{d \le D \\ (d, Q_{\rho})=Q_0 \\ K_j (d) = \emptyset}} 1_y^{(Q)}(d) \ll \# \mathcal{D}_j (Q_0).  
\] Its contribution to the bound for $S_0^P$ is thus
\begin{CAlign} \label{former_R_j_ex}
    \ll \Big( \frac{DN}{\log y} \Big)^{P-1} \cdot DN \cdot \frac{\mathfrak{S}}{N^{1/1000}}.
\end{CAlign}

Next, we use
\[
    E_{2j}^{(d)}(b_j, \ell) \leq \max_{a_j \bmod \ell} \bigg| C_{2j}^{(d)}(b_j, a_j, \ell) - \frac{B_{i,t}}{q_i^{\mu_i+\sigma_i} M_0 \ell} \bigg| + \frac{\big| H_{2j}^{(d)}(b_j) - \frac{B_{i,t}}{q_i^{\mu_i+\sigma_i}M_0}\big|}{\ell}.
\]
We apply Lemma~\ref{lem_distribution_Kj1} to find
\[
    \sum_{\substack{d\leq D\\ (d, Q_{\rho}) = Q_0\\d\notin \mathcal{D}_j(Q_0)}}1_y^{(Q)}(d) F_{2j}^{(d)}(\ell) \leq \frac{2\ell q_i^{\mu_i+\sigma_i}}{B_{i,t}} \sum_{\substack{d\leq D\\ (d, Q_{\rho}) = Q_0}} 1_y^{(Q)}(d) \sum_{b_j\bmod M_0} E_{2j}^{(d)}(b_j, \ell)
    \ll D \ell^2 \frac{\mathfrak{S}}{N^{1/1000}}.
\]
Summing over $\ell$ gives the upper bound $D R^3 \mathfrak{S} N^{-1/1000}$.

For $d\in \mathcal{D}_j(Q_0)$ we use the trivial bound $F_{2j}^{(d)}(\ell) \leq \ell$ and obtain the corresponding upper bound of $DR^2 \mathfrak{S} N^{-1/1000}$.
Therefore, we have in total
\begin{CAlign} \label{case_1_in_total}
    \sum_{\substack{d\leq D\\(d, Q_{\rho}) = Q_0}} 1_y^{(Q)}(d) \cdot \mathcal{E}_{2j}^{(d)}(M_0, R) \ll D R^3 \frac{\mathfrak{S}}{N^{1/1000}}.
\end{CAlign}

\vspace{2ex}

We state one general lemma which will then be used in the next two cases.
\begin{lemma}\label{lem_count_Kj}
    Let $q\geq 2$, $\lambda, \mu, \sigma$ be non-negative integers with $\lambda \geq \mu + \sigma$, and let $d,M\in \Z_{\geq 1}$ and $B \in \R_{\geq 1}$.
    Put
    \begin{align*}
        K &= \{1\leq k\leq B: (dk \bmod q^{\lambda}) < q^{\lambda-\mu-\sigma}\}, \qquad g := \gcd(d,q^{\lambda}),
    \end{align*}
    and for $b\bmod M$, define
    \begin{align*}
        A(b) &:= \# \cb{y\in \Z: 0\leq y < q^{\lambda-\mu-\sigma}, \, y \equiv db \bmod \gcd(dM, q^{\lambda})}.
    \end{align*}
    Then, for every $\ell\geq 1$ with $\gcd(\ell, Mq) = 1$, uniformly for $b \bmod M$ and $a\bmod \ell$, we have
    \begin{align*}
        \#\cb{k \in K: k\equiv b \bmod M, \, k \equiv a \bmod \ell} = \frac{B \gcd(dM, q^{\lambda})}{\ell M q^{\lambda}}\cdot A(b) + O(A(b)).
    \end{align*}
    Here the implied constant is absolute.
\end{lemma} 
\begin{proof}
    We write the restrictions for $k$ as follows
    \begin{align*}
        dk &\equiv y \bmod q^{\lambda} \qquad \text{with} \quad 0\leq y < q^{\lambda-\mu-\sigma}, \\
        k&\equiv b \bmod M \qquad \Longleftrightarrow \qquad dk \equiv db \bmod dM, \\
        k&\equiv a \bmod \ell \qquad \Longleftrightarrow \qquad dk \equiv da \bmod d\ell.
    \end{align*}
    For each such $y$ we have a unique solution for $k$ modulo $\lcm(q^{\lambda}/g, M, \ell)$ if and only if (see Lemma~\ref{le_CRT})
    \begin{align*}
        y &\equiv db \bmod \gcd(dM, q^{\lambda})\\
        y &\equiv da \bmod \gcd(d\ell, q^{\lambda}) \qquad \Longleftrightarrow \qquad y \equiv 0 \bmod g. \\
        da &\equiv db \bmod \gcd(dM, d\ell)
    \end{align*}
    We note that the third condition is always true as $\gcd(dM, d\ell) = d$. Furthermore, the first condition implies the second one as $g \mid \gcd(dM, q^{\lambda})$ and $g\mid d$. 
    Thus, we see that there are exactly $A(b)$ such values of $y$.
    For each such $y$ there is a unique residue class for $k$ modulo $$M_0 := \lcm\big(\frac{q^{\lambda}}{g}, M, \ell\big) = \ell \lcm\big(\frac{q^{\lambda}}{g}, M\big) = \ell \frac{q^{\lambda}/g M}{\gcd(q^{\lambda}/g, M)} = \frac{q^{\lambda} \ell M}{\gcd(q^{\lambda}, gM)} = \frac{q^{\lambda} \ell M}{\gcd(q^{\lambda}, dM)}.$$
    Each such class contains $\frac{B}{M_0} + O(1)$ integers in $[1,B]$, which proves the claim.
\end{proof}

\textit{Case 2: $t < m$ and $q_i^{\lambda_{i,t}} \le N q_i^{-10r\rho_i}$.} 
\begin{lemma}\label{lem_distribution_K_j2}
        Let $j = i + r(t-1)$ with $t<m$ and suppose that $q_i^{\lambda_{i,t}} \le N q_i^{-10r\rho_i}$.
        Let $Q_0\mid Q_{\rho}$ satisfy $\nu_p(Q_0)<\nu_p(Q_{\rho})$ for all $p\mid Q$ and put $M_0 = Q_{\rho}/Q_0$.
        Then uniformly for $d\leq D$ with $1_y^{(Q)}(d) = 1$ and $\gcd(d, Q_{\rho}) = Q_0$,  $\ell \mid P^{(Q)}(y), \ell \leq R$, and $b_j \bmod M_0$ we have
        \[
            \max_{a_j\bmod \ell} \bigg| C_{2j}^{(d)}(b_j, a_j, \ell) - \frac{B_{i,t}}{q_i^{\mu_i+\sigma_i} M_0 \ell} \bigg|
            \ll \frac{B_{i,t}}{q_i^{\mu_i+\sigma_i} M_0 \ell} \cdot \frac{\ell}{N^{1/10000}}.
        \]
        The implied constant only depends on the fixed bases $q_i$, $r$, and $m$.
    \end{lemma}
    
    \begin{proof}
    We write $d = d_0 \cdot Q_0$ with $\gcd(d_0, M_0) = 1$ and $\gcd(d, \ell) = 1$.
    We count solutions to the following three congruence conditions
    \begin{align*}
        d k_j &\equiv y_0 \bmod q_i^{\lambda_{i,t}} \qquad \text{with} \quad  0\leq y_0 < q_i^{\lambda_{i,t}-\mu_i-\sigma_i}, \\
        d k_j &\equiv Q_0 \cdot b_j \bmod Q_{\rho} \qquad \Longleftrightarrow \qquad k_j \equiv d_0^{-1} b_j \bmod M_0, \\
        d k_j &\equiv Q_0 \cdot a_j \bmod \ell \qquad \Longleftrightarrow \qquad k_j \equiv d_0^{-1} a_j \bmod \ell.
    \end{align*} 
    Thus, we are in a situation where we can apply Lemma~\ref{lem_count_Kj} with $q = q_i, \lambda = \lambda_{i,t}, \mu = \mu_i, \sigma = \sigma_i, M = M_0$ and $B = B_{i,t}$.
    We note that by our assumptions we have $\gcd(d_0, Q_{\rho}) = 1$. 
    Moreover, since $dM_0 = d_0 Q_{\rho}$ we have $\gcd(dM_0, q_i^{\lambda_{i,t}}) = q_i^{\rho_i}$ and  $\lambda_{i,t}-\mu_i-\sigma_i = \rho_i + (m-t) \mu_i-\sigma_i\geq \rho_i$ (as $t<m$ and $\mu_i \geq \sigma_i$) so that we have exactly
    \begin{align*}
        A(b) = q_i^{\lambda_{i,t}-\mu_i-\sigma_i-\rho_i},
    \end{align*}
    for all $b$. Therefore, we get
    \[
        C_{2j}^{(d)}(b_j, a_j, \ell) 
        = \frac{B_{i,t} q_i^{\rho_i}}{\ell M_0 q_i^{\lambda_{i,t}}} q_i^{\lambda_{i,t} - \mu_i -\sigma_i-\rho_i} + O\Big( q_i^{\lambda_{i,t}-\mu_i-\sigma_i-\rho_i} \Big) = \frac{B_{i,t}}{\ell M_0 q_i^{\mu_i+\sigma_i}} + O\rb{q_i^{\lambda_{i,t}-\mu_i-\sigma_i-\rho_i}}.
    \]
    We find by our parameter choices
    \[
        \frac{M_0 q_i^{\lambda_{i,t}-\rho_i}}{B_{i,t}} \ll M_0 q_i^{-10r\rho_i} \leq Q_{\rho} q_i^{-10r\rho_i} \ll N^{-1/10000},
    \] which finishes the proof.
    \end{proof}

\vspace{2ex}
   
\textit{Case 3: $t = m$.}
\begin{lemma}\label{le_distribution_K_j3}
    Let $j = i + r(t-1)$ with $t=m$.
        Let $Q_0\mid Q_{\rho}$ satisfy $\nu_p(Q_0)<\nu_p(Q_{\rho})$ for all $p\mid Q$ and put $M_0 = Q_{\rho}/Q_0$. Then uniformly for $d\leq D$ with $1_y^{(Q)}(d) = 1$ and $\gcd(d, Q_{\rho}) = Q_0$,  $\ell \mid P^{(Q)}(y), \ell \leq R$, and $b_j \bmod M_0$ with $(Q_0 b_j \bmod q_i^{\rho_i})<q_i^{\rho_i-\sigma_i}$ we have
        \begin{align*}
            \max_{a_j\bmod \ell} \Big| C_{2j}^{(d)}(b_j, a_j, \ell) - \frac{B_{i,t}}{q_i^{\mu_i} M_0 \ell} \Big|
            &\ll \frac{B_{i,t}}{q_i^{\mu_i} M_0 \ell} \cdot \frac{\ell}{N^{1/10000}}.
        \end{align*}
        The implied constant only depends on the fixed bases $q_i$, $r$ and $m$. For $b_j$ with $(Q_0 b_j \bmod q_i^{\rho_i})\geq q_i^{\rho_i-\sigma_i}$ we have $C_{2j}^{(d)}(b_j, a_j, \ell) = 0$.
    \end{lemma}
    
    \begin{proof}
    As in the preceding case (Lemma~\ref{lem_distribution_K_j2}), we write $d=d_0Q_0$ and apply Lemma~\ref{lem_count_Kj} with $q=q_i$, $\lambda=\rho_i+\mu_i$, $\mu=\mu_i$, $\sigma=\sigma_i$, $M=M_0$, and $B=B_{i,m}$, after relabeling the residues modulo $M_0$ and $\ell$ by multiplication with $d_0^{-1}$ (e.g. $b \equiv d_0^{-1} b_j \bmod M_0$).
    Again, we have $\gcd(dM_0,q_i^{\rho_i+\mu_i})=q_i^{\rho_i}$.
    Hence, for $b\equiv d_0^{-1}b_j\bmod M_0$, the quantity $A(b)$ counts the solutions to
    \begin{align*}
        y_0 \equiv d b \equiv Q_0 b_j\bmod q_i^{\rho_i}, \qquad 0\leq y_0<q_i^{\rho_i-\sigma_i}.
    \end{align*}
    By the assumption on $b_j$, there is exactly one such value.
    Lemma~\ref{lem_count_Kj} therefore gives
    \begin{align*}
        C_{2j}^{(d)}(b_j,a_j,\ell) &= \frac{B_{i,m}}{\ell M_0q_i^{\mu_i}}+O(1).
    \end{align*}
    As $B_{i,t} = \lfloor N q_i^{-\rho_i} \rfloor$, our parameter choices ensure 
    \begin{align*}
        \frac{M_0 q_i^{\mu_i}}{B_{i,t}} \ll \frac{Q_{\rho} q_i^{\mu_i+\rho_i}}{N}\ll N^{-1/10000}.
    \end{align*}
    Thus, the error term $O(1)$ has the required size.
    If $b_j$ does not satisfy the admissibility condition, then $A(b)=0$ and the count vanishes.
    \end{proof}

We will now apply Lemma~\ref{lem_distribution_K_j2} and Lemma~\ref{le_distribution_K_j3} to estimate the corresponding distribution errors. 
Comparing again the estimates for general $\ell$ and $\ell = 1$, we get
\[
    E_{2j}^{(d)} (b_j, \ell) = \max_{a_j\bmod \ell} \bigg| C_{2j}^{(d)}(b_j, a_j, \ell) - \frac{H_{2j}^{(d)}(b_j)}{\ell} \bigg| \ll \frac{H_{2j}^{(d)}(b_j)}{N^{1/10000}}.
\]
In the case $t = m$ this also holds for the inadmissible values of $b_j$ as in this case $C_{2j}^{(d)}(b_j, a_j, \ell) = H_{2j}^{(d)}(b_j) = 0$.
Using $\sum_{b_j\mod M_0} H_{2j}^{(d)}(b_j) = \# K_j(d)$, we conclude that
\[
    F_{2j}^{(d)}(\ell) = \frac{\ell}{\# K_j(d)} \sum_{b_j \bmod M_0} E_{2j}^{(d)}(b_j, \ell) \ll \frac{\ell}{N^{1/10000}}.
\]

Consequently, we have uniformly for all admissible $d$,
\begin{CAlign} \label{cases_2_3_total}
    \mathcal{E}_{2j}^{(d)}(M_0, R)\ll \frac{R^2}{N^{1/10000}}.
\end{CAlign}

\subsection{Discrepancy estimate}
\label{subsec_de}
It remains to estimate the rotation discrepancy occurring in the carry propagation error.
We recall that we are interested in estimating
\[
    \frac{\log y}{D} \sum_{d\leq D} 1_y^{(Q)}(d) D_{\mathcal{N}}^{(1,R)} \Big( \frac{d}{q_i^{\lambda_{i,t}}};q_i^{-\mu_i-\sigma_i} \Big) = \sum_{\ell}^{*} \frac{\log y}{D} \sum_{d\leq D} 1_y^{(Q)}(d) \max_{c\bmod \ell} D_{[N]_{c, \ell}} \Big( \frac{d}{q_i^{\lambda_{i,t}}};q_i^{-\mu_i-\sigma_i} \Big).
\]
Assume that $R\leq \frac{N}{2}$, and fix a sieve modulus $\ell$.
Each residue class modulo $\ell$ contains either $\floor{\frac{N}{\ell}}$ or $\floor{\frac{N}{\ell}}+1$ elements.
After removing the initial translation, we obtain
\[
    \max_{c\bmod \ell} D_{[N]_{c,\ell}} \Big( \frac{d}{q_i^{\lambda_{i,t}}};q_i^{-\mu_i-\sigma_i} \Big) \ll \sum_{L \in \{\floor{N/\ell}, \floor{N/\ell} + 1\}} D_{L} \Big( \frac{d\ell}{q_i^{\lambda_{i,t}}} \Big).
\]
In both cases we have $L \asymp \frac{N}{\ell}$, and they will be treated simultaneously.

We distinguish two possible ranges. For $D\geq N^{1/15}$ we use the averaging over $d$. Dropping the weight $1_y^{(Q)}(d)$ and applying the first estimate
of Lemma~\ref{mean-discr} with modulus $q_i^{\lambda_{i,t}}$ and
length $L$, we obtain, for each of the two possible values of $L$,
\begin{multline*}
    \frac{\log y}{D}
    \sum_{d\leq D}1_y^{(Q)}(d)
    D_L\Big(\frac{d\ell n}{q_i^{\lambda_{i,t}}}\Big)
    \ll
    \frac{\log y}{D}
    \Big(\frac{D}{q_i^{\lambda_{i,t}}}+1\Big)
    \Big(1+\frac{q_i^{\lambda_{i,t}}}{L}\Big)
    (\log q_i^{\lambda_{i,t}})^{2+\omega(q_i)} \\ \ll
    \Big( \frac{1}{q_i^{\lambda_{i,t}}} + \frac{\ell}{N} + \frac{1}{D} + \frac{\ell q_i^{\lambda_{i,t}}}{ND} \Big) (\log N)^{O(1)}
\end{multline*}
since $\gcd(\ell,q_i^{\lambda_{i,t}})=1$.

Summing over $\ell$ gives
\begin{equation} \label{eq_disc_1}
    \frac{\log y}{D} \sum_{d\leq D} 1_y^{(Q)}(d) D_{\mathcal{N}}^{(1,R)} \Big( \frac{d}{q_i^{\lambda_{i,t}}};q_i^{-\mu_i-\sigma_i} \Big) \ll \Big( \frac{R}{q_i^{\lambda_{i,t}}} + \frac{R^2}{N} + \frac{R}{D} + \frac{R^2 q_i^{\lambda_{i,t}}}{ND} \Big) (\log N)^{O(1)}.
\end{equation}

For $D\leq N^{1/15}$, we use the pointwise bound supplied by Lemma~\ref{le_discrepancy_3} (with $d\ell$ instead of $d$) to find
\[
    D_L \Big( \frac{(d\ell) n}{q_i^{\lambda_{i,t}}} \Big) \ll \frac{\gcd(d\ell, q_i^{\lambda_{i,t}})}{q_i^{\lambda_{i,t}}} + \frac{q_i^{\lambda_{i,t}}}{\gcd(d\ell, q_i^{\lambda_{i,t}}) L} = \frac{\gcd(d, q_i^{\lambda_{i,t}})}{q_i^{\lambda_{i,t}}} + \frac{q_i^{\lambda_{i,t}}}{\gcd(d, q_i^{\lambda_{i,t}}) L}.
\]
Using Lemma~\ref{gcd_sum} gives in this case
\begin{equation} \label{eq_disc_2}
    \frac{\log y}{D} \sum_{d\leq D} 1_y^{(Q)}(d) D_{\mathcal{N}}^{(1,R)} \Big( \frac{d}{q_i^{\lambda_{i,t}}};q_i^{-\mu_i-\sigma_i} \Big) \ll \Big( \frac{R}{q_i^{\lambda_{i,t}}} + \frac{q_i^{\lambda_{i,t}} R^2}{N}\Big) (\log N)^{O(1)}.
\end{equation}

Multiplying both estimates~\eqref{eq_disc_1} and~\eqref{eq_disc_2} with the number of intervals $O(q_i^{\mu_i+\sigma_i(1-\eta)})$ given in both cases following our parameter choice we obtain an upper bound of the form
\[
    R^2 \big( q_i^{-3\rho_i/4} + N^{-1/30} \big) (\log N)^{O(1)}.
\]
Thus, we get
\[
    \frac{(\log y)^{P_I+1}}{D} \sum_{d\leq D}1_y^{(Q)}(d) q_i^{\mu_i+\sigma_i(1-\eta)} D_{\mathcal{N}}^{(1,R)} \Big( \frac{d}{q_i^{\lambda_{i,t}}}; q_i^{-\mu_i-\sigma_i} \Big) \ll
    R^2 \Big( q_i^{-3\rho_i/4}+N^{-1/30} \Big) (\log N)^{O(1)}.
\]
Since $q_i^{\rho_i} \asymp N^{1/(50000r)}$, we can choose $R = N^{\vartheta}$ with $0<\theta < \frac{1}{400000r}$.
Then we have
\[
    R^2 \Big( q_i^{-3\rho_i/4}+N^{-1/30} \Big) (\log N)^{O(1)} \ll N^{-1/(200000r)}.
\]
Therefore, the discrepancy contribution to each $E_3(I)'$ is $O(N^{-1/(200000r)})$.
Next we collect all the terms contributing to $E_3'(I)$:
\[
    E_3'(I) \ll q_i^{-\eta\sigma_i} + \frac{(\log y)^{P_I+1}}{D} \sum_{d\leq D} 1_y^{(Q)}(d) \Big( q_i^{-\eta \sigma_i}\big( \mathcal{E}_{carry}^{(d)}(1,R) + \mathcal{E}_{\mathcal{N}}(1,R) \big) \Big) + N^{-1/(200000r)}.
\]
Using $\mathcal{E}_{carry}^{(d)}(1,R) \leq \mathcal{E}^{(d)}(M_d, R)$ and $\mathcal{E}_{\mathcal{N}}(1,R) \ll \frac{R^2}{N}$ we obtain
\[
    E_3'(I) \ll q_i^{-\eta\sigma_i} + (\log N)^{O(1)} \Big( \frac{R^2 Q_{\rho}}{K_0} + \frac{R^3 \mathfrak{S}}{N^{1/1000}} + \frac{R^2}{N^{1/10000}} \Big) + N^{-1/(200000r)} \ll q_i^{-\eta \sigma_i} + N^{-1/(200000r)}.
\]
Here we used the crude estimate $q_i^{-\eta\sigma_i} \leq 1$.
Summing over the truncation indices $I$ gives
\begin{CAlign} \label{E_3_total}
    E_3 = \sum_{I=1}^{rm} E_3'(I) \ll \mathfrak{S}^{-\eta} + N^{-1/(200000r)}.
\end{CAlign}

    \subsection{Main term.} 
    \label{subsec_mt}
    It remains to estimate the main term, involving the expression
    \[
        \sum_{b_1, \ldots, b_{2rm+1} \bmod M_d} \prod_{j=1}^{2rm+1} \frac{H_j^{(d)}(b_j)}{\# U_j^{(d)}} \Big| \E_{b_0\bmod M_d} F^{(d)}(b_0, \bf{b}) \Big|.
    \]

    Our first goal is to replace the weights $H_j^{(d)}(b_j)/ \# U_j^{(d)}$ by  $p_j(b_j) = \frac{1}{M_d}$ for those $j$ corresponding to the case $t<m$. When $t=m$, we set
    \[
        p_{2j}(b)=p_{2j+1}(b)
    :=
    \frac{
        \Id\big(
            Q_db\bmod q_i^{\rho_i}
            <q_i^{\rho_i-\sigma_i}
        \big)
    }{
        \displaystyle
        \sum_{c\bmod M_d}
        \Id\big(
            Q_dc\bmod q_i^{\rho_i}
            <q_i^{\rho_i-\sigma_i}
        \big)
    }.
    \] For the values of $Q_d$ preserved in the main term, our later restriction will ensure that
    $\gcd(Q_d,q_i^{\rho_i}) \mid q_i^{\rho_i-\sigma_i}$. 
    By the restriction on $d$ at the beginning of the proof and the bound $\sigma_i\leq\rho_i/4$, we have $\gcd(Q_d,q_i^{\rho_i})\mid q_i^{\rho_i-\sigma_i}$.
    Therefore, the denominator equals $\frac{M_d}{q_i^{\sigma_i}}$.
    Consequently, $p_{2j}(b)=p_{2j+1}(b)=\frac{q_i^{\sigma_i}}{M_d}$ on the admissible residues, and both functions vanish otherwise.
    Applying~Lemma~\ref{lem_replace_product}, we find
    \begin{align*}
        &\sum_{b_1, \ldots, b_{2rm+1} \bmod M_d} \bigg( \prod_{j=1}^{2rm+1} \frac{H_j^{(d)}(b_j)}{\# U_j^{(d)}} \Big| \E_{b_0\bmod M_d} F^{(d)}(b_0, \bm{b}) \Big| - \prod_{j=1}^{2rm+1} p_j(b_j) \Big| \E_{b_0\bmod M_d} F^{(d)}(b_0, \bf{b}) \Big| \bigg) \\
         &\qquad \leq \sum_{b_1, \ldots, b_{2rm+1}\bmod M_d}\sum_{i=1}^{2rm+1} \bigg| \frac{H_i^{(d)}(b_i)}{\# U_i^{(d)}} - p_i(b_i) \bigg| \prod_{j<i} \frac{H_j^{(d)}(b_j)}{\# U_j^{(d)}} \prod_{j>i} p_j(b_j) \\
        &\qquad = \sum_{i=1}^{2rm+1} \sum_{b_i \bmod M_d} \bigg| \frac{H_i^{(d)}(b_i)}{\# U_i^{(d)}} - p_i(b_i) \bigg| \cdot \prod_{j<i} \bigg( \sum_{b_j \bmod M_d} \frac{H_j^{(d)}(b_j)}{\# U_j^{(d)}} \bigg) \cdot \prod_{j>i} \bigg( \sum_{b_j \bmod M_d} p_j(b_j) \bigg) \\
        &\qquad = \sum_{i=1}^{2rm+1} \sum_{b_i\bmod M_d} \bigg| \frac{H_i^{(d)}(b_i)}{\# U_i^{(d)}} - p_i(b_i) \bigg|.
    \end{align*}

    Next, we estimate these differences in the same way as we estimated $\mathcal{E}_j^{(d)}$, but this time we apply the Lemmas~\ref{lem_distribution_Kj1}, \ref{lem_distribution_K_j2}, \ref{le_distribution_K_j3} with $\ell = 1$. 
    In the \textit{Case 1}, we use again the exceptional sets $\mathcal{D}_j(Q_0)$ and for those exceptional $d$ we use 
    \[
        \sum_{b_i\bmod M_d} \bigg| \frac{H_i^{(d)}(b_i)}{\# U_i^{(d)}} - p_i(b_i) \bigg| \leq \sum_{b_i\bmod M_d} \bigg( \frac{H_i^{(d)}(b_i)}{\# U_i^{(d)}} + p_i(b_i) \bigg) = 2.
    \]
    In the \textit{Case 2} and \textit{Case 3}, the corresponding differences are bounded by $O(N^{-1/10000})$, uniformly for all admissible $d$.
    Together with the estimate for $H^{(d)}_1$, this gives a normalized error bounded by
    \[
        \ll (\log N)^{O(1)} \Big( \frac{Q_{\rho}}{K_0} + \frac{\mathfrak{S}}{N^{1/1000}} + N^{-1/10000} \Big) \ll N^{-1/(200000r)}.
    \]

    Thus, the contribution of the main term reduces to
    \begin{multline*}
        \Big( \frac{D}{\log y} \Big)^{P-1} \sum_{d\leq D} 1_y^{(Q)}(d) \frac{N^P}{(\log y)^P} \max_{0\leq a < d} \sum_{b_1, \ldots, b_{2rm+1}\bmod M_d} \prod_{j=1}^{2rm+1} p_j(b_j) \Big| \E_{b_0\bmod M_d} F^{(d)} (b_0, \mathbf{b}, a) \Big| \\ +
        O\bigg( \Big( \frac{DN}{(\log y)^2} \Big)^P \cdot N^{-1/(200000r)} \bigg).
    \end{multline*}

    Here we will distinguish between small and large values of $Q_0$. Let $\beta = \beta(N) \ge 0$ be a function of $N$, which will be chosen depending on the Gowers norm bounds of the functions $f_i$.

    Assume first that $Q_0 > N^{\beta}$. In this case, we apply the trivial bound $|F^{(d)}| \le 1$ and estimate the main term using Lemma~\ref{lem_rough_number_bounds}~(i) and~(iv) as
    \begin{multline} \label{E_gcd_large}
        \Big( \frac{D}{\log y} \Big)^{P-1} \frac{N^P}{(\log y)^P} \sum_{\substack{N^{\beta} < Q_0 \le D\\ Q_0 \mid Q_{\rho}}} \sum_{\substack{d \le D \\ (d, Q_{\rho}) = Q_0}} 1_y^{(Q)} (d) \\ \ll
        \Big( \frac{D}{\log y} \Big)^{P-1} \frac{N^P}{(\log y)^P} \bigg( \sum_{\substack{N^{\beta} < Q_0 \le D\\ Q_0 \mid Q_{\rho}}} \frac{D}{Q_0 \log y} \Id_{y \le D/Q_0} + \sum_{\substack{N^{\beta} < Q_0 \le D\\ Q_0 \mid Q_{\rho}}} \big( \log \frac{D}{Q_0} + 1 \big)^{O(1)} \Id_{y > D/Q_0} \bigg) \\ \ll
        \Big( \frac{D}{\log y} \Big)^{P-1} \frac{N^P}{(\log y)^P} \Big( \frac{D}{N^{\beta/2} \log y} + (\log D)^{O(1)} (\log \frac{D}{N^{\beta}} + 1)^{O(1)} \Id_{D > N^{\beta}} \Big) \\ \ll
        \Big( \frac{DN}{(\log y)^2} \Big)^P N^{-\beta/2} + \Big( \frac{DN}{(\log y)^2} \Big)^P \frac{(\log D)^{O(1)}}{D} \Id_{D > N^{\beta}} \ll \Big( \frac{DN}{(\log y)^2} \Big)^P N^{-\beta / 2}.
    \end{multline}
    For the second inequality above we used
\[
    \sum_{\substack{Q_0\mid Q_\rho\\Q_0>N^\beta}}\frac{1}{Q_0}
    \leq
    N^{-\beta/2}\sum_{Q_0\mid Q_\rho}\frac{1}{\sqrt{Q_0}}
    \leq
    N^{-\beta/2}\prod_{p\mid Q}(1-p^{-1/2})^{-1}
    \ll_Q N^{-\beta/2},
\] and for the last inequality, we used that, whenever $D>N^\beta$,
\[
    \frac{(1+\log D)^{O(1)}}{D}
    \ll D^{-1/2}\leq N^{-\beta/2}.
\]
    
    Next, we assume that $Q_0 \leq N^{\beta}$ and we use the notation $M_0 = Q_{\rho}/Q_0$. 
    For each base $q_i$ we bound each of the two weights corresponding to the final truncation ($t = m$) by $\frac{q_i^{\sigma_i}}{M_0}$. All other weights equal exactly $\frac{1}{M_0}$.
    Thus, enlarging the restricted residue sums to complete sums, we obtain the upper bound (for each $d$ we choose $0\leq a(d)<d$ maximizing the complete residue average below)
    \begin{align*}
        S_{Q_0, main} := \Big( \prod_{i=1}^r q_i^{2\sigma_i} \Big) \sum_{\substack{d \le D \\ (d,Q_{\rho}) = Q_0}} 1_y^{(Q)}(d) \E_{b_1,\ldots, b_{2rm+1} \bmod M_0}
        \abs{\E_{b_0 \bmod M_0} F^{(d)} \Big(b_0, \mathbf{b}, a(d) \Big)}.
    \end{align*}
    Its contribution to the original main term is bounded by
    \[
        \Big( \frac{D}{\log y} \Big)^{P-1} \frac{N^P}{(\log y)^P} \sum_{\substack{Q_0 \leq N^{\beta}\\Q_0 \mid Q_{\rho}}}S_{Q_0, main}.
    \]

    Applying Cauchy on all the sums outside of the absolute value we obtain
    \begin{multline*}
        S_{Q_0, main}^2 \ll \Big( \prod_{i=1}^r q_i^{4\sigma_i} \Big) \frac{D}{\log y} \sum_{\substack{d \le D \\ (d,Q_{\rho}) = Q_0}} 1_y^{(Q)}(d) \E_{b_1, \ldots, b_{2rm+1} \bmod M_0} \frac{1}{M_0^2} \bigg| \sum_{b_0 \bmod M_0} F^{(d)}(b_0, \mathbf{b}, a(d)) \bigg|^2 \\ =
        \Big( \prod_{i=1}^r q_i^{4\sigma_i} \Big) \frac{D}{\log y} \sum_{\substack{d \le D \\ (d,Q_{\rho}) = Q_0}} 1_y^{(Q)}(d) \E_{b_0 \bmod M_0} \E_{b_0' \bmod M_0}
        \E_{b_1,\ldots, b_{2rm+1} \bmod M_0} F^{(d)} \rb{b_0, \mathbf{b}, a(d)}\overline{F^{(d)} \rb{b_0', \mathbf{b}, a(d)}}.
    \end{multline*}
    We can replace $b_0'$ by $b_0 + b_0'$ which allows us to write the last product as
    \[
        F^{(d)} (b_0, \mathbf{b}, a(d)) \overline{F^{(d)} ( b_0+b_0', \mathbf{b}, a(d)}).
    \] Thus, $b_0'$ supplies one more ``cube direction'' for the resulting Gowers norm.

    For each $i$, we denote $q_{i,0} := \gcd(Q_0, q_i^{\rho_i})$.
    Since the bases are coprime we have
    \begin{align*}
        Q_0 = \prod_{i=1}^{r} q_{i,0}, \qquad M_0 = \prod_{i=1}^{r} \frac{q_i^{\rho_i}}{q_{i,0}}.
    \end{align*}
    We recall that the shift variables in $F^{(d)}$ occur through $b_1$ and the differences $b_{2j} - b_{2j+1}$ for $j = 1, \ldots, rm$. 
    Since all residue averages are complete, we can replace each pair $(b_{2j}, b_{2j+1})$ by its difference (denoted by $h_j$) averaged uniformly modulo $M_0$.

  Next, we apply the Chinese Remainder Theorem to split the sums over $\bmod~M_0$ into independent sums over $\bmod~q_i^{\rho_i} / q_{i,0}$.
  Since $Q_0/q_{i,0}$ is invertible modulo $q_i^{\rho_i}/q_{i,0}$, we can remove the factor $Q_0/q_{i,0}$ (as it just permutes the values of $x^{(i)}, h_j^{(i)}$). Moreover, we extend the indexing of the selected matrix entries by setting
  \begin{align*}
      f_{i, (\varepsilon_0, \ldots, \varepsilon_{rm+1})} := f_{i, (\varepsilon_0, \ldots, \varepsilon_{rm})}.
  \end{align*}
  In particular, the selected entry does not depend on the last coordinate. Thus, we get
  \begin{multline*}
      S_{Q_0, main}^2 \ll \frac{D}{\log y} \sum_{\substack{d \le D \\ (d,Q_{\rho}) = Q_0}} 1_y^{(Q)} (d) \prod_{i=1}^{r} \Big(q_i^{4\sigma_i} \E_{x^{(i)}, h_0^{(i)}, \ldots, h_{rm+1}^{(i)} \bmod \frac{q_i^{\rho_i}}{q_{i,0}}} \\
      \prod_{\bm{\eps}^{(i)} \in \{ 0, 1 \}^{rm+2}} \Con^{\abs{\bm{\eps}^{(i)}}} 
      f_{i, \bm{\eps}^{(i)}}^{(\rho_i)} \Big( q_{i,0} \cdot \big(x^{(i)} + \sum_{j=0}^{rm+1} \eps_j^{(i)} h_j^{(i)} \big)+a(d) \Big) \Big).
  \end{multline*}
  This estimate can be expressed in terms of a Gowers scalar product, which then can be estimated by a product of Gowers norms
  \begin{multline*}
      S_{Q_0, main}^2 \ll \frac{D}{\log y} \sum_{\substack{d \le D \\ (d,Q_{\rho}) = Q_0}} 1_y^{(Q)}(d) \prod_{i=1}^{r} \bigg( q_i^{4\sigma_i} \cdot \Big\langle f_{i,\bm{\eps}^{(i)}}^{(\rho_i)}( q_{i,0} \cdot \bullet + a(d))\Big\rangle_{U^{rm+2}[q_i^{\rho_i} / q_{i,0}]}\bigg) \\ \ll
      \frac{D}{\log y} \sum_{\substack{d \le D \\ (d,Q_{\rho}) = Q_0}} 1_y^{(Q)}(d) \prod_{i=1}^{r} \bigg( q_i^{4\sigma_i} \cdot \prod_{\bm{\eps}^{(i)} \in \{0,1\}^{rm+2}} \norm{f_{i,\bm{\eps}^{(i)}}^{(\rho_i)}(q_{i,0} \cdot \bullet + a(d))}_{U^{rm+2}[q_i^{\rho_i} / q_{i,0}]} \bigg).
  \end{multline*}
    As the Gowers norm of a matrix-valued function is the maximum of the Gowers norms of its entries, we find directly
    \[
        S_{Q_0, main}^2 \ll \frac{D}{\log y} \sum_{\substack{d \le D \\ (d,Q_{\rho}) = Q_0}} 1_y^{(Q)}(d) \prod_{i=1}^{r} \bigg( q_i^{4\sigma_i} \cdot \norm{f_{i}^{(\rho_i)} \big( q_{i,0} \cdot \bullet + a(d) \big)}^{2^{rm+2}}_{U^{rm+2}[q_i^{\rho_i} / q_{i,0}]} \bigg).
    \]
	
	Applying Lemma~\ref{le_Gowers_arithmetic} (see below), we finally get
 \begin{align} \label{rescaling}
 \begin{split}
     S_{Q_0, main}^2 &\ll \frac{D}{\log y} \sum_{\substack{d \le D \\ (d,Q_{\rho}) = Q_0}} 1_y^{(Q)}(d) \prod_{i=1}^{r} \bigg( q_i^{4\sigma_i} \cdot (q_{i,0})^{rm+3}\norm{f_{i}^{(\rho_i)}}^{2^{rm+2}}_{U^{rm+2}[q_i^{\rho_i}]} \bigg) \\
       &\leq \frac{D}{\log y} \sum_{\substack{d \le D \\ (d,Q_{\rho}) = Q_0}} 1_y^{(Q)}(d) \cdot (Q_0)^{rm+3} \prod_{i=1}^{r} \bigg( q_i^{4\sigma_i} \cdot \norm{f_{i}^{(\rho_i)}}^{2^{rm+2}}_{U^{rm+2}[q_i^{\rho_i}]} \bigg).
\end{split}
 \end{align} 
	
    Since here we only consider small values of $Q_0$, we only lose a (small) factor $(Q_0)^{rm+3}$, which will be compensated by the Gowers norm saving.

	\subsection{Gowers norm rescaling} Here we prove the first inequality in~\eqref{rescaling}:

    \begin{lemma}\label{le_Gowers_arithmetic}
        Let $M\geq 1$, and $f: \Z/M\Z \to \C$, and $m\geq 1$ such that $m\mid M$. Then for any $a \in \Z$ define the function $g: \Z/(M/m)\Z\to \C$ via $g(n) = f(nm + a)$. Then for any $d \geq 2$ we have
        \begin{align*}
            \norm{g}_{U^d(\Z/(M/m)\Z)} \leq m^{(d+1)/2^d} \norm{f}_{U^d (\Z/M\Z)}.
        \end{align*}
    \end{lemma}
	\begin{proof}
	    We define the function $h(n) = f(n) \ind_{[n \equiv a \bmod m]}$ and consider
        \begin{align*}
            \norm{h}_{U^{d}(\Z/M\Z)}^{2^d} = \frac{1}{M^{d+1}}\sum_{n_0 \bmod M} \ldots \sum_{n_d \bmod M} \prod_{\bm{\eps} \in \{0,1\}^{d}} \Con^{\abs{\bm{\eps}}} h(n_0 + \langle \bm{\eps}, \bm{n}\rangle ).
        \end{align*}
        As this product contains the factor $h(n_0) = f(n_0) \ind_{n_0 \equiv a \bmod m}$ we can write each $n_0$ uniquely as $a + m n'_0$ for some $n'_0 \bmod \frac{M}{m}$.
        We find inductively that for each $i = 1, \ldots, d$ we can write $n_i = m n'_i$ for some unique $n_i' \bmod \frac{M}{m}$:
        this follows directly from the fact that the product contains the factor $f(n_0 + n_1 + \ldots + n_i) \ind_{[n_0 + n_1 + \ldots + n_i \equiv a \bmod m]}$ and simple modulo arithmetic. Thus, we see that
        \begin{align*}
            \norm{h}_{U^{d}(\Z/M\Z)}^{2^d} &= \frac{1}{M^{d+1}} \sum_{n_0' \bmod M/m} \ldots \sum_{n_d' \bmod M/m} \prod_{\bm{\eps} \in \{0,1\}^d} \mathcal C^{|\bm{\eps}|} f(m(n_0' + \langle \bm{\eps}, \bm{n}'\rangle) + a) \\
               &=  \frac{1}{m^{d+1}} \norm{g}_{U^{d}(\Z/(M/m)\Z)}^{2^{d}}.
        \end{align*}
        It only remains to write
        \[
            h(n) = f(n)\Id_{n \equiv a \bmod m} = \frac{1}{m} \sum_{0\leq i < m} f(n) e \Big( \frac{i(n-a)}{m} \Big).
        \]
        As the Gowers norm (for $d\geq 2$) is independent of multiplication with linear phases we have by the triangle inequality
        \[
            \norm{h}_{U^d(\Z/M\Z)} \leq m \cdot \norm{\frac{1}{m} f}_{U^d(\Z/M\Z)} = \norm{f}_{U^d(\Z/M\Z)},
        \]
        which finishes the proof.
	\end{proof}

	\vspace{2ex}
    
	\subsection{Final bound} 
    By Cauchy's inequality and the trivial bound $\#\{Q_0 \mid Q_{\rho}: Q_0 \leq N^{\beta}\}\leq N^{\beta}$, we have
    \[
        \bigg( \sum_{\substack{Q_0 \leq N^{\beta}\\Q_0 \mid Q_{\rho}}}S_{Q_0, main} \bigg)^2 \leq N^{\beta} \sum_{\substack{Q_0 \leq N^{\beta}\\Q_0 \mid Q_{\rho}}}S_{Q_0, main}^2.
    \] Since $R=N^\vartheta$, we have
$s = \vartheta\frac{\log N}{\log y}$,
and therefore, for some constant $\kappa>0$,
\[
    s^{-s/2}
    \ll
    \Big(
        \frac{\log N}{\log y}
    \Big)^{
        -\kappa \frac{\log N}{\log y}
    }.
\]

    Combining together~\eqref{short-interval-error}--\eqref{E_3_total}, \eqref{E_gcd_large}, and \eqref{rescaling}, we obtain 
    \begin{multline*}
            S_0^P \ll \bigg( \frac{DN}{(\log y)^2} \bigg)^P \bigg( N^{\beta} \frac{\log y}{D} \sum_{\substack{Q_0 \leq N^{\beta}\\Q_0 \mid Q_{\rho}}}\sum_{\substack{d\leq D\\(d, Q_{\rho}) = Q_0}} 1_y^{(Q)}(d) Q_0^{rm+3} \prod_{i=1}^{r} \Big( q_i^{4\sigma_i} \cdot \norm{f_{i}^{(\rho_i)}}^{2^{rm+2}}_{U^{rm+2}[q_i^{\rho_i}]} \Big) \bigg)^{1/2} \\ +
            \Big( \frac{DN}{(\log y)^2} \Big)^P \bigg( N^{-\beta/2} + E_1 + E_2 + E_3 + \Big( \frac{\log N}{\log y} \Big)^{-\kappa \frac{\log N}{\log y}} + N^{-c_6} \bigg)
    \end{multline*}
    for a sufficiently small fixed $c_6>0$, decreased below if necessary. Using the bounds for $E_1, E_2, E_3$ and including the preliminary errors, the expression in parantheses in the second summand is bounded by 
    \[
        \ll N^{-\beta/2} + \mathfrak{S}^{-\eta} + \rb{\frac{\log N}{\log y}}^{-\kappa \frac{\log N}{\log y}} + N^{-c_6}.
    \]
    Next, Lemma~\ref{lem_rough_number_bounds} (i) gives 
    \[
        \sum_{\substack{Q_0 \leq N^{\beta}\\Q_0 \mid Q_{\rho}}}\sum_{\substack{d\leq D\\ (d, Q_{\rho}) = Q_0}}1_y^{(Q)}(d) Q_0^{rm+3} \ll \frac{D}{\log y} N^{\beta(rm+3)}.
    \]
    Therefore, we have
    \[
        S_0^P \ll \Big( \frac{DN}{(\log y)^2} \Big)^P \bigg( N^{\beta(rm+4)/2} \mathfrak{S}^{2r} \prod_{i=1}^{r} \norm{f_{i}^{(\rho_i)}}^{2^{rm+1}}_{U^{rm+2}[q_i^{\rho_i}]} + N^{-\beta/2}
        + \mathfrak{S}^{-\eta} + \Big( \frac{\log N}{\log y} \Big)^{-\kappa \frac{\log N}{\log y}} + N^{-c_6} \bigg).
    \]
    Finally, we choose a sufficiently small fixed $\beta^*>0$ such that the following choices satisfy all the preceding restrictions for $\sigma_i$ (i.e. $\sigma_i \leq \frac{\rho_i}{4}, \sigma_i \leq \mu_i$, $N^{\beta} < q_i^{\rho_i / 10\omega(q_i)} \ \forall i$). Then we take $\mathfrak{S} \asymp N^{\beta / 2}$, and choose $\beta$ via
    \[
        N^{\beta} = \min \bigg( N^{\beta^*}, \ \ \prod_{i=1}^{r} \Big( \norm{f_{i}^{(\rho_i)}}^{2^{rm+2}}_{U^{rm+2}[q_i^{\rho_i}]} \Big)^{-1/(rm+4 + 2r + \eta)} \bigg).
    \]
    If the product of the Gowers norms vanishes, we choose $\beta = \beta^*$.
    Finally, we choose $\sigma_i$ to satisfy the earlier assumption $\mathfrak{S} \asymp q_i^{\sigma_i}$ for all $1 \le i \le r$. 
    Then we can choose any $u_0>0$ sufficiently small such that $\frac{\vartheta}{u_0}\geq s_0$, where $s_0$ is the threshold required by Proposition~\ref{prop_sieve}. 
    Substituting these parameter choices and taking the $P$-th root yields the asserted estimate.
    This finishes the proof in the case $D > y$.

        \begin{remark}
            We note that most of the parameters used in the proof can be chosen more carefully, but since we are not aiming at the optimal exponent, we do not pursue this here.
        \end{remark}

\subsection{Pointwise range $D\leq y$}

Here we prove the second half of Proposition~\ref{prop_main}. For the most part, the proof is similar and we will mostly focus on the necessary changes. Fix $d\leq D\leq y$ with
$1_y^{(Q)}(d)=1$, and put
\[
    T_d
    :=
    \max_{\substack{0\leq z<w\leq N\\0\leq a<d}}
    \bigg\|
        \sum_{z<n\leq w}
        1_y^{(Q)}(n)
        \bigotimes_{i=1}^r f_i(dn+a)
    \bigg\|_F.
\] We retain the choices of $\rho_i$, $K_0$, and $R=N^\vartheta$ from the first part. For each $i$, choose $\mu_i = \lfloor \frac1m(\log_{q_i}d+10r\rho_i) \rfloor$ and put $\lambda_i:=\rho_i+m\mu_i$. Thus,
\begin{equation}\label{small-D-parameter-sizes}
    q_i^{\lambda_i}
    \asymp dq_i^{(10r+1)\rho_i},
    \qquad
    q_i^{\mu_i}
    \asymp d^{1/m}q_i^{10r\rho_i/m}.
\end{equation}
For all $1\leq t\leq m$, take $B_{i,t}:=\lfloor Nq_i^{-\rho_i}\rfloor$. As before, we choose $q_i^{\sigma_i}\asymp\mathfrak S$,
where $\mathfrak S\geq1$ will be specified below, subject to $\sigma_i\leq\frac{\rho_i}{4}$ and $\sigma_i\leq\mu_i$.
Put
\[
    Q_d:=\gcd(d,Q_\rho),
    \qquad
    M_d:=\frac{Q_\rho}{Q_d},
    \qquad
    d_0:=\frac{d}{Q_d},
    \qquad
    q_{i,0}:=\gcd(d,q_i^{\rho_i}).
\]
By decreasing $u_0$ if necessary, we may assume that
$
    N^{u_0}
    <
    \min_{p\mid Q}p^{\nu_p(Q_\rho)/2}
$
for all sufficiently large $N$. Since $d\leq N^{u_0}$, this gives
$\nu_p(Q_d)<\nu_p(Q_\rho)$ for all $p \mid Q$, and
$q_{i,0}\mid q_i^{\rho_i-\sigma_i}$.
Moreover, again taking $u_0$ sufficiently small, we have
\[
    q_i^{\lambda_{i,t}}
    \leq q_i^{\lambda_i}
    \ll dq_i^{(10r+1)\rho_i}
    \leq Nq_i^{-10r\rho_i}.
\]
Consequently, all indices with $t<m$ belong to
\textit{Case~2} in the previous part, while $t=m$ belongs to \textit{Case~3}.
The Lemmas~\ref{lem_distribution_K_j2}
and~\ref{le_distribution_K_j3} therefore apply with these
parameters. In particular, all sets $K_j(d)$ are nonempty
for sufficiently large $N$.

As before, intervals with $w-z<N^{1-c_1}$ contribute only
a power-saving error. We may therefore restrict to
$\widetilde N:=w-z\geq N^{1-c_1}$.
Applying Lemma~\ref{le_vdc_matrix}~\textup{(i)}, removing the
boundary restriction, and separating the diagonal term gives
\begin{multline}\label{first-vdc-rough-pointwise}
    T_d^2
    \ll
    \max_{\substack{0\leq z<w\leq N\\
                    w-z\geq N^{1-c_1}\\0\leq a<d}}
    \frac{\widetilde N}{K_0}
    \sum_{0<k_0<K_0}
    \bigg\|
        \sum_{z<n\leq w}
        1_y^{(Q)}(n)1_y^{(Q)}(n+k_0)
        \\
        \bigotimes_{i=1}^r
        \Big(
            f_i(dn+dk_0+a)^H f_i(dn+a)
        \Big)
    \bigg\|_F
    +
    O\bigg(
        \Big(\frac{N}{\log y}\Big)^2E_{1,0,d}
    \bigg),
\end{multline}
where
\[
    E_{1,0,d}
    \ll
    (\log y)^2
    \Big(
        N^{-c_1}+\frac1{K_0}+\frac{K_0}{N}
    \Big).
\]

For the first truncation, put
$\nu_{2,i}:=\lceil\log_{q_i}(dK_0)\rceil$,
$\nu_{1,i}:=\lceil\log_{q_i}(\frac{N}{K_0})\rceil+2$.
For fixed $a,k_0$, the carry property gives at most
$\ll q_i^{\nu_{1,i}-\eta(\lambda_i-\nu_{2,i})}$
exceptional blocks, each containing at most
$q_i^{\nu_{2,i}}/d+O(1)$ relevant values of $n$.
Their total number is therefore
$\ll N(dK_0 / q_i^{\lambda_i})^\eta$.
We apply this truncation to the matrix products in
\eqref{first-vdc-rough-pointwise}.
Afterwards, Lemmas~\ref{le_prod_to_otimes}
and~\ref{le_change_order} give
\begin{multline*}
    T_d^2
    \ll
    \max_{\substack{0\leq z<w\leq N\\
                    w-z\geq N^{1-c_1}\\0\leq a<d}}
    \frac{\widetilde N}{K_0}
    \sum_{0<k_0<K_0}
    \bigg\|
        \sum_{z<n\leq w}
        1_y^{(Q)}(n)1_y^{(Q)}(n+k_0)
        \\
        \bigotimes_{i=1}^r
        \Big(
            f_i^{(\lambda_i)}(dn+dk_0+a)^H
            \otimes
            f_i^{(\lambda_i)}(dn+a)
        \Big)
    \bigg\|_F
    +
    O\bigg(
        \Big(\frac{N}{\log y}\Big)^2E_{1,d}
    \bigg),
\end{multline*}
where
\[
    E_{1,d}
    \ll
    (\log N)^4
    \bigg(
        N^{-c_1}
        +\frac1{K_0}
        +\frac{K_0}{N}
        +\sum_{i=1}^r
        \Big(\frac{dK_0}{q_i^{\lambda_i}}\Big)^\eta
    \bigg).
\]

We now use the same sets $K_j(d)$, quantities
$P_I,L_{\bm\varepsilon}^{(I)},\Psi_y^{(I)},Z_I$, and
iteration as in the first part. At each step, the carry
property is applied before replacing matrix products by
tensor products. For $1\leq I\leq rm$, this gives
\begin{multline*}
    T_d^{P_I}
    \ll
    \max_{\substack{0\leq z<w\leq N\\
                    w-z\geq N^{1-c_1}\\0\leq a<d}}
    \frac{\widetilde N^{P_I-1}}
         {K_0\prod_{j=1}^I\#K_j(d)^2}
    \sum_{0<k_0<K_0}
    \prod_{j=1}^I
    \sum_{k_j,k_j'\in K_j(d)} \bigg\|
        \sum_{z<n\leq w}
        \Psi_y^{(I)}(n,\bm k)Z_I(n,\bm k)
    \bigg\|_F
    \\ +
    O\bigg(
        \Big(\frac{N}{\log y}\Big)^{P_I}
        \big(
            E_{1,d}+E_{2,d}(I)+E_{3,d}(I)
        \big)
    \bigg).
\end{multline*}
Here we may use the bound
\[
    E_{2,d}(I)
    \ll
    (\log y)^{P_I}
    \sum_{i=1}^r\sum_{t=1}^m\frac{B_{i,t}}N,
\qquad \text{and} \qquad
    E_{3,d}(I):=\sum_{h=1}^I E_{3,d}'(h),
\]
where $E_{3,d}'(h)$ is the normalized carry error
in~\eqref{E_3_def}, with the outer $d$-average omitted.

Since $K_0\asymp q_i^{5r\rho_i}$, we have
\[
    \frac{dK_0}{q_i^{\lambda_i}}
    \ll q_i^{-(5r+1)\rho_i}.
\]
Thus, for some fixed $c_2>0$ independent of $\eta$,
\[
    E_{1,d}
    \ll
    (\log N)^4
    \bigg(
        N^{-c_1}
        +q_1^{-5r\rho_1}
        +\frac{q_1^{5r\rho_1}}N
        +\sum_{i=1}^r q_i^{-(5r+1)\eta\rho_i}
    \bigg)
    \ll N^{-c_2\eta}.
\]
Also, putting $P:=2^{rm+1}$,
\[
    E_{2,d}
    \ll
    (\log y)^P
    \sum_{i=1}^r\sum_{t=1}^m q_i^{-\rho_i}
    \ll N^{-1/(100000r)}.
\]

We next estimate the carry errors using
Corollary~\ref{cor_sieve_rotation}, with exactly the same
averaging sets as in the first part, but with $d$ fixed.
For $I=i+r(t-1)$, this gives
\[
    E_{3,d}'(I)
    \ll
    q_i^{-\eta\sigma_i}
    +
    (\log y)^{P_I}
    \bigg[
        q_i^{-\eta\sigma_i}
        \Big(
            \mathcal E_{carry}^{(d)}(1,R)
            +\frac{R^2}{N}
        \Big)
        +
        q_i^{\mu_i+\sigma_i(1-\eta)}
        D_{\mathcal{N}}^{(1,R)}
        \Big(
            \frac{d}{q_i^{\lambda_{i,t}}};
            q_i^{-\mu_i-\sigma_i}
        \Big)
    \bigg].
\]
By~\eqref{E_1_Md_R} and~\eqref{cases_2_3_total},
\[
    \mathcal E_{carry}^{(d)}(1,R)
    \leq \mathcal E^{(d)}(M_d,R)
    \ll
    \frac{R^2Q_\rho}{K_0}
    +\frac{R^2}{N^{1/10000}}.
\]

For the discrepancy term, Lemma~\ref{le_discrepancy_3}
and the parametrization of the residue classes modulo
$\ell$ give, directly for each fixed $d$,
\[
    D_{\mathcal{N}}^{(1,R)}
    \Big(
        \frac{d}{q_i^{\lambda_{i,t}}};
        q_i^{-\mu_i-\sigma_i}
    \Big)
    \ll
    \frac{R\gcd(d,q_i^{\lambda_{i,t}})}
         {q_i^{\lambda_{i,t}}}
    +
    \frac{R^2q_i^{\lambda_{i,t}}}
         {N\gcd(d,q_i^{\lambda_{i,t}})}.
\]
Using $\gcd(d,q_i^{\lambda_{i,t}})\leq d$,
$\lambda_{i,t}\geq\rho_i+\mu_i$, and
$\sigma_i\leq \frac{\rho_i}{4}$, we obtain
\[
    q_i^{\mu_i+\sigma_i(1-\eta)}
    D_{\mathcal{N}}^{(1,R)}
    \Big(
        \frac{d}{q_i^{\lambda_{i,t}}};
        q_i^{-\mu_i-\sigma_i}
    \Big)
    \ll
    R^2\Big(dq_i^{-3\rho_i/4}+N^{-1/2}\Big)
    \ll N^{-c_3}
\]
for some fixed $c_3>0$, after taking $u_0$ sufficiently
small. Here the second term follows
from~\eqref{small-D-parameter-sizes}, and the last
estimate uses $d\leq N^{u_0}$ and the smallness of
$\vartheta$.
Consequently, after decreasing $c_3$ to absorb fixed
powers of $\log N$,
\[
    E_{3,d}
    :=\sum_{I=1}^{rm}E_{3,d}'(I)
    \ll \mathfrak S^{-\eta}+N^{-c_3}.
\]

For the main term, we reduce to scalar components and
apply Corollary~\ref{cor_sieve_F} with the same functions
$F^{(d)}(\ldots,a)$ and scaled averaging sets
$\mathcal N^{(d)},U_j^{(d)}$ as in the first part.
The distribution estimates above and~\eqref{E_N_d_Md_R}
give
\[
    \mathcal E^{(d)}(M_d,R)
    +
    \mathcal E_{\mathcal N^{(d)}}(M_d,R)
    \ll
    \frac{R^2Q_\rho}{K_0}
    +\frac{R^2}{N^{1/10000}}
    +\frac{R^2Q_\rho}{N^{1-c_1}}.
\]
Applying the counting lemmas with $\ell=1$ also gives
\[
    \sum_{j=1}^{2rm+1}
    \sum_{b_j\bmod M_d}
    \bigg|
        \frac{H_j^{(d)}(b_j)}{\#U_j^{(d)}}-p_j(b_j)
    \bigg|
    \ll
    \frac{Q_\rho}{K_0}+N^{-1/10000}.
\]
For the final cycle, the weights are supported on the
same restricted residue classes as before and satisfy
$p_j(b_j)\leq q_i^{\sigma_i}/M_d$.
Enlarging these sums to complete residue averages,
and then applying Cauchy, CRT,
Gowers--Cauchy--Schwarz, and
Lemma~\ref{le_Gowers_arithmetic}, gives
\[
    T_d^P
    \ll
    \Big(\frac{N}{\log y}\Big)^P
    \bigg[
        \bigg(
            Q_d^{rm+3}
            \prod_{i=1}^r
            \Big(
                q_i^{4\sigma_i}
                \norm{f_i^{(\rho_i)}}_
                {U^{rm+2}(\Z/q_i^{\rho_i}\Z)}^{2^{rm+2}}
            \Big)
        \bigg)^{1/2}
        +
        \mathfrak S^{-\eta}
        +s^{-s/2}
        +N^{-c_2\eta}+N^{-c_3}
    \bigg],
\]
where $c_2,c_3>0$ may be decreased.
In contrast to the averaged case, $Q_d$ is fixed;
we simply use the bound $Q_d\leq d$.

Finally, choose a sufficiently small constant $\beta^*>0$ and set
\[
    \mathfrak S
    :=
    \min\bigg(
        N^{\beta^*/2},
        \ \prod_{i=1}^r
        \Big(
            \norm{f_i^{(\rho_i)}}_
            {U^{rm+2}(\Z/q_i^{\rho_i}\Z)}^{2^{rm+2}}
        \Big)^{-1/(4r+2\eta)}
    \bigg),
\]
with $\mathfrak S=N^{\beta^*/2}$ if the product vanishes.
With $q_i^{\sigma_i}\asymp_{q_i}\mathfrak S$ these choices satisfy all the preceding restrictions. Next, we have
\[
    \mathfrak S^{2r}
    \prod_{i=1}^r
    \norm{f_i^{(\rho_i)}}_
    {U^{rm+2}(\Z/q_i^{\rho_i}\Z)}^{P}
    \leq
    \bigg(
        \prod_{i=1}^r
        \norm{f_i^{(\rho_i)}}_
        {U^{rm+2}(\Z/q_i^{\rho_i}\Z)}
    \bigg)^{P\eta/(2r+\eta)},
\]
and
\[
    \mathfrak S^{-\eta}
    \leq
    N^{-\beta^*\eta/2}
    +
    \bigg(
        \prod_{i=1}^r
        \norm{f_i^{(\rho_i)}}_
        {U^{rm+2}(\Z/q_i^{\rho_i}\Z)}
    \bigg)^{P\eta/(2r+\eta)}.
\]
Substituting these estimates into the bound for $T_d^P$ and taking the $P$-th root, we obtain, after decreasing the constants $\kappa_1,\kappa_2,\kappa_3>0$ if necessary,
\[
    T_d
    \ll
    d^{c_{r,m}}\frac{N}{\log y}
    \bigg(
        \prod_{i=1}^r
        \norm{f_i^{(\rho_i)}}_
        {U^{rm+2}(\Z/q_i^{\rho_i}\Z)}
    \bigg)^{\kappa_1\eta}
    +
    N^{1-\eta\kappa_2}
    +
    \frac{N}{\log y}
    \Big(\frac{\log N}{\log y}\Big)^{
        -\kappa_3\frac{\log N}{\log y}
    }
\] with $c_{r,m} = \frac{rm+3}{2^{rm+2}}$. 
This completes the proof.


	\section{Type II estimate}
	
        In this section, we prove Proposition~\ref{prop_type_II}. Most steps are similar to the proof of Proposition~\ref{prop_main}. Here our goal is to estimate the sum
        \[
            S_0 := \sum_{d_1, d_2 \le D} 1_y^{(Q)}(d_1) 1_y^{(Q)}(d_2) \max_{0 \le z < w \le N} \bigg\| \sum_{z < n \le w} 1_y^{(Q)}(n) \bigotimes_{i=1}^r \big( f_{i,1} (d_1 n) \otimes f_{i,2} (d_2 n) \big) \bigg\|_F.
        \] We again apply consequently Cauchy's inequality, Lemma~\ref{le_vdc_matrix}~(i), Lemma~\ref{le_norm_basic}, and the carry property $2r$ times. By analogy with the type I computation, we get
        \begin{multline*}
		S_0^2  \ll \frac{D^2 N}{(\log y)^2} 
		  \sum_{d_1, d_2 \le D} 1_y^{(Q)}(d_1) 1_y^{(Q)}(d_2) \max_{\substack{0 \le z < w \le N \\ w-z \ge N^{1-c_1}}} \E_{k_0 \le K_0} \\
         \bigg\| \sum_{z < n \le w} \Psi_y^{(0)} (n,k_0) \bigotimes_{i=1}^r \Big( f_{i,1}^{(\lambda_i)} (d_1 n + d_1 k_0) \otimes
		 \overline{f_{i,1}^{(\lambda_i)}(d_1 n)} \otimes f_{i,2}^{(\lambda_i)} (d_2 n + d_2 k_0) \otimes 
		 \overline{f_{i,2}^{(\lambda_i)}(d_2 n)} \Big) \bigg\|_F  \\ +O\bigg( \Big( \frac{D^2 N}{(\log y)^3} \Big)^2 E_1 \bigg),
	\end{multline*} where
    \[
        E_1 = (\log N)^{O(1)} \bigg( \frac{1}{N^{c_1}} + \frac{1}{K_0} + \frac{K_0}{N} + (\log D) \sum_{i=1}^r \Big( \frac{DK_0}{q_i^{\lambda_i}} \Big)^{\eta} \bigg)
    \] and $\Psi_y^{(0)} (n,k_0) = 1_y^{(Q)}(n+k_0) 1_y^{(Q)}(n)$.

    Since in this case we only need the bound for $\Theta < 1$, we do not have to iterate the truncation process multiple times. In fact, we will only apply it twice. Therefore, we will truncate the digits of the functions $f_{i,j}$ one by one just like in the type I case, iterating the whole process two times (separately for $f_{i,1}$ and $f_{i,2}$). Thus, the total number of (remaining) truncations is $4r$. This way we get the sets $K_1 (d_1), \ldots, K_r (d_1)$, $K_{r+1} (d_2), \ldots, K_{2r} (d_2)$, $K_{2r+1} (d_1), \ldots, K_{3r} (d_1)$, $K_{3r+1} (d_2), \ldots, K_{4r} (d_2)$, which are defined analogously to the previous section~\eqref{eq_def_K_i} but with the new way of assigning indices. We denote the index of the multiplier used at step $j$ by
\begin{align*}
    \kappa(j) &:= \begin{cases}
        1,& 1\leq j\leq r\ \text{or}\ 2r<j\leq3r,\\
        2,& r<j\leq2r\ \text{or}\ 3r<j\leq4r.
    \end{cases}
\end{align*}
    With this convention we consider the sets $K_j(d_{\kappa(j)})$.     
    We name the corresponding boundaries for $k_j$'s again $B_1, \ldots, B_{4r}$. Let $P := 2^{4r+1}$. By iterating Cauchy inequality, Lemma~\ref{le_vdc_matrix} (ii), Lemma~\ref{carry_lemma_gen_new}, Lemma~\ref{le_norm_basic}, Lemma~\ref{le_prod_to_otimes}, and Lemma~\ref{le_change_order}, we find
    \begin{multline*} 
		S_0^P \ll \Big( \frac{D^2 N}{(\log y)^2} \Big)^{P-1} \sum_{d_1, d_2 \le D} 1_y^{(Q)}(d_1) 1_y^{(Q)}(d_2) \max_{\substack{0 \le z < w \le N \\ w-z \ge N^{1-c_1}}} \E_{k_0 \le K_0} \E_{k_1, k_1' \in K_1 (d_{\kappa(1)})} \ldots \E_{k_{4r}, k_{4r}' \in K_{4r} (d_{\kappa(4r)})} \\ 
		\bigg\| \sum_{z < n \le w} \Psi_y^{(4r)}(n,\bm{k}) \bigotimes_{\substack{\eps_0, \ldots, \eps_{4r} \\ \in \{0, 1\}}} \Con^{\eps_0 + \eps_1 + \ldots + \eps_{4r}} \bigotimes_{i=1}^r \Big( f_{i,1}^{(\lambda_i - 2\mu_i)} \big( d_1 n + d_1 \eps_0 k_0 + d_1 \langle \bm{\eps}, \bm{k}-\bm{k'} \rangle  \big) \otimes \\
        f_{i,2}^{(\lambda_i - 2\mu_i)} \big( d_2 n + \eps_0 d_2 k_0 + d_2 \langle \bm{\eps}, \bm{k}-\bm{k'} \rangle  \big) \Big)
        \bigg\|_F + \Big( \frac{D^2 N}{(\log y)^3} \Big)^P \big( E_1 + E_2 + E_3 \big),
	\end{multline*} 
    where $\bm{\eps}$ and $\bm{k - k'}$ are the corresponding vectors of dimension $4r$. Here $E_2$ and $E_3$ encode the errors coming from all iterations $1 \le I \le 4r$. We have for $j = i + r(t-1)$,
    \[
        E_2 \ll (\log N)^{O(1)} \sum_{i=1}^r \sum_{t=1}^4 \frac{B_j}{N}.
    \] The term $E_3$ is again bounded by a sum of the terms of the form
    \begin{multline*}
        E_3' (I) := \frac{(\log y)^2}{D^2} \sum_{d_1, d_2 \le D} 1_y^{(Q)} (d_1) 1_y^{(Q)} (d_2) \\
        \frac{1}{K_0} \sum_{k_0 \le K_0} \Big( \prod_{j=1}^I \frac{1}{\# K_j (d_{\kappa(j)})^2} \sum_{k_j, k_j' \in K_j (d_{\kappa(j)})} \Big) \frac{(\log y)^{P_I}}{N} \sum_{\substack{n \le N \\ n \in \mathcal A_I (d_{\kappa(I)}, \bm{k})}} \Psi_y^{(I)} (n, \bm k).
    \end{multline*}
    The sets $\mathcal A_I (d_{\kappa(I)}, \bm{k})$ are defined again as the sets of $n \in \N$ satisfying the following inequality for $k=0$ or $k=1$:
    \begin{multline*} 
        f_{i,\kappa(I)}^{(\lambda_i-k\mu_i)}(d_{\kappa(I)} n+a(d_{\kappa(I)},\bm{k})+ d_{\kappa(I)} (k_I - k_I') )^H
        f_{i,\kappa(I)}^{(\lambda_i-k\mu_i)}(d_{\kappa(I)} n+a(d_{\kappa(I)},\bm{k}))
        \\ \neq
        f_{i,\kappa(I)}^{(\lambda_i-(k+1)\mu_i)}(d_{\kappa(I)} n+a(d_{\kappa(I)},\bm{k}) + d_{\kappa(I)} (k_I - k_I'))^H
        f_{i,\kappa(I)}^{(\lambda_i-(k+1)\mu_i)}(d_{\kappa(I)} n+a(d_{\kappa(I)},\bm{k})).
    \end{multline*}

    We now choose the parameters in the following way: for each $1\le i\le r$, choose $\rho_i$ to be the largest non-negative
    integer such that
\begin{equation}
\label{choice_of_qrho_type2}
    q_i^{\rho_i}
    \le
    \min \Big(
        N^{\frac{1}{1000\cdot 12r}},
        D^{\frac{1}{100\cdot 8r}},
        \Big(\frac ND\Big)^{\frac{1}{100r}}
    \Big),
\end{equation} which follows the choice in the statement of Proposition~\ref{prop_type_II}. We note that in this section all the intermediate upper bounds of the form $q_i^{-c\rho_i}$ that we get are now estimated in terms of 
    \[
        \max \Big( N^{-\frac{c'}{120}}, D^{-\frac{c'}{8}}, \Big(\frac{N}{D}\Big)^{-c'} \Big)
    \] for the appropriate $c' = c'(c) > 0$ due to the new choice~\eqref{choice_of_qrho_type2} of $\rho_i$. Since $\Theta < 1$, the latter can be bounded by $N^{-c_1'} + D^{-c_2'}$.

Then we choose $\mu_i = \lfloor \frac12 (\log_{q_i}D+10r\rho_i ) \rfloor$ and set
$\lambda_i:=\rho_i+2\mu_i$. Then we have 
    \[
        q_i^{\lambda_i} \asymp D q_i^{\rho_i (10r+1)}, \qquad q_i^{\mu_i} \asymp D^{1/2} q_i^{5r\rho_i}.
    \] We choose $K_0$ and $B_i$ so that
    \[
        K_0 \asymp q_1^{5r\rho_1}, \qquad B_i \asymp N q_i^{-\rho_i}.
    \] We again introduce the parameter $\mathfrak{S} \ge 1$ satisfying $\mathfrak{S} \asymp q_i^{\sigma_i}$ (and assume that $q_i^{\sigma_i} \asymp q_j^{\sigma_j}$ for all $i, j \le r$ as well as $1 \le \sigma_i \le \frac{\rho_i}{4}$). Then we have $E_1, E_2 \ll q_i^{-c_2 \rho_i} \ll N^{-c_3} + D^{-c_4}$ for some $c_2, c_3, c_4 > 0$, which might depend on $\Theta$. 

    The $E_3'$-terms are estimated in exactly the same way as in the type I case. We fix the step $I$ and the corresponding $k \in \{0,1\}$.
    Then we use again Lemma~\ref{carry_lemma_gen_new} to estimate
    \[
        \Id \big( n\in \mathcal{A}_I(d_{\kappa(I)}, \bm{k}) \big) \leq\sum_{v\in \mathcal{L}_I} \Id \bigg(  \Big\{ \frac{d_{\kappa(I)} n}{q_i^{\lambda_i-k\mu_i}} \Big\} \in J_{I, v}(d_{\kappa(I)}, \bm{k}) \bigg),
    \]
    where each $J_{I,v}$ is an interval of length $q_i^{-\mu_i-\sigma_i}$ for $v \in \mathcal{L}_I$ with $\#\mathcal{L}_I \ll_{c,r} q_i^{\mu_i+\sigma_i(1-\eta)}$.

    Next we apply the sieve (Corollary~\ref{cor_sieve_rotation}) with
    \begin{align*}
        \mathcal{N} = \{1,\ldots, N\}, \qquad U_1 = \{1,\ldots, K_0\}, \qquad U_{2j} = U_{2j+1} = K_j(d_{\kappa(j)}) \quad (1\leq j \leq I),\\
        G = \Phi^{(I)}, \qquad W = 2I+1, \qquad X = P_I, \qquad M = 1, \qquad \alpha = \frac{d_{\kappa(I)}}{q_i^{\lambda_i-k\mu_i}}, \qquad \delta = \frac{1}{q_i^{\mu_i+\sigma_i}}.
    \end{align*}

    We denote the resulting shift-distribution error again by $\mathcal{E}_{carry}^{(d_1, d_2)}(1,R)$, where we suppress the dependence on $I$.
    Summing over $v$ gives
    \begin{multline*}
        E_3'(I) \ll q_i^{-\eta \sigma_i} + \frac{(\log y)^{P_I+2}}{D^2} \sum_{d_1, d_2\leq D} 1_y^{(Q)}(d_1) 1_y^{(Q)}(d_2) \\ \cdot
        \bigg( q_i^{-\eta\sigma_i} \Big( \mathcal{E}_{carry}^{(d_1, d_2)}(1,R)+ \mathcal{E}_{\mathcal{N}}(1,R) \Big) + q_i^{\mu_i+(1-\eta)\sigma_i} D_{\mathcal{N}}^{(1,R)} \Big( \frac{d_{\kappa(I)}}{q_i^{\lambda_i-k\mu_i}}; \frac{1}{q_i^{\mu_i+\sigma_i}} \Big) \bigg).
    \end{multline*}
    We estimate the distribution and discrepancy errors below.

    Next, we again bound the Frobenius norm of the matrix by its maximum element. Let
    \begin{multline*}
        \mathcal F (d_1 n, d_2 n, d_1 k_0, d_2 k_0, d_1 (\bm k - \bm k'), d_2 (\bm k - \bm k')) \\ :=
        \bigotimes_{\bm\varepsilon\in\{0,1\}^{4r+1}}
        \Con^{|\bm\varepsilon|}
        \bigotimes_{i=1}^r
        f_{i,1}^{(\rho_i)}(d_1 (n+\varepsilon_0 k_0 + \sum_{h=1}^{4r}\varepsilon_h (k_h - k_h'))) \otimes f_{i,2}^{(\rho_i)}(d_2 (n+\varepsilon_0 k_0 + \sum_{h=1}^{4r}\varepsilon_h (k_h - k_h'))).
    \end{multline*} Then, taking $\Psi(n, \bm{k}) := \Psi_y^{(4r)}(n,\bm{k})$, we get
    \begin{multline*}
    \bigg\|
        \sum_n \Psi(n,\bm{k}) \,
        \mathcal F(d_1 n, d_2 n, d_1 k_0, d_2 k_0, d_1 (\bm k - \bm k'), d_2 (\bm k - \bm k'))
    \bigg\|_F
     \\ \ll
    \max_{\{u_{i,j,\bm\varepsilon},
           v_{i,j,\bm\varepsilon}\}}
    \bigg|
        \sum_n \Psi(n,\bm{k})
        \prod_{\bm\varepsilon\in\{0,1\}^{4r+1}}
        \Con^{|\bm\varepsilon|}
        \prod_{i=1}^r 
            f_{i,1}^{(\rho_i)}
            \big(
                d_1 (n+\varepsilon_0 k_0 + \sum_{h=1}^{4r}\varepsilon_h (k_h - k_h'))
            \big)_{u_{i,1,\bm\varepsilon}, v_{i,1,\bm\varepsilon}}  \\ \cdot
            f_{i,2}^{(\rho_i)}
            \big(
                d_2 (n+\varepsilon_0 k_0 + \sum_{h=1}^{4r}\varepsilon_h (k_h - k_h'))
            \big)_{
            u_{i,2,\bm\varepsilon},
            v_{i,2,\bm\varepsilon}}
    \bigg|,
\end{multline*} which again can be replaced with the sum over all of the matrix components.
We can then move this sum outside of the remaining sums and maxima. Thus, it is sufficient to consider one fixed choice of entries.
We then continue working with the expression
\[
    \bigg|
        \sum_{z<n\leq w}
        \Psi(n,\bm k) F_1 \big(d_1 n, d_1 k_0, d_1 \bm k, d_1 \bm k' \big) F_2 \big( d_2 n, d_2 k_0, d_2 \bm k, d_2 \bm k'\big) 
    \bigg|
\] with 
\[
    F_j(x,x_0, \bm{x}, \bm{x}') = \prod_{\bm{\varepsilon}\in \{0,1\}^{4r+1}} \Con^{\abs{\bm{\varepsilon}}} \prod_{i=1}^{r} f_{i,j,\bm{\varepsilon}}^{(\rho_i)} \Big( x + \varepsilon_0 x_0 + \sum_{h=1}^{4r} \varepsilon_h(x_h - x'_h) \Big),
\] where $f_{i,j,\bm{\varepsilon}}$ denotes the selected entry.
Next, set 
\begin{gather*}
    Q_{\rho} := q_1^{\rho_1} \ldots q_r^{\rho_r}, 
    \qquad Q_1 = \gcd(d_1, Q_{\rho}), \qquad Q_2 = \gcd(d_2, Q_{\rho}), \qquad M_d = \frac{Q_{\rho}}{\gcd(d, Q_{\rho})}, \\ d_{0,1} = \frac{d_1}{Q_1}, \qquad d_{0,2} = \frac{d_2}{Q_2}. 
\end{gather*} Correspondingly, we use the notation $F_1^{(d)}$ and $F_2^{(d)}$ to denote the renormalized functions:
\[
    F_{j}^{(d_j)}(x, x_0, \bm{x}, \bm{x}') := F_j(Q_j x, Q_j x_0, Q_j \bm{x}, Q_j \bm{x}').
\]
In particular, we have
\[
    F_j (d_j n, d_j k_0, d_j \bm k, d_j \bm k') = F_{j}^{(d_j)} (d_{0,j} n, d_{0,j} k_0, d_{0,j} \bm k, d_{0,j} \bm k').
\]
For fixed $d_1, d_2$ we put
\[
    L_{d_1, d_2} = \lcm(M_{d_1}, M_{d_2}) = \frac{Q_{\rho}}{\gcd(d_1, d_2, Q_{\rho})}.
\]
We define
\[
    F^{(d_1, d_2)}(x, x_0, \bm{x}, \bm{x}') = F_{1}^{(d_1)} (d_{0,1} x, d_{0,1} x_0, d_{0,1}\bm{x}, d_{0,1} \bm{x}') \cdot F_{2}^{(d_2)} (d_{0,2} x, d_{0,2} x_0, d_{0,2}\bm{x}, d_{0,2} \bm{x}').
\]
This function is $1$-bounded and $L_{d_1, d_2}$-periodic in every variable.
Next, we apply Corollary~\ref{cor_sieve_F} with
\begin{gather*}
    \mathcal{N} = \{z+1,\ldots, w\}, \qquad U_1 = \{1,\ldots, K_0\}, \qquad U_{2j} = U_{2j+1} = K_j(d_{\kappa(j)}) \quad (1\leq j \leq 4r),\\
        G = \Phi^{(4r)}, \qquad W = 8r+1, \qquad X = P, \qquad M = L_{d_1, d_2}, \qquad F= F^{(d_1, d_2)}.
\end{gather*}

We denote the corresponding residue counts by $H_j^{(d_1,d_2)}$
and the shift-distribution error by $\mathcal{E}^{(d_1,d_2)}$.
For $1\leq j\leq 4r$, we have
\[
    H_{2j}^{(d_1,d_2)}(b)
    = H_{2j+1}^{(d_1,d_2)}(b)
    = \#\{k\in K_j(d_{\kappa(j)}): k\equiv b\bmod L_{d_1,d_2}\}.
\]
Thus, although the shift set depends only on $d_{\kappa(j)}$,
the modulus depends on both $d_1$ and $d_2$.
Applying the corollary and using $\# \mathcal{N} \leq N$, we obtain
\begin{multline*}
    S_0^P \ll \Big( \frac{D}{\log y} \Big)^{2(P-1)} \frac{N^P}{(\log y)^P} \sum_{d_1, d_2 \leq D} 1_y^{(Q)}(d_1)1_y^{(Q)}(d_2) \\ \cdot
        \sum_{b_1, \ldots, b_{8r+1} \bmod L_{d_1, d_2}} \prod_{j=1}^{8r+1} \frac{H_j^{(d_1, d_2)}(b_j)}{\# U_j} \Big| \E_{b_0 \bmod L_{d_1, d_2}} F^{(d_1, d_2)}(b_0, \bm{b}) \Big| \\ +
    \Big( \frac{D^2 N}{(\log y)^3} \Big)^P \Big( E_1 + E_2 + E_3 + \exp\big(-\frac{1}{2} s \log s\big) + E_{sieve} \Big),
\end{multline*}
where $s = \frac{\log R}{\log y}$ and
\[
    E_{sieve} := \frac{(\log y)^{P+2}}{D^2} \sum_{d_1, d_2 \leq D} 1_y^{(Q)}(d_1) 1_y^{(Q)}(d_2) \Big( \mathcal{E}^{(d_1, d_2)}(L_{d_1, d_2}, R) + \max_{z,w} \mathcal{E}_{\mathcal{N}}(L_{d_1, d_2}, R) \Big).
\]
Here $\mathcal{N} = \{z+1,\ldots, w\}$, and the maximum is as usual taken over $0\leq z < w \leq N$, $w-z \geq N^{1-c_1}$.

We start by estimating the distribution errors for $\mathcal{N}$ and $U_1$.
The arguments from Section~\ref{sec_type1} apply with $L_{d_1, d_2}$ in place of $M_d$ and give, uniformly over the admissible $z,w$
\[
    \mathcal{E}_{\mathcal{N}}(L_{d_1, d_2}, R) \ll \frac{L_{d_1, d_2} R^2}{w-z} \leq \frac{Q_{\rho} R^2}{N^{1-c_1}}.
\]
Moreover, since $\gcd(L_{d_1, d_2}, \ell) = 1$, we have
\begin{align*}
    H_1^{(d_1, d_2)}(b) &= \frac{K_0}{L_{d_1, d_2}} + O(1),\\
    C_1^{(d_1, d_2)}(b,a,\ell) &= \frac{K_0}{L_{d_1, d_2} \cdot \ell} + O(1).
\end{align*}
Thus, we find
\[
    \mathcal{E}_1^{(d_1, d_2)}(L_{d_1, d_2}, R) \ll \sum_{\ell}^{*} \frac{\ell L_{d_1, d_2}}{K_0} \ll \frac{Q_{\rho} R^2}{K_0}.
\]
Finally, using Lemma~\ref{lem_rough_number_bounds}, their combined contribution to $E_{sieve}$ is bounded by
\[
    \ll (\log y)^P \cdot Q_{\rho}\cdot R^2 \Big( \frac{1}{N^{1-c_1}} + \frac{1}{K_0} \Big). 
\]
Next we estimate the distribution errors for $U_{2j} = U_{2j+1}$. We have
\[
    C_{2j}^{(d_1,d_2)}(b,a,\ell) = C_{2j+1}^{(d_1,d_2)}(b,a,\ell)
    = \#\big\{ k\in K_j(d_{\kappa(j)}): k\equiv b\bmod L_{d_1,d_2},\,k\equiv a\bmod\ell \big\}.
\]
For the following lemma, we restrict to the pairs $(d_1,d_2)$ satisfying
\begin{align}\label{eq_cond_divisibility}
    \nu_p(Q_s) < \nu_p(Q_\rho)\qquad(p\mid Q,\ s=1,2).
\end{align}
The contribution of the remaining pairs will be estimated separately.
Since $L_{d_1,d_2}\mid Q_\rho$ and our parameter choices give $\mu_i\geq\rho_i+\sigma_i$, these restrictions imply
\begin{align*}
    \gcd(d_{\kappa(j)}L_{d_1,d_2},q_i^{\lambda_i}) &\mid q_i^{2\rho_i}\mid q_i^{\lambda_i-\mu_i-\sigma_i}.
\end{align*}
We first deal with the case $j= 1,\ldots, 2r$.
Here we have
\[
    C_{2j}^{(d_1, d_2)}(b, a, \ell) = \# \Big\{ 1\leq k\leq B_j: (d_{\kappa(j)} k \bmod q_i^{\lambda_i}) < q_i^{\lambda_i - \mu_i -\sigma_i}, k\equiv b\bmod L_{d_1,d_2}, k\equiv a\bmod\ell \Big\},
\]
and this case corresponds to \textit{Case 2} in the previous section.

\begin{lemma}\label{lem_distribution_Kj_typeII_first}
    Let $1\leq j\leq2r$, and let $d_1,d_2\leq D$ satisfy $1_y^{(Q)}(d_1)=1_y^{(Q)}(d_2)=1$ and the divisibility constraints~\eqref{eq_cond_divisibility}.
    Then, for every $\ell\mid P^{(Q)}(y)$ with $\ell\leq R$, uniformly for $b\bmod L_{d_1,d_2}$ and $a\bmod\ell$, we have
    \[
        C_{2j}^{(d_1,d_2)}(b,a,\ell) = C_{2j+1}^{(d_1,d_2)}(b,a,\ell)
        = \frac{B_j}{\ell L_{d_1,d_2}q_i^{\mu_i+\sigma_i}}+O\bigg(\frac{q_i^{\lambda_i-\mu_i-\sigma_i}}{\gcd(d_{\kappa(j)} L_{d_1,d_2},q_i^{\lambda_i})}\bigg).
    \]
    The implied constant is absolute.
\end{lemma}
\begin{proof}
    We apply Lemma~\ref{lem_count_Kj} with $q=q_i$, $\lambda=\lambda_i$, $\mu=\mu_i$, $\sigma=\sigma_i$, $d=d_{\kappa(j)}$, $M=L_{d_1,d_2}$, and $B=B_j$.
    Since $L_{d_1,d_2}\mid Q_\rho$, we have $\gcd(\ell,L_{d_1,d_2}q_i)=1$.
    By the divisibility assumption (and its implication recorded above), the interval defining $A(b)$ contains an exact number of complete periods modulo $\gcd(d_{\kappa(j)} L_{d_1,d_2},q_i^{\lambda_i})$.
    Hence, for every $b$,
    \[
        A(b) = \frac{q_i^{\lambda_i-\mu_i-\sigma_i}}{\gcd(d_{\kappa(j)} L_{d_1,d_2},q_i^{\lambda_i})}.
    \]
    Substituting this into Lemma~\ref{lem_count_Kj} gives the claim.
\end{proof}

For $j = 2r+1, \ldots, 4r$ we have 
\begin{align*}
    C_{2j}^{(d_1, d_2)}(b, a, \ell) = \#\cb{1\leq k\leq B_j: (d_{\kappa(j)} k \bmod q_i^{\lambda_i-\mu_i}) < q_i^{\lambda_i - 2\mu_i -\sigma_i}, k\equiv b\bmod L_{d_1,d_2}, k\equiv a\bmod\ell},
\end{align*}
and this case corresponds to \textit{Case 3} in the previous section.

\begin{lemma}\label{lem_distribution_Kj_typeII_final}
    Let $2r+1\leq j\leq4r$, and let $d_1,d_2\leq D$ satisfy $1_y^{(Q)}(d_1)=1_y^{(Q)}(d_2)=1$.
    Suppose that $0\leq\sigma_i\leq\rho_i$.
    Then, for every $\ell\mid P^{(Q)}(y)$ with $\ell\leq R$, uniformly for $a\bmod\ell$ and $b\bmod L_{d_1,d_2}$ satisfying
    \[
        d_{\kappa(j)}b\bmod\gcd(d_{\kappa(j)}L_{d_1,d_2},q_i^{\rho_i+\mu_i}) < q_i^{\rho_i-\sigma_i},
    \]
    we have
    \[
        C_{2j}^{(d_1,d_2)}(b,a,\ell) = C_{2j+1}^{(d_1,d_2)}(b,a,\ell) = \frac{B_j\gcd(d_{\kappa(j)}L_{d_1,d_2},q_i^{\rho_i+\mu_i})}{\ell L_{d_1,d_2}q_i^{\rho_i+\mu_i}}+O(1).
    \]
    For all other residues $b$, both counts vanish.
    The implied constant is absolute.
\end{lemma}

\begin{proof}
    We apply Lemma~\ref{lem_count_Kj} with $q=q_i$, $\lambda=\lambda_i-\mu_i = \rho_i+\mu_i$, $\mu=\mu_i$, $\sigma=\sigma_i$, $d=d_{\kappa(j)}$, $M=L_{d_1,d_2}$, and $B=B_j$.
    Since $\gcd(d_1,d_2,Q_\rho)$ divides $d_{\kappa(j)}$ and $L_{d_1,d_2}=Q_\rho/\gcd(d_1,d_2,Q_\rho)$, we have $Q_\rho\mid d_{\kappa(j)}L_{d_1,d_2}$.
    Consequently,
    \[
        q_i^{\rho_i} \mid \gcd(d_{\kappa(j)}L_{d_1,d_2},q_i^{\rho_i+\mu_i}).
    \]
    The interval $[0,q_i^{\rho_i-\sigma_i})$ therefore contains at most one integer in each residue class modulo this gcd.
    Hence $A(b)=1$ precisely for the admissible residues in the statement, and $A(b)=0$ otherwise.
    The claim follows directly from Lemma~\ref{lem_count_Kj}.
\end{proof}

We use these lemmas now to estimate the error terms corresponding to pairs $(d_1, d_2)$ satisfying~\eqref{eq_cond_divisibility}.
For $1\leq j\leq2r$, we apply
Lemma~\ref{lem_distribution_Kj_typeII_first} both for
the given $\ell$ and for $\ell=1$.
The latter gives
\[
    H_{2j}^{(d_1,d_2)}(b)
    =
    C_{2j}^{(d_1,d_2)}(b,0,1).
\]
Subtracting this estimate divided by $\ell$ from the
estimate for $C_{2j}^{(d_1,d_2)}(b,a,\ell)$, and then
summing over $b$ and $\ell$, gives, as in
Section~\ref{sec_type1},
\[
    \mathcal{E}_{2j}^{(d_1, d_2)}(L_{d_1, d_2}, R) = \mathcal{E}_{2j+1}^{(d_1, d_2)}(L_{d_1, d_2}, R) \ll \frac{R^2 L_{d_1, d_2} q_i^{\lambda_i}}{B_j \gcd(d_{\kappa(j)}L_{d_1, d_2}, q_i^{\lambda_i})}.
\]
For $2r+1\leq j \leq 4r$, we only sum over the admissible residues $b$.
By Lemma~\ref{lem_distribution_Kj_typeII_final} with $\ell = 1$, each such residue contains
\[
    \frac{B_j \gcd(d_{\kappa(j)}L_{d_1, d_2}, q_i^{\rho_i+\mu_i})}{L_{d_1, d_2} q_i^{\rho_i+\mu_i}} + O(1)
\]
elements of $K_j(d_{\kappa(j)})$.
Applying Lemma~\ref{lem_distribution_Kj_typeII_final}
for the given $\ell$ and subtracting the estimate
with $\ell=1$ divided by $\ell$, we obtain
\[
    E_{2j}^{(d_1,d_2)}(b,\ell)
    \ll \Id(b\text{ admissible}).
\]
The main term in the preceding estimate for
$H_{2j}^{(d_1,d_2)}(b)$ dominates its error, as verified
below. Thus, the number of admissible residues cancels
after normalization by $\#K_j(d_{\kappa(j)})$, giving
\[
    \mathcal{E}_{2j}^{(d_1, d_2)}(L_{d_1, d_2}, R) = \mathcal{E}_{2j+1}^{(d_1, d_2)}(L_{d_1, d_2}, R) \ll \frac{R^2 L_{d_1, d_2} q_i^{\rho_i+\mu_i}}{B_j \gcd(d_{\kappa(j)} L_{d_1, d_2}, q_i^{\rho_i+\mu_i})}.
\]
As $Q_{\rho} \mid d_{\kappa(j)} L_{d_1, d_2}$ and $B_j \asymp N q_i^{-\rho_i}$, both bounds are at most $R^2 Q_{\rho} q_i^{\lambda_i-\rho_i}/B_j$.
Our parameter choices give
\[
    \frac{Q_{\rho} q_i^{\lambda_i-\rho_i}}{B_j} \ll Q_{\rho} \frac{D}{N} q_i^{(10r+1)\rho_i} \ll q_i^{-10r\rho_i}
\] (here we used $Q_{\rho} \ll q_i^{r \rho_i}$ and $q_i^{100r \rho_i} \ll \frac{N}{D}$).
These estimates also ensure that the main terms in the counts with $\ell=1$ dominate their errors.
Consequently, we have for every $1\leq j \leq 4r$,
\[
    \mathcal{E}_{2j}^{(d_1, d_2)}(L_{d_1, d_2}, R) = \mathcal{E}_{2j+1}^{(d_1, d_2)}(L_{d_1, d_2}, R) \ll R^2 q_i^{-10r\rho_i}.
\]

It remains to consider the pairs $(d_1, d_2)$ that do not satisfy~\eqref{eq_cond_divisibility}.
For each such pair, there exists $p\mid Q$ such that $p^{\nu_p(Q_{\rho})}\mid d_1$ or $p^{\nu_p(Q_{\rho})}\mid d_2$.
Consequently, we have
\[
    \# \Big\{ d_1, d_2 \leq D: \text{\eqref{eq_cond_divisibility} fails} \Big\} \leq 2D \sum_{p\mid Q} \floor{\frac{D}{p^{\nu_p(Q_{\rho})}}} \leq 2D^2 \sum_{p\mid Q} p^{-\nu_p(Q_{\rho})}.
\]
Since $q_i^{\rho_i}\asymp q_1^{\rho_1}$ and the bases are pairwise coprime, we have
\[
    \sum_{p\mid Q} p^{-\nu_p(Q_{\rho})} \ll q_1^{-c_Q \rho_1},
\]
where
\[
    c_Q = \min_{\substack{1\leq i \leq r\\ p \mid q_i}} \frac{\nu_p(q_i) \log p}{\log q_i} > 0.
\]

For these pairs we use the trivial bound $F_h^{(d_1, d_2)}(\ell)\leq \ell$, which gives
\[
    \mathcal{E}_h^{(d_1, d_2)}(L_{d_1, d_2}, R) \ll R^2.
\]
Summing these bounds over $h = 1, \ldots, 8r+1$ and dropping the roughness weights, the contribution of these pairs $(d_1, d_2)$ to the part of $E_{sieve}$ containing
$\mathcal{E}^{(d_1,d_2)}(L_{d_1,d_2},R)
=\sum_{h=1}^{8r+1}
\mathcal{E}_h^{(d_1,d_2)}(L_{d_1,d_2},R)$ is bounded by
\[
    \ll (\log y)^{P+2} R^2 q_1^{-c_Q \rho_1}.
\]

Combining the estimates above, we obtain
\[
    E_{sieve} \ll R^2 \bigg( (\log y)^P \Big( \frac{Q_{\rho}}{N^{1-c_1}} + \frac{Q_{\rho}}{K_0} + \sum_{i=1}^{r} q_i^{-10r\rho_i} \Big) + (\log y)^{P+2}q_1^{-c_Q \rho_1} \bigg)
    \ll (\log y)^{P+2} R^2 q_1^{-c_Q \rho_1}.
\]
Here we used $K_0 \asymp q_1^{5 r \rho_1}$, $Q_{\rho}\asymp q_1^{r\rho_1}$, $q_1^{\rho_1} \leq N^{1/(12000 r)}$, and our sufficiently small choice of $c_1$.
Here we decrease $c_Q$, if necessary, so that $c_Q\leq 4r$.

As in Section~\ref{sec_type1}, we use the inequality $\eta_h(\ell)\leq F_h(\ell)$ to find
\[
    \mathcal{E}_{carry}^{(d_1, d_2)}(1,R) \leq \mathcal{E}^{(d_1, d_2)}(L_{d_1, d_2}, R).
\]
Together with $\mathcal{E}_{[N]}(1,R)\ll R^2/N$,
this bounds the terms in $E_3'(I)$ containing
\[
    q_i^{-\eta\sigma_i}
    \Big(
        \mathcal{E}_{carry}^{(d_1,d_2)}(1,R)
        +\mathcal{E}_{[N]}(1,R)
    \Big) \quad \text{by} \quad
    \ll (\log y)^{P+2} R^2 q_1^{-c_Q \rho_1}.
\]
It remains to estimate the discrepancy contribution to $E_3'(I)$. 
We fix the corresponding base $q_i$ and the ``truncation round'' $k \in \{0,1\}$.
Since the discrepancy estimate only depends on $d_{\kappa(I)}$, Lemma~\ref{lem_rough_number_bounds} bounds the normalized sum over the other multiplier by $O(1)$.
Applying~\eqref{eq_disc_1}, with $R\leq \frac{N}{2}$, we find that the discrepancy contribution is at most
\[
    \ll R^2 (\log N)^{O(1)} q_i^{\mu_i+ \sigma_i(1-\eta)} \bigg( \frac{1}{q_i^{\lambda_i-k\mu_i}} + \frac{1}{D} + \frac{1}{N} + \frac{q_i^{\lambda_i-k\mu_i}}{DN} \bigg).
\]
Here the factor $(\log y)^{P_I}$ is absorbed into $(\log N)^{O(1)}$. Since $\lambda_i = \rho_i + 2\mu_i, \sigma_i \leq \frac{\rho_i}{4}$, and (due to the parameter choice) $q_i^{800 r \rho_i}\leq D, q_i^{12000 r \rho_i} \leq N$, $D\leq N$, $q_i^{\rho_i} \asymp q_1^{\rho_1}$, we bound the discrepancy contribution by 
\[
    \ll R^2 (\log N)^{O(1)} q_1^{-3/4 \rho_1}.
\]
Combining the distribution and discrepancy estimates and summing over the $4r$ truncation steps, we obtain
\[
    E_3 \ll \mathfrak{S}^{-\eta} + R^2 (\log N)^{O(1)} q_1^{-3/4 c_Q \rho_1}.
\]

Next, we focus on the main term.  In particular, we aim to replace for each pair $(d_1, d_2)$ satisfying~\eqref{eq_cond_divisibility}, the weights $\frac{H_h^{(d_1, d_2)}(b_h)}{\# U_h}$ by some $p_h(b_h)$. Thus, we define for all $b \bmod L_{d_1, d_2}$
\[
    p_1(b) = \frac{1}{L_{d_1, d_2}}, \qquad p_{2j}(b) = p_{2j+1}(b) = \frac{1}{L_{d_1, d_2}}, \quad (1\leq j \leq 2r).
\]
For the second round of truncations we use
\[
    p_{2j}(b) = p_{2j+1}(b) = \frac{\Id(b \text{ admissible})}{\# \{c \bmod L_{d_1, d_2}: c \text{ admissible}\}} \qquad (2r+1 \leq j \leq 4r).
\]
Here admissibility is defined by Lemma~\ref{lem_distribution_Kj_typeII_final}, and we suppress the dependence of $p_h$ on $d_1, d_2$.
All these weights sum to $1$.
Next, we use Lemma~\ref{lem_replace_product} to replace the product of $\frac{H_h^{(d_1, d_2)}(b_h)}{\# U_h}$ by the product of $p_h(b_h)$. The resulting error is at most
\[
    \sum_{h=1}^{8r+1} \sum_{b\bmod L_{d_1,d_2}} \Big| \frac{H_h^{(d_1,d_2)}(b)}{\# U_h} - p_h(b) \Big| \ll \frac{Q_\rho}{K_0}+\sum_{i=1}^r q_i^{-10r\rho_i}.
\]
Indeed, for $h=1$, we have
$U_1=\{1,\ldots,K_0\}$ and $p_1(b)=\frac{1}{L_{d_1,d_2}}$. Since
$|H_1^{(d_1,d_2)}(b)-\frac{K_0}{L_{d_1,d_2}}|\leq1$ for every $b\bmod L_{d_1,d_2}$, we obtain
\[
    \sum_{b\bmod L_{d_1,d_2}}
    \bigg|\frac{H_1^{(d_1,d_2)}(b)}{K_0}-\frac{1}{L_{d_1,d_2}}\bigg|
    \leq \frac{L_{d_1,d_2}}{K_0}
    \leq \frac{Q_\rho}{K_0}.
\]
For $h=2j$ or $h=2j+1$, we apply
Lemmas~\ref{lem_distribution_Kj_typeII_first}
and~\ref{lem_distribution_Kj_typeII_final} with $\ell=1$.
For each admissible pair $(d_1,d_2)$, the resulting estimate for
$H_h^{(d_1,d_2)}(b)$ has the same main term on every admissible
residue class, with error $O(q_i^{-10r\rho_i})$ by the
parameter bounds above. In the first round all classes are
admissible; in the second round the count vanishes outside the
admissible classes. Summing over $b$ gives the same
error for $\#U_h=\sum_{b\bmod L_{d_1,d_2}}H_h^{(d_1,d_2)}(b)$. Hence
\[
    \frac{H_h^{(d_1,d_2)}(b)}{\#U_h}
    =p_h(b)\big(1+O(q_i^{-10r\rho_i})\big).
\]
Thus, the contribution of each such $h$ is
$O(q_i^{-10r\rho_i})$.

For the pairs $(d_1, d_2)$ not satisfying~\eqref{eq_cond_divisibility}, the original weighted average is at most $1$.
Using the previously established sparsity bound, the normalized total error is therefore
\[
    \ll \frac{Q_\rho}{K_0}+\sum_{i=1}^r q_i^{-10r\rho_i}+(\log y)^2q_1^{-c_Q\rho_1}
    \ll(\log y)^2q_1^{-c_Q\rho_1}.
\]
We next bound the weights $p_{2j}(b)=p_{2j+1}(b)$
for $2r<j\leq4r$. Put
\[
    g_j := \gcd(d_{\kappa(j)},q_i^{\rho_i+\mu_i}),
    \qquad
    G_j := \gcd(d_{\kappa(j)}L_{d_1,d_2},q_i^{\rho_i+\mu_i}).
\]
We need to count the residues $b\bmod L_{d_1,d_2}$ satisfying
\[
    d_{\kappa(j)}b\bmod G_j<q_i^{\rho_i-\sigma_i}.
\]
We have
\[
    p_{2j}(b)=p_{2j+1}(b) = \frac{G_j \Id (d_{\kappa(j)}b\bmod G_j<q_i^{\rho_i-\sigma_i}) }{L_{d_1,d_2}g_j\big\lceil q_i^{\rho_i-\sigma_i}/g_j\big\rceil} 
    \leq \frac{G_j}{L_{d_1,d_2}q_i^{\rho_i-\sigma_i}}.
\]
Since $L_{d_1,d_2}\mid Q_\rho$, the valuation restrictions~\eqref{eq_cond_divisibility} give
\[
    G_j \leq q_i^{\rho_i}\gcd(d_{\kappa(j)},q_i^{\rho_i}).
\]
Hence, for $2r<j\leq4r$,
\begin{align*}
    p_{2j}(b)=p_{2j+1}(b) &\leq \frac{q_i^{\sigma_i}\gcd(d_{\kappa(j)},q_i^{\rho_i})}{L_{d_1,d_2}}.
\end{align*}
The counting argument is the same as in the Type~I case, where
the weights on the final iteration were bounded by $q_i^{\sigma_i}/M_d$.
Here we use a common modulus $L_{d_1,d_2}$ for both multipliers,
so $G_j$ can exceed $q_i^{\rho_i}$. This accounts for the
additional factor $\gcd(d_{\kappa(j)},q_i^{\rho_i})$ in the
upper bound.
All other weights equal $\frac{1}{L_{d_1,d_2}}$.
Since each base occurs once for each multiplier in the final truncation round, and each step contributes two weights, we obtain
\begin{equation} \label{eq_bound_weights}
    \prod_{h=1}^{8r+1}p_h(b_h) \leq \frac{(Q_1Q_2)^2}{L_{d_1,d_2}^{8r+1}}\prod_{i=1}^r q_i^{4\sigma_i} \ll \frac{(Q_1Q_2)^2}{L_{d_1, d_2}^{8r+1}} \mathfrak{S}^{4r},
\end{equation}
i.e. we lose, up to a constant, a factor $(Q_1 Q_2)^2 \mathfrak{S}^{4r}$ when replacing the weights $p_h(b_j)$ by uniform weights.

We now distinguish between small and large values of $Q_1,Q_2$.
Let $Z\geq 1$ be a parameter to be chosen later.
Since the $p_h$ are probability weights and $|F^{(d_1,d_2)}|\leq1$, the weighted residue average is at most $1$.
As in the treatment of large gcd classes in Section~\ref{sec_type1}, Lemma~\ref{lem_rough_number_bounds} gives
\[
    \sum_{\substack{d\leq D\\\gcd(d,Q_\rho)>Z}}1_y^{(Q)}(d) \ll \frac{D}{\log y}Z^{-1/2}.
\]
Therefore, the contribution of pairs $(d_1, d_2)$ with $\max(Q_1,Q_2)>Z$ is bounded by
\[
    \ll \Big(\frac{D^2N}{(\log y)^3}\Big)^PZ^{-1/2}.
\]
For the remaining pairs, we use the preceding bound for the weights~\eqref{eq_bound_weights}.
Since $(Q_1Q_2)^2\leq Z^4$, their contribution to the main term is at most
\begin{align*}
    \ll \Big(\frac{D}{\log y}\Big)^{2(P-1)}\frac{N^P}{(\log y)^P}Z^4\mathfrak S^{4r} \cdot\sum_{\substack{d_1,d_2\leq D\\Q_1,Q_2\leq Z \\\text{\eqref{eq_cond_divisibility} holds}}}1_y^{(Q)}(d_1)1_y^{(Q)}(d_2) & \\ \cdot
    \E_{b_1,\ldots,b_{8r+1}\bmod L_{d_1,d_2}}\Big| & \E_{b_0\bmod L_{d_1,d_2}}F^{(d_1,d_2)}(b_0,\bm b) \Big|.
\end{align*}

Applying Cauchy's inequality to the combined sum over the retained pairs $(d_1,d_2)$ and the outer residue averages, we introduce one additional cube direction.
Since $L_{d_1,d_2}\mid Q_\rho$, periodicity allows us to lift the complete residue averages modulo $L_{d_1, d_2}$ to averages modulo $Q_\rho$.
We then replace each pair of shift variables by its difference, apply the Chinese Remainder Theorem to separate the bases, and use Gowers--Cauchy--Schwarz just as in Section~\ref{sec_type1}.
Extending the resulting non-negative sum to all $d_1,d_2\leq D$, we obtain
\begin{multline} \label{type_II_with_coupled_Gowers}
        S_0^P \ll \Big( \frac{D^2N}{(\log y)^3} \Big)^P \cdot \bigg[ \mathfrak S^{4r}Z^4 \bigg( \frac{(\log y)^2}{D^2}\sum_{d_1,d_2\leq D}1_y^{(Q)}(d_1)1_y^{(Q)}(d_2)\prod_{i=1}^r\mathcal G_i(d_1,d_2)^{2^{4r+2}}\bigg)^{1/2} \\ +
        Z^{-1/2}+\mathfrak{S}^{-\eta}+\exp(-cs\log s)+R_{total}\bigg],
\end{multline}
where
\[
    \mathcal G_i(d_1,d_2) := \norm{f_{i,1}^{(\rho_i)}(d_1\cdot \bullet)\otimes f_{i,2}^{(\rho_i)}(d_2\cdot \bullet)}_{U^{4r+2}(\Z/q_i^{\rho_i}\Z)}
\]
and
\[
    R_{total} \ll E_1+E_2+R^2(\log N)^{O(1)}q_1^{-3c_Q\rho_1/4}.
\] Here the Gowers norm of the matrix-valued function denotes the maximum of the Gowers norms of its entries as usual. By~\eqref{choice_of_qrho_type2} and $N^{\delta}\leq D \leq N^{\Theta}$, we have $q_1^{\rho_1} \gg N^{a}$ for some $a = a(\delta, \Theta, r)>0$ and we choose $R = N^{\vartheta}$ with $\vartheta\in (0,\frac{a c_Q}{4})$.

The required upper bound will now follow from the next two statements:

\begin{lemma} \label{lem_rough_fixed_gcd_reduction}
Let $Q\geq1$ be fixed, let $2\leq y\leq D$, and suppose that
$Q_\rho\mid Q^\infty$ and $Q_\rho\leq D^{1/2}$.
Let $Q_1,Q_2\mid Q_\rho$ and write $G_m:=(\Z/m\Z)^\times$.
If $A:\Z^2\to\R_{\geq0}$ is $Q_\rho$-periodic in both
variables, then
\[
    \sum_{\substack{d_1,d_2\leq D\\
                    (d_1,Q_\rho)=Q_1\\
                    (d_2,Q_\rho)=Q_2}}
    1_y^{(Q)}(d_1)1_y^{(Q)}(d_2)A(d_1,d_2)
    \ll
    \frac{D^2}{Q_1Q_2(\log y)^2}
    \E_{u,v\in G_{Q_\rho}} A(Q_1u,Q_2v).
\]
\end{lemma}

\begin{proof}
$z:=\min(y,\lceil \frac{D}{Q_{\rho}} \rceil)$.
Since $Q_\rho\leq D^{1/2}$ and $y\leq D$, we have
$\log z\asymp\log y$. Writing $d=a+Q_\rho t$, we see that $t$
runs over at most $\lceil \frac{D}{Q_{\rho}} \rceil$ consecutive integers. Moreover, since
$\gcd(Q_\rho,P^{(Q)}(z))=1$, we may choose $b$ such that
$Q_\rho b\equiv a\bmod P^{(Q)}(z)$. Then
\[
    1_y^{(Q)}(a+Q_\rho t)
    \leq 1_z^{(Q)}(a+Q_\rho t)
    = 1_z^{(Q)}(b+t).
\]
Thus Lemma~\ref{lem_rough_number_bounds}~\textup{(i)}, applied
to the translated interval, gives uniformly for $a\bmod Q_\rho$
\[
    \sum_{\substack{d\leq D\\d\equiv a\bmod Q_\rho}}
    1_y^{(Q)}(d)
    \ll_Q \frac{\lceil D / Q_{\rho} \rceil}{\log z}
    \ll_Q \frac{D}{Q_\rho\log y}.
\]

Then splitting the two sums into residue classes gives
\[
    \sum_{\substack{d_1,d_2\leq D\\
                    (d_1,Q_\rho)=Q_1\\
                    (d_2,Q_\rho)=Q_2}}
    1_y^{(Q)}(d_1)1_y^{(Q)}(d_2)A(d_1,d_2)
    \ll
    \frac{D^2}{Q_\rho^2(\log y)^2}
    \varphi\big(\frac{Q_\rho}{Q_1}\big) \varphi\big(\frac{Q_\rho}{Q_2}\big)
    \E_{\substack{u\in G_{Q_\rho/Q_1}\\
                  v\in G_{Q_\rho/Q_2}}}
    A(Q_1u,Q_2v).
\]
Finally, we apply $\varphi(\frac{Q_\rho}{Q_\nu})\leq \frac{Q_\rho}{Q_\nu}$ for $\nu=1,2$ and extend the expectation over $u,v$ to $G_{Q_\rho}$ by surjectivity.
\end{proof}

\begin{proposition}\label{prop_bilinear_Gowers}
    Let $q\geq2$, $\rho\geq2$, $k\geq2$, and let
    $q_{0,1},q_{0,2}\mid q^\rho$. Let $f:\N_0\to\U(d_f)$ and $g:\N_0\to\U(d_g)$, and assume that $g$ has the carry property in base $q$ with constant $c\geq1$ and exponent $0<\eta\leq1$.
    Then
    \[
        \E_{\substack{a\bmod q^\rho\\(a,q)=1}}
        \norm{
            f^{(\rho)}(q_{0,1}a\cdot \bullet)
            \otimes g^{(\rho)}(q_{0,2}\cdot \bullet)
        }_{U^k(\Z/q^\rho\Z)}^{2^k}
        \ll_{c,q,k,d_f,d_g}
        \\
        q_{0,1}^{\eta(k+2)/2^{k+2}}
        q_{0,2}^{\eta/8}
        \norm{f^{(\rho)}}_
        {U^{k+1}(\Z/q^\rho\Z)}^{\eta/2}.
    \]
\end{proposition}

The proof of this proposition will be given at the end of the section. We are now ready to complete the proof of Proposition~\ref{prop_type_II}. Put
\[
    \Gamma:=
    \prod_{i=1}^r
    \norm{f_{i,1}^{(\rho_i)}}_
    {U^{4r+3}(\Z/q_i^{\rho_i}\Z)}.
\]
For $Q_1,Q_2\mid Q_\rho$, put
$q_{i,\nu}:=\gcd(Q_\nu,q_i^{\rho_i})$ for $\nu=1,2$.
Splitting the multipliers according to their gcd with $Q_\rho$ and applying Lemma~\ref{lem_rough_fixed_gcd_reduction}, Chinese remainder theorem, and Proposition~\ref{prop_bilinear_Gowers}, we obtain 
\begin{align*}
    &\frac{(\log y)^2}{D^2}
    \sum_{d_1,d_2\leq D}
    1_y^{(Q)}(d_1)1_y^{(Q)}(d_2)
    \prod_{i=1}^r \mathcal G_i(d_1,d_2)^{2^{4r+2}} \\
    &\qquad\ll
    \sum_{Q_1,Q_2\mid Q_\rho}\frac{1}{Q_1Q_2}
    \E_{u,v\in G_{Q_\rho}}
    \prod_{i=1}^r \mathcal G_i(Q_1u,Q_2v)^{2^{4r+2}}
    \\
    &\qquad=
    \sum_{Q_1,Q_2\mid Q_\rho}\frac{1}{Q_1Q_2}
    \prod_{i=1}^r
    \E_{u,v\in G_{q_i^{\rho_i}}}
    \mathcal G_i(q_{i,1}u,q_{i,2}v)^{2^{4r+2}}
    \\
    &\qquad=
    \sum_{Q_1,Q_2\mid Q_\rho}\frac{1}{Q_1Q_2}
    \prod_{i=1}^r
    \E_{a\in G_{q_i^{\rho_i}}}
    \mathcal G_i(q_{i,1}a,q_{i,2})^{2^{4r+2}}
    \\
    &\qquad\ll
    \sum_{Q_1,Q_2\mid Q_\rho}\frac{1}{Q_1Q_2}
    \prod_{i=1}^r
    \bigg(
        q_{i,1}^{\eta(4r+4)/2^{4r+4}}
        q_{i,2}^{\eta/8}
        \norm{f_{i,1}^{(\rho_i)}}_
        {U^{4r+3}(\Z/q_i^{\rho_i}\Z)}^{\eta/2}
    \bigg)
    \\
    &\qquad=
    \Gamma^{\eta/2}
    \sum_{Q_1,Q_2\mid Q_\rho}
    Q_1^{-1+\eta(4r+4)/2^{4r+4}}
    Q_2^{-1+\eta/8}
    \ll_Q \Gamma^{\eta/2}.
\end{align*}
Here we used that $\frac{Q_\nu}{q_{i,\nu}}$ is a unit modulo $q_i^{\rho_i}$
and that $\prod_{i=1}^r q_{i,\nu}=Q_\nu$. The two divisor sums are
bounded by convergent Euler products over $p\mid Q$.

Using the preceding bounds for $E_1,E_2,E_3$ and the
preliminary errors, we have
$R_{total}\ll N^{-c_6\eta}$ for some sufficiently small
fixed $c_6>0$. Thus,
\eqref{type_II_with_coupled_Gowers} gives
\[
    S_0^P
    \ll
    \Big(\frac{D^2N}{(\log y)^3}\Big)^P
    \bigg(
        \mathfrak S^{4r}Z^4\Gamma^{\eta/4}
        +Z^{-1/2}
        +\mathfrak S^{-\eta}
        +
        \Big(\frac{\log N}{\log y}\Big)^{
            -c\frac{\log N}{\log y}
        }
        +N^{-c_6\eta}
    \bigg),
\]
where we used
$s=\vartheta \frac{\log N}{\log y}$, as in
Section~\ref{sec_type1}.

Finally, choose a sufficiently small fixed
$\beta^*>0$, with $\beta^*\leq c_6$, such that the
following choices satisfy all the preceding
restrictions. Put
\[
    Z=N^\beta
    :=
    \min\Big(
        N^{\beta^*},
        \Gamma^{-\eta/(2(4r+9))}
    \Big),
    \qquad
    \mathfrak S\asymp Z^{1/2}.
\]
If $\Gamma=0$, we take $Z=N^{\beta^*}$.
The case of bounded $Z$ follows from the trivial
rough-number bounds. Otherwise, we choose the integers
$\sigma_i$ so that $q_i^{\sigma_i}\asymp\mathfrak S$
for every $1\leq i\leq r$.
We then have
\[
    \mathfrak S^{4r}Z^4\Gamma^{\eta/4}
    \ll Z^{-1/2}\leq Z^{-\eta/2},
    \qquad
    \mathfrak S^{-\eta}\ll Z^{-\eta/2},
    \qquad
    N^{-c_6\eta}\leq Z^{-\eta/2},
\]
and
\[
    Z^{-\eta/2}
    \ll
    N^{-\beta^*\eta/2}
    +
    \Gamma^{\eta^2/(4(4r+9))}.
\]
Choose $u_0>0$ sufficiently small that
$\frac{\vartheta}{u_0}\geq s_0$, where $s_0$ is the threshold
required by Proposition~\ref{prop_sieve}.
Substituting these parameter choices and taking the
$P$-th root, we obtain
\[
    S_0
    \ll
    \frac{D^2N}{(\log y)^3}
    \Big(
        \prod_{i=1}^r
        \norm{f_{i,1}^{(\rho_i)}}_
        {U^{4r+3}(\Z/q_i^{\rho_i}\Z)}
    \Big)^{\kappa_1\eta^2}
    +
    D^2N^{1-\kappa_2\eta}
    +
    \frac{D^2N}{(\log y)^3}
    \Big(\frac{\log N}{\log y}\Big)^{
        -\kappa_3\frac{\log N}{\log y}
    },
\]
for some fixed $\kappa_1,\kappa_2,\kappa_3>0$. 
This completes the proof.

\begin{proof}[Proof of Proposition~\ref{prop_bilinear_Gowers}]
    Put $M:=q^\rho$ and
    \[
        S_0:=
        \E_{\substack{a\bmod M\\(a,q)=1}}
        \norm{
            f^{(\rho)}(q_{0,1}a\cdot \bullet)
            \otimes g^{(\rho)}(q_{0,2}\cdot \bullet)
        }_{U^k(\Z/M\Z)}^{2^k}.
    \] Define
    \[
        Z_a(n,\bm h)
        :=
        \bigotimes_{\bm\eps\in\{0,1\}^k}
        \Con^{|\bm\eps|}
        \bigg[
            f^{(\rho)}
            \big(
                q_{0,1}a(n+\langle\bm\eps,\bm h\rangle)
            \big)
            \otimes
            g^{(\rho)}
            \big(
                q_{0,2}(n+\langle\bm\eps,\bm h\rangle)
            \big)
        \bigg].
    \]
    Each scalar entry Gowers cube is an entry of
    $\E_{n,\bm h\bmod M}Z_a(n,\bm h)$. Consequently,
    \[
        S_0
        \leq
        \E_{\substack{a\bmod M\\(a,q)=1}}
        \bigg\|
            \E_{n,\bm h\bmod M}Z_a(n,\bm h)
        \bigg\|_F.
    \]
    Applying Cauchy's inequality to the averages over
    $a$ and $\bm h$ (for each entry), we obtain
    \[
        S_0^2
        \leq
        \E_{\substack{a\bmod M\\(a,q)=1}}
        \E_{\bm h\bmod M}
        \bigg\|
            \E_{n\bmod M}Z_a(n,\bm h)
        \bigg\|_F^2.
    \] Choose integers $\widetilde K_0\geq2$ and $\lambda_0$ such that
    \[
        \kappa:=
        \lceil\log_q(q_{0,2}\widetilde K_0)\rceil
        <\lambda_0<\rho,
        \qquad L:=q^{\lambda_0}.
    \] By periodicity and Cauchy's inequality,
    \[
        \bigg\|\E_{n\bmod M}Z_a(n,\bm h)\bigg\|_F^2
        \leq
        \E_{n\bmod M}
        \bigg\|
            \frac1{\widetilde K_0}
            \sum_{u=1}^{\widetilde K_0}Z_a(n+u,\bm h)
        \bigg\|_F^2.
    \] Opening the square we obtain
\[
    \frac1{\widetilde K_0^2}
    \sum_{u,v=1}^{\widetilde K_0}
    \E_{n\bmod M}
    \tr\big(
        Z_a(n+u,\bm{h})^H Z_a(n+v,\bm{h})
    \big).
\] Now put $r=u-v$ and replace $n+v$ by $n$. For each $r$, there are $\widetilde K_0-|r|$ pairs $(u,v)$. Therefore,
    \[
        S_0^2
        \leq
        \frac1{\widetilde K_0}
        \sum_{|r|<\widetilde K_0}
        \Big(1-\frac{|r|}{\widetilde K_0}\Big)
        \E_{\substack{a\bmod M\\(a,q)=1}}
        \E_{n,\bm h\bmod M}
        \tr\big(
            Z_a(n+r,\bm h)^H Z_a(n,\bm h)
        \big).
    \] Next, put
    \[
        T_{a,r}(n)
        :=
        \tr\big(
            f^{(\rho)}(q_{0,1}a(n+r))^H
            f^{(\rho)}(q_{0,1}an)
        \big).
    \]
    By the mixed-product property and multiplicativity
    of the trace for tensor products,
    \[
        \E_{n,\bm h\bmod M}
        \tr\big(
            Z_a(n+r,\bm h)^H Z_a(n,\bm h)
        \big)
        =
        \bigg\|
            T_{a,r}(\bullet)
            \tr\big(
                g^{(\rho)}(q_{0,2}(\bullet+r))^H
                g^{(\rho)}(q_{0,2}\cdot \bullet)
            \big)
        \bigg\|_{U^k}^{2^k}.
    \]
    In particular, this expression is non-negative.
    The term $r=0$ contributes $(d_fd_g)^{2^k}/\widetilde K_0$ to $S_0^2$, and negative shifts give the same contributions as positive shifts. Hence
    \[
        S_0^2
        \ll
        \frac1{\widetilde K_0}
        +
        \frac1{\widetilde K_0}\sum_{0<r<\widetilde K_0}
        \E_{\substack{a\bmod M\\(a,q)=1}}
        \bigg\|
            T_{a,r}(\bullet)
            \tr\big(
                g^{(\rho)}(q_{0,2}(\bullet+r))^H
                g^{(\rho)}(q_{0,2}\cdot \bullet)
            \big)
        \bigg\|_{U^k}^{2^k}.
    \]
    We now apply the carry property to $g^{(\rho)}$. Define
    \[
        h_r(n)
        :=
        \tr\big(
            g^{(\lambda_0)}(q_{0,2}(n+r))^H
            g^{(\lambda_0)}(q_{0,2}n)
        \big).
    \]
    This is an $L$-periodic scalar function satisfying
    $|h_r|\leq d_g$.

    Since $q_{0,2}r<q_{0,2}\widetilde K_0\leq q^\kappa$,
    the carry property, applied with parameters
    $\lambda_0$, $\rho-\kappa$, and $\kappa$, gives
    at most $c q^{\rho-\kappa-\eta(\lambda_0-\kappa)}$
    exceptional blocks of length $q^\kappa$.
    Each such block contains at most $q^\kappa / q_{0,2}+1$
    multiples of $q_{0,2}$. Moreover, as $n$ runs uniformly modulo $M$, $q_{0,2}n$ is uniform on the multiples of $q_{0,2}$
    modulo $M$.

    Outside these exceptional blocks and the residues
    for which adding $q_{0,2}r$ passes beyond $M-1$,
    we have
    \[
        g^{(\rho)}(q_{0,2}(n+r))^H
        g^{(\rho)}(q_{0,2}n)
        =
        g^{(\lambda_0)}(q_{0,2}(n+r))^H
        g^{(\lambda_0)}(q_{0,2}n).
    \]
    The exceptional proportion is therefore at most
    \[
        \frac{q_{0,2}}{M}
        c q^{\rho-\kappa-\eta(\lambda_0-\kappa)}
        \Big(\frac{q^\kappa}{q_{0,2}}+1\Big)
        +\frac{q_{0,2}\widetilde K_0}{M}
        \ll
        q^{-\eta(\lambda_0-\kappa)}
        +\frac{q_{0,2}\widetilde K_0}{M}
        \ll
        \Big(\frac{q_{0,2}\widetilde K_0}{L}\Big)^\eta.
    \]
    Here we used $q^\kappa\geq q_{0,2}$,
    $q^\kappa<q q_{0,2}\widetilde K_0$, and
    $q_{0,2}\widetilde K_0<L<M$.

    For each fixed $\bm h$, taking the union over
    the $2^k$ cube vertices changes only the implied
    constant. Since the traces are bounded in terms
    of the matrix dimensions, we conclude that
    \[
        S_0^2
        \ll
        \frac1{\widetilde K_0}
        +
        \Big(\frac{q_{0,2}\widetilde K_0}{L}\Big)^\eta
        +
        \frac1{\widetilde K_0}\sum_{0<r<\widetilde K_0}
        \E_{\substack{a\bmod M\\(a,q)=1}}
        \norm{T_{a,r} (\bullet) h_r (\bullet)}_{U^k}^{2^k}.
    \]

    Next we use the Fourier expansion
    \[
        h_r(n)
        =
        \sum_{j\bmod L}\widehat{h_r}(j)e\big( \frac{jn}{L} \big),
        \qquad
        \widehat{h_r}(j)
        :=
        \E_{x\bmod L}h_r(x)e\big(-\frac{jx}{L}\big).
    \]
    Applying Cauchy and Parseval, we get
    \[
        \sum_{j\bmod L}|\widehat{h_r}(j)|
        \leq
        L^{1/2}
        \Big(
            \sum_{j\bmod L}|\widehat{h_r}(j)|^2
        \Big)^{1/2}
        \leq d_gL^{1/2}.
    \]
    Since $k\geq2$ and $L\mid M$, multiplication by
    $e(\frac{jn}{L})$ preserves the $U^k$-norm. Thus
    \[
        \norm{T_{a,r} (\bullet) h_r (\bullet)}_{U^k}
        \leq
        \sum_{j\bmod L}|\widehat{h_r}(j)|
        \norm{T_{a,r}(\bullet)e(j\cdot\bullet/L)}_{U^k}
        \leq
        d_gL^{1/2}\norm{T_{a,r} (\bullet)}_{U^k}.
    \]
    It follows that
    \[
        S_0^2
        \ll
        \frac1{\widetilde K_0}
        +
        \Big(\frac{q_{0,2}\widetilde K_0}{L}\Big)^\eta
        +
        \frac{L^{2^{k-1}}}{\widetilde K_0}
        \sum_{0<r<\widetilde K_0}
        \E_{\substack{a\bmod M\\(a,q)=1}}
        \norm{T_{a,r} (\bullet)}_{U^k}^{2^k}.
    \]

    Next, write
    \[
        T_{a,r}(n)
        =
        \sum_{u,v=1}^{d_f}
        \overline{
            f_{u,v}^{(\rho)}(q_{0,1}a(n+r))
        }
        f_{u,v}^{(\rho)}(q_{0,1}an).
    \]
    The triangle inequality for $U^k$, invariance under complex conjugation, and H\"older inequality give
    \[
        \norm{T_{a,r}(\bullet)}_{U^k}^{2^k}
        \ll_{d_f,k}
        \sum_{u,v=1}^{d_f}
        \norm{
            f_{u,v}^{(\rho)}(q_{0,1}a(\bullet+r))
            \overline{
                f_{u,v}^{(\rho)}(q_{0,1}a\cdot\bullet)
            }
        }_{U^k}^{2^k}.
    \]
    Put
    \[
        \Gamma:=
        \norm{
            f^{(\rho)}(q_{0,1}\cdot\bullet)
        }_{U^{k+1}(\Z/M\Z)}.
    \]
    For each $a$ with $(a,q)=1$, make the change of variables
$n'=an$ and $h_j'=ah_j$ $(1\leq j\leq k)$ in the definition
of the $U^k$-norm. Since $a$ is invertible modulo $M$, the new
variables still run over all residues modulo $M$, and $a$ now
appears only in the shift $ar$. For each $b\bmod M$, at most
$\gcd(r,M)$ values of $a\bmod M$ satisfy $ar\equiv b\bmod M$.
Since the summands are nonnegative, we obtain
    \begin{multline*}
        \E_{\substack{a\bmod M\\(a,q)=1}}
        \norm{
            f_{u,v}^{(\rho)}(q_{0,1}a(\bullet+r))
            \overline{
                f_{u,v}^{(\rho)}(q_{0,1}a\cdot\bullet)
            }
        }_{U^k}^{2^k} 
        \\ \leq
        \frac{\gcd(r,M)}{\varphi(M)}
        \sum_{b\bmod M}
        \norm{
            f_{u,v}^{(\rho)}(q_{0,1}(\bullet+b))
            \overline{
                f_{u,v}^{(\rho)}(q_{0,1}\cdot\bullet)
            }
        }_{U^k}^{2^k} 
        \\ =
        \frac{M}{\varphi(M)}
        \gcd(r,M)
        \norm{
            f_{u,v}^{(\rho)}(q_{0,1}\cdot\bullet)
        }_{U^{k+1}}^{2^{k+1}}
        \ll_q
        \gcd(r,M)\cdot\Gamma^{2^{k+1}}.
    \end{multline*}
    Consequently,
    \[
        S_0^2
        \ll
        \frac1{\widetilde K_0}
        +
        \Big(\frac{q_{0,2}\widetilde K_0}{L}\Big)^\eta
        +
        \frac1{\widetilde K_0}\sum_{0<r<\widetilde K_0}\gcd(r,M)
        L^{2^{k-1}}\Gamma^{2^{k+1}}.
    \] Next, we have
    \[
        \frac1{\widetilde K_0}\sum_{0<r<\widetilde K_0}\gcd(r,M)
        =
        \frac1{\widetilde K_0}
        \sum_{\substack{d\mid M\\d<\widetilde K_0}}
        \varphi(d)
        \Big\lfloor\frac{\widetilde K_0-1}{d}\Big\rfloor
        \leq
        \sum_{\substack{d\mid M\\d<\widetilde K_0}}1
        \ll_q
        \big(\log(2\widetilde K_0)\big)^{\omega(q)}.
    \]
    Hence
    \begin{equation}\label{two_dilations_before_choice}
        S_0^2
        \ll
        \frac1{\widetilde K_0}
        +
        \Big(\frac{q_{0,2}\widetilde K_0}{L}\Big)^\eta
        +
        \big(\log(2\widetilde K_0)\big)^{\omega(q)}
        L^{2^{k-1}}\Gamma^{2^{k+1}}.
    \end{equation}

    We now choose the parameters. Put
    \[
        \delta:=q_{0,2}^{1/4}\Gamma.
    \]
    If $\delta$ is bounded from below by a sufficiently
    small fixed constant, the estimate
    $S_0\ll\delta^{\eta/2}$ follows from $S_0\leq1$.
    We may therefore assume that $\delta$ is
    sufficiently small, and choose
    \[
        \widetilde K_0:=\lfloor\delta^{-1}\rfloor,
        \qquad
        L:=q^{\lceil\log_q(q_{0,2}\delta^{-2})\rceil}
        \asymp q_{0,2}\delta^{-2}.
    \]

    We verify that these choices satisfy the required restrictions.
Since $f^{(\rho)}(q_{0,1}n)$ is unitary, the squared absolute
values of the entries in its first row sum to $1$ for every $n$.
Thus, after averaging over $n$, we can choose an entry
$F(n):=f_{1,v}^{(\rho)}(q_{0,1}n)$ such that
$\E_{n\bmod M}|F(n)|^2\geq \frac{1}{d_f}$. We have
\[
    \Gamma^{2^{k+1}}
    \geq
    \frac{1}{M}\sum_{b\bmod M}
    \norm{F(\bullet+b)\overline{F(\bullet)}}_{U^k}^{2^k}
    \geq
    \frac{1}{M}\norm{|F|^2}_{U^k}^{2^k}
    \geq
    \frac{d_f^{-2^k}}{M}.
\]
In the second inequality we kept only the term $b=0$, and in
the last we used $\norm{|F|^2}_{U^k}\geq\E_{n\bmod M}|F(n)|^2$.
     Therefore,
    \[
        \Gamma^{2^{k+1}}
        \geq \frac{d_f^{-2^k}}{M} \quad \Longrightarrow \quad
        M
        \geq
        d_f^{-2^k}
        q_{0,2}^{2^{k-1}}
        \delta^{-2^{k+1}},
    \] which implies
    \[
        \frac{L}{M}
        \leq
        qd_f^{2^k}
        q_{0,2}^{1-2^{k-1}}
        \delta^{2^{k+1}-2}
        \leq
        qd_f^{2^k}\delta^{2^{k+1}-2}
        <1
    \]
    when $\delta$ is sufficiently small.
    Also,
    \[
        q^\kappa
        <
        q q_{0,2}\widetilde K_0
        \leq
        q q_{0,2}\delta^{-1}
        <
        q_{0,2}\delta^{-2}
        \leq L.
    \]
    Thus $\kappa<\lambda_0<\rho$ and $\widetilde K_0\geq2$.

    Substituting these choices into
    \eqref{two_dilations_before_choice}, and using
    $\Gamma=\delta q_{0,2}^{-1/4}$, we obtain
    \[
        S_0^2
        \ll
        \delta+\delta^\eta
        +
        \big(\log(2/\delta)\big)^{\omega(q)}
        \big(q_{0,2}\delta^{-2}\big)^{2^{k-1}}
        \big(\delta q_{0,2}^{-1/4}\big)^{2^{k+1}}
        =
        O\Big(
            \delta+\delta^\eta
            +
            \big(\log(2/\delta)\big)^{\omega(q)}
            \delta^{2^k}
        \Big)
        \ll
        \delta^\eta.
    \]
    Therefore,
    \[
        S_0
        \ll
        \delta^{\eta/2}
        =
        q_{0,2}^{\eta/8}\Gamma^{\eta/2}.
    \]

    Finally, Lemma~\ref{le_Gowers_arithmetic} gives
    \[
        \Gamma
        =
        \norm{
            f^{(\rho)}(q_{0,1}\cdot)
        }_{U^{k+1}(\Z/(M/q_{0,1})\Z)}
        \leq
        q_{0,1}^{(k+2)/2^{k+1}}
        \norm{
            f^{(\rho)}
        }_{U^{k+1}(\Z/M\Z)}.
    \]
    Combining the last two estimates proves
    \[
        S_0
        \ll
        q_{0,1}^{\eta(k+2)/2^{k+2}}
        q_{0,2}^{\eta/8}
        \norm{
            f^{(\rho)}
        }_{U^{k+1}(\Z/M\Z)}^{\eta/2},
    \]
    as required.
\end{proof}



    \section{Local theorem}

In this section, we prove Theorem~\ref{local_thm}.
Our proof follows the general strategy used by Drmota~\cite{Drmota_01} for integers in two bases.
First, by the orthogonality of additive characters, we can write
\[
    S(x) := \# \Big\{ p \le x : s_{q_1} (p) = k_1, \ s_{q_2} (p) = k_2 \Big\} = 
    \int_0^1 \int_0^1 \sum_{p \le x} e\big( \alpha s_{q_1} (p) + \beta s_{q_2} (p) - \alpha k_1 - \beta k_2 \big) d\alpha d\beta. 
\] Next, we rewrite the integrals in a more convenient form, which will allow us to split them into major and minor arcs. For the integral over $\alpha$, we have
\begin{align*}
    \int_0^1 e\big( \alpha s_{q_1} (p) - \alpha k_1 \big) d\alpha &= \int_{-\frac{1}{2(q_1-1)}}^{1-\frac{1}{2(q_1-1)}} e\big( \alpha s_{q_1} (p) - \alpha k_1 \big) d\alpha\\
    &= \sum_{\ell \bmod (q_1 - 1)} \int_{\frac{\ell}{(q_1-1)} -\frac{1}{2(q_1-1)}}^{\frac{\ell}{(q_1-1)} + \frac{1}{2(q_1-1)}} e\big( \alpha s_{q_1} (p) - \alpha k_1 \big) d\alpha\\
    &= \sum_{\ell \bmod (q_1 - 1)} \int_{-\frac{1}{2(q_1-1)}}^{\frac{1}{2(q_1-1)}} e\Big( \alpha s_{q_1} (p) + \frac{s_{q_1} (p) \ell}{q_1 - 1} - \alpha k_1 - \frac{k_1 \ell}{q_1 - 1} \Big) d\alpha\\
    &= (q_1 - 1) \Id \Big( s_{q_1} (p) \equiv k_1 \bmod (q_1 - 1) \Big) \int_{-\frac{1}{2(q_1-1)}}^{\frac{1}{2(q_1-1)}} e\big( \alpha s_{q_1} (p) - \alpha k_1 \big) d\alpha\\
    &=(q_1 - 1) \Id \Big( p \equiv k_1 \bmod (q_1 - 1) \Big) \int_{-\frac{1}{2(q_1-1)}}^{\frac{1}{2(q_1-1)}} e\big( \alpha s_{q_1} (p) - \alpha k_1 \big) d\alpha.
\end{align*} We apply the same transformation to the integral over $\beta$. Thus, we obtain
\[
    S(x) =
    (q_1 - 1) (q_2 - 1) \int_{-\frac{1}{2(q_1-1)}}^{\frac{1}{2(q_1-1)}} \int_{-\frac{1}{2(q_2-1)}}^{\frac{1}{2(q_2-1)}} \sum_{\substack{p \le x \\ p \equiv k_1 \bmod (q_1-1) \\ p \equiv k_2 \bmod (q_2-1)}} e\big( \alpha s_{q_1} (p) + \beta s_{q_2} (p) - \alpha k_1 - \beta k_2 \big) d\beta d\alpha.
\]

We now split the new double integral into major and minor arcs:
\[
    S(x) = S_{\mathcal{M}} (x) + S_{\mathbbm{m}} (x),
\] where 
\begin{gather*}
    \mathcal{M} := \Big[ -\frac{K}{\sqrt{\log x}}, \frac{K}{\sqrt{\log x}} \Big]^2, \\
    \mathbbm{m} := \Big[ -\frac{1}{2(q_1-1)}, \frac{1}{2(q_1-1)} \Big] \times  \Big[ -\frac{1}{2(q_2-1)}, \frac{1}{2(q_2-1)} \Big] \ \setminus \ \mathcal{M}.
\end{gather*} Throughout the proof, let $K=K(x)$ satisfy
$K\to\infty$ as $x\to\infty$ and $K\leq\log\log\log x$. 

We now introduce some notation. Put
\[
    \mu_q:=\frac{q-1}{2},
    \qquad
    \sigma_q^2:=\frac{q^2-1}{12}, \qquad  L_i:=\lceil \log_{q_i}x\rceil \quad \text{for } i = 1,2.
\] Let $\varepsilon_j(n)$ denote the $j$-th digit of $n$ in base $q_1$,
and let $\delta_j(n)$ denote the $j$-th digit of $n$ in base $q_2$.
Thus
\[
    s_{q_1}(n)=\sum_{0\le j\le L_1}\varepsilon_j(n),
    \qquad
    s_{q_2}(n)=\sum_{0\le j\le L_2}\delta_j(n).
\]

Let $d:=\gcd(q_1-1,q_2-1)$, $Q_0:=\operatorname{lcm}(q_1-1,q_2-1) =\frac{(q_1-1)(q_2-1)}{d}$. Let us assume that $k_1\equiv k_2 \bmod d$, and let $a_0\bmod Q_0$ be the unique
residue class satisfying $a_0\equiv k_1 \pmod {q_1-1}$, and
$a_0\equiv k_2 \pmod {q_2-1}$. Then we define
\[
    \pi (x;a_0, Q_0):=
    \# \big\{p\le x:p\equiv a_0 \bmod Q_0 \big\}.
\] Since $Q_0$ is fixed and $(a_0,Q_0)=1$, the prime number theorem in
arithmetic progressions gives, for every $A>0$, 
\begin{equation} \label{PNT_fixed_AP}
    \pi (x; a_0, Q_0) =
    \frac{\pi(x)}{\varphi(Q_0)}
    +O_A\Big(\frac{x}{(\log x)^A}\Big).
\end{equation} In light of recent developments, we note that the Generalized Riemann Hypothesis, or even a Quasi-Riemann Hypothesis for the Dirichlet $L$-functions modulo $Q_0$, would give a much smaller error term in~\eqref{PNT_fixed_AP}, but the classical estimate suffices for our purposes here.

    \vspace{2ex}

    \subsection{Minor arcs}

    Here our main goal is to prove the following proposition:

\begin{proposition} \label{minor_arcs_prop}
    Let $r\geq1$ be fixed, and let $q_1,\ldots,q_r$ be pairwise
    coprime bases. Let $k_1,\ldots,k_r$, $a_0$, and $Q_0$ be as
    above, so that $Q_0=\lcm(q_1-1,\ldots,q_r-1)$ and
    $a_0\bmod Q_0$ is the common reduced residue class satisfying $a_0\equiv k_i\bmod(q_i-1)$ for $1\leq i\leq r$.
    Then there exist $c,\kappa>0$ such that for all
    sufficiently large $x$ and for all
    $(\alpha_1,\ldots,\alpha_r)\in[0,1]^r$ one has
    \[
        \bigg|
            \sum_{\substack{p\leq x\\
                p\equiv k_i\bmod(q_i-1) \\ 1\leq i\leq r}}
            e\Big(\sum_{i=1}^r\alpha_i s_{q_i}(p)\Big)
        \bigg|
        \ll_{q_i,k_i}
        \pi(x;a_0,Q_0)
        x^{-c\sum_{i=1}^r \norm{(q_i-1)\alpha_i}^2}
        +x^{1-\kappa}.
    \]
\end{proposition}

\begin{proof}
    We put
    \[
        \Delta:=\sum_{i=1}^r\norm{(q_i-1)\alpha_i}^2.
    \]
    In particular, $0\leq\Delta\leq \frac{r}{4}$. All constants below are independent of $\alpha_1,\ldots,\alpha_r$.
    We use the following Gowers norm estimate for the sum
    of digits: for every fixed integer $s\geq2$, there exists
    $a_{q,s}>0$ such that
    \begin{equation} \label{digit_gowers_minor_arcs}
        \norm{
            e\big(\theta s_q^{(\rho)}(\cdot)\big)
        }_{U^s[\Z/q^\rho\Z]}
        \ll_{q,s}
        q^{-a_{q,s}\rho\norm{(q-1)\theta}^2},
    \end{equation}
    uniformly for $\theta\in\R$ and $\rho\geq1$.
    This is the base-$q$ case of the estimate at the end of the
    proof of~\cite[Theorem~1.4]{JelinekGowers}, where $h=q-1$.

    Next, put
    \[
        f_i(n):=e\big(\alpha_i s_{q_i}(n)\big),
        \qquad 1\leq i\leq r.
    \]
    These functions have the carry property with $c=\eta=1$,
    uniformly in $\alpha_1,\ldots,\alpha_r$.
    Applying~\eqref{digit_gowers_minor_arcs} with $s=15r+2$,
    we may choose constants $C_0\geq1$ and $0<a\leq1$,
    depending only on $q_1,\ldots,q_r$, such that
    \[
        \norm{f_i^{(\rho)}}_{U^{15r+2}(\Z/q_i^\rho\Z)}
        \leq
        C_0q_i^{-a\rho\norm{(q_i-1)\alpha_i}^2}
    \]
    for every $1\leq i\leq r$ and every integer $\rho\geq1$.
    At least one of the quantities $\norm{(q_i-1)\alpha_i}^2$
    is at least~$\frac{\Delta}{r}$. Hence, for some $i_0\in\{1,\ldots,r\}$,
    \[
        \norm{f_{i_0}^{(\rho)}}_
        {U^{15r+2}(\Z/q_{i_0}^\rho\Z)}
        \leq
        C_0q_{i_0}^{-\rho\beta_*},
        \qquad
        \beta_*:=\frac{a\Delta}{r},
    \]
    for every integer $\rho\geq1$.
    Since $0\leq\beta_*\leq \frac{1}{4}$, Proposition~\ref{th_PNT_technical}
    applies with $\eta=1$ and $\beta$ replaced by $\beta_*$.
    It gives
    \[
        \bigg|
            \sum_{n\leq x}\Lambda(n)\prod_{i=1}^r f_i(n)
        \bigg|
        \ll
        x^{1-\kappa_0\beta_*/r}
        =
        x^{1-\kappa_0a\Delta/r^2},
    \]
    where $\kappa_0>0$ is the constant in that proposition.
    Thus, for some fixed $0<c\leq \frac{1}{r}$,
    \[
        \bigg|
            \sum_{n\leq x}\Lambda(n)
            e\Big(\sum_{i=1}^r\alpha_i s_{q_i}(n)\Big)
        \bigg|
        \ll x^{1-c\Delta}.
    \]
    This estimate is uniform also when $\Delta$ tends to zero
    with $x$.

    Removing higher prime powers, whose contribution is
    $O(x^{1/2}(\log x)^2)$, and applying partial summation,
    we obtain
    \begin{equation} \label{minor_arcs_primes_unrestricted}
        \bigg|
            \sum_{p\leq x}
            e\Big(\sum_{i=1}^r\alpha_i s_{q_i}(p)\Big)
        \bigg|
        \ll
        \frac{x}{\log x}x^{-c\Delta}
        +
        x^{1-\kappa}
    \end{equation}
    for some fixed $0<\kappa<1$.
    The implied constant is uniform in $\alpha_1,\ldots,\alpha_r$,
    since $0\leq c\Delta \leq \frac{1}{4}$.

    To impose the congruence conditions, we use
    \[
        \Id_{n\equiv k_i\bmod(q_i-1)}
        =
        \frac{1}{q_i-1}
        \sum_{j_i\bmod(q_i-1)}
        e\Big(\frac{j_i(n-k_i)}{q_i-1}\Big).
    \]
    Since $s_{q_i}(n)\equiv n\bmod(q_i-1)$, the Fourier factors
    depending on $n$ can be absorbed by replacing each $\alpha_i$
    by $\alpha_i+\frac{j_i}{q_i-1}$. These replacements leave
    $\Delta$ unchanged. Averaging the bound
    \eqref{minor_arcs_primes_unrestricted} over
    $j_1,\ldots,j_r$, we therefore obtain
    \[
        \bigg|
            \sum_{\substack{p\leq x\\
                p\equiv k_i\bmod(q_i-1) \\ 1\leq i\leq r}}
            e\Big(\sum_{i=1}^r\alpha_i s_{q_i}(p)\Big)
        \bigg|
        \ll_{q_i,k_i}
        \frac{x}{\log x}x^{-c\Delta}
        +
        x^{1-\kappa}.
    \]
    Since $\pi(x;a_0,Q_0)\sim \frac{x}{\varphi(Q_0)\log x}$ by the prime number theorem in arithmetic progressions, the result follows.
\end{proof}

Let
\[
    \mathcal B :=
    \Big[-\frac{1}{2(q_1-1)},\frac{1}{2(q_1-1)}\Big]
    \times
    \Big[-\frac{1}{2(q_2-1)},\frac{1}{2(q_2-1)}\Big].
\]
The minor arcs are the union of the two strips
\[
    \mathbbm m
    =
    \Big\{(\alpha,\beta)\in\mathcal B:
        |\alpha|>\frac{K}{\sqrt{\log x}}\Big\}
    \,\cup\,
    \Big\{(\alpha,\beta)\in\mathcal B:
        |\beta|>\frac{K}{\sqrt{\log x}}\Big\}.
\]
We bound the integral of the absolute value over $\mathbbm m$
by the sum of the integrals over these two strips. On each strip, we use the Gaussian tail bound in the coordinate constrained by $\frac{K}{\sqrt{\log x}}$ and integrate the Gaussian over the whole real line in the other coordinate.

On $\mathcal B$ we have
$\norm{(q_1-1)\alpha}=(q_1-1)|\alpha|$ and
$\norm{(q_2-1)\beta}=(q_2-1)|\beta|$. Put
$c_0:=\min\{c(q_1-1)^2,c(q_2-1)^2\}$.
Rescaling both coordinates by $\sqrt{\log x}$ and applying
the Gaussian tail bound on each strip, we obtain
\begin{multline*}
    |S_{\mathbbm{m}}(x)|
    \ll
    \frac{\pi(x;a_0,Q_0)}{\log x}
    \bigg(\int_K^\infty \exp(-c_0 u^2)\,du\bigg)
    \bigg(\int_{\R}\exp(-c_0 v^2)\,dv\bigg)
    + x^{1-\kappa}
    \\ \ll
    \frac{\pi(x;a_0,Q_0)}{\log x}
    \frac{\exp(-c_0 K^2)}{K}
    + x^{1-\kappa}.
\end{multline*}
Clearly, the right hand side in the last inequality is $o(\frac{\pi(x)}{\log x})$
as $x\to\infty$.

    \vspace{2ex}

\subsection{Major arcs}

With the above notation, the major-arc contribution is given by
\begin{align*}
    S_{\mathcal M}(x) =
    (q_1-1)(q_2-1)
    \int_{-K/\sqrt{\log x}}^{K/\sqrt{\log x}}
    \int_{-K/\sqrt{\log x}}^{K/\sqrt{\log x}} &  \\
    \sum_{\substack{p\le x\\ p\equiv a_0\bmod Q_0}}
    e\Big(
        \alpha s_{q_1}(p)+\beta s_{q_2}(p)
        &-\alpha k_1-\beta k_2
    \Big)
    \,d\alpha\,d\beta.
\end{align*}

We first remove the low and high digits. Fix $ 0 < \nu < \frac{1}{2} $, and define
\begin{gather*}
    \mathcal J_i
    :=
    \{j\in\mathbb Z:L_i^\nu<j\le L_i-L_i^\nu\},
    \qquad
    \widetilde L_i:=|\mathcal J_i|, \\
    s_{q_1}^{\ast}(n):=\sum_{j\in\mathcal J_1}\varepsilon_j(n),
    \qquad
    s_{q_2}^{\ast}(n):=\sum_{j\in\mathcal J_2}\delta_j(n).
\end{gather*} Since $|s_{q_i}(n)-s_{q_i}^{\ast}(n)| \ll_{q_i} L_i^\nu$ and $|\alpha|,|\beta|\leq \frac{K}{\sqrt{\log x}}$, we have
\[
    e\big(\alpha s_{q_1}(p)+\beta s_{q_2}(p)\big)
    =
    e\big(\alpha s_{q_1}^{\ast}(p)+\beta s_{q_2}^{\ast}(p)\big)
    +
    O\Big(
        \frac{K(\log x)^\nu}{\sqrt{\log x}}
    \Big).
\]
After integration over the major arcs, this gives
\begin{align}
    S_{\mathcal M}(x)
    =
    (q_1-1)(q_2-1)
    \int_{-K/\sqrt{\log x}}^{K/\sqrt{\log x}}
    \int_{-K/\sqrt{\log x}}^{K/\sqrt{\log x}} & \notag \\
     \label{truncate_boundary_digits}
    \sum_{\substack{p\le x\\ p\equiv a_0\bmod Q_0}}
    e\Big(
        \alpha s_{q_1}^{\ast}(p)+\beta s_{q_2}^{\ast}(p)
        -\alpha k_1-\beta k_2
    \Big) &
    \,d\alpha\,d\beta
    +
    O\Big(
        \pi(x)\frac{K^3(\log x)^\nu}{(\log x)^{3/2}}
    \Big).
\end{align}
Since $\nu<\frac12$, the error term is $o (\frac{\pi(x)}{\log x} )$.

Next, we will prove the following asymptotic formula for the sum over primes:

\begin{lemma} \label{lem:central_digits_major_arc}
    Let $K = K(x) > 0$ be a growing function of $x$ such that $K \le \log \log \log x$. Uniformly for
    $|\alpha|,|\beta|\leq \frac{K}{\sqrt{\log x}}$, one has
    \[
        \frac{1}{\pi(x;a_0,Q_0)}
        \sum_{\substack{p\le x\\ p\equiv a_0\bmod Q_0}}
        e\big(
            \alpha s_{q_1}^{\ast}(p)
            +
            \beta s_{q_2}^{\ast}(p)
        \big) =
        \bigg(
            \frac{1}{q_1}
            \sum_{a=0}^{q_1-1} e(\alpha a)
        \bigg)^{\widetilde L_1}
        \bigg(
            \frac{1}{q_2}
            \sum_{b=0}^{q_2-1} e(\beta b)
        \bigg)^{\widetilde L_2}
        +
        o \big( K^{-2} \big).
    \]
    The constants may depend on
    $q_1,q_2,\nu$, but not on $k_1,k_2,\alpha,\beta$.
\end{lemma}

In order to prove this lemma, we need three auxiliary statements. The first one is a (by now standard) corollary of Baker's theorem:

 \begin{lemma} \label{Baker_lemma}
        Let $q_1, q_2 > 1$ be coprime integers and let $m_1, m_2$ be integers such that $m_1 \neq 0 \bmod q_1$ and $m_2 \neq 0 \bmod q_2$. Then there exists a constant $C > 0$ depending on $q_1, q_2$ such that for all integers $k_1, k_2 > 1$ one has
        \[
            \Big| \frac{m_1}{q_1^{k_1}} + \frac{m_2}{q_2^{k_2}} \Big| \ge \max \Big( \frac{|m_1|}{q_1^{k_1}}, \frac{|m_2|}{q_2^{k_2}} \Big) \cdot \exp \Big( -C \log (\max(k_1, k_2)) \cdot \log (2\max (|m_1|, |m_2|)) \Big).
        \]
    \end{lemma} For the proof see~\cite[Corollary~5]{Drmota_01} or~\cite[Corollary~2]{DMR20}.
The second one is a standard estimate for exponential sums over primes.

\begin{lemma} \label{lem:prime_sum_small_frequency_AP}
    Let $Q\geq1$ be fixed and let $(a,Q)=1$.
    Suppose that $x\geq2$, $1\leq B=B(x)<\sqrt x$, and
    $\frac{B}{x} \leq |\delta| \leq \frac{1}{B}$.
    Then
    \[
        \bigg|
            \sum_{\substack{n\leq x\\n\equiv a\bmod Q}}
            \Lambda(n)e(\delta n)
        \bigg|
        \ll_Q
        x (\log x)^4
        \big(B^{-1/2}+x^{-1/5}\big).
    \]
\end{lemma}

\begin{proof}
    We use the standard exponential sum estimate
    \cite[Chapter~25]{Davenport}: if $(b,q)=1$ and
    $\big|\alpha-\frac bq \big|\leq\frac1{q^2}$,
    then, for $x\geq2$,
    \begin{equation} \label{standard_bound}
        \bigg|
            \sum_{n\leq x}\Lambda(n)e(\alpha n)
        \bigg|
        \ll
        \Big(
            xq^{-1/2}+x^{4/5}+x^{1/2}q^{1/2}
        \Big)(\log x)^4.
    \end{equation}
    We note that this bound was recently improved in~\cite{MPR26}. By orthogonality,
    \[
        \sum_{\substack{n\leq x\\n\equiv a\bmod Q}}
        \Lambda(n)e(\delta n)
        =
        \frac1Q
        \sum_{j=0}^{Q-1}
        e\Big(-\frac{ja}{Q}\Big)
        \sum_{n\leq x}
        \Lambda(n)e\Big(\Big(\delta+\frac jQ\Big)n\Big).
    \]
    Fix $0\leq j<Q$ and put
    \[
        \alpha:=\delta+\frac jQ,
        \qquad
        \mathcal Q:=
        \bigg\lceil\frac{2Qx}{B}\bigg\rceil.
    \]
    Dirichlet's approximation theorem gives coprime
    integers $b,q$ such that
    $1\leq q\leq\mathcal Q$, $\big|\alpha-\frac bq\big|
        \leq\frac1{q\mathcal Q}
        \leq\frac1{q^2}$.
    We first show that $\frac{b}{q}\neq \frac{j}{Q}$. Otherwise,
    \[
        |\delta|
        =
        \Big|\alpha-\frac bq\Big|
        \leq\frac1{q\mathcal Q}
        \leq\frac{B}{2Qx}
        <\frac Bx,
    \]
    contradicting the lower bound on $|\delta|$.
    Therefore $Qb-jq$ is a nonzero integer, and hence
    \[
        1
        \leq |Qb-jq|
        \leq Qq|\delta|+\frac{Q}{\mathcal Q}
        \leq \frac{Qq}{B}+\frac12 \qquad \Longrightarrow \qquad
        \frac{B}{2Q}
        \leq q
        \leq\mathcal Q
        \leq(2Q+1)\frac xB.
    \]

    We keep this rational approximation fixed.
    Applying~\eqref{standard_bound}, we obtain
    \[
        \bigg|
            \sum_{n\leq x}\Lambda(n)e(\alpha n)
        \bigg|
        \ll_Q
        \big(
            xB^{-1/2}
            +x^{4/5}
        \big)(\log x)^4.
    \]
    After averaging over $j$, it follows that
    \[
        \bigg|
            \sum_{\substack{n\leq x\\n\equiv a\bmod Q}}
            \Lambda(n)e(\delta n)
        \bigg|
        \ll_Q
        x(\log x)^4
        \big(B^{-1/2}+x^{-1/5}\big).
    \]
\end{proof}

This lemma shows, in particular, that if $0<\eta<1$ is fixed and
    \[
        \frac1x\exp\big((\log x)^\eta\big)
        \leq|\delta|\leq
        \exp\big(-(\log x)^\eta\big),
    \]
    then, for every fixed $0<\eta'<\eta$,
    \[
        \sum_{\substack{p\leq x\\p\equiv a\bmod Q}}
        e(\delta p)
        \ll_{Q,\eta,\eta'}
        x\exp\big(-(\log x)^{\eta'}\big).
    \]

The third ingredient is the smooth approximation to digit indicators used in \cite[p.~24]{Drmota_01} and~\cite{Bassily_Katai_q_additive}. For $q\geq2$, $0\leq a<q$ and $0<\delta<\frac{1}{2q}$, put
\[
    F_{a,q,\delta}(x)
    :=
    \frac1\delta
    \int_{-\delta/2}^{\delta/2}
    \Id\bigg(
        \{x+t\}\in
        \Big[\frac aq,\frac{a+1}{q}\Big)
    \bigg)\,dt.
\]
Then $0\leq F_{a,q,\delta}\leq1$, and this function agrees with
the digit indicator outside the $\delta$-neighbourhoods of the
two endpoints. Its absolutely convergent Fourier expansion
\[
    F_{a,q,\delta}(x)
    =
    \sum_{h\in\Z}\widehat F_{a,q,\delta}(h)e(hx)
\]
satisfies
$\widehat F_{a,q,\delta}(0)=\frac1q$,
$\widehat F_{a,q,\delta}(h)=0$ if $h\neq0, \ q\mid h$,
and, for $h\neq0$,
\[
    |\widehat F_{a,q,\delta}(h)|
    \leq
    \min\Big(
        \frac1{\pi|h|},
        \frac1{\pi^2\delta h^2}
    \Big).
\]
Consequently, uniformly in $x$,
\[
    F_{a,q,\delta}(x)
    =
    \sum_{|h|\leq H}\widehat F_{a,q,\delta}(h)e(hx)
    +
    O\Big(\frac1{\delta H}\Big).
\]

\begin{proof}[Proof of Lemma~\ref{lem:central_digits_major_arc}]

We define
\begin{gather*}
    \mu_i:=\mu_{q_i}=\frac{q_i-1}{2},
    \qquad
    \sigma_i^2:=\sigma_{q_i}^2=\frac{q_i^2-1}{12}, \\
    T_1(n):=\sum_{j\in\mathcal J_1}\big(\varepsilon_j(n)-\mu_1\big),
    \qquad
    T_2(n):=\sum_{j\in\mathcal J_2}\big(\delta_j(n)-\mu_2\big), \\
    Z_1:=\sum_{j\in\mathcal J_1}(X_j-\mu_1),
    \qquad
    Z_2:=\sum_{j\in\mathcal J_2}(Y_j-\mu_2),
\end{gather*}
where the $X_j$'s are independent and uniformly distributed on
$\{0,\ldots,q_1-1\}$, the $Y_j$'s are independent and uniformly distributed
on $\{0,\ldots,q_2-1\}$, and the two families are independent. Since
\[
    s_{q_1}^{\ast}(n)=\mu_1\widetilde L_1+T_1(n),
    \qquad
    s_{q_2}^{\ast}(n)=\mu_2\widetilde L_2+T_2(n),
\]
it is enough to prove that, uniformly for
$|\alpha|,|\beta|\leq \frac{K}{\sqrt{\log x}}$,
one has
\begin{equation} \label{comparison_formula}
    \frac{1}{\pi(x; a_0, Q_0)}
    \sum_{\substack{p\le x\\p\equiv a_0\bmod Q_0}}
    e\big(\alpha T_1(p)+\beta T_2(p)\big)
    = \mathbb E e\big(\alpha Z_1+\beta Z_2\big) +
    o\big( K^{-2} \big).
\end{equation} Multiplying both sides by $  e(\alpha\mu_1\widetilde L_1+\beta\mu_2\widetilde L_2)$
then gives Lemma~\ref{lem:central_digits_major_arc}.

\vspace{1ex}

Fix $A>0$, and put
\[
    R:=\lceil A_0K^2\rceil,\qquad W:=2R,\qquad
    \widetilde A:=100(A+W+1),\qquad
    H:=\lfloor(\log x)^{\widetilde A}\rfloor,\qquad
    \delta:=H^{-1/2},
\] where $A_0>0$ is a sufficiently large constant. We will first reduce \eqref{comparison_formula} to the comparison of
mixed moments of $T_1,T_2$ and $Z_1,Z_2$ up to total order $2R$. Using the Taylor expansion of $e(x)$, we get
\begin{multline} \label{taylor_deterministic}
    \frac{1}{\pi(x; a_0, Q_0)}
    \sum_{\substack{p\le x\\p\equiv a_0\bmod Q_0}}
    e\big(\alpha T_1(p)+\beta T_2(p)\big)
    \\ =
    \sum_{m=0}^{2R-1}
    \frac{(2\pi i)^m}{m!}
    \frac{1}{\pi(x; a_0, Q_0)}
    \sum_{\substack{p\le x\\p\equiv a_0\bmod Q_0}}
    \big(\alpha T_1(p)+\beta T_2(p)\big)^m
    +\mathcal E_{\mathrm{det}},
\end{multline}
where
\[
    |\mathcal E_{\mathrm{det}}|
    \ll
    \frac{1}{(2R)!}
    \frac{1}{\pi(x; a_0, Q_0)}
    \sum_{\substack{p\le x\\p\equiv a_0\bmod Q_0}}
    \big|2\pi(\alpha T_1(p)+\beta T_2(p))\big|^{2R}.
\]
Similarly,
\begin{equation} \label{taylor_random}
    \mathbb E e\big(\alpha Z_1+\beta Z_2\big) =
    \sum_{m=0}^{2R-1}
    \frac{(2\pi i)^m}{m!}
    \mathbb E
    \big(\alpha Z_1+\beta Z_2\big)^m
    +\mathcal E_{\mathrm{rand}},
\end{equation}
where
\[
    |\mathcal E_{\mathrm{rand}}|
    \ll
    \frac{1}{(2R)!}
    \mathbb E
    \big|2\pi(\alpha Z_1+\beta Z_2)\big|^{2R}.
\]
Hoeffding's inequality~\cite[Theorem~2]{Hoeffding}
gives
\[
    \mathbb P\big(|Z_i|\geq t\big)
    \leq 2\exp\Big(-\frac{2t^2}{(q_i-1)^2\widetilde L_i}\Big), \qquad t > 0.
\]
Put $B_i:=(q_i-1)^2 \frac{\widetilde L_i}{2}$. Integrating the tail probability and substituting $u=\frac{t^2}{B_i}$, we obtain
\begin{multline}\label{random_moment_bound}
    \mathbb E|Z_i|^{2R}
    = 2R\int_0^\infty t^{2R-1}\mathbb P(|Z_i|\geq t)\,dt
    \leq 4R\int_0^\infty t^{2R-1}e^{-t^2/B_i}\,dt
     = \\ 2R B_i^R\int_0^\infty u^{R-1}e^{-u}\,du
     = 2(R!)B_i^R
    \leq \frac{(2R)!}{R!}(C_i\widetilde L_i)^R,
    \qquad i=1,2.
\end{multline}
By the Taylor remainder bound and the inequality
$|a+b|^{2R}\leq 2^{2R-1}(|a|^{2R}+|b|^{2R})$, we obtain
from~\eqref{random_moment_bound} that
\[
    |\mathcal E_{\mathrm{rand}}|
    \leq \frac{(2\pi)^{2R}}{(2R)!}
        \mathbb E|\alpha Z_1+\beta Z_2|^{2R}
    \leq \frac{(2\pi)^{2R}2^{2R-1}}{R!}
        \Big(
            (C_1\alpha^2\widetilde L_1)^R
            +(C_2\beta^2\widetilde L_2)^R
        \Big)
    \leq \frac{(CK^2)^R}{R!},
\]
where the last inequality follows from
$|\alpha|,|\beta|\leq \frac{K}{\sqrt{\log x}}$ and
$\widetilde L_i\asymp\log x$. Here $C$ depends only on the bases. Since $R=\lceil A_0K^2\rceil$ and $R!\geq(\frac{R}{e})^R$, choosing
$A_0\geq 2eC$ gives
\[
    | \mathcal E_{\mathrm{rand}} | \le \frac{(CK^2)^R}{R!}
    \leq \Big(\frac{eCK^2}{R}\Big)^R
    \leq 2^{-R}
    \leq \exp(-cK^2),
    \qquad c:=A_0\log 2.
\]

The same bound will hold for $\mathcal E_{\mathrm{det}}$ once we show that the moments up to order $2R$ are the same. More precisely, it is enough to prove that, for all $k,\ell\ge0$ with $k+\ell\le 2R$, 
\begin{equation} \label{mixed_moment_comparison}
    \frac{1}{\pi(x; a_0, Q_0)}
    \sum_{\substack{p\le x\\p\equiv a_0\bmod Q_0}}
    T_1(p)^kT_2(p)^\ell =
    \mathbb E Z_1^k Z_2^\ell +
    O\Big( \frac{1}{(\log x)^A} \Big).
\end{equation} Indeed, applying \eqref{mixed_moment_comparison} with $k+\ell=2R$, and
using \eqref{random_moment_bound}, gives the same upper bound
for the deterministic $2R$-th moment, up to a negligible error. Thus the proof of \eqref{comparison_formula} reduces to
\eqref{mixed_moment_comparison}.

We now prove \eqref{mixed_moment_comparison}. Expanding the powers, we get
\[
    T_1(p)^kT_2(p)^\ell = \sum_{\substack{d_1,\ldots,d_k\in\mathcal J_1\\              g_1,\ldots,g_\ell\in\mathcal J_2}}
    \prod_{s=1}^k(\varepsilon_{d_s}(p)-\mu_1)
    \prod_{t=1}^\ell(\delta_{g_t}(p)-\mu_2).
\]
It is therefore enough to compare the average of each fixed product with its
random analogue, uniformly for $k+\ell\le2R$, with an error small enough to survive the summation over all tuples of digit positions.

We fix such a tuple and group equal digit positions. Thus, we write the product in the
form
\[
    \prod_{s=1}^{u}(\varepsilon_{a_s}(p)-\mu_1)^{\kappa_s}
    \prod_{t=1}^{v}(\delta_{b_t}(p)-\mu_2)^{\lambda_t},
\]
where
\[
    a_1,\ldots,a_u\in\mathcal J_1,\qquad
    b_1,\ldots,b_v\in\mathcal J_2,
\]
are distinct inside each base, and
\[
    \kappa_1+\cdots+\kappa_u+\lambda_1+\cdots+\lambda_v = k+\ell \le 2R.
\] Since $q_1,q_2$ are fixed, this product is a finite linear combination of
digit-pattern indicators:
\begin{equation} \label{central_product_to_indicators}
    \prod_{s=1}^{u}(\varepsilon_{a_s}(p)-\mu_1)^{\kappa_s}
    \prod_{t=1}^{v}(\delta_{b_t}(p)-\mu_2)^{\lambda_t} =
    \sum_{\substack{e_1,\ldots,e_u\in\{0,\ldots,q_1-1\}\\
                    f_1,\ldots,f_v\in\{0,\ldots,q_2-1\}}}
    C_{\mathbf e,\mathbf f}
    \prod_{s=1}^{u}{\bf 1}_{\varepsilon_{a_s}(p)=e_s}
    \prod_{t=1}^{v}{\bf 1}_{\delta_{b_t}(p)=f_t},
\end{equation}
with $|C_{\mathbf e,\mathbf f}|\le C^{k+\ell}$ for 
some constant $C=C(q_1,q_2)$. Thus it remains to prove that for every fixed
choice of distinct central positions $a_s,b_t$ and digits $e_s,f_t$,
\begin{equation} \label{digit_pattern_asymp}
    \frac{1}{\pi(x; a_0, Q_0)}
    \sum_{\substack{p\le x\\p\equiv a_0\bmod Q_0}}
    \prod_{s=1}^{u}{\bf 1}_{\varepsilon_{a_s}(p)=e_s}
    \prod_{t=1}^{v}{\bf 1}_{\delta_{b_t}(p)=f_t} =
    \frac{1}{q_1^u q_2^v} +
    O\Big( \frac{1}{(\log x)^{A+2W}} \Big),
\end{equation}
uniformly for $u+v\le 2R$.
Summing over the digit positions and the possible digit values, including the coefficients in~\eqref{central_product_to_indicators},
costs at most $(C\log x)^W$. Thus the error in
\eqref{mixed_moment_comparison} is $O((\log x)^{-A})$.

It remains to prove \eqref{digit_pattern_asymp}.
We use the smooth digit indicators $F_{a,q,\delta}$ described
above. Since the digits are indexed starting from $0$, we have
\[
    \Id_{\varepsilon_{a_s}(p)=e_s}
    =
    \Id\bigg(
        \Big\{\frac{p}{q_1^{a_s+1}}\Big\}
        \in
        \Big[\frac{e_s}{q_1},\frac{e_s+1}{q_1}\Big)
    \bigg),
\]
and similarly in base $q_2$.

We first estimate the error in replacing these indicators
by their smooth approximations.
For $i\in\{1,2\}$, $j\in\mathcal J_i$ and $1\leq h\leq H$,
the central position of $j$ gives, for sufficiently large $x$,
\[
    \frac1x\exp((\log x)^{\nu/2})
    \leq
    \frac{h}{q_i^{j+1}}
    \leq
    \exp(-(\log x)^{\nu/2}).
\]
Thus Lemma~\ref{lem:prime_sum_small_frequency_AP} gives some
$\eta_0>0$ such that
\[
    \bigg|
        \frac1{\pi(x;a_0,Q_0)}
        \sum_{\substack{p\leq x\\p\equiv a_0\bmod Q_0}}
        e\Big(\frac{hp}{q_i^{j+1}}\Big)
    \bigg|
    \ll
    \exp(-(\log x)^{\eta_0}),
\]
uniformly in these ranges.

Applying the Erd\"os--Tur\'an inequality to an
interval of length $2\delta$ centred at $b\in\R/\Z$, we obtain
\begin{align*}
    \frac1{\pi(x;a_0,Q_0)}
    \sum_{\substack{p\leq x\\p\equiv a_0\bmod Q_0}}
    \Id\bigg(
        \Big\|\frac{p}{q_i^{j+1}}-b\Big\|\leq\delta
    \bigg)
    \ll
    \delta+\frac1H &
    \\ +
    \sum_{h=1}^H\frac1h
    \bigg|
        \frac1{\pi(x;a_0,Q_0)}
        \sum_{\substack{p\leq x\\p\equiv a_0\bmod Q_0}} &
        e\Big(\frac{hp}{q_i^{j+1}}\Big)
    \bigg|
    \ll H^{-1/2}.
\end{align*}
Applying this at the two endpoints of each digit interval
shows that replacing the product of the digit indicators by
\[
    \prod_{s=1}^u
    F_{e_s,q_1,\delta}\Big(\frac{p}{q_1^{a_s+1}}\Big)
    \prod_{t=1}^v
    F_{f_t,q_2,\delta}\Big(\frac{p}{q_2^{b_t+1}}\Big)
\]
changes their normalized prime average by $O(RH^{-1/2})$.

Next, we truncate the Fourier expansions of $F_{a,q,\delta}$ at
$|h|\leq H$. Since $\delta=H^{-1/2}$, each truncation has uniform
error at most $CH^{-1/2}$. The smooth functions take values in
$[0,1]$, so their truncated Fourier sums have absolute value at
most $1+CH^{-1/2}$. Applying Lemma~\ref{lem_replace_product} to
the $u+v\leq 2R$ factors, we see that the error in their product
is at most
\[
    2RCH^{-1/2}(1+CH^{-1/2})^{2R-1}
    \leq 2RCH^{-1/2}\exp(2RCH^{-1/2})
    \ll RH^{-1/2},
\]
since $RH^{-1/2}=o(1)$ by our choice of $H$. Expanding the resulting product, we obtain
\begin{multline}\label{digit_pattern_vaaler}
    \frac{1}{\pi(x;a_0,Q_0)}
    \sum_{\substack{p\leq x\\p\equiv a_0\bmod Q_0}}
    \prod_{s=1}^{u}{\bf 1}_{\varepsilon_{a_s}(p)=e_s}
    \prod_{t=1}^{v}{\bf 1}_{\delta_{b_t}(p)=f_t}
    =
    \frac1{q_1^u q_2^v}
    +
    O(RH^{-1/2})
    \\ +
    O\bigg(
        \sum_{\substack{|h_1|,\ldots,|h_u|\leq H\\
                        |r_1|,\ldots,|r_v|\leq H\\
                        (\bm h,\bm r)\neq\bm0}}
        r(\bm h,\bm r)
        \bigg|
            \frac1{\pi(x;a_0,Q_0)}
            \sum_{\substack{p\leq x\\p\equiv a_0\bmod Q_0}}
            e\Big(
                p\Big(
                    \sum_{s=1}^{u}\frac{h_s}{q_1^{a_s+1}}
                    +
                    \sum_{t=1}^{v}\frac{r_t}{q_2^{b_t+1}}
                \Big)
            \Big)
        \bigg|
    \bigg),
\end{multline}
where $r(\bm h,\bm r)=0$ if some nonzero $h_s$ is divisible
by $q_1$, or some nonzero $r_t$ is divisible by $q_2$, and
\[
    r(\bm h,\bm r)
    :=
    \bigg(
        \prod_{s=1}^{u}\max(1,|h_s|)
        \prod_{t=1}^{v}\max(1,|r_t|)
    \bigg)^{-1}
\]
otherwise. Clearly $H^{-1/2}\ll(\log x)^{-\tilde A/2}$, and
\begin{equation}\label{pure_sum}
    \sum_{\substack{|h_1|,\ldots,|h_u|\leq H\\
                    |r_1|,\ldots,|r_v|\leq H}}
    r(\mathbf h,\mathbf r)
    \leq
    \bigg(1+2\sum_{h=1}^{H}\frac1h\bigg)^{u+v}
    \leq (C\log H)^W.
\end{equation} Therefore \eqref{digit_pattern_asymp} will follow once we prove that, for
every vector $(\bm{h}, \bm{r})$ (corresponding to a non-zero weight $r(\bm{h}, \bm{r})$) appearing in the sum, one has
\begin{equation} \label{prime_exp_sum_needed}
    \sum_{\substack{p\le x\\p\equiv a_0\bmod Q_0}}
    e(\theta_{\mathbf h,\mathbf r}p)
    \ll x \exp \big( -(\log x)^{\eta_2} \big),
\end{equation}
where
\[
    \theta := \theta_{\mathbf h,\mathbf r} =
    \sum_{s=1}^{u}\frac{h_s}{q_1^{a_s+1}}
    + \sum_{t=1}^{v}\frac{r_t}{q_2^{b_t+1}}.
\]

It remains to prove the necessary lower bound for the frequencies appearing in
\eqref{prime_exp_sum_needed} as the necessary upper bound  follows immediately. Fix a nonzero vector occurring in the
sum in \eqref{digit_pattern_vaaler} with
$|h_s|,|r_t|\le H$, $h_s=0$ or $q_1 \nmid h_s$, and $r_t=0$ or $q_2 \nmid r_t$, and not all $h_s,r_t$ are zero. Recall that $u+v\le 2R$, and that
$L_1^\nu<a_s \le L_1-L_1^\nu$, $L_2^\nu < b_t \le L_2-L_2^\nu$.
We will show that, for some $\eta_1>0$,
\begin{equation} \label{theta_lower_bound}
    \|\theta\| =
    |\theta| \ge
    \frac1x \exp \big((\log x)^{\eta_1} \big).
\end{equation}
The equality $\|\theta\|=|\theta|$ follows from the upper bound
\[
    |\theta|
    \le
    (u+v)H
    \big(q_1^{-L_1^\nu}+q_2^{-L_2^\nu}\big)
    \le
    \exp(-c(\log x)^\nu).
\]

Recall that $W=2R$. We will choose exponents $0 <\nu_1<\nu_2<\cdots<\nu_W<\nu$
such that, for every $1\le j\le W$,
\[
    (\log\log x)
    \Big(\log H+\sum_{\ell<j}(\log x)^{\nu_\ell}\Big)
    = o\big((\log x)^{\nu_j}\big).
\] Precisely, put $\nu_j:=\frac{j\cdot \nu}{W+1}$.
List all nonzero summands in $\theta$ as
$\tau_1,\ldots,\tau_m$; $m\le W$, where each $\tau_\ell$ is of the form $\frac{h_s}{q_1^{a_s+1}}$ or
$\frac{r_t}{q_2^{b_t+1}}$. Reorder them so that
$|\tau_1|\ge|\tau_2|\ge\cdots\ge|\tau_m|$.
Write $\lambda_\ell:=|\tau_\ell|$.
We distinguish two cases.

\medskip

\noindent
\textit{Case 1: no large gap.}
Assume that for every $1\le \ell<m$,
\begin{equation} \label{no_large_gap_assumption}
    \lambda_{\ell+1} >
    \lambda_\ell\exp \big(-(\log x)^{\nu_\ell} \big).
\end{equation}
Group the $q_1$-terms and the $q_2$-terms separately:
\[
    \theta=\theta_1+\theta_2,
    \qquad
    \theta_1:=\sum_{s=1}^{u}\frac{h_s}{q_1^{a_s+1}},
    \qquad
    \theta_2:=\sum_{t=1}^{v}\frac{r_t}{q_2^{b_t+1}}.
\]
If $\theta_1\ne0$, let
$A_1:=\max\{a_s:h_s\ne0\}$.
Then
\[
    \theta_1=\frac{M_1}{q_1^{A_1+1}},
    \qquad
    M_1:=\sum_{s:h_s\ne0}h_s q_1^{A_1-a_s}.
\]
Since the positions $a_s$ are distinct, the term with $a_s=A_1$ is unique.
Hence, $q_1 \nmid M_1$.

Similarly, if $\theta_2\ne0$, then
\[
    \theta_2=\frac{M_2}{q_2^{A_2+1}},
    \qquad
    q_2\nmid M_2.
\] For each nonempty base, the term at position $A_i$ has
absolute value at least $\lambda_m$ and coefficient at most
$H$. Hence
\[
    q_i^{A_i+1}\leq\frac{H}{\lambda_m},
    \qquad
    |M_i|
    \leq W\lambda_1q_i^{A_i+1}
    \leq WH\frac{\lambda_1}{\lambda_m}.
\]
By~\eqref{no_large_gap_assumption}, we therefore have
\[
    \log\big(2\max_i|M_i|\big)
    \leq
    \log(2WH)+\sum_{\ell<m}(\log x)^{\nu_\ell},
\]
where the maximum is taken over the nonempty bases.
Since $W\ll(\log\log\log x)^2$, the ratio
$(\log x)^{\nu/(W+1)}$ grows faster than any fixed power
of $\log\log x$. Hence, uniformly for $1\leq j\leq W$,
\[
    (\log\log x)
    \Big(\log(2WH)+\sum_{\ell<j}(\log x)^{\nu_\ell}\Big)
    =o\big((\log x)^{\nu_j}\big).
\]
If both $\theta_1$ and $\theta_2$ are nonzero, Lemma~\ref{Baker_lemma} gives
\[
    |\theta|
    \ge
    \max \bigg(
        \frac{|M_1|}{q_1^{A_1+1}},
        \frac{|M_2|}{q_2^{A_2+1}}
    \bigg)
    \exp \Big(
        -C(\log\log x)\log (2\max(|M_1|,|M_2|))
    \Big).
\]
If only one of $\theta_1,\theta_2$ is nonzero, the same conclusion holds
without the exponential loss. Since the digit positions are central, $A_i\le L_i-L_i^\nu$, and therefore
\[
    q_i^{-A_i} \gg
    \frac1x \exp \big(c(\log x)^\nu\big).
\] 
Thus
\[
    |\theta| \ge
    \frac1x \exp \Big(c(\log x)^\nu-o((\log x)^\nu)\Big) \ge
    \frac1x \exp\big((\log x)^{\eta_1}\big),
\] where we can take $\eta_1 = \frac{\nu}{2}$. 

\medskip

\noindent
\textit{Case 2: at least one large gap.}
Let $j$ be the first index such that
$\lambda_{j+1} \le \lambda_j \exp(-(\log x)^{\nu_j})$.
Write
$T_1 := \tau_1+\cdots+\tau_j$,
$T_2 := \tau_{j+1}+\cdots+\tau_m$.
By the minimality of $j$, the terms in $T_1$ have no large gap. Therefore, applying the argument from \textit{Case~1} to $T_1$ instead of $\theta$, we get
$|T_1| \ge \lambda_j \exp (-o((\log x)^{\nu_j}))$.
On the other hand, $|T_2| \le W\lambda_{j+1} \le W\lambda_j\exp(-(\log x)^{\nu_j})
\le \frac12 |T_1|$ for all sufficiently large $x$. Hence
$|\theta|=|T_1+T_2|\ge |T_1|-|T_2|\ge \frac12|T_1|$. Finally, since every nonzero summand is supported at a central digit position,
\[
    \lambda_j \gg
    \min \big(q_1^{-L_1+L_1^\nu},q_2^{-L_2+L_2^\nu} \big) \gg
    \frac1x\exp\big( c(\log x)^\nu \big).
\] Thus, when $\eta_1>0$ is sufficiently small, we have
$|\theta| \ge \frac1x\exp ((\log x)^{\eta_1})$, as desired.

Applying Lemma~\ref{lem:prime_sum_small_frequency_AP} with $Q=Q_0, a=a_0, \delta=\theta$,
and using~\eqref{theta_lower_bound}, we obtain
\[
    \sum_{\substack{p\le x\\p\equiv a_0\bmod Q_0}}
    e(\theta p)
    \ll
    x\exp(-(\log x)^{\eta_2})
\]
for some $\eta_2>0$. This is precisely
\eqref{prime_exp_sum_needed}.
Substituting this estimate into \eqref{digit_pattern_vaaler} and using~\eqref{pure_sum}, 
we get
\begin{multline*}
    \frac{1}{\pi(x; a_0, Q_0)}
    \sum_{\substack{p\le x\\p\equiv a_0\bmod Q_0}}
    \prod_{s=1}^{u}{\bf 1}_{\varepsilon_{a_s}(p)=e_s}
    \prod_{t=1}^{v}{\bf 1}_{\delta_{b_t}(p)=f_t} \\ =
    \frac1{q_1^u q_2^v}
+ O\big(RH^{-1/2}\big)
+ O\Big((\log x)(C\log H)^W
        \exp\big(-(\log x)^{\eta_2}\big)\Big)
=
\frac1{q_1^u q_2^v}
+ O\big((\log x)^{-A-2W}\big).
\end{multline*} 
This proves~\eqref{digit_pattern_asymp} and hence, after summing
over the digit positions,~\eqref{mixed_moment_comparison},
uniformly for $k+\ell\leq 2R$.
We now return to the Taylor expansions
\eqref{taylor_deterministic} and~\eqref{taylor_random}.
Put $B:=2\pi(|\alpha|+|\beta|)$. By the binomial theorem
and~\eqref{mixed_moment_comparison}, the difference between
their main parts is
\[
    \ll (\log x)^{-A}\sum_{m=0}^{2R-1}\frac{B^m}{m!}
    \ll (\log x)^{-A},
\]
since $B\ll \frac{K}{\sqrt{\log x}}=o(1)$. Applying the same moment comparison at order $2R$ in the bound for the deterministic remainder gives
\[
    |\mathcal E_{\mathrm{det}}|
    \leq
    \frac{(2\pi)^{2R}}{(2R)!}
    \mathbb E|\alpha Z_1+\beta Z_2|^{2R}
    + O\Big((\log x)^{-A}\frac{B^{2R}}{(2R)!}\Big)
    \ll e^{-cK^2}+(\log x)^{-A}.
\]
Together with the bound for $\mathcal E_{\mathrm{rand}}$, this
shows that the error in~\eqref{comparison_formula} is
\[
    O\big(e^{-cK^2}+(\log x)^{-A}\big)=o(K^{-2}).
\]
\end{proof}

We now compute the main term in the local theorem. For $q\ge2$, set
\[
    \Phi_q(t):=\frac1q\sum_{a=0}^{q-1}e(ta).
\]
A Taylor expansion at $t=0$ gives
\[
    \Phi_q(t) =
    e(\mu_q t)
    \exp(-2\pi^2\sigma_q^2t^2)
    \big(1+O_q(|t|^3)\big),
\] uniformly for $|t|\le \frac{1}{10q}$. Hence, uniformly on the major arcs,
\[
    \Phi_{q_i}(t)^{\widetilde L_i}
    = e(\mu_{q_i}t\,\widetilde L_i)
    \exp(-2\pi^2\sigma_{q_i}^2t^2\widetilde L_i)
    \Big(
        1+O\big(|t|^3\widetilde L_i\big)
    \Big).
\]
Since $|t|^3\widetilde L_i \ll \frac{K^3}{\sqrt{\log x}}
= o(1)$, we obtain from Lemma~\ref{lem:central_digits_major_arc} and
\eqref{truncate_boundary_digits}
\begin{multline*}
    S_{\mathcal M}(x)
    = (q_1-1)(q_2-1)\pi(x; a_0, Q_0)
    \\ \cdot
    \int_{-K/\sqrt{\log x}}^{K/\sqrt{\log x}}
    e\big(\alpha(\mu_{q_1}\widetilde L_1-k_1)\big)
    \exp(-2\pi^2\sigma_{q_1}^2\alpha^2\widetilde L_1)
    \,d\alpha
    \\ \cdot
    \int_{-K/\sqrt{\log x}}^{K/\sqrt{\log x}}
    e\big(\beta(\mu_{q_2}\widetilde L_2-k_2)\big)
    \exp(-2\pi^2\sigma_{q_2}^2\beta^2\widetilde L_2)
    \,d\beta + 
    o \Big(\frac{\pi(x)}{\log x}\Big).
\end{multline*}

Next, we can replace $\widetilde L_i$ by $\log_{q_i}x$. Indeed, $\widetilde L_i = \log_{q_i}x+O((\log x)^\nu)$,
and on the major arcs this replacement changes the integrand by
\[
    1+O\Big(
        \frac{K(\log x)^\nu}{\sqrt{\log x}}
        +
        \frac{K^2(\log x)^\nu}{\log x}
    \Big)
    = 1+o(1).
\]
Consequently,
\begin{multline*}
    S_{\mathcal M}(x) =
    (q_1-1)(q_2-1) \cdot \pi(x;a_0, Q_0)
    \\ \cdot
    \prod_{i=1}^2
    \int_{-K/\sqrt{\log x}}^{K/\sqrt{\log x}}
    e\big(\alpha_i (\mu_{q_i}\log_{q_i}x-k_i)\big)
    \exp\big(-2\pi^2\sigma_{q_i}^2\alpha_i^2\log_{q_i}x\big)
    \,d\alpha_i +
    o \Big(\frac{\pi(x)}{\log x}\Big).
\end{multline*}

We extend each integral to the whole real line. The Gaussian tail for each extension contributes
$\ll \frac{\pi(x)}{\log x} \exp(-cK^2)$. Therefore
\begin{multline*} 
    S_{\mathcal M}(x) =
    (q_1-1)(q_2-1)\pi(x; a_0, Q_0)
    \\ \cdot
    \prod_{i=1}^2
    \int_{\mathbb R}
    e\big(\alpha(\mu_{q_i}\log_{q_i}x-k_i)\big)
    \exp(-2\pi^2\sigma_{q_i}^2\alpha^2\log_{q_i}x)
    \,d\alpha
    + O\Big( \frac{\pi(x)}{\log x} \exp(-cK^2) \Big) + 
    o \Big(\frac{\pi(x)}{\log x}\Big).
\end{multline*} 

The Fourier transform of the Gaussian gives
\[
    \int_{\mathbb R}
    e(\alpha y)
    \exp(-2\pi^2\sigma^2L\alpha^2)
    \,d\alpha =
    \frac{1}{\sqrt{2\pi\sigma^2L}}
    \exp\Big(-\frac{y^2}{2\sigma^2L}\Big).
\]
Applying this with
$y=\mu_{q_i}\log_{q_i}x-k_i$, $L=\log_{q_i}x$,
$\sigma^2=\sigma_{q_i}^2$,
we obtain 
\begin{align*}
    S_{\mathcal M}(x) =
    (q_1-1)(q_2-1)\pi(x; a_0, Q_0) & \\
    \cdot \prod_{i=1}^2 \bigg(
    \frac{1}{
        \sqrt{2\pi\sigma_{q_i}^2\log_{q_i}x}
    }
    \exp&\Big(
        -
        \frac{
            (k_i-\mu_{q_i}\log_{q_i}x)^2
        }{
            2\sigma_{q_i}^2\log_{q_i}x
        }
    \Big) \bigg)
    +
    o \Big(\frac{\pi(x)}{\log x}\Big).
\end{align*}

Finally, by \eqref{PNT_fixed_AP}, 
\[
    \pi(x;a_0, Q_0) =
    \frac{\pi(x)}{\varphi(Q_0)} \big( 1 + o(1) \big).
\] Since $Q_0=\frac{(q_1-1)(q_2-1)}{d}$, this yields the desired formula.



	\appendix

    \section{Proof of Proposition~\ref{th_decompose_aut}} \label{appendix_proof_of_prop}
    It follows from~\cite{BKM23} (Theorem 5.4, Corollary 5.7) that we can write $a(n)$ as a finite sum of so called basic functions which take the form
    \[
        \alpha(f(n)) \cdot g(n),
    \]
    where (with the notation in~\cite{BKM23}) $f = \rho\circ\lambda(s_0, \bullet): \N_0 \to \C^{d\times d}$ and $g(n) = \Id\rb{\delta(s_0, (n)_q) = s}$ is a synchronizing automatic sequence. Moreover, by Lemma 4.11 of~\cite{Mullner17} we have that $f$ has the carry property and, by Theorem 5.8 of~\cite{BKM23}, $f$ is either periodic or highly Gowers uniform.

    We briefly sketch how one can identify the structured contribution with the average in Section~\ref{subsec_structured_part}. This will be also done in more details and in a more general setting in an upcoming paper by Adamczewski, Konieczny and the first author. In the notation of~\cite[Section~5]{BKM23}, fix the terminal minimal set $M_i$ and the input residue $r\bmod d'$. By~(T2), the possible group labels form the coset $G_0g_0^r$. Averaging over this coset retains precisely the Fourier components whose representations are trivial on $G_0$.

    The states reached by these labels form $S_{i,r\bmod h}$: indeed, $h\mid d'$ by~\cite[(41)]{BKM23}, since every identity-labelled return to the initial tuple returns $q_0$ to itself. 
    Conversely, for $s\in S_{i,r\bmod h}$, choose a word $w$ with $\delta(Q,w)=M_i$ and a word $v$ with $\delta(q_0,vw)=s$. Then $[vw]_q\equiv r\bmod h$. 
    Since $\gcd(q,d')=1$ and $h\mid d'$, the congruence $[vw]_q\equiv r\bmod h$ implies that $q^{-\abs{vw}}(r-[vw]_q)\bmod d'$ is a multiple of $h$. By~\cite[Lemma~4.3]{Konieczny2023}, we may therefore choose a return word $u$ at $q_0$ with this residue. Then $[uvw]_q\equiv r\pmod{d'}$, and the suffix $w$ still forces the terminal minimal set $M_i$.
    Finally, each state in this orbit occurs equally often as the label ranges over the coset, by the orbit--stabilizer theorem. The structured output is therefore the stated average of $\tau$.

    We note that synchronizing automatic sequences always satisfy the carry property (when they take values in $\U(d)$).
    \begin{lemma}\label{lem_synch_carry}
        Let $(s(n))_{n\in\N}$ be a synchronizing $q$-automatic sequence with values in $\U(d)$ for some $d\in \N$. Then $s$ satisfies the carry property in base $q$.
    \end{lemma}
    \begin{proof}
        We need to bound the number of integers $0 \leq \ell <q^{\kappa_1}$ such that there exists $(n_1, n_2) \in \{0,\ldots, q^{\kappa_2} -1\}^2$ with
		\begin{align}\label{eq_carry_2}
			s(\ell q^{\kappa_2} + n_1 + n_2)^H s(\ell q^{\kappa_2} + n_1) \neq s^{(\lambda)}(\ell q^{\kappa_2} + n_1 + n_2)^H s^{(\lambda)}(\ell q^{\kappa_2} + n_1).
		\end{align}
        This can only happen when
        \[
            s(\ell q^{\kappa_2} + n_1) \neq s^{(\lambda)}(\ell q^{\kappa_2} + n_1)\qquad \text{or}\qquad s^{(\lambda)}(\ell q^{\kappa_2} + n_1 + n_2)\neq s(\ell q^{\kappa_2} + n_1 + n_2),
        \]
        so, in particular, if there exists some $n\in \{0,\ldots, 2\cdot q^{\kappa_2}-2\}$ such that
        \begin{align}\label{eq_carry_synch}
            s(\ell q^{\kappa_2} + n) \neq s^{(\lambda)}(\ell q^{\kappa_2} + n).
        \end{align}
        We note that the digits of $\ell q^{\kappa_2} + n$ between positions $\lambda$ and $\kappa_2$ are either $(\ell)^{\lambda-\kappa_2}_q$ (where $(n)_q^{x}$ denotes the base $q$ expansion of $n$ modulo $q^x$ with length $x$) or $(\ell+1)^{\lambda-\kappa_2}_q$ and if both of them are synchronizing, then~\eqref{eq_carry_synch} is always false. 
        Thus, the number of $\ell$ such that~\eqref{eq_carry_2} holds is at most twice the number of words of length $\lambda-\kappa_2$ that are not synchronizing times $q^{\kappa_1-(\lambda-\kappa_2)}$ which is at most $c q^{\kappa_1-\eta(\lambda-\kappa_2)}$ by Lemma~2.2 in~\cite{DDM}.
    \end{proof}

    We have now the necessary tools to finish the proof of Proposition~\ref{th_decompose_aut}.
    We rewrite $g(n)$ as
    \[
        g(n) = \frac{1}{2} - \frac{1}{2} \cdot (-1)^{\Id\rb{\delta(s_0, (n)_q) = s}}.
    \]
    Thus, we rewrite the basic function as
    \[
        \Big( \frac{\alpha}{2} \Big) (f(n)) + \Big( \frac{-\alpha}{2}\Big) \Big( f(n) \cdot (-1)^{\Id (\delta(s_0, (n)_q) = s)} \Big).
    \]
    We see that both summands satisfy the carry property, as $f$ has the carry property and the sign factor is scalar and has the carry property by Lemma~\ref{lem_synch_carry}. Moreover, when $f$ is periodic then we have already the desired properties of the structured part. When $f$ is highly Gowers uniform, then so is each entry of $f(n)g(n)$ by~\cite[Theorem 5.8 (2)]{BKM23}. Since $g(n) \in \{0,1\}$, we have $f(n) (-1)^{g(n)} = f(n)-2f(n)g(n)$, so $f(n) (-1)^{g(n)}$ is also highly Gowers uniform.
    This finishes the proof.


    \section{An example with a two-dimensional Fourier component}
    \label{app:matrix_example}
    
    We recall Example~\ref{ex_complicated_automaton} where we use the output function $\tau(a) = \tau(b) = \tau(d) = \tau(e) = 0, \tau(c) = 1$. We write $s_0 = \{a,b,c\}, s_1 = \{d,e,c\}$ with $\delta(s_0, 0) = s_0, \delta(s_0, 1) = s_1, \delta(s_1, 0) = s_0, \delta(s_1, 1) = s_0$ and $\lambda(s_0, 0) = (23), \lambda(s_0, 1) = (12), \lambda(s_1, 0) = (23), \lambda(s_1, 1) = (1)$ (where we use the usual cycle notation for permutations).

    We compose permutations from right to left, so each new edge label multiplies the accumulated permutation on the left.
    The initial state $a$ occupies position $1$ in $s_0$, and the only state with output $1$, namely $c$, occupies position $3$ in both triples. 
    Thus, putting $g(n):=\lambda(s_0,(n)_2)$, we have
    \[
    a(n)=f(g(n)),
    \qquad
    f(g):=\mathbf{1}_{\{g(1)=3\}}
    =\mathbf{1}_{\{g=(13)\}}+\mathbf{1}_{\{g=(132)\}}.
    \]
    Therefore, we are interested in rewriting $f(g) = \Id\rb{g = (13)} + \Id\rb{g = (132)}$ using irreducible representations.
    The three irreducible representations of $S_3$ are the trivial
representation $1$, the sign representation $\operatorname{sgn}$,
and the two-dimensional standard representation $\operatorname{std}$.
In a suitable orthonormal basis, the latter is given by
\begin{align*}
    \operatorname{std}(\mathrm{id})
        &= \begin{pmatrix}1&0\\0&1\end{pmatrix},
    &
    \operatorname{std}((13))
        &= \begin{pmatrix}-1&0\\0&1\end{pmatrix}, \\
    \operatorname{std}((12))
        &= \frac12\begin{pmatrix}1&\sqrt{3}\\\sqrt{3}&-1\end{pmatrix},
    &
    \operatorname{std}((23))
        &= \frac12\begin{pmatrix}1&-\sqrt{3}\\-\sqrt{3}&-1\end{pmatrix}, \\
    \operatorname{std}((123))
        &= \frac12\begin{pmatrix}-1&-\sqrt{3}\\\sqrt{3}&-1\end{pmatrix},
    &
    \operatorname{std}((132))
        &= \frac12\begin{pmatrix}-1&\sqrt{3}\\-\sqrt{3}&-1\end{pmatrix}.
\end{align*}
For $\rho\in\{1,\operatorname{sgn},\operatorname{std}\}$, define
\[
    \widehat f(\rho):=\sum_{g\in S_3} f(g)\rho(g^{-1}).
\]
Since $(13)$ is odd and $(132)$ is even, we obtain
\[
    \widehat f(1)=2,\qquad
    \widehat f(\operatorname{sgn})=0,\qquad
    \widehat f(\operatorname{std})
        =\frac12\begin{pmatrix}-3&-\sqrt{3}\\\sqrt{3}&1\end{pmatrix}.
\]
Fourier inversion on $S_3$ therefore gives
\begin{align*}
    f(g)
    &=\frac{1}{6}
      \sum_{\rho\in\{1,\operatorname{sgn},\operatorname{std}\}}
      d_\rho\operatorname{tr}\big(\widehat f(\rho)\rho(g)\big) \\
    &=\frac13+\alpha_2\big(\operatorname{std}(g)\big),
\end{align*}
where $d_\rho$ is the dimension of $\rho$ and
\[
    \alpha_2\big((m_{i,j})_{1\leq i,j\leq2}\big)
    :=
    -\frac12 m_{1,1}
    +\frac{1}{2\sqrt{3}}m_{1,2}
    -\frac{1}{2\sqrt{3}}m_{2,1}
    +\frac16 m_{2,2}.
\]

    In total we have
    \begin{align*}
        a(n) = \frac{1}{3} + \alpha_2(std(\lambda(s_0, (n)_2))),
    \end{align*}
    where $\frac{1}{3}$ corresponds to the structured part and $std(\lambda(s_0, (\bullet)_2))$ is highly Gowers uniform.

	\bibliographystyle{abbrv}
	\bibliography{bibliography}
	
\end{document}